\documentclass[11pt,a4paper]{article}
\usepackage[T1]{fontenc}
\usepackage{lmodern}
\usepackage[hmargin=27mm,top=24mm,bottom=26mm]{geometry}
\usepackage{amsmath,amssymb,amsthm,microtype,xcolor,etoolbox,tikz}
\usepackage[colorlinks=true,linkcolor=blue!35!black,citecolor=blue!35!black,urlcolor=blue!35!black]{hyperref}
\hypersetup{pdftitle={Infinite cycles and the Poisson-Dirichlet law for random interchange},pdfauthor={Andreas Klippel}}
\allowdisplaybreaks[1]
\newtheorem{theorem}{Theorem}[section]
\newtheorem{lemma}[theorem]{Lemma}
\newtheorem{proposition}[theorem]{Proposition}
\newtheorem{corollary}[theorem]{Corollary}
\numberwithin{equation}{section}
\newcommand{\T}{\mathbb T_L^d}
\newcommand{\Pp}{\mathbb P_L}
\newcommand{\Ee}{\mathbb E_L}
\newcommand{\ind}{\mathbf 1}
\DeclareMathOperator{\dist}{dist}
\DeclareMathOperator{\divg}{div}
\title{Infinite cycles and the Poisson-Dirichlet law\\for random interchange}
\author{Andreas Klippel}
\newcommand{\affiliation}{Institut f\"ur Mathematik, Johannes Gutenberg-Universit\"at Mainz\\
Staudingerweg 9, 55128 Mainz, Germany\\
\href{mailto:anklippe@uni-mainz.de}{anklippe@uni-mainz.de}}
\date{21 December 2026}
\makeatletter
\renewcommand{\maketitle}{
  \begin{center}
  {\LARGE \@title\par}
  \medskip{\large\@author\par}
  \smallskip{\small\affiliation\par}
  \medskip{\normalsize\@date\par}
  \end{center}}
\makeatother
\begin{document}
\maketitle

\begin{abstract}
We show that the random interchange process on $\mathbb Z^d$, $d\geq3$, has
infinite cycles at all sufficiently large times. This was conjectured by
T\'oth~\cite{Toth} in 1993 and proved for $d\geq5$ by Elboim and Sly~\cite{ES}.
The density $\rho_\beta$ of the sites on infinite cycles at time $\beta$ satisfies
$1-\rho_\beta\sim\zeta(d/2)(4\pi\beta)^{-d/2}$ as $\beta\to\infty$, where $\zeta$ is the
Riemann zeta function. On the torus of side length $L$, a fraction
$\rho_\beta+o(1)$ of the sites lies on cycles whose length is of order $L^d$, and
the ordered lengths of these cycles, divided by their sum, converge to the
Poisson-Dirichlet law with parameter one. The last statement was conjectured, for all times above a critical time, by
Goldschmidt, Ueltschi and Windridge~\cite{GUW} (2011) and by Ioffe and
T\'oth~\cite[Conjecture~2]{IT} (2020).
\end{abstract}

\begingroup
\renewcommand{\abstractname}{Use of AI}
\begin{abstract}
GPT-6.2 Astra (OpenAI) was used to find the literature related to~\cite{Bloch}. Claude
Opus 5.5 (Anthropic) was used in an interactive process to understand the
papers~\cite{OAI} and~\cite{Bloch} on the Heisenberg ferromagnet, which led to an
understanding of how their methods can be transferred to the random interchange process.
Claude Opus 5.5 helped to generate a first draft, which was then completely revised and
rewritten by the author.
This model was also used to review several versions of the manuscript, which led to
improvements of some of the statements. GPT-6.2 Astra also helped with arguments in the
proof of the Poisson-Dirichlet law, especially with Lemma~\ref{lem:pairs} and the
estimates~\eqref{eq:chain-bounded} and~\eqref{eq:pairs}. All AI-assisted text and
mathematical arguments were reviewed and verified by the author, who takes
full responsibility for the correctness of the proofs and the final content of the
manuscript.
\end{abstract}
\endgroup

\begingroup
\footnotesize
\makeatletter\patchcmd{\l@section}{1.0em}{0.45em}{}{}\makeatother
\tableofcontents
\endgroup
\clearpage
\section{Introduction}
Let $(V,\mathcal E)$ be a finite graph and let $\omega_e$, $e\in\mathcal E$, be
independent Poisson processes of rate one on $(0,\infty)$. Starting from
$\pi_0=\mathrm{id}$ we set $\pi_t=(x\,y)\,\pi_{t-}$ whenever
$t\in\omega_{\{x,y\}}$. This random walk $(\pi_t)_{t\geq0}$ on the permutations of
$V$ is the \emph{random interchange process}, or random stirring process, of
Harris~\cite{Harris}, who also constructed it on $\mathbb Z^d$. Here $\pi_t(x)$
is the position at time $t$ of the particle that starts at $x$, and $(\pi_t(x))_{t\geq0}$ is a simple
random walk in continuous time that crosses every edge at rate one. In this paper we study how long the cycles of
$\pi_t$ are if $t$ is large. We prove that for $d\geq3$ some cycles of $\pi_t$ on
$\mathbb Z^d$ are infinite, and that on a torus with $N$ sites a positive fraction of the
sites lies on cycles whose length is of order $N$.

The question goes back to the work of Powers~\cite{Powers} and T\'oth~\cite{Toth} on the
quantum Heisenberg ferromagnet with spin $1/2$. Let $S^3_x$ be the third component of the
spin at $x\in V$, let $\langle\,\cdot\,\rangle$ be the thermal expectation at an inverse
temperature proportional to $t$, and let $c(\sigma)$ be the number of cycles of a permutation
$\sigma$. In this notation T\'oth's formula reads
\[
 \langle S^3_xS^3_y\rangle
 =\frac14\,\frac{\mathbb E\bigl[2^{c(\pi_t)}\ind_{\{x\text{ and }y\text{ are in the same cycle of }\pi_t\}}\bigr]}
      {\mathbb E\bigl[2^{c(\pi_t)}\bigr]} .
\]
The ferromagnet has long-range order if the left side is at least a constant $c>0$ for all
$x,y\in V$ and all sizes of $V$. By the formula this is a statement about the long cycles of $\pi_t$ if
every permutation $\sigma$ has the additional weight $2^{c(\sigma)}$. In the present paper
this weight is absent. Similar formulas hold for the
antiferromagnet~\cite{AN} and for the Bose gas~\cite{Feynman}, where long cycles correspond to
Bose-Einstein condensation, see~\cite{GUW,Ueltschi} for surveys.

T\'oth~\cite{Toth} conjectured in 1993 that for $d=2$ all cycles of $\pi_t$ are finite at every
time $t$, and that for $d\geq3$ there are infinite cycles for all $t$ above a critical time
$\beta_c(d)\in(0,\infty)$, see also~\cite{ES}. The two cases correspond to
recurrence and transience of the simple random walk. If the Poisson points of $(0,t]$ are repeated
with period $t$, the cycle of $x$ is finite if and only if the particle that starts at $x$ is again
at $x$ at one of the times $kt$, $k\geq1$. A particle that met new Poisson points in every
period would perform a simple random walk $Y$ with $Y_0=x$. For this walk $\mathbb P(Y_{jt}=x)$ is of order $(jt)^{-d/2}$, and
$\sum_{j\geq1}\mathbb P(Y_{jt}=x)$ is finite only for $d\geq3$. For small $t$ all cycles are finite, since every
cycle of $\pi_t$ lies in a connected component of the graph with the edges
$\{e:\omega_e\cap(0,t]\neq\varnothing\}$. This is Bernoulli percolation with parameter
$1-e^{-t}$~\cite{Grimmett}, and by~\cite{Muhl,BKK} the cycles are finite even for some $t$
above the percolation threshold. For large $t$ infinite cycles were so far known only for
$d\geq5$, by a theorem of Elboim and Sly~\cite{ES}. They consider the path of one
particle for the periodic Poisson points above, which is the cyclic time random walk of
Angel~\cite{Angel}, and show by a multiscale induction that it is diffusive, which
means that the distance of $\pi_{kt}(x)$ from $x$ is of order $\sqrt k$ for the repeated Poisson points. Our method is
different and works for all $d\geq3$.

\subsection{Main results}\label{sec:results}
From now on we fix a time $\beta$ and write $\pi=\pi_\beta$ for the permutation on
$\mathbb Z^d$. The corresponding permutation on the torus
$\T=(\mathbb Z/L\mathbb Z)^d$ with $N=L^d$ sites is denoted by $\pi_L$, see
Section~\ref{sec:setting} for the details. We write $\mathbb P,\mathbb E$ on
$\mathbb Z^d$ and $\Pp,\Ee$ on $\T$. For a permutation $\sigma$ let
$n_x(\sigma)\in\{1,2,\ldots\}\cup\{\infty\}$ be the length of the cycle of $x$, and put
\[
 \mathcal I_\beta=\{x\in\mathbb Z^d:n_x(\pi)=\infty\},\qquad
 \rho_\beta=\mathbb P(0\in\mathcal I_\beta).
\]
Let $Y$ be the simple random walk on $\mathbb Z^d$ in continuous time that starts at $0$ and crosses
every edge at rate one, and let $p_t(z)=\mathbb P(Y_t=z)$.
The constants $\beta_*(d)$ and $C_d$ depend only on $d$, and $O_d(x)$ denotes a
number of absolute value at most $C_dx$.

\begin{theorem}[Infinite cycles]\label{th:lattice}
Let $d\geq3$ and $\beta\geq\beta_*(d)$. Almost surely $\pi$ has infinite cycles and
\[
 \lim_{h\to\infty}\frac{|\mathcal I_\beta\cap[-h,h]^d|}{(2h+1)^d}
       =\rho_\beta>0 .
\]
For every nonempty finite set $S\subset\mathbb Z^d$,
\begin{equation}\label{eq:joint}
 \mathbb P(S\cap\mathcal I_\beta=\varnothing)\leq (C_d|S|\beta^{-d/2})^{|S|} .
\end{equation}
Moreover
\begin{equation}\label{eq:fixed-point}
 p_\beta(0)\leq 1-\rho_\beta\leq C_d\beta^{-d/2}.
\end{equation}
\end{theorem}

Note that $p_\beta(0)=\mathbb P(\pi(0)=0)$, which gives the lower bound in \eqref{eq:fixed-point}. Since
$p_\beta(0)\sim(4\pi\beta)^{-d/2}$ as $\beta\to\infty$, the two bounds have the same order. The exact constant is as
follows.

\begin{theorem}[Density of finite cycles]\label{th:finite-constant}
For $d\geq3$, as $\beta\to\infty$,
\begin{equation}\label{eq:finite-constant}
\begin{aligned}
 1-\rho_\beta
 &=\sum_{j\geq1}p_{j\beta}(0)+O_d\bigl(\beta^{7/8-d}\bigr)\\
 &=(4\pi\beta)^{-d/2}\bigl(\zeta(d/2)+O_d(\beta^{-1}+\beta^{7/8-d/2})\bigr).
\end{aligned}
\end{equation}
\end{theorem}

The sum in \eqref{eq:finite-constant} is the expected number $\mathbb E|\{j\geq1:Y_{j\beta}=0\}|$ of returns of $Y$ at
the times $j\beta$. By the Markov property it is equal to $q/(1-q)$ for
$q=\mathbb P(Y_{j\beta}=0\text{ for some }j\geq1)$, and therefore $1-\rho_\beta\sim q$ as $\beta\to\infty$. The number $q$ is
the return probability of a particle that meets new Poisson points in each of the time intervals
$(j\beta,(j+1)\beta]$.

We now consider the torus. Let
\[
 Z_L(k)=\frac1N\bigl|\{x\in\T:n_x(\pi_L)>k\}\bigr|\qquad(k\geq0)
\]
be the fraction of sites on cycles longer than $k$.

\begin{theorem}[Macroscopic cycles]\label{th:main}
Let $d\geq3$, $\beta\geq\beta_*(d)$, $K_L\to\infty$ and $K_L/N\to0$. Then
\begin{equation}\label{eq:full}
 \lim_{L\to\infty}\Ee[(Z_L(K_L)-\rho_\beta)^2]=0 .
\end{equation}
For every finite $S\subset\mathbb Z^d$, identified with its image in $\T$, the
vector $(\ind_{\{n_x(\pi_L)>K_L\}})_{x\in S}$ converges in law to
$(\ind_{\{n_x(\pi)=\infty\}})_{x\in S}$, jointly with the Poisson processes of
every finite set of edges.
\end{theorem}

The limit in \eqref{eq:full} does not depend on $(K_L)_L$. If $K_L\leq K'_L$ are two such sequences, it follows that
$\Ee[(Z_L(K_L)-Z_L(K'_L))^2]\to0$, which means that the fraction of the sites on cycles with lengths in $(K_L,K'_L]$ tends to zero. It
remains to describe the lengths of the cycles of order $N$. On the complete graph
Schramm~\cite{Schramm} proved that they have the Poisson-Dirichlet law with
parameter one as their limit. Goldschmidt, Ueltschi and
Windridge~\cite{GUW} conjectured in 2011 that this law appears in random loop
models in all dimensions $d\geq3$, see also~\cite{Ueltschi,GLU} and the
simulations for $d=3$ in~\cite{BBBU}. For the interchange process on the
torus started from the identity this is~\cite[Conjecture~2]{IT}, and it is
listed as an open problem in~\cite[Section~1.2.1]{ES}. The conjecture is based
on the observation that multiplication by a transposition $(x\,y)$ joins the
cycles of $x$ and $y$ if they are different and cuts their common cycle into
two otherwise. Let $s_1,s_2,\ldots$ be the lengths of the long cycles divided by their sum, and suppose that $x$ and $y$ are
chosen independently and uniformly among the sites on these cycles. With probability $2s_is_{i'}$ the numbers
$s_i$ and $s_{i'}$, $i\neq i'$, are replaced by $s_i+s_{i'}$, and with probability $s_i^2$ the number $s_i$ is
replaced by $Us_i$ and $(1-U)s_i$, where $U$ is almost uniformly distributed on $(0,1)$. For a uniform $U$ this is the
split-merge chain of~\cite{DMZZ}, whose only invariant law is the Poisson-Dirichlet law with parameter one. For the
interchange process started from a uniform permutation the normalised cycle lengths converge to this chain as $L\to\infty$ by
a theorem of Ioffe and T\'oth~\cite{IT}.

Let $\mathbf s_L=(s_{L,1},s_{L,2},\ldots)$ be the sequence of the cycle lengths of $\pi_L$ divided by $N$, in decreasing order and
followed by zeros. The entries with $Ns_{L,i}>K_L$ have the sum $Z_L(K_L)$. We put
\[
 \mathbf X_L=\bigl(s_{L,i}\ind_{\{Ns_{L,i}>K_L\}}\bigr)_{i\geq1},\qquad
 \widehat{\mathbf X}_L=\frac{\mathbf X_L}{Z_L(K_L)},
\]
and $\widehat{\mathbf X}_L=(1,0,0,\ldots)$ if no cycle of $\pi_L$ is longer than $K_L$. Let $U_1,U_2,\ldots$ be independent and uniformly distributed on
$(0,1)$, and let
\[
 P_i^*=U_i\prod_{h=1}^{i-1}(1-U_h)\quad(i\geq1),\qquad\text{so that}\qquad
 1-\sum_{i=1}^mP_i^*=\prod_{h=1}^m(1-U_h)\longrightarrow0\quad\text{almost surely}.
\] The Poisson-Dirichlet law $\mathrm{PD}(1)$ is the law of the sequence $\mathbf P=(P_i)_{i\geq1}$ of the numbers $P_i^*$ in decreasing
order. Convergence in law is denoted by $\Longrightarrow$.

\begin{theorem}[Poisson-Dirichlet law]\label{th:pd}
Under the assumptions of Theorem~\ref{th:main},
\begin{equation}\label{eq:pd-normalised}
 (\mathbf X_L,\widehat{\mathbf X}_L)
 \ \Longrightarrow\ (\rho_\beta\mathbf P,\mathbf P)\quad\text{in }\ell^1\times\ell^1,
\end{equation}
where $\mathbf P$ has the law $\mathrm{PD}(1)$, and for every $1<q<\infty$
\begin{equation}\label{eq:pd-limit}
 \mathbf s_L\ \Longrightarrow\ \rho_\beta\mathbf P
 \quad\text{in }\ell^q .
\end{equation}
\end{theorem}

To our knowledge, the existence of infinite cycles on $\mathbb Z^3$ and
$\mathbb Z^4$ and of macroscopic cycles on the corresponding tori was not known
before.

\subsection{Related results}
On the complete graph with $N$ vertices one usually considers the product $\sigma$ of
$\lfloor\gamma N/2\rfloor$ independent uniform transpositions. By a theorem of Berestycki and
Durrett~\cite{BD} the number of its cycles satisfies $c(\sigma)/N\to1-u(\gamma)$ in probability as $N\to\infty$, where
$u(\gamma)=\gamma/2$ for $\gamma\leq1$ and $u(\gamma)<\gamma/2$ for $\gamma>1$. Schramm~\cite{Schramm} proved for $\gamma>1$ that the cycle
lengths, divided by the size of the largest component of the graph formed by the
transpositions, converge to $\mathrm{PD}(1)$. There are extensions to products
of $k$-cycles~\cite{Berestycki}, to the weights $\theta^{c(\pi_t)}$ with
$\theta>1$~\cite{Bjornberg}, and to loop models in which some of the
transpositions are replaced by events that reverse the direction of time,
where the limit is the Poisson-Dirichlet law with parameter
$1/2$~\cite{BKLM}. On the hypercube and on Hamming graphs, cycles with length of order $|V|$ were found
in~\cite{KMU,MilosSengul,AKM}. If $V$ is any finite connected graph and
$\lambda_1,\ldots,\lambda_{|V|-1}$ are the nonzero eigenvalues of its Laplacian, counted with multiplicity, then by a
theorem of Alon and Kozma~\cite{AlonKozma}
\[
 \mathbb P(\pi_t\text{ has only one cycle})=\frac1{|V|}\prod_{i=1}^{|V|-1}\bigl(1-e^{-\lambda_it}\bigr).
\]

Angel~\cite{Angel} proved that on every regular tree of degree at least five there are infinite cycles for all $t$ in an interval $(t_1,t_2)$ with
$0<t_1<t_2<\infty$. By Hammond~\cite{Hammond13} they exist for all large $t$
on every rooted tree of bounded degree in which each vertex has at least two neighbours
farther from the root. On regular trees of large degree there is a time $t_c$ such that
infinite cycles exist for $t>t_c$ and do not exist for $t<t_c$~\cite{Hammond15}. The value of $t_c$ was studied
in~\cite{BjornbergUeltschi,HammondHegde}.

In $d\geq3$ loops with length of order $|V|$ are known for several other loop models~\cite{Ueltschi,LeesTaggi,QuitmannTaggi}.
The proofs use reflection positivity, a method of Fr\"ohlich, Simon and Spencer~\cite{FSS} for classical spin systems. Dyson, Lieb
and Simon~\cite{DLS} applied it to quantum spin systems and proved long-range order for example for the Heisenberg antiferromagnet.
The Heisenberg ferromagnet is not reflection positive~\cite{Speer}, and for $d\geq3$ its spontaneous magnetization at low temperature
was proved only this year, in the preprint~\cite{OAI}. The proof there estimates the expectations in T\'oth's formula directly. In
Sections~\ref{sec:prelim} and~\ref{sec:occ} we use many arguments of this preprint.

\subsection{Main ideas of the proof}\label{sec:strategy}
\begin{figure}[t]
\centering
\begin{tikzpicture}[x=0.72cm,y=1cm,font=\footnotesize,line join=round,
 first loop/.style={line width=1.2pt,blue!60!black},
 second loop/.style={line width=1.2pt,red!75!black,densely dashed},
 fixed point/.style={line width=0.6pt,gray}]
\draw[->,gray!60] (-0.1,0)--(-0.1,4.4);
\node[left] at (-0.1,0) {$0$};\node[left] at (-0.1,4.1) {$\beta$};
\fill[gray!22] (0.72,0) rectangle (1.28,4.1) (7.72,0) rectangle (8.28,4.1);
\draw[gray!60] (0.5,0)--(8.5,0) (0.5,4.1)--(8.5,4.1);
\draw[fixed point] (6,0)--(6,0.22)--(7,0.49)--(7,2.32)--(6,2.59)--(6,4.1);
\draw[first loop] (1,0)--(1,0.92)--(2,1.19)--(2,1.97)--(3,2.24)--(3,4.1)
 (3,0)--(3,0.57)--(4,0.84)--(4,1.62)--(3,1.89)--(3,1.97)--(2,2.24)--(2,4.1)
 (2,0)--(2,0.92)--(1,1.19)--(1,4.1);
\draw[second loop] (4,0)--(4,0.57)--(3,0.84)--(3,1.62)--(4,1.89)--(4,2.67)--(5,2.94)--(5,4.1)
 (5,0)--(5,1.27)--(6,1.54)--(6,2.32)--(7,2.59)--(7,3.01)--(8,3.28)--(8,4.1)
 (8,0)--(8,3.01)--(7,3.28)--(7,4.1)
 (7,0)--(7,0.22)--(6,0.49)--(6,1.27)--(5,1.54)--(5,2.67)--(4,2.94)--(4,4.1);
\foreach \x/\t in {6.5/0.36,3.5/0.71,1.5/1.06,5.5/1.41,3.5/1.75,2.5/2.10,6.5/2.45,4.5/2.80,7.5/3.15} \fill (\x,\t) circle (1.3pt);
\foreach \x in {1,...,8} \node[below] at (\x,0) {$\x$};
\node[above] at (3,4.1) {$x$};\node[above] at (4,4.1) {$y$};
\begin{scope}[xshift=7.1cm]
\fill[gray!22] (0.72,0) rectangle (1.28,4.1) (7.72,0) rectangle (8.28,4.1);
\draw[gray!60] (0.5,0)--(8.5,0) (0.5,4.1)--(8.5,4.1);
\draw[fixed point] (6,0)--(6,0.22)--(7,0.49)--(7,2.32)--(6,2.59)--(6,4.1);
\draw[first loop] (1,0)--(1,0.92)--(2,1.19)--(2,1.97)--(3,2.24)--(3,3.60)--(4,3.88)--(4,4.1)
 (4,0)--(4,0.57)--(3,0.84)--(3,1.62)--(4,1.89)--(4,2.67)--(5,2.94)--(5,4.1)
 (5,0)--(5,1.27)--(6,1.54)--(6,2.32)--(7,2.59)--(7,3.01)--(8,3.28)--(8,4.1)
 (8,0)--(8,3.01)--(7,3.28)--(7,4.1)
 (7,0)--(7,0.22)--(6,0.49)--(6,1.27)--(5,1.54)--(5,2.67)--(4,2.94)--(4,3.60)--(3,3.88)--(3,4.1)
 (3,0)--(3,0.57)--(4,0.84)--(4,1.62)--(3,1.89)--(3,1.97)--(2,2.24)--(2,4.1)
 (2,0)--(2,0.92)--(1,1.19)--(1,4.1);
\foreach \x/\t in {6.5/0.36,3.5/0.71,1.5/1.06,5.5/1.41,3.5/1.75,2.5/2.10,6.5/2.45,4.5/2.80,7.5/3.15,3.5/3.74} \fill (\x,\t) circle (1.3pt);
\foreach \x in {1,...,8} \node[below] at (\x,0) {$\x$};
\node[above] at (3,4.1) {$x$};\node[above] at (4,4.1) {$y$};
\draw (3.5,3.74) circle (5pt);
\end{scope}
\end{tikzpicture}
\caption{The loops for the graph with the sites $1,\ldots,8$ and the edges $\{i,i+1\}$ in place of $\T$. The two sites of $D=\{1,8\}$ are gray. Time runs
from $0$ at the bottom to $\beta$ at the top. A particle that is at $z$ at time $\beta$ continues from $z$ at time $0$. At each
Poisson point (dot) the particles at the two endpoints of an edge are exchanged. On the left $\pi$ has the cycles $(1\,3\,2)$,
$(4\,5\,8\,7)$ and $(6)$. The loop of the first cycle (solid) and the loop of the second cycle (dashed) visit $D$, and the
loop of $6$ (thin) avoids $D$. On the right there is one more Poisson point at the end of the period (circle), and the
permutation is $(x\,y)\pi$ with $x=3$, $y=4$. The first two cycles are joined, so that the number of cycles that visit $D$ is one
instead of two.}\label{fig:loops}
\end{figure}
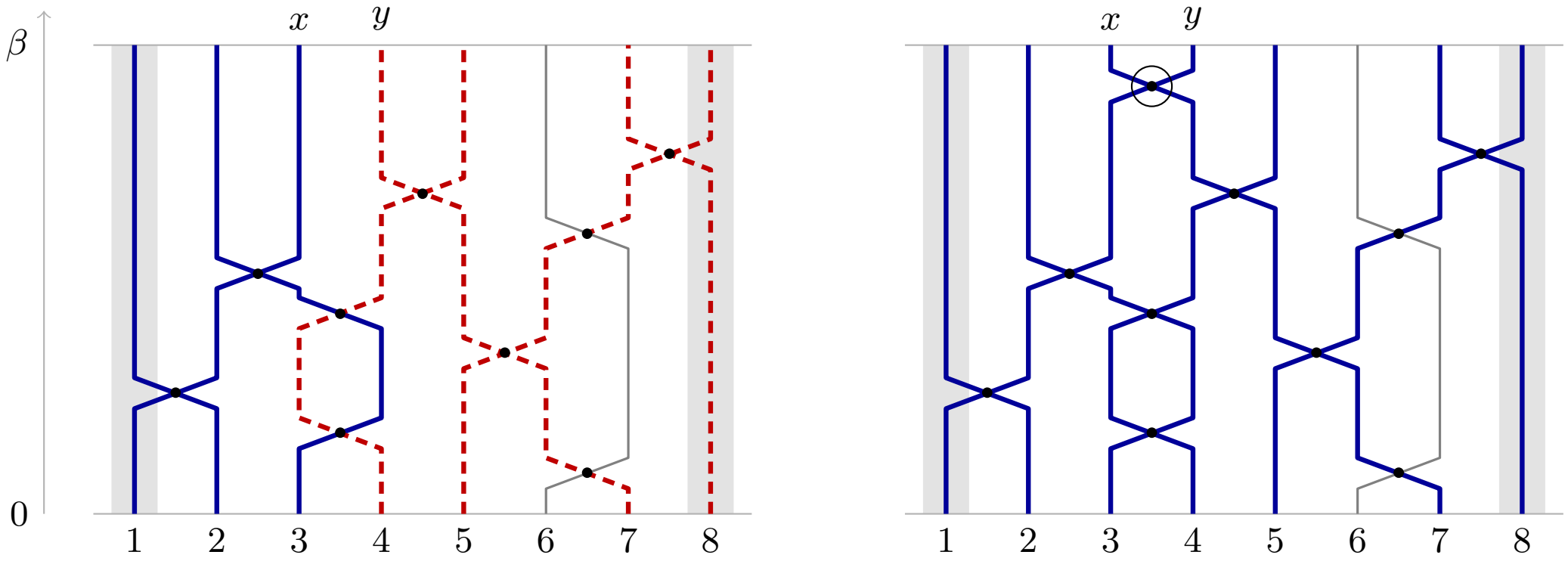

As above we repeat the Poisson points of $[0,\beta]$ with period $\beta$. The particle that starts at $x$, in short the
particle $x$, is at $\pi^k(x)$ at time $k\beta$, and the cycle of $x$ is finite if and only if the particle $x$ returns to $x$ at
a time $k\beta$ with $k\geq1$. We call
\[
 \mathcal L_x=\bigl\{(\pi_t(x),t\bmod\beta):t\geq0\bigr\}
\]
the loop of $x$, see Figure~\ref{fig:loops}. The loop of a finite cycle consists of the paths of all particles of this cycle
during one period, and at time $0$ one finds exactly the sites of the cycle. In this way every finite cycle corresponds to one
loop, and different cycles have disjoint loops.

For $d\geq3$ a simple random walk is at its starting point at one of the times $\beta,2\beta,\ldots$ only with probability of
order $\beta^{-d/2}$, and we want to show the same for the particle $x$. On the torus all cycles are finite, and we need a
substitute for the infinite cycles. We choose a grid $D\subset\T$ of about $4d\log L$ sites. A loop visits $D$ if it
contains a point $(z,t)$ with $z\in D$, and otherwise it avoids $D$. A random walk that has moved for a long time is almost
uniformly distributed on $\T$. Since $D$ has many sites, it visits $D$ before its starting point with probability close to one.
The loops that avoid $D$ therefore typically belong to particles that return before they have moved far away, and the loops
that visit $D$ correspond to the infinite cycles. For large $\beta$ and $L$ we show in Proposition~\ref{prop:ground} that
\begin{equation}\label{eq:intro-avoid}
 \Pp\bigl(\text{the loops of all }x\in S\text{ avoid }D\bigr)\leq\bigl(C|S|\beta^{-d/2}\bigr)^{|S|}
 \qquad(S\subset\T\setminus D).
\end{equation}
Up to the value of $C$ this is the bound for $|S|$ independent simple random walks, each of which has to return to a site of $S$.
Theorem~\ref{th:lattice} follows from \eqref{eq:intro-avoid} as $L\to\infty$, since the loops of finitely many finite cycles lie in
a box, and on a large torus the grid $D$ can be placed outside of this box.

The main difficulty in the proof of \eqref{eq:intro-avoid} is that the particle $x$ meets the same Poisson points again in every
period, and therefore its path is not a Markov process. The first idea is due to~\cite{OAI} and concerns the loops of the other
particles. Suppose that we know all loops that avoid $D$ and also the points $(y,0)$, $y\in S$. We say that a site is occupied at time
$t$ if one of these loops is there, and denote the set of the occupied sites by $\mathcal O_t$. For $S=\{x\}$ in
Figure~\ref{fig:loops} it only contains the position of the particle $6$. Given these loops, the probability that the particle $x$ is in
$S$ at one of the times $\beta,2\beta,\ldots$ before it visits $D$ is the same as for a random walk on the other sites which meets new
Poisson points in every period (Lemma~\ref{lem:next}). This walk is a Markov process, and we call it the Markov walk. The repetition of the Poisson points
influences it only through the occupied sites.

If $\beta$ is large, few sites are occupied, since their loops avoid $D$, and this is a rare event by \eqref{eq:intro-avoid}. At
first sight this argument is circular. However, the loops in question also avoid the points $(y,0)$, $y\in S$, and for this larger set
the estimate is known by induction. Next we need that the Markov walk spreads as fast as a simple random walk if only few sites are
occupied. This is shown with a Nash inequality~\cite{Nash}, and hence the return probability of the Markov walk is of order
$\beta^{-d/2}$ as well. The power $|S|$ in \eqref{eq:intro-avoid} comes from Lemma~\ref{lem:prod}, by which the returns of different
particles are negatively correlated. The reason for this is that a Poisson point only exchanges the two particles at the endpoints of
its edge. Theorem~\ref{th:finite-constant} is based on a more precise comparison of the two walks. The Markov walk can differ from a simple random walk only after it has come next to an occupied site, and this
changes the probability of a return only by a term of smaller order.

The second idea concerns the cycles that visit $D$. We multiply $\pi_L$ by a transposition $(x\,y)$ of two sites whose distance
is slightly smaller than $\log L$. If $x$ and $y$ lie on different cycles, these are joined to one cycle, and otherwise their
common cycle is cut into two, see Figure~\ref{fig:loops}. The law of $\pi_L$, however, hardly changes. Since $(x\,y)$ is a product
of transpositions of neighbours, it can be produced by Poisson points at the end of the period, and the probability of such points
is $L^{-o(1)}$. The torus has $L^d$ sites, so that they are present at many places in a typical configuration, and one more
place that is chosen at random changes the law only by $o(1)$ in total variation. In particular the expected number of cycles that visit
$D$ is almost the same before and after the multiplication, and hence joining and cutting are almost equally likely. This means
that two sites near each other whose cycles visit $D$ lie on the same cycle with probability close to $1/2$, like two elements
of a uniform permutation.

It follows that these cycles are spread evenly over large balls. Consider two neighbouring balls and only their sites whose cycles
visit $D$. Let $p_{\mathfrak C}$ and $q_{\mathfrak C}$ be the fractions of these sites that lie on the cycle $\mathfrak C$. Two sites of
the same ball lie on the same cycle with probability close to $1/2$, and two sites of different balls as well. The sums of
$p_{\mathfrak C}^2$, of $q_{\mathfrak C}^2$ and of $p_{\mathfrak C}q_{\mathfrak C}$ over $\mathfrak C$ therefore all have expectation close to
$1/2$, and the expectation of $\sum_{\mathfrak C}(p_{\mathfrak C}-q_{\mathfrak C})^2$ is close to zero. This means that the cycles have
almost the same density in both balls. By iteration their density is almost constant up to distances that are slightly larger than
$\log L$. With a uniform permutation of several sites in place of the transposition we also see that most of the sites lie on a cycle
that contains a positive fraction of the ball of this size around them.

Now we count how often such a cycle visits $D$. Two random sites of the ball are so far from each other that the particle of one of
them visits $D$ before it visits the other site, up to a probability of order $1/\log L$. Hence a cycle that contains many sites
of the ball has to visit $D$ at least $c\log L$ times on average (Lemma~\ref{lem:pairs}). Since all cycles together visit $D$ only
$O(\log L)$ times, there are only few such cycles, and their lengths are of order $L^d$.

For Theorem~\ref{th:main} it remains to show that the density of the sites on cycles that visit $D$ converges to $\rho_\beta$. In
the limit $L\to\infty$ an infinite cycle of $\pi$ arises either from cycles that visit $D$ or from cycles that avoid $D$. By a
theorem of El Alami, Pete and Tim\'ar~\cite{EPT} the infinite cycles are indistinguishable, see Lyons and
Schramm~\cite{LyonsSchramm} for the corresponding theorem on percolation clusters. The probability $a$ of the first case is
therefore the same for all infinite cycles. Now we multiply $\pi_L$ by a uniform permutation of $m$ distant sites. The new cycle of
one of these sites consists of parts of many cycles, and it visits $D$ with probability $1-O(1/m)$. We show that this probability is
not larger than $a$ in the limit $L\to\infty$. Since $m$ is arbitrary, we get $a=1$.

For Theorem~\ref{th:pd} we multiply $\pi_L$ by a uniform permutation of $j$ random sites near each other, where $j$ tends to
infinity slowly. As before the law of the cycle lengths hardly changes. The $j$ sites cut the long cycles into $j$ arcs,
and in the product these arcs are joined according to a uniform permutation of $j$ elements. If all arcs are short compared with
$L^d$, the law of large numbers shows that the new cycle lengths, divided by $\rho_\beta L^d$, are close to the cycle lengths of a
uniform permutation of $j$ elements, divided by $j$. These converge to the Poisson-Dirichlet law. To see that the arcs are short
consider two random sites of $\T$ on long cycles. By the Cauchy-Schwarz inequality the probability that they lie on the same cycle is not
larger than for two sites near each other, that is, at most $1/2+o(1)$. The same is true after the multiplication. In the product,
however, two sites on different arcs lie on the same cycle with probability $1/2$, and two sites on the same arc always do. The
probability that the two sites lie on the same arc must therefore tend to zero.

The following parts of the proof are taken from the literature. Sections~\ref{sec:prelim},
\ref{sec:field} and~\ref{sec:ground} are based on~\cite{OAI}, where the process with T\'oth's weight
$2^{c(\pi_t)}$ is studied. From there we take the negative correlation, the Markov walk with the determinant identity \eqref{eq:det}, the vector fields of Lemma~\ref{lem:routing}, the Nash inequality, the induction, and most of the numerical parameters. Two things are different. The set $D$ replaces the boundary of a box, and the
negative correlation is proved with relative entropies and not with stable polynomials. In
Section~\ref{sec:lattice} we use the comparison of the Markov walk with the simple random walk from the
proof of Bloch's law in~\cite{Bloch}. In that proof the two walks are compared for a fixed number of periods as
$\beta\to\infty$, while the error term in \eqref{eq:finite-constant} requires that this number grows with $\beta$.
Lemma~\ref{lem:common} is due to~\cite{EPT}.
\section{The periodic process and two tools}\label{sec:prelim}
The estimate \eqref{eq:intro-avoid} is based on two lemmas, which hold for the interchange process on every finite graph. Let $S$ and
$D$ be disjoint sets of sites. For $x\in S$ put $Y_x=1$ if the particle $x$ is at a site of $S$ at one of the times
$\beta,2\beta,\ldots$ and has not visited $D$ before, and $Y_x=0$ otherwise. Lemma~\ref{lem:prod} is the inequality
\[
 \mathbb E\prod_{x\in S}Y_x\leq\prod_{x\in S}\mathbb E Y_x .
\]
In Lemma~\ref{lem:next} we condition on all loops that contain no point of $S\times\{0\}$ and no point of $D\times[0,\beta)$, and
consider the first point of these two sets that the particle $x\in S$ visits after time zero. Its conditional law is the same as for
the Markov walk of Section~\ref{sec:strategy}. Both lemmas are proved in~\cite{OAI} for permutations with the weight $2^{c(\pi_t)}$.

For the proof of Lemma~\ref{lem:prod} we pass to a discrete version of the process. The
period is divided into short intervals $I_j$, and $\omega_e\cap I_j$ is replaced by the parity $|\omega_e\cap I_j|\bmod2$. These parities are
independent. Let $P_0$ be their joint law and $Q_0$ the conditional law given $\prod_{x\in S}Y_x=1$. For $x\in S$ let
$q$ and $p$ be the laws under $Q_0$ and $P_0$ of the parities that the particle $x$ meets on its path, and let $\mathsf h_x=\sum q\log(q/p)$ be
their relative entropy. In the proof of Lemma~\ref{lem:network} we show that
\[
 -\sum_{x\in S}\log\mathbb EY_x\leq\sum_{x\in S}\mathsf h_x\leq\sum_\xi Q_0(\xi)\log\frac{Q_0(\xi)}{P_0(\xi)}=-\log\mathbb E\prod_{x\in S}Y_x ,
\]
which is the inequality above. For Lemma~\ref{lem:next} we construct the process from two independent families $\omega^1$ and $\omega^2$ of
Poisson processes. The paths of the sites whose loops avoid the given set are a function of $\omega^1$, and given these paths all other paths are a
function of $\omega^2$. The law of the next point is then computed from the identity $\mathbb E\det(I-\mathsf M\Upsilon)=\det(I-\mathsf M\,\mathbb E\Upsilon)$ for
a random permutation matrix $\Upsilon$, see \eqref{eq:det}.

\subsection{The periodic interchange process}\label{sec:setting}
Let $d\geq3$. Distances are taken with respect to the sup norm, which means
$\dist(x,y)=\max_k|x_k-y_k|$ on $\mathbb Z^d$ and
\[
 \dist(x,y)=\max_{1\leq k\leq d}\ \min_{m\in\mathbb Z}|x_k-y_k+mL|
\]
on $\T$. In both cases $B_r(z)=\{y:\dist(y,z)\leq r\}$ is the ball of radius $r$ around $z$. We use natural
logarithms and the convention $\inf\varnothing=\infty$, and we write $x\wedge y$ for the minimum of two real
numbers, $\mathbb N$ for $\{0,1,2,\ldots\}$ and $\mathbf e_1,\ldots,\mathbf e_d$ for the standard basis of
$\mathbb R^d$. The indicator of $A$ is $\ind_A$, and $\delta_x=\ind_{\{x\}}$. We do not distinguish between a
signed measure $\mu$ on a countable set and the function $x\mapsto\mu(\{x\})$. The constants $c,C,c_d,C_d,\ldots$ are positive, may
change from line to line, and depend only on $d$ unless we mention
a dependence on $\beta$. We write $x\asymp y$ if $cy\leq x\leq Cy$. Limits $L\to\infty$ are taken for fixed $d$ and $\beta$.

Let $G$ be a graph with vertex set $V$ and edge set $\mathcal E$, whose vertices
we call sites, and let $\omega_e\subseteq(0,\infty)$, $e\in\mathcal E$, be independent
Poisson point processes of rate one. Products of permutations are read from
right to left, $(y\,y')$ is the transposition of $y$ and $y'$, and $(e)=(y\,y')$ for an edge $e=\{y,y'\}$. If $G$ is
finite, we define $\pi_0=\mathrm{id}$ and
\begin{equation}\label{eq:interchange-rule}
 \pi_u=(y\,y')\,\pi_{u-}\quad\bigl(u\in\omega_e,\ e=\{y,y'\}\bigr),\qquad
 \pi_t=\pi_{t-}\quad\Bigl(t\notin\bigcup_e\omega_e\Bigr).
\end{equation}
We consider $\mathbb Z^d$ with the edges $\{x,y\}$, $\|x-y\|_1=1$, and $\T$ with
the images of these edges. As in the introduction we call $\pi_t(x)$ the
position of $x$ at time $t$. We say that $x$ moves
from $y$ to $y'$ and crosses the edge $\{y,y'\}$ at time $u$ if $\pi_{u-}(x)=y$ and
$\pi_u(x)=y'$. We use these words also for the random walks defined later.
On $\mathbb Z^d$ there are infinitely many Poisson points in every time
interval, and we apply the rule \eqref{eq:interchange-rule} to each site
separately. For $x\in\mathbb Z^d$ put $x_0=x$, $t_0=0$ and,
for $k\geq0$,
\[
 t_{k+1}=\inf\Bigl(\,\bigcup_{e\ni x_k}\omega_e\cap(t_k,\infty)\Bigr),\qquad
 \{x_k,x_{k+1}\}=\text{the edge }e\ni x_k\text{ with }t_{k+1}\in\omega_e ,
\]
and $\pi_t(x)=x_k$ for $t\in[t_k,t_{k+1})$. The differences $t_{k+1}-t_k$ are
independent and exponential with mean $1/(2d)$, so $t_k\to\infty$ almost
surely. By Harris~\cite{Harris}, almost surely $\pi_t$ is a bijection of $\mathbb Z^d$ for
every $t\geq0$. The inverse map is obtained by applying the rule \eqref{eq:interchange-rule} backwards in time. For fixed $t$ and
$y\in\mathbb Z^d$ put $y_0=y$, $v_0=t$ and, for $k\geq0$,
\[
 v_{k+1}=\sup\Bigl(\,\bigcup_{e\ni y_k}\omega_e\cap(0,v_k)\Bigr),\qquad
 \{y_k,y_{k+1}\}=\text{the edge }e\ni y_k\text{ with }v_{k+1}\in\omega_e .
\]
Almost surely there is a smallest $k$ for which the set in the definition of $v_{k+1}$ is empty, and $\pi_t^{-1}(y)=y_k$ for this $k$.

In Sections~\ref{sec:prelim} to~\ref{sec:lattice} we double all times. We replace $\omega_e$
by $2\omega_e=\{2u:u\in\omega_e\}$, which is a Poisson point process of rate $1/2$, and
$\beta$ by $b=2\beta$, which we call the period. If $\pi'_t$ is defined by
\eqref{eq:interchange-rule} with $2\omega_e$ in place of $\omega_e$, then
$\pi'_{2t}=\pi_t$ for all $t\geq0$, and hence $\pi'_b=\pi_L$ on $\T$ and $\pi'_b=\pi$ on
$\mathbb Z^d$. From now on we write $\omega_e$ and $\pi_t$ for $2\omega_e$ and $\pi'_t$,
until we return to the original time scale in Section~\ref{sec:torus}.

For the rest of this section let $G$ be finite. The permutation $\pi_b$ depends only on the
points in $[0,b)$, up to an event of probability zero. We therefore let $\omega_e$,
$e\in\mathcal E$, be independent Poisson point processes of rate $1/2$ on $[0,b)$, with law
$\Pp$ and expectation $\Ee$.

Let $\mathbb T_b=\mathbb R/b\mathbb Z$ be the set of times modulo $b$, which we
identify with $[0,b)$. We call the elements of $V\times\mathbb T_b$ space-time
points, or simply points. We replace every
$\omega_e$ by the periodic set $\{u+kb:u\in\omega_e,\ k\geq0\}$, and
$\pi_t$, $t\geq0$, denotes the permutation defined from these sets by
\eqref{eq:interchange-rule}. We have $\pi_{t+b}=\pi_t\pi_b$. For a site $z$ and a time $t\in[0,b)$
the trajectory from $(z,t)$ is
\[
 X_u=\pi_{t+u}\bigl(\pi_t^{-1}(z)\bigr)\qquad(u\geq0),
\]
the position at time $t+u$ of $\pi_t^{-1}(z)$. The map $u\mapsto X_u$ is right-continuous, and
$X_{kb}=(\pi_t\pi_b\pi_t^{-1})^k(z)$ for $k\geq0$, so the trajectory is
periodic. The set
\[
 \mathcal L(z,t)=\{(X_u,t+u\bmod b):u\geq0\}
\]
is the loop of $(z,t)$, and we also write $\mathcal L(i)=\mathcal L(z,t)$ for the
point $i=(z,t)$.
For $v\geq0$ the trajectory from $(X_v,t+v)$ is $u\mapsto X_{v+u}$, so two
loops are equal or disjoint. For $t=0$ we have $X_{kb}=\pi_b^k(z)$. The points of $\mathcal L(z,0)$ with time $0$ are therefore the
points $(y,0)$ for the sites $y$ on the cycle of $z$ under $\pi_b$, and two sites $z,z'$ lie on the same cycle of $\pi_b$ if and only if
$\mathcal L(z,0)=\mathcal L(z',0)$.

Let $T$ be a nonempty finite set of points with a common time. Let $\Lambda_E$ be a
finite set of sites and $E'$ a finite set of points with
$E'\cap(\Lambda_E\times\mathbb T_b)=\varnothing$, and put
\[
 E=E'\cup(\Lambda_E\times\mathbb T_b),\qquad P=E\cup T,\qquad P'=E'\cup T,
\]
where we assume $E\cap T=\varnothing$. We have $P'=P\setminus(\Lambda_E\times\mathbb T_b)$. In the applications $T=A\times\{t_0\}$ with a finite
set $A$ of sites and $D\subseteq\Lambda_E$, and $E'$ is needed for the induction in Section~\ref{sec:ground}.
We write $X^p$ for the trajectory from a point $p$. For $p=(z,t)$, $X=X^p$
and a set $A$ of points put
\[
 \tau_A=\inf\{u\geq0:(X_u,t+u)\in A\},\qquad
 \tau_A^+=\inf\{u>0:(X_u,t+u)\in A\},
\]
and $X^p[A]=(X_{\tau_A^+},t+\tau_A^+)$.
Almost surely $|\omega_e\cap[0,b)|<\infty$, $\omega_e\cap\omega_{e'}=\varnothing$ for
$e\neq e'$, and no point of $\omega_e$ is the time coordinate of a point of $P'$. On this event
$\tau_P^+$ is positive, finite and attained for $p\in P'$, and we call
$X^p[P]$ the next point of $P$ after $p$. For $i\in T$ let
\[
 Y_i=\ind_{\{\tau_T^+<\tau_E\}}=\ind_{\{X^i[P]\in T\}}\qquad(X=X^i).
\]
Hence $Y_i=1$ if the trajectory from $i$ returns to $T$ before it visits $E$, and $Y_i=0$ otherwise.

\subsection{Negative correlation of returns}\label{sec:product}

In this subsection we show that $\Ee\prod_iY_i\leq\prod_i\Ee Y_i$, see Lemma~\ref{lem:prod}. In the simplest case this can be
seen as follows. Consider two particles at the two endpoints of an edge on which a Poisson point occurs with probability
$\varepsilon$. Suppose that afterwards a particle at the first endpoint returns to $T$ before it visits $E$ with probability
$a_1$, and a particle at the second endpoint with probability $a_2$, independently of each other. The Poisson point exchanges
the two particles, and with or without it both of them return with probability $a_1a_2$. The product of the single
probabilities is
\begin{equation}\label{eq:two-particles}
 \bigl((1-\varepsilon)a_1+\varepsilon a_2\bigr)\bigl((1-\varepsilon)a_2+\varepsilon a_1\bigr)
 =a_1a_2+\varepsilon(1-\varepsilon)(a_1-a_2)^2\geq a_1a_2 .
\end{equation}
We begin with a version of the inequality for discrete time. Let $e=\{x_0,x_1\}$ be an edge, $I$ a short time interval and
$\xi=|\omega_e\cap I|\bmod2$. If the other edges at $x_0$ and $x_1$ have no Poisson point in $I$, a trajectory that is at $x_\iota$ at
the beginning of $I$ is at $x_{\iota'}$ with $\iota'=\iota+\xi\bmod2$ at the end of $I$, and it goes on from there to the next edge and
the next interval. The following model describes this without reference to a graph. Let $\mathsf I$, $\mathsf O$ and
$\mathsf V$ be finite sets, put $\mathsf I^+=\mathsf I\sqcup(\mathsf V\times\{0,1\})$
and $\mathsf O^+=\mathsf O\sqcup(\mathsf V\times\{0,1\})$, and let
$\mathsf R:\mathsf I^+\to\mathsf O^+$ be a bijection. Let $\xi=(\xi_{\mathsf v})_{\mathsf v\in\mathsf V}$ be a random vector
with independent coordinates in $\{0,1\}$, let $P_0$ be its law and $p_{\mathsf v}$ the law of
$\xi_{\mathsf v}$, and put
\[
 \varrho_\xi(\mathsf v,\iota)=(\mathsf v,\iota+\xi_{\mathsf v}\bmod2)\qquad(\mathsf v\in\mathsf V,\ \iota\in\{0,1\}).
\]
In the application the elements of $\mathsf V$ are the pairs $\mathsf v=(e,j)$ of an edge and a time interval $I_j$, the pairs
$(\mathsf v,0)$ and $(\mathsf v,1)$ correspond to the two endpoints of $e$, and the trajectories start in $\mathsf I$ and end in
$\mathsf O$. For $a\in\mathsf I$ let $\mathsf z_0(a)=\mathsf R(a)$ and, as long as
$\mathsf z_l(a)\in\mathsf V\times\{0,1\}$,
\begin{equation}\label{eq:net-path}
 \mathsf z_{l+1}(a)=\mathsf R\bigl(\varrho_\xi(\mathsf z_l(a))\bigr).
\end{equation}
We write $\mathsf z^{\xi}_l(a)$ if we need to
indicate the dependence on $\xi$, and put
\[
 \mathsf V(a)=\bigl\{\mathsf v\in\mathsf V:\ \mathsf z_l(a)\in\{(\mathsf v,0),(\mathsf v,1)\}
 \text{ for some }l\bigr\} .
\]

The map $\varrho_\xi$ is a bijection of $\mathsf V\times\{0,1\}$ for every $\xi$. We can therefore
invert \eqref{eq:net-path},
\begin{equation}\label{eq:net-back}
 \mathsf z_{l-1}(a)=\varrho_\xi^{-1}\bigl(\mathsf R^{-1}(\mathsf z_l(a))\bigr)
 \quad(l\geq1),\qquad
 \mathsf R^{-1}(\mathsf z_l(a))\in\mathsf I\iff l=0 .
\end{equation}
Let $\mathsf z_l(a)=\mathsf z_{l'}(a')$ with $l\leq l'$. We apply the first identity in \eqref{eq:net-back} $l$ times and
obtain $\mathsf R(a)=\mathsf z_0(a)=\mathsf z_{l'-l}(a')$. In particular
$\mathsf R^{-1}(\mathsf z_{l'-l}(a'))=a\in\mathsf I$, which by the second identity is possible
only for $l'=l$, and in this case $\mathsf R(a)=\mathsf z_0(a')=\mathsf R(a')$ and $a=a'$. We have
shown that
\begin{equation}\label{eq:net-unique}
 \mathsf z_l(a)=\mathsf z_{l'}(a')\quad\text{only if}\quad(a,l)=(a',l') .
\end{equation}
The sequence from $a$ takes values in the finite set $\mathsf O^+$ without
repetition. It therefore ends at an element $\sigma(a)=\mathsf z_{l_a}(a)$ of $\mathsf O$.
By \eqref{eq:net-unique} the map $\sigma:\mathsf I\to\mathsf O$ is injective, and each element $(\mathsf v,\iota)$ of
$\mathsf V\times\{0,1\}$ occurs at most once in all sequences together. In
particular $|\{a\in\mathsf I:\mathsf v\in\mathsf V(a)\}|\leq2$ for every $\mathsf v\in\mathsf V$.

Fix distinct elements $a_1,\ldots,a_k$ of $\mathsf I$ and a set $\mathsf B\subseteq\mathsf O$, and
put
\[
 \Omega_i=\{\sigma(a_i)\in\mathsf B\}\quad(1\leq i\leq k),\qquad
 \Omega=\bigcap_{i=1}^k\Omega_i .
\]

\begin{lemma}\label{lem:network}
$P_0(\Omega)\leq\prod_{i=1}^kP_0(\Omega_i)$.
\end{lemma}

\begin{proof}
We may assume $P_0(\Omega)>0$ and put $Q_0=P_0(\,\cdot\mid\Omega)$. Let $p$ and $q$ be probability laws on
a finite set such that $q(x)=0$ whenever $p(x)=0$. Their relative entropy is
\[
 D(q\Vert p)=\sum_{x:\,q(x)>0}q(x)\log\frac{q(x)}{p(x)}
 =\sum_{x:\,p(x)>0}p(x)\,\phi\Bigl(\frac{q(x)}{p(x)}\Bigr),\qquad
 \phi(s)=s\log s,\ \phi(0)=0 .
\]
The convexity of $\phi$ shows that $q\mapsto D(q\Vert p)$ is convex, and with Jensen's inequality that
$D(q\Vert p)\geq\phi(1)=0$. For a pair $(\psi_1,\psi_2)$ of
random variables with finitely many values, we factor the joint mass
functions into marginal and conditional ones and obtain the chain rule
\begin{equation}\label{eq:chain-rule}
 D(q_{\psi_1,\psi_2}\Vert p_{\psi_1,\psi_2})
 =D(q_{\psi_1}\Vert p_{\psi_1})+\sum_{x:\,q_{\psi_1}(x)>0}q_{\psi_1}(x)\,
      D(q_{\psi_2\mid\psi_1=x}\Vert p_{\psi_2\mid\psi_1=x}).
\end{equation}
In this proof conditional laws are only taken on events of positive
$Q_0$-probability.

The idea of the proof is as follows. Let $\mathsf v\in\mathsf V(a_i)\cap\mathsf V(a_{i'})$ with $i'<i$. By \eqref{eq:net-unique}
one of the two sequences contains $(\mathsf v,0)$ and the other one $(\mathsf v,1)$. If $\xi_{\mathsf v}$ is replaced by
$1-\xi_{\mathsf v}$, the values $\sigma(a_i)$ and $\sigma(a_{i'})$ are exchanged, and $\Omega$ is not affected. The variable
$\xi_{\mathsf v}$ therefore still has the law $p_{\mathsf v}$ under $Q_0$ if we condition on $\mathsf v\in\mathsf V(a_i)\cap\mathsf V(a_{i'})$.
Let $Z_i$ be the vector of the variables $\xi_{\mathsf v}$, $\mathsf v\in\mathsf V(a_i)$, in the order in which they occur in the
sequence from $a_i$. We shall deduce the inequality \eqref{eq:entropy-step}, which compares the relative entropy of $Z_i$ with the
one conditionally on $Z_1,\ldots,Z_{i-1}$. By \eqref{eq:chain-rule} the sum of its right sides over $i$ is $-\log P_0(\Omega)$, and each
left side is at least $-\log P_0(\Omega_i)$.

For $1\leq i\leq k$ let $l_1<l_2<\cdots$ be the indices $l$ with $\mathsf z_l(a_i)\in\mathsf V\times\{0,1\}$ whose first component
does not occur in $\mathsf z_0(a_i),\ldots,\mathsf z_{l-1}(a_i)$, and let $\mathsf v_m(i)$ be the first component
of $\mathsf z_{l_m}(a_i)$. We have
$\mathsf V(a_i)=\{\mathsf v_1(i),\ldots,\mathsf v_{|\mathsf V(a_i)|}(i)\}$. With a symbol
$\ast\notin\{0,1\}$ we put $Z_i=(Z_{i,1},\ldots,Z_{i,|\mathsf V|})$,
\[
 Z_{i,m}=\xi_{\mathsf v_m(i)}\quad(m\leq|\mathsf V(a_i)|),\qquad
 Z_{i,m}=\ast\quad(m>|\mathsf V(a_i)|).
\]
It contains $\xi_{\mathsf v}$ for every $\mathsf v\in\mathsf V(a_i)$, also when
$\mathsf v\in\mathsf V(a_{i'})$ for some $i'<i$. Put $l_{m+1}=l_{a_i}$ if
$m=|\mathsf V(a_i)|$. By \eqref{eq:net-path}, $\mathsf z_l(a_i)$ depends for $l\leq l_{m+1}$ only on $a_i$,
$\mathsf R$ and the variables $\xi_{\mathsf v_1(i)},\ldots,\xi_{\mathsf v_m(i)}$. Write
$Z_{i,\leq n}=(Z_{i,1},\ldots,Z_{i,n})$. It follows that for every
$\chi\in\{0,1\}^n$ with $P_0(Z_{i,\leq n}=\chi)>0$ there are distinct elements
$\mathsf v^\chi_1,\ldots,\mathsf v^\chi_n$ of $\mathsf V$, which are functions of $a_i$, $\mathsf R$ and
$\chi$, such that
\begin{equation}\label{eq:transcript-event}
 \{Z_{i,\leq n}=\chi\}=\bigcap_{m=1}^n\{\xi_{\mathsf v^\chi_m}=\chi_m\} .
\end{equation}
We prove this by induction on $n$, where the case $n=0$ is immediate. Let
$\chi\in\{0,1\}^{n+1}$ with $P_0(Z_{i,\leq n+1}=\chi)>0$ and put
$\chi_{\leq n}=(\chi_1,\ldots,\chi_n)$. On $\{Z_{i,\leq n}=\chi_{\leq n}\}$ we have
$\xi_{\mathsf v_m(i)}=\chi_m$ for $m\leq n$, so that $\mathsf z_l(a_i)$, $l\leq l_{n+1}$, is
the same for all $\xi$ in this event. In particular
$\mathsf v_{n+1}(i)$ is constant on the event, and we denote it by
$\mathsf v^\chi_{n+1}$. It is different from $\mathsf v^\chi_1,\ldots,\mathsf v^\chi_n$ by the
definition of $l_{n+1}$, and
\[
 \{Z_{i,\leq n+1}=\chi\}=\{Z_{i,\leq n}=\chi_{\leq n}\}\cap\{\xi_{\mathsf v^\chi_{n+1}}=\chi_{n+1}\}.
\]
In particular $Z_i$ determines the sequence from $a_i$ and $\sigma(a_i)$, so
$\Omega_i$ is determined by $Z_i$ and $\Omega$ by $Z=(Z_1,\ldots,Z_k)$. Let $Z_{<i}=(Z_1,\ldots,Z_{i-1})$. The main step of the proof is the inequality
\begin{equation}\label{eq:entropy-step}
 D\bigl((Q_0)_{Z_i}\Vert(P_0)_{Z_i}\bigr)
 \leq\mathbb E_{Q_0}D\bigl((Q_0)_{Z_i\mid Z_{<i}}\Vert(P_0)_{Z_i\mid Z_{<i}}\bigr).
\end{equation}

We compare the entries of $Z_i$ one after the other. Let $0\leq n<|\mathsf V|$, let $\chi$ be a
value of $Z_{i,\leq n}$ with $Q_0(Z_{i,\leq n}=\chi)>0$, and put $F=\{Z_{i,\leq n}=\chi\}$. For
the values $\chi'$ of $Z_{<i}$ with $Q_0(F\cap\{Z_{<i}=\chi'\})>0$ let
\[
\begin{aligned}
 D_n(\chi)&=D\bigl(Q_0(Z_{i,n+1}\in\cdot\mid F)\,\Vert\,P_0(Z_{i,n+1}\in\cdot\mid F)\bigr),\\
 D_n(\chi,\chi')&=D\bigl(Q_0(Z_{i,n+1}\in\cdot\mid F,\,Z_{<i}=\chi')\,\Vert\,
    P_0(Z_{i,n+1}\in\cdot\mid F,\,Z_{<i}=\chi')\bigr).
\end{aligned}
\] By \eqref{eq:chain-rule}, applied to the entries of $Z_i$ one after the other,
\[
 D\bigl((Q_0)_{Z_i}\Vert(P_0)_{Z_i}\bigr)=\sum_{n<|\mathsf V|}\sum_\chi
 Q_0(F)\,D_n(\chi),
\]
and in the same way the right-hand side of \eqref{eq:entropy-step} equals
$\sum_{n<|\mathsf V|}\sum_\chi Q_0(F)\sum_{\chi'}Q_0(Z_{<i}=\chi'\mid F)\,D_n(\chi,\chi')$.
It therefore suffices to show that
\begin{equation}\label{eq:entropy-entry}
 D_n(\chi)\leq\sum_{\chi'}Q_0(Z_{<i}=\chi'\mid F)\,D_n(\chi,\chi') .
\end{equation}

If $Z_{i,n+1}=\ast$ on $F$, both sides of \eqref{eq:entropy-entry} vanish.
Otherwise $\chi\in\{0,1\}^n$, and $Z_{i,n+1}=\xi_{\mathsf v}$ on $F$ for an element
$\mathsf v\notin\{\mathsf v^\chi_1,\ldots,\mathsf v^\chi_n\}$ of $\mathsf V$ determined by $\chi$. Let
$\mathcal G_{\mathsf v}$ be the $\sigma$-algebra generated by the variables
$\xi_{\mathsf w}$, $\mathsf w\neq\mathsf v$. By \eqref{eq:transcript-event},
$F\in\mathcal G_{\mathsf v}$, and
since the variables $\xi_{\mathsf w}$ are independent,
\begin{equation}\label{eq:cond-pF}
 P_0(\xi_{\mathsf v}\in\cdot\mid F)=p_{\mathsf v} .
\end{equation}
Let $\mathcal Z$ be the set of
values $\chi'$ of $Z_{<i}$ with $\mathsf v\notin\bigcup_{i'<i}\mathsf V(a_{i'})$ on
$\{Z_{<i}=\chi'\}$. For $\chi'\in\mathcal Z$, \eqref{eq:transcript-event} for
$a_1,\ldots,a_{i-1}$ gives $\{Z_{<i}=\chi'\}\in\mathcal G_{\mathsf v}$, and
therefore
\begin{equation}\label{eq:cond-pFZ}
 P_0(\xi_{\mathsf v}\in\cdot\mid F,\,Z_{<i}=\chi')=p_{\mathsf v}
 \qquad(\chi'\in\mathcal Z).
\end{equation}
For $\chi'\notin\mathcal Z$ the variable $\xi_{\mathsf v}$ is an entry of $\chi'$. It is
constant on $\{Z_{<i}=\chi'\}$, and $D_n(\chi,\chi')=0$.

Let $A_{\mathsf v}=\{\mathsf v\in\bigcup_{i'<i}\mathsf V(a_{i'})\}$. It is the union of the events
$\{Z_{<i}=\chi'\}$ with $\chi'\notin\mathcal Z$. We claim that
\begin{equation}\label{eq:flip-net}
 Q_0(\xi_{\mathsf v}\in\cdot\mid F\cap A_{\mathsf v})=p_{\mathsf v}
 \qquad\text{if }Q_0(F\cap A_{\mathsf v})>0 .
\end{equation}
Let $\xi'$ arise from $\xi$ by replacing $\xi_{\mathsf v}$ with $1-\xi_{\mathsf v}$,
and let $\xi\in F\cap A_{\mathsf v}$. We have $\mathsf v\in\mathsf V(a_i)$ and
$\mathsf v\in\mathsf V(a_{i'})$ for some $i'<i$. By \eqref{eq:net-unique} there are
$\iota\in\{0,1\}$ and indices $l,l'$ with
\[
 \mathsf z^{\xi}_l(a_i)=(\mathsf v,\iota),\qquad \mathsf z^{\xi}_{l'}(a_{i'})=(\mathsf v,1-\iota),
\]
and $(\mathsf v,0)$ and $(\mathsf v,1)$ occur nowhere else in the sequences from the elements of $\mathsf I$. By
\eqref{eq:net-path} we have $\mathsf z^{\xi'}_m(a_i)=\mathsf z^{\xi}_m(a_i)$ for $m\leq l$ and $\mathsf z^{\xi'}_m(a_{i'})=\mathsf z^{\xi}_m(a_{i'})$ for
$m\leq l'$, and
$\mathsf z^{\xi'}_{l+1}(a_i)=\mathsf R((\mathsf v,1-\iota+\xi_{\mathsf v}\bmod2))=\mathsf z^{\xi}_{l'+1}(a_{i'})$.
The later elements of both sequences are computed from the variables $\xi_{\mathsf w}$, $\mathsf w\neq\mathsf v$, so that
\[
 \mathsf z^{\xi'}_{l+m}(a_i)=\mathsf z^{\xi}_{l'+m}(a_{i'}),\qquad
 \mathsf z^{\xi'}_{l'+m}(a_{i'})=\mathsf z^{\xi}_{l+m}(a_i)\qquad(m\geq1),
\]
while $\mathsf z^{\xi'}_m(a)=\mathsf z^{\xi}_m(a)$ for all $m$ and all other $a\in\mathsf I$. For the last elements of the sequences this
means
\[
 \sigma^{\xi'}(a_i)=\sigma^{\xi}(a_{i'}),\qquad \sigma^{\xi'}(a_{i'})=\sigma^{\xi}(a_i),\qquad
 \sigma^{\xi'}(a)=\sigma^{\xi}(a)\quad(a\in\mathsf I\setminus\{a_i,a_{i'}\}).
\]
We can now show that $\xi\in F\cap A_{\mathsf v}\cap\Omega$ implies $\xi'\in F\cap A_{\mathsf v}\cap\Omega$. Since
$F\in\mathcal G_{\mathsf v}$, we have $\xi'\in F$. From $\mathsf z^{\xi'}_{l'}(a_{i'})=\mathsf z^{\xi}_{l'}(a_{i'})=(\mathsf v,1-\iota)$ we get
$\xi'\in A_{\mathsf v}$. If $\xi\in\Omega$, all values $\sigma^{\xi}(a_1),\ldots,\sigma^{\xi}(a_k)$ are in $\mathsf B$, and the same is
true for $\xi'$ by the last display. Since $(\xi')'=\xi$, it follows that
\[
 \ind_{F\cap A_{\mathsf v}\cap\Omega}(\xi')=\ind_{F\cap A_{\mathsf v}\cap\Omega}(\xi)
 \qquad\text{for all }\xi .
\]
This means $F\cap A_{\mathsf v}\cap\Omega\in\mathcal G_{\mathsf v}$. Since $\xi_{\mathsf v}$ is independent
of $\mathcal G_{\mathsf v}$, we get
\[
 P_0\bigl(\{\xi_{\mathsf v}=x\}\cap F\cap A_{\mathsf v}\cap\Omega\bigr)
 =p_{\mathsf v}(x)\,P_0(F\cap A_{\mathsf v}\cap\Omega)\qquad(x\in\{0,1\}).
\]
We divide by $P_0(F\cap A_{\mathsf v}\cap\Omega)$ and obtain \eqref{eq:flip-net}.

By the definition of $\mathcal Z$ we have the disjoint decomposition
\[
 F=(F\cap A_{\mathsf v})\cup\bigcup_{\chi'\in\mathcal Z}\bigl(F\cap\{Z_{<i}=\chi'\}\bigr),
\]
and together with \eqref{eq:flip-net} this yields
\[
 Q_0(\xi_{\mathsf v}\in\cdot\mid F)
 =Q_0(A_{\mathsf v}\mid F)\,p_{\mathsf v}
 +\sum_{\chi'\in\mathcal Z}Q_0(Z_{<i}=\chi'\mid F)\,
       Q_0(\xi_{\mathsf v}\in\cdot\mid F,\,Z_{<i}=\chi').
\]
Since $q\mapsto D(q\Vert p_{\mathsf v})$ is convex and $D(p_{\mathsf v}\Vert p_{\mathsf v})=0$, this
decomposition implies
\[
 D\bigl(Q_0(\xi_{\mathsf v}\in\cdot\mid F)\Vert p_{\mathsf v}\bigr)
 \leq\sum_{\chi'\in\mathcal Z}Q_0(Z_{<i}=\chi'\mid F)\,
 D\bigl(Q_0(\xi_{\mathsf v}\in\cdot\mid F,\,Z_{<i}=\chi')\Vert p_{\mathsf v}\bigr).
\]
The left-hand side is $D_n(\chi)$ by \eqref{eq:cond-pF}, and the summands on the right are
$Q_0(Z_{<i}=\chi'\mid F)\,D_n(\chi,\chi')$ by \eqref{eq:cond-pFZ}. As
$D_n(\chi,\chi')=0$ for $\chi'\notin\mathcal Z$, we have proved \eqref{eq:entropy-entry}, and
\eqref{eq:entropy-step} follows.

The law $(Q_0)_{Z_i}$ is supported on the values of $Z_i$ in $\Omega_i$, so
that
\[
 D\bigl((Q_0)_{Z_i}\Vert(P_0)_{Z_i}\bigr)
 =-\log P_0(\Omega_i)
  +D\bigl((Q_0)_{Z_i}\Vert(P_0)_{Z_i\mid\Omega_i}\bigr)
 \geq-\log P_0(\Omega_i).
\]
We insert this lower bound on the left side of \eqref{eq:entropy-step} and sum
over $i$. By \eqref{eq:chain-rule} the right sides add up to
$D((Q_0)_Z\Vert(P_0)_Z)$. Since $\Omega$ is determined by $Z$, we have
$Q_0(Z=\zeta)=P_0(Z=\zeta)/P_0(\Omega)$ for every value $\zeta$ of $Z$ with
$Q_0(Z=\zeta)>0$, and therefore
\[
 -\sum_{i=1}^k\log P_0(\Omega_i)
 \leq D\bigl((Q_0)_Z\Vert(P_0)_Z\bigr)=-\log P_0(\Omega).
 \qedhere
\]
\end{proof}

\begin{lemma}\label{lem:prod}
For every $T'\subseteq T$,
\[
 \Ee\prod_{i\in T'}Y_i\leq\prod_{i\in T'}\Ee Y_i .
\]
Moreover, $\prod_{i\in T}Y_i=1$ if and only if $E\cap\mathcal L(i)=\varnothing$
for every $i\in T$.
\end{lemma}

\begin{proof}
Suppose first that $\Lambda_E=\varnothing$, so that $P$ is finite, and write
$\sigma_P(i)=X^i[P]$ for $i\in P$. The trajectory from $(X_v,t+v)$ is
$u\mapsto X_{v+u}$. Hence $\sigma_P(i),\sigma_P^2(i),\ldots$ are the points of $P$ on the
trajectory from $i$ after time zero, in this order, and since this trajectory
is periodic, $\sigma_P^m(i)=i$ for some $m\geq1$. It follows that $\sigma_P$ is a
permutation of $P$ with the cycles $P\cap\mathcal L(i)$, $i\in P$. By definition $Y_i=1$ if and only
if $\sigma_P(i)\in T$. Since $\sigma_P$ is injective and $T$ is finite,
$\sigma_P(T)\subseteq T$ is only possible if $\sigma_P(T)=T$, that is, if $T$ is a union of cycles
of $\sigma_P$. We obtain
\begin{align*}
 \prod_{i\in T}Y_i=1&\iff\sigma_P(T)\subseteq T\iff\sigma_P(T)=T\\
 &\iff P\cap\mathcal L(i)\subseteq T\ \ \forall i\in T
 \iff E\cap\mathcal L(i)=\varnothing\ \ \forall i\in T .
\end{align*}

The inequality will first be proved for a process in discrete time. Let $\Delta>0$, and choose
$0=s_0<s_1<\cdots<s_m=b$ with $s_j-s_{j-1}\leq\Delta$ such that the time coordinates of all
points of $P$ are among the numbers $s_j$. For $e\in\mathcal E$ and $1\leq j\leq m$
put
\[
 N_{e,j}=|\omega_e\cap(s_{j-1},s_j]|,\qquad \xi_{e,j}=N_{e,j}\bmod2 .
\]
The processes $\omega_e$ are independent Poisson point processes, so the parities
$\xi_{e,j}$ are independent. In the discrete process all transpositions of the interval $(s_{j-1},s_j]$ take place at the time $s_j$, one after the other. We
number the edges by $e_1,\ldots,e_{|\mathcal E|}$ and put
\[
 \varpi_j=(e_{|\mathcal E|})^{\xi_{e_{|\mathcal E|},j}}\cdots(e_2)^{\xi_{e_2,j}}(e_1)^{\xi_{e_1,j}},\qquad
 \pi^\Delta_t=\varpi_j\cdots\varpi_1(\varpi_m\cdots\varpi_1)^k ,
\]
where $t\in[kb+s_j,kb+s_{j+1})$ with $0\leq j<m$ and $k\geq0$. We write $X^{\Delta,p}$ for the trajectory from $p$ that is defined as
$X^p$, but with $\pi^\Delta$ in place of $\pi$.

We denote the endpoints of $e\in\mathcal E$ by $x^e_0$ and $x^e_1$ and apply Lemma~\ref{lem:network} to
$\mathsf I=\mathsf O=P$, $\mathsf V=\mathcal E\times\{1,\ldots,m\}$ and the variables $\xi_{e,j}$. To define $\mathsf R$ we list for every site $x$ the pairs $(e,j)$
with $x\in e$ and the points $(x,s_j)\in P$, $1\leq j\leq m$, with $j=m$ for a point with time coordinate $0$. We
order this list lexicographically by $(j,\varkappa)$, where $\varkappa$ is the
number of the edge for $(e_\varkappa,j)$ and $\varkappa=|\mathcal E|+1$
for $(x,s_j)$. For an element $\eta$ of the list let $\eta^{+x}$ be the next element, and the first element if $\eta$ is the last one. Put
\[
 [x,\eta]=\begin{cases}((e,j),\iota) & \text{if }\eta=(e,j)\text{ and }x=x^e_\iota,\\ \eta & \text{if }\eta\in P.\end{cases}
\]
Every element of $\mathsf I^+$ and of $\mathsf O^+$ is of the form $[x,\eta]$ for exactly one site $x$ and one element $\eta$ of its list, and we
define $\mathsf R([x,\eta])=[x,\eta^{+x}]$.

Let $i\in P$ be a point at the site $x_0$, and write $\mathsf z_l(i)=[x_l,\eta_l]$. We have $\eta_0=i^{+x_0}$, and if $\eta_l=(e,j)$, then
\eqref{eq:net-path} gives
\[
 x_{l+1}=(e)^{\xi_{e,j}}(x_l),\qquad \eta_{l+1}=\eta_l^{+x_{l+1}} .
\]
Here $(e)^{\xi_{e,j}}$ is the next factor of $\pi^\Delta$ in which the site $x_l$ occurs, and the trajectory $X^{\Delta,i}$ is at $x_l$ before and at
$x_{l+1}$ after this factor is applied. The sequence ends at the first $\eta_l\in P$, and this is the next point of $P$ on the trajectory. Hence
\[
 \sigma(i)=X^{\Delta,i}[P]\qquad(i\in P),
\]
and we put $Y^\Delta_i=\ind_{\{\sigma(i)\in T\}}$. Lemma~\ref{lem:network} with
$\{a_1,\ldots,a_k\}=T'$ and $\mathsf B=T$ gives
$\Ee\prod_{i\in T'}Y_i^\Delta\leq\prod_{i\in T'}\Ee Y_i^\Delta$.

Put $\lambda_0=|\mathcal E|/2$ and $N_j=\sum_{e\in\mathcal E}N_{e,j}$. The variable
$N_j$ is Poisson with mean $\lambda_0(s_j-s_{j-1})$, and
$\ind_{\{N_j\geq2\}}\leq\frac12N_j(N_j-1)$, so that
\begin{equation}\label{eq:two-points}
 \Pp\bigl(\max_jN_j\geq2\bigr)\leq
 \epsilon_\Delta=\sum_{j=1}^m\tfrac12\Ee[N_j(N_j-1)]
 =\tfrac12\lambda_0^2\sum_{j=1}^m(s_j-s_{j-1})^2
 \leq\tfrac12\lambda_0^2b\Delta .
\end{equation}
If $N_j=1$ and $\omega_e\cap(s_{j-1},s_j]\neq\varnothing$, then
$\varpi_j=(e)=\pi_{s_j}\pi_{s_{j-1}}^{-1}$, and if $N_j=0$, then
$\varpi_j$ and $\pi_{s_j}\pi_{s_{j-1}}^{-1}$ are the identity. On $\{\max_jN_j\leq1\}$ we therefore have
$\pi^\Delta_{kb+s_j}=\pi_{kb+s_j}$ for all $k\geq0$ and $0\leq j\leq m$. Since the time
coordinate of every point of $P$ is one of the $s_j$, this implies
$X^{\Delta,i}[P]=X^i[P]$ and $Y^\Delta_i=Y_i$ for all $i\in T$ on this event. All these
variables take values in $\{0,1\}$, and by \eqref{eq:two-points}
\[
 \Bigl|\Ee\prod_{i\in T'}Y_i-\Ee\prod_{i\in T'}Y_i^\Delta\Bigr|\leq\epsilon_\Delta,\qquad
 |\Ee Y_i-\Ee Y_i^\Delta|\leq\epsilon_\Delta\quad(i\in T).
\]
Together with the inequality for the variables $Y_i^\Delta$ this shows
\[
 \Ee\prod_{i\in T'}Y_i\leq\Ee\prod_{i\in T'}Y_i^\Delta+\epsilon_\Delta
 \leq\prod_{i\in T'}\Ee Y_i^\Delta+\epsilon_\Delta
 \leq\prod_{i\in T'}\bigl(\Ee Y_i+\epsilon_\Delta\bigr)+\epsilon_\Delta .
\]
Letting $\Delta\downarrow0$ we obtain the inequality of the lemma for finite $P$.

If $\Lambda_E\neq\varnothing$, we choose finite sets
$\mathcal S_1\subseteq\mathcal S_2\subseteq\cdots$ in $\mathbb T_b$ whose union is dense, and
replace $E$ by the finite set $E_n=E'\cup(\Lambda_E\times\mathcal S_n)$. Let $Y_i^{(n)}$ be the
variable that is defined as $Y_i$, but with $E_n$ in place of $E$. Almost surely no $\omega_e$ has a point in
$\bigcup_n\mathcal S_n$, so that the finite case applies to every $E_n$. From
$E_n\subseteq E_{n+1}\subseteq E$ we get $\tau_{E_n}\geq\tau_{E_{n+1}}\geq\tau_E$ and
$Y^{(n)}_i\geq Y^{(n+1)}_i\geq Y_i$. The sets $E_n$ approximate $E$ in the following sense. Let $X$ be the trajectory from a point with time coordinate $t$, and let
$(X_u,t+u)\in E$ for some $u\geq0$. For every $\epsilon>0$ and all large $n$ there is a $u'\in[u,u+\epsilon)$ with
$(X_{u'},t+u')\in E_n$. This is clear for $(X_u,t+u)\in E'$, since $E'\subseteq E_n$. Otherwise $X_u\in\Lambda_E$. As $X$ is
right-continuous and has only finitely many jumps in each period, we have $X_{u'}=X_u$ for all $u'>u$ close to $u$, and for large $n$ one
of these times $t+u'$ is in $\mathcal S_n$, because $\bigcup_n\mathcal S_n$ is dense.

This has two consequences. If $Y_i=0$, then $\tau_E<\tau_T^+$, because both infima are attained and $E\cap T=\varnothing$. With
$u=\tau_E$ and $\epsilon=\tau_T^+-\tau_E$ we get $\tau_{E_n}<\tau_T^+$ and hence $Y_i^{(n)}=0$ for large $n$. This shows
$Y^{(n)}_i\downarrow Y_i$. Moreover a loop that contains a point of $E$ contains a point of $E_n$ for large $n$. Since $E_n\subseteq E$, we
have for every point $p$
\[
 E\cap\mathcal L(p)=\varnothing\iff E_n\cap\mathcal L(p)=\varnothing\text{ for all }n .
\] By the finite case and bounded convergence,
\[
 \Ee\prod_{i\in T'}Y_i=\lim_{n\to\infty}\Ee\prod_{i\in T'}Y_i^{(n)}
 \leq\lim_{n\to\infty}\prod_{i\in T'}\Ee Y_i^{(n)}=\prod_{i\in T'}\Ee Y_i ,
\]
and
\begin{align*}
 \prod_{i\in T}Y_i=1&\iff\prod_{i\in T}Y_i^{(n)}=1\ \ \forall n
 \iff E_n\cap\mathcal L(i)=\varnothing\ \ \forall n,\ \forall i\in T\\
 &\iff E\cap\mathcal L(i)=\varnothing\ \ \forall i\in T .
 \qedhere
\end{align*}
\end{proof}

\subsection{The next point of $P$ given the loops that avoid $P$}\label{sec:markov}

For a site $x$ let $\gamma_x(t)=\pi_t(x)$, $0\leq t\leq b$. In this subsection we determine
the law of the next point $X^i[P]$, $i\in T$, conditionally on the variable
\[
 \mathsf L^\circ=\{x\in V:\mathcal L(x,0)\cap P=\varnothing\},\qquad
 \mathcal R=\bigl(\mathsf L^\circ,(\gamma_x)_{x\in\mathsf L^\circ}\bigr),
\]
which consists of the sites whose loops avoid $P$ and of the paths of these sites. By
Lemma~\ref{lem:next} it is the law of the next point of a Markov walk, whose definition
uses the sets
\[
 \mathcal O_t=\{\gamma_x(t):x\in\mathsf L^\circ\},\qquad W_t=V\setminus\mathcal O_t .
\]
We say that the sites of $\mathcal O_t$ are occupied at time $t$ and that those of $W_t$ are
available. If $x\in\mathsf L^\circ$, then
$\mathcal L(\gamma_x(b),0)=\mathcal L(x,0)$ does not meet $P$, and hence
$\gamma_x(b)\in\mathsf L^\circ$. The map
$x\mapsto\gamma_x(b)$ is injective, and $\mathcal O_b=\mathcal O_0$ follows.
Both sets therefore depend only on $t\bmod b$.

Let $W_{u-}$ be the set of available sites just before time $u$, and let
$u\in\omega_e$ for an edge $e=\{z,y\}$ with $z\in\mathcal O_{u-}$ and
$y\in W_{u-}$. At time $u$ the element $\pi_{u-}^{-1}(z)\in\mathsf L^\circ$ moves from $z$
to $y$, and $\pi_{u-}^{-1}(y)$ moves from $y$ to $z$, so that
\begin{equation}\label{eq:transport-def}
 W_u=(W_{u-}\setminus\{y\})\cup\{z\},\qquad
 \mathsf T_u(y)=z,\qquad \mathsf T_u(y')=y'\quad(y'\in W_{u-}\setminus\{y\}).
\end{equation}
We call the map $\mathsf T_u:W_{u-}\to W_u$ the transport at $u$. If both
endpoints of $e$ lie in $\mathcal O_{u-}$, then $W_u=W_{u-}$ and $\mathsf T_u$ is the identity. Transports are
bijections and repeat with period $b$. The sites of $\Lambda_E$ are available at all times and fixed by every
transport, because $\gamma_x(t)\notin\Lambda_E$ for $x\in\mathsf L^\circ$.

Let $\widetilde\omega_e$, $e\in\mathcal E$, be independent Poisson point processes on $(0,\infty)$ of rate $1/2$ which are independent of
$(\omega_e)_e$. They are not repeated periodically. Given $\mathcal R$, the Markov walk $\widetilde X^p$ from a point $p=(y,s)$ with $y\in W_s$
is defined by $\widetilde X^p_0=y$ and
\[
 \widetilde X^p_u=\begin{cases}
  \mathsf T_{s+u}(\widetilde X^p_{u-}) & \text{if $s+u$ is the time of a transport,}\\
  (y'\,y'')(\widetilde X^p_{u-}) & \text{if }s+u\in\widetilde\omega_e\text{ for an edge }e=\{y',y''\}\subseteq W_{s+u},\\
  \widetilde X^p_{u-} & \text{otherwise.}
 \end{cases}
\]
Its position $\widetilde X^p_u$ at time $s+u$ lies in $W_{s+u}$. We write $\widetilde{\mathbb P}$
for the law of the Markov walk, and we define $\tau_A$, $\tau_A^+$ and
$\widetilde X^p[A]$ for $X=\widetilde X^p$ as for trajectories.

\begin{lemma}\label{lem:next}
For $\Pp$-almost every value of $\mathcal R$,
\[
 \Pp\bigl(X^i[P]=j\bigm|\mathcal R\bigr)=\widetilde{\mathbb P}\bigl(\widetilde X^i[P]=j\bigr)
 \qquad(i\in T,\ j\in P').
\]
\end{lemma}

\begin{proof}
We first describe the proof. The process will be constructed from two independent Poisson families $\omega^1$ and
$\omega^2$ such that the paths of the sites whose loops avoid $P$ are a function $w$ of $\omega^1$, and the paths of the other sites are a function
of $w$ and $\omega^2$. Given $\mathcal R$, the family $\omega^2$ has the law of a Poisson family conditioned on the event $C_P$ that the loops of all
other sites visit $P$. We compute the law of the next points under this condition with the help of determinants. Let $J$ be a finite set in
place of $P$, let $\Upsilon$ be the permutation matrix that maps the position of every trajectory at a time of a point of $J$ to its position at
the next such time, and let $\bar\Upsilon=\mathbb E\Upsilon$, which is the transition matrix of the Markov walk
between these times. The exchanges at different Poisson points are independent, and a transposition matrix differs from the
identity by a matrix of rank one. It follows that
\[
 \mathbb E\det(I-\mathsf M\Upsilon)=\det(I-\mathsf M\bar\Upsilon)
\]
for every matrix $\mathsf M$. We take $\mathsf M=\Xi$ on $J$ and $\mathsf M=I$ on the other points and show that
\[
 \det(I-\mathsf M\Upsilon)=\ind_{C_J}\det(I-\Xi\Sigma),\qquad \Sigma_{ji}=\ind_{\{X^i[J]=j\}}\quad(i,j\in J).
\]
Here $C_J$ is defined as $C_P$, but with $J$ in place of $P$. Since the matrix $\Xi$ is arbitrary, the two identities determine the conditional
probabilities of $\{X^i[J]=j\}$ given $C_J$.

Let $r\subseteq V$, and let $\omega^1_e,\omega^2_e$, $e\in\mathcal E$, be independent Poisson point processes
on $[0,b)$ of rate $1/2$, whose joint law is again denoted by $\Pp$. Let $u_1<\cdots<u_n$ be the points of $\bigcup_e(\omega^1_e\cup\omega^2_e)$, put $u_{n+1}=b$, and define
$e_l=\{x_l,y_l\}\in\mathcal E$ and $\phi_l\in\{1,2\}$ by $u_l\in\omega^{\phi_l}_{e_l}$. Let $\sigma_t=\mathrm{id}$ for
$0\leq t<u_1$. For $l=1,\ldots,n$ we define successively
\[
 \mathsf a_l=\begin{cases}\ind_{\{\phi_l=1\}} & \text{if }e_l\cap\sigma_{u_l-}(r)\neq\varnothing,\\
  \ind_{\{\phi_l=2\}} & \text{if }e_l\cap\sigma_{u_l-}(r)=\varnothing,\end{cases}\qquad
 \sigma_t=(x_l\,y_l)^{\mathsf a_l}\,\sigma_{u_l-}\quad(u_l\leq t<u_{l+1}),
\]
and $\sigma_b=\sigma_{b-}$. Let $\mathcal O^r_t=\sigma_t(r)$ be the set of the positions of the sites of $r$ at time $t$, and let $W^r_t=V\setminus\mathcal O^r_t$.

We claim that the sets
\[
 \omega_e=\{u_l:\ e_l=e,\ \mathsf a_l=1\}\qquad(e\in\mathcal E)
\]
are independent Poisson point processes of rate $1/2$. The union $\omega^1_e\cup\omega^2_e$ is a Poisson process of rate one, and given all its points
$(u_l,e_l)$, $l\leq n$, the variables $\phi_1,\ldots,\phi_n$ are independent and uniform on $\{1,2\}$. We have $\mathsf a_l=1$ for exactly one of the two
values of $\phi_l$, and by definition this value is a function of $\sigma_{u_l-}(r)$ and $e_l$, that is, of the points $(u_{l'},e_{l'})_{l'\leq n}$ and of
$(\phi_{l'})_{l'<l}$. Hence
\[
 \Pp\bigl(\mathsf a_l=1\bigm|(u_{l'},e_{l'})_{l'\leq n},(\phi_{l'})_{l'<l}\bigr)=\tfrac12 .
\]
In other words, each of the points $u_l$ belongs to $\bigcup_e\omega_e$ with probability $1/2$, independently of all other points, and this
proves the claim. By construction $\sigma_t$ is the permutation that \eqref{eq:interchange-rule} defines from the processes $\omega_e$. We may and do assume $\pi_t=\sigma_t$ for $t\in[0,b]$,
so that $\gamma_x(t)=\sigma_t(x)$.

If $e_l\cap\mathcal O^r_{u_l-}\neq\varnothing$, then $\mathsf a_l=1$ if and only if
$u_l\in\omega^1_{e_l}$. If $e_l\cap\mathcal O^r_{u_l-}=\varnothing$, then $\sigma_{u_l}(x)=\sigma_{u_l-}(x)$ for
$x\in r$. Hence $w=(w_x)_{x\in r}$, $w_x(t)=\sigma_t(x)$, is a function of
$\omega^1$. It equals $(\pi^1_t(x))_{x\in r,\,t\in[0,b]}$ for the permutations $\pi^1_t$
defined from $\omega^1$, so $w$ has the law $\nu_r$ of
$(\gamma_x)_{x\in r}$. The
transports of $w$ are defined by \eqref{eq:transport-def}, with $\mathcal O^r_t$ and $W^r_t$ in
place of $\mathcal O_t$ and $W_t$. Now let $x\notin r$ and $u\in\omega^1_e\cup\omega^2_e$ with $y=\sigma_{u-}(x)\in e$, and let
$y'$ be the other endpoint of $e$. The definition of $\mathsf a_l$ gives
\[
 \sigma_u(x)=
 \begin{cases}
  \mathsf T_u(y)=y' & \text{if }u\in\omega^1_e\text{ and }y'\in\mathcal O^r_{u-},\\
  y' & \text{if }u\in\omega^2_e\text{ and }y'\in W^r_{u-},\\
  y & \text{otherwise.}
 \end{cases}
\]
The transports are determined by $w$, so that
$(\sigma_t(x))_{x\notin r,\,t\in[0,b]}$ is a function of $w$ and $\omega^2$. We write $Q_w$ for
its law if $w$ is fixed and only $\omega^2$ is random. Let
\[
 \mathcal W_r=\bigl\{w:\ (w_x(t),t)\notin P\text{ for }x\in r,\ t\in[0,b],
 \text{ and }\{w_x(b):x\in r\}=r\bigr\}.
\]
For $w\in\mathcal W_r$ we have $\mathcal O^r_b=r=\mathcal O^r_0$. We extend $\sigma$
periodically by $\sigma_{t+kb}=\sigma_t\sigma_b^k$, so that the loops $\mathcal L(y,0)$
are defined, and we put
\[
 C_P=\bigcap_{y\notin r}\bigl\{\mathcal L(y,0)\cap P\neq\varnothing\bigr\}.
\]
The event $C_P$ is determined by $(\sigma_t(x))_{x\notin r,\,t\in[0,b]}$. We show that
\begin{equation}\label{eq:R-event}
 \{\mathsf L^\circ=r\}=\{w\in\mathcal W_r\}\cap C_P .
\end{equation}
For $w\in\mathcal W_r$ and $x_0\in r$ put $x_{k+1}=w_{x_k}(b)$, so that $x_k\in r$
and
\[
 \mathcal L(x_0,0)=\bigcup_{k\geq0}\bigl\{(w_{x_k}(t),t):t\in[0,b)\bigr\}.
\]
By the definition of $\mathcal W_r$ this set does not meet $P$, and hence
$r\subseteq\mathsf L^\circ$. On $C_P$ we also have $\mathsf L^\circ\subseteq r$, and
$\supseteq$ in \eqref{eq:R-event} is proved. Now let $\mathsf L^\circ=r$. The event $C_P$ occurs,
because $\mathcal L(y,0)$ meets $P$ for $y\notin\mathsf L^\circ$. If $x\in r$, the loop
$\mathcal L(x,0)$ contains the points $(w_x(t),t)$, $0\leq t\leq b$, none of which is in $P$, and
$\{w_x(b):x\in r\}=\mathcal O_b=\mathcal O_0=r$. This means $w\in\mathcal W_r$ and proves
$\subseteq$.

Let $g$ be a bounded measurable function of $w$ and $h$ a bounded measurable function of
$(\sigma_t(x))_{x\notin r,\,t\in[0,b]}$. Since $\omega^1$ and $\omega^2$ are independent,
\eqref{eq:R-event} implies
\[
 \Ee[\ind_{\{\mathsf L^\circ=r\}}g(w)h]
 =\int_{\mathcal W_r}g(w)\,\mathbb E_{Q_w}[\ind_{C_P}h]\,\nu_r(\mathrm dw).
\]
For $h=1$ we see that the law of $w$ on the event $\{\mathsf L^\circ=r\}$ has the density
$Q_w(C_P)$ with respect to $\nu_r$ on $\mathcal W_r$, and in particular
$Q_w(C_P)>0$ almost surely on this event. Dividing the two formulas we obtain,
for each of the finitely many sets $r\subseteq V$ and hence for $\Pp$-almost every value $(r,w)$ of
$\mathcal R$,
\[
 \Pp\bigl((\sigma_t(x))_{x\notin r,\,t\in[0,b]}\in\cdot\bigm|\mathcal R\bigr)
 =Q_w(\,\cdot\mid C_P).
\]
We fix such a value $(r,w)$ and write $Q=Q_w$, $\mathcal O_t=\mathcal O^r_t$ and
$W_t=W^r_t$. For a finite nonempty set $J\subseteq P$ let
\[
 C_J=\bigcap_{y\notin r}\bigl\{\mathcal L(y,0)\cap J\neq\varnothing\bigr\},
\]
and suppose that $Q(C_J)>0$. For $(z,s)\in J$ we have $z\in W_s$, because
$\mathcal L(x,0)\cap P=\varnothing$ for $x\in r$. Put
\[
 \Phi=\{0\}\cup\{s:(z,s)\in J\},\qquad
 \mathcal X=\bigcup_{t\in\Phi}\bigl(W_t\times\{t\}\bigr),\qquad
 \ell_t=\min\{\ell\in(0,b]:t+\ell\in\Phi\}\quad(t\in\Phi),
\]
and
\[
 \Upsilon(p)=\bigl(X^p_{\ell_t},\,t+\ell_t\bigr)\qquad(p=(y,t)\in\mathcal X).
\]
Since $\sigma_t(V\setminus r)=W_t$ for all $t$, the map
$y\mapsto X^{(y,t)}_{\ell_t}=\sigma_{t+\ell_t}\sigma_t^{-1}(y)$ is a bijection from $W_t$
onto $W_{t+\ell_t}$. Hence $\Upsilon$ is a permutation of $\mathcal X$, and its
cycles are the sets $\mathcal X\cap\mathcal L(y,0)$, $y\notin r$. We also write $\Upsilon$ for the
matrix with the entries $\Upsilon_{ji}=\ind_{\{\Upsilon(i)=j\}}$, $i,j\in\mathcal X$, and $\bar\Upsilon$ for its
expectation $\mathbb E_Q\Upsilon$. During $[0,\ell_t]$ the trajectory $X^{(y,t)}$ under $Q$ and the Markov walk
$\widetilde X^{(y,t)}$ are moved by the same transports. In addition they cross the edges
$e\subseteq W_{t+u-}$ at the points $t+u$ of $\omega^2_e$ and of $\widetilde\omega_e$, respectively. On an interval of
length $\ell_t\leq b$ both families consist of independent Poisson point processes of rate $1/2$, and therefore
\begin{equation}\label{eq:bar-Upsilon}
 \bar\Upsilon_{(y',t+\ell_t),(y,t)}=Q\bigl(X^{(y,t)}_{\ell_t}=y'\bigr)
 =\widetilde{\mathbb P}\bigl(\widetilde X^{(y,t)}_{\ell_t}=y'\bigr).
\end{equation}
The restrictions of the processes $\widetilde\omega_e$ to the intervals
$[t,t+\ell_t)+kb$, $t\in\Phi$, $k\geq0$, are independent. For $p=(y,s)\in\mathcal X$
let $p_0=p$, and let $p_m$ be the point of $\mathcal X$ at which $\widetilde X^p$ is
at the $m$-th time $u>0$ with $s+u\bmod b\in\Phi$. The sequence $(p_m)_{m\geq0}$ is a
Markov chain with transition matrix $\bar\Upsilon$.

For every fixed matrix $\mathsf M$ on $\mathcal X$,
\begin{equation}\label{eq:det}
 \mathbb E_Q\det(I-\mathsf M\Upsilon)=\det(I-\mathsf M\bar\Upsilon).
\end{equation}
For the proof fix $\Delta>0$ and times $0=s_0<\cdots<s_k=b$ with
$s_j-s_{j-1}\leq\Delta$ such that $\Phi$ and the times of the transports in
$[0,b)$ are among the $s_j$. Indices of the $s_j$ are taken modulo $k$. The
set of available sites is constant on $(s_{j-1},s_j)$, and we write $W^{(j)}$
for it. For an edge $e\subseteq W^{(j)}$ put
\[
 \xi_{e,j}=|\omega^2_e\cap(s_{j-1},s_j)|\bmod2 ,
\]
and let $\Pi_e$ be the permutation matrix on $\mathbb R^{W^{(j)}}$ of the
transposition of the endpoints of $e$. Let $\mathsf T^{(j)}$ be the
matrix of the transport at $s_j$ from $\mathbb R^{W^{(j)}}$ to
$\mathbb R^{W_{s_j}}$, and $\mathsf T^{(j)}=I$ if $s_j$ is not the time of a
transport. Fix an order of $\mathcal E$ and put
\[
 \mathsf F_j=\mathsf T^{(j)}\prod_{e\subseteq W^{(j)}}\bigl(I+\xi_{e,j}(\Pi_e-I)\bigr),
\]
with the factors of the product in this order. For $t=s_{j_0}\in\Phi$ and
$t+\ell_t=s_{j_1}$ let $\Upsilon^\Delta$ be the matrix on $\mathcal X$ whose block
with columns in $W_t\times\{t\}$ and rows in $W_{t+\ell_t}\times\{t+\ell_t\}$ is
\[
 \mathsf F_{j_1}\mathsf F_{j_1-1}\cdots\mathsf F_{j_0+1},
\]
and whose other entries vanish. Suppose that $\bigcup_e\omega^2_e$ has at most one point in each of the intervals
$(s_{j-1},s_j)$. In this case $\mathsf F_j$ is the matrix of the map
$y\mapsto X^{(y,s_{j-1})}_{s_j-s_{j-1}}$ from $W_{s_{j-1}}$ to $W_{s_j}$ for every $j$, and
therefore $\Upsilon^\Delta=\Upsilon$.

We enumerate the parities $\xi_{e,j}$, which are independent under $Q$, as
$\xi_1,\ldots,\xi_{\alpha_\Delta}$. Let $\xi_\alpha=\xi_{e,j}$ with $e=\{x,y\}$. It enters only one block of
$\Upsilon^\Delta$, and we denote by $\mathsf A$ and $\mathsf B$ the products of the factors to
the left and to the right of $I+\xi_\alpha(\Pi_e-I)$ in this block. From
\[
 \Pi_e-I=-(\delta_x-\delta_y)(\delta_x-\delta_y)^{\mathsf T}
\]
we get for the block
\[
 \mathsf A\bigl(I+\xi_\alpha(\Pi_e-I)\bigr)\mathsf B
 =\mathsf A\mathsf B-\xi_\alpha\,\mathsf A(\delta_x-\delta_y)\,
   \bigl(\mathsf B^{\mathsf T}(\delta_x-\delta_y)\bigr)^{\mathsf T}.
\]
Let $\mathsf c_\alpha$ and $\mathsf d_\alpha$ be the vectors $-\mathsf A(\delta_x-\delta_y)$ and
$\mathsf B^{\mathsf T}(\delta_x-\delta_y)$, extended by zero to $\mathbb R^{\mathcal X}$. We have
\[
 \Upsilon^\Delta=\Upsilon^\Delta_\alpha+\xi_\alpha\,\mathsf c_\alpha\mathsf d_\alpha^{\mathsf T},
\]
where $\Upsilon^\Delta_\alpha$, $\mathsf c_\alpha$ and $\mathsf d_\alpha$ do not depend on
$\xi_\alpha$. For every square matrix $\mathsf C$ with adjugate $\operatorname{adj}(\mathsf C)$ and
all vectors $\mathsf c,\mathsf d$,
\begin{equation}\label{eq:rank-one}
 \det(\mathsf C+s\,\mathsf c\mathsf d^{\mathsf T})
 =\det\mathsf C+s\,\mathsf d^{\mathsf T}\operatorname{adj}(\mathsf C)\,\mathsf c
 \qquad(s\in\mathbb R).
\end{equation}
We apply this with $\mathsf C=I-\mathsf M\Upsilon^\Delta_\alpha$,
$\mathsf c=-\mathsf M\mathsf c_\alpha$, $\mathsf d=\mathsf d_\alpha$ and $s=\xi_\alpha$, and see that
$\det(I-\mathsf M\Upsilon^\Delta)$ is affine in $\xi_\alpha$. Hence
the entries of $\Upsilon^\Delta$ and $f(\xi_1,\ldots,\xi_{\alpha_\Delta})=\det(I-\mathsf M\Upsilon^\Delta)$
are polynomials that are affine in each variable. For such a polynomial and
independent $\xi_\alpha$, integrating one variable after the other gives
$\mathbb E f(\xi_1,\ldots,\xi_{\alpha_\Delta})=f(\mathbb E\xi_1,\ldots,\mathbb E\xi_{\alpha_\Delta})$.
The same holds for the entries of $\Upsilon^\Delta$, so
$f(\mathbb E\xi_1,\ldots)=\det(I-\mathsf M\,\mathbb E_Q\Upsilon^\Delta)$ and
\begin{equation}\label{eq:det-Delta}
 \mathbb E_Q\det(I-\mathsf M\Upsilon^\Delta)=\det\bigl(I-\mathsf M\,\mathbb E_Q\Upsilon^\Delta\bigr).
\end{equation}
The number of points of $\bigcup_e\omega^2_e$ in $(s_{j-1},s_j)$ is Poisson with mean
$\lambda_0(s_j-s_{j-1})$, with $\lambda_0$ from the proof of Lemma~\ref{lem:prod}, and as in
\eqref{eq:two-points}
\[
 Q(\Upsilon^\Delta\neq\Upsilon)\leq\tfrac12\lambda_0^2b\Delta .
\]
The matrices $\Upsilon^\Delta$ and $\Upsilon$ are permutation matrices of $\mathcal X$,
so $|\det(I-\mathsf M\Upsilon^\Delta)|$ and $|\det(I-\mathsf M\Upsilon)|$ are bounded by a
constant $C_{\mathsf M}$ depending on $\mathsf M$ and $|\mathcal X|$, and every entry of
$\mathbb E_Q\Upsilon^\Delta-\bar\Upsilon$ is at most $\lambda_0^2b\Delta$ in absolute value.
Both sides of \eqref{eq:det-Delta} therefore converge to the two sides of
\eqref{eq:det} as $\Delta\downarrow0$.

Order the points of $\mathcal X$ as $J$ followed by $H=\mathcal X\setminus J$,
and take $\mathsf M=\operatorname{diag}(\Xi,I_H)$ with an arbitrary matrix $\Xi$
on $J$. For a matrix $\mathsf N$ on $\mathcal X$ with $I-\mathsf N_{HH}$ invertible
put
\[
 \mathsf S(\mathsf N)=\mathsf N_{JJ}+\mathsf N_{JH}(I-\mathsf N_{HH})^{-1}\mathsf N_{HJ}.
\]
This means that $I-\mathsf S(\mathsf N)$ is the Schur complement of $I-\mathsf N_{HH}$ in $I-\mathsf N$.
We have
\[
 \begin{pmatrix} I&\Xi\mathsf N_{JH}(I-\mathsf N_{HH})^{-1}\\ 0&I\end{pmatrix}
 (I-\mathsf M\mathsf N)
 =\begin{pmatrix} I-\Xi\mathsf S(\mathsf N)&0\\ -\mathsf N_{HJ}&I-\mathsf N_{HH}\end{pmatrix},
\]
and by taking determinants we obtain
\begin{equation}\label{eq:schur-det}
 \det(I-\mathsf M\mathsf N)=\det(I-\mathsf N_{HH})\det\bigl(I-\Xi\mathsf S(\mathsf N)\bigr).
\end{equation}
For $H=\varnothing$ the first factor is one and $\mathsf S(\mathsf N)=\mathsf N_{JJ}$. For
$\Xi=0$ and every matrix $\mathsf N$ on $\mathcal X$,
\[
 I-\mathsf M\mathsf N=\begin{pmatrix} I&0\\ -\mathsf N_{HJ}&I-\mathsf N_{HH}\end{pmatrix},
 \qquad \det(I-\mathsf M\mathsf N)=\det(I-\mathsf N_{HH}).
\]

For $p\in\mathcal X$ put $d(p)=\inf\{m\geq1:\Upsilon^m(p)\in J\}$. If $C_J$
fails, $\Upsilon$ has a cycle $\mathcal U\subseteq H$. Its indicator vector
satisfies $\Upsilon\ind_{\mathcal U}=\ind_{\mathcal U}=\mathsf M\ind_{\mathcal U}$, so
$(I-\mathsf M\Upsilon)\ind_{\mathcal U}=0$ and $\det(I-\mathsf M\Upsilon)=0$. On $C_J$
every cycle of $\Upsilon$ meets $J$, the points $\Upsilon^m(p)$, $1\leq m<d(p)$,
are distinct points of $H$, and $d(h)\leq|H|$ for $h\in H$. For $h,h'\in H$
and $k\geq1$,
\[
 (\Upsilon_{HH}^k)_{h'h}
 =\ind_{\{\Upsilon^m(h)\in H\text{ for }1\leq m\leq k\text{ and }\Upsilon^k(h)=h'\}},
\]
which vanishes for $k\geq d(h)$. Hence $\Upsilon_{HH}^{|H|}=0$ on $C_J$, so that
$\det(I-\Upsilon_{HH})=1$ and $(I-\Upsilon_{HH})^{-1}=\sum_{k<|H|}\Upsilon_{HH}^k$. For
$i,j\in J$ and $k\geq0$,
\[
 (\Upsilon_{JJ})_{ji}=\ind_{\{d(i)=1,\ \Upsilon(i)=j\}},\qquad
 (\Upsilon_{JH}\Upsilon_{HH}^k\Upsilon_{HJ})_{ji}=\ind_{\{d(i)=k+2,\ \Upsilon^{k+2}(i)=j\}},
\]
and after summation over $k$ we obtain
\[
 \mathsf S(\Upsilon)=\Sigma,\qquad \Sigma_{ji}=\ind_{\{\Upsilon^{d(i)}(i)=j\}}
 \quad(i,j\in J).
\]
For $\Xi=0$ we obtain $\det(I-\mathsf M\Upsilon)=\ind_{C_J}$, and \eqref{eq:det}
yields
\[
 \det(I-\bar\Upsilon_{HH})=Q(C_J)>0 .
\]

If $H\neq\varnothing$, we also have
$(I-\bar\Upsilon_{HH})^{-1}=\sum_{k\geq0}\bar\Upsilon_{HH}^k$. Since $\mathcal X$ has
finitely many permutations, there is a value $\Upsilon_0$ of $\Upsilon$ in $C_J$
with $\theta=Q(\Upsilon=\Upsilon_0)>0$. We have $\bar\Upsilon_{\Upsilon_0(p)\,p}\geq\theta$
for all $p\in\mathcal X$. Let $d_0$ be defined as $d$ with $\Upsilon_0$ in place
of $\Upsilon$, so that $d_0(h)\leq|H|$ for $h\in H$. Let
$(p_m)_{m\geq0}$ be the Markov chain with transition matrix $\bar\Upsilon$ and
$p_0=h\in H$. We have
\[
\begin{aligned}
 \sum_{h'\in H}(\bar\Upsilon_{HH}^{|H|})_{h'h}&=\widetilde{\mathbb P}(p_m\in H\text{ for }1\leq m\leq|H|),\\
 \widetilde{\mathbb P}\bigl(p_m=\Upsilon_0^m(h)\text{ for }1\leq m\leq d_0(h)\bigr)&\geq\theta^{d_0(h)}\geq\theta^{|H|},
\end{aligned}
\]
and $\Upsilon_0^{d_0(h)}(h)\in J$. Hence
\begin{equation}\label{eq:column-sum}
 \sum_{h'\in H}(\bar\Upsilon_{HH}^{|H|})_{h'h}\leq1-\theta^{|H|}\qquad(h\in H),
\end{equation}
and the largest column sum of $\bar\Upsilon_{HH}^k$ is at most
$(1-\theta^{|H|})^{\lfloor k/|H|\rfloor}$. The series converges, and
$(I-\bar\Upsilon_{HH})\sum_{k<K}\bar\Upsilon_{HH}^k=I-\bar\Upsilon_{HH}^K\to I$ as
$K\to\infty$.

By \eqref{eq:schur-det} on both sides of \eqref{eq:det},
\[
 \mathbb E_Q\bigl[\ind_{C_J}\det(I-\Xi\Sigma)\bigr]
 =\mathbb E_Q\det(I-\mathsf M\Upsilon)=\det(I-\mathsf M\bar\Upsilon)
 =Q(C_J)\det\bigl(I-\Xi\mathsf S(\bar\Upsilon)\bigr).
\]
For $i,j\in J$ and $\upsilon\in\mathbb R$ take $\Xi=\upsilon\delta_i\delta_j^{\mathsf T}$. By
\eqref{eq:rank-one} with $\mathsf C=I$,
\[
 \det(I-\upsilon\delta_i\delta_j^{\mathsf T}\Sigma)=1-\upsilon\Sigma_{ji},\qquad
 \det\bigl(I-\upsilon\delta_i\delta_j^{\mathsf T}\mathsf S(\bar\Upsilon)\bigr)
 =1-\upsilon\,\mathsf S(\bar\Upsilon)_{ji},
\]
and since the coefficients of $\upsilon$ on both sides agree,
\[
 \mathbb E_Q[\Sigma_{ji}\mid C_J]=\mathsf S(\bar\Upsilon)_{ji}.
\]

Fix $i\in J$. The points of $J$ have their time coordinates in $\Phi$, so $X^i[J]=\Upsilon^{d(i)}(i)$ and $\Sigma_{ji}=\ind_{\{X^i[J]=j\}}$.
Let $(p_m)_{m\geq0}$ be the Markov chain defined after \eqref{eq:bar-Upsilon} for $p=i$. With $m_J=\inf\{m\geq1:p_m\in J\}$ it follows from the series for $(I-\bar\Upsilon_{HH})^{-1}$ that
\[
 \mathsf S(\bar\Upsilon)_{ji}
 =\bar\Upsilon_{ji}+\sum_{k\geq0}(\bar\Upsilon_{JH}\bar\Upsilon_{HH}^k\bar\Upsilon_{HJ})_{ji}
 =\sum_{m\geq1}\widetilde{\mathbb P}(m_J=m,\ p_m=j)
 =\widetilde{\mathbb P}(\widetilde X^i[J]=j).
\]
Hence
\begin{equation}\label{eq:next-J}
 Q\bigl(X^i[J]=j\bigm|C_J\bigr)=\widetilde{\mathbb P}\bigl(\widetilde X^i[J]=j\bigr)
 \qquad(i,j\in J).
\end{equation}
If $P$ is finite, we take $J=P$. In this case $X^i[P]$ is the next point of $P$ after $i$, and
$Q(\,\cdot\mid C_P)$ is the conditional law given $\mathcal R$, so
\eqref{eq:next-J} proves the lemma.

Now let $\Lambda_E\neq\varnothing$, fix the value of $\mathcal R$ and $Q$, and put
$J_n=P'\cup(\Lambda_E\times\mathcal S_n)$ with the sets $\mathcal S_n$ from the
proof of Lemma~\ref{lem:prod}. We have $J_n\subseteq J_{n+1}\subseteq P$ and
$C_{J_n}\subseteq C_{J_{n+1}}\subseteq C_P$. Positions are right-continuous,
so a loop that meets $\{z\}\times\mathbb T_b$ with $z\in\Lambda_E$ contains
$\{z\}\times[s,s+\epsilon)$ for a time $s$ and some $\epsilon>0$. As
$\bigcup_n\mathcal S_n$ is dense, such a loop meets $J_n$ for all large $n$.
There are finitely many loops $\mathcal L(y,0)$, $y\notin r$, and hence
\[
 C_P=\bigcup_nC_{J_n},\qquad Q(C_{J_n})\uparrow Q(C_P)>0 .
\]
Fix $i\in T$ and $j\in P'$. For all large $n$, \eqref{eq:next-J} with
$J=J_n$ reads
\begin{equation}\label{eq:next-Jn}
 \frac{Q(\{X^i[J_n]=j\}\cap C_{J_n})}{Q(C_{J_n})}
 =\widetilde{\mathbb P}\bigl(\widetilde X^i[J_n]=j\bigr).
\end{equation}
The point $X^i[P]$ exists since $X^i$ returns to $i$, and $\widetilde X^i[P]$ exists
almost surely since $\widetilde X^i$ reaches $J_n\subseteq P$ by
\eqref{eq:column-sum}. If $X^i[P]\in P'$, then $X^i[J_n]=X^i[P]$ for all $n$, because
$P'\subseteq J_n\subseteq P$. If $X^i[P]\in\{z\}\times\mathbb T_b$ with
$z\in\Lambda_E$, then $X^i$ stays at $z$ during $[\tau_P^+,\tau_P^++\epsilon)$ for
some $\epsilon>0$, and $X^i[J_n]\in\{z\}\times\mathbb T_b$ for all large $n$. In
both cases $\ind_{\{X^i[J_n]=j\}}\to\ind_{\{X^i[P]=j\}}$, and the same holds for
$\widetilde X^i$. Since also $C_{J_n}\uparrow C_P$, bounded convergence shows that the two sides of \eqref{eq:next-Jn} converge to the two sides of
\[
 Q\bigl(X^i[P]=j\bigm|C_P\bigr)=\widetilde{\mathbb P}\bigl(\widetilde X^i[P]=j\bigr).
\]
The left side is the conditional probability in the lemma, and the proof is complete.
\end{proof}

\section{Return probabilities on the torus}\label{sec:occ}
In this section we prove two estimates for the periodic process on $\T$ with period $b=2\beta$. Let $D$ be a set of $M$ sites that
satisfies \eqref{eq:admissible}, and let $\beta$ and $L$ be large. The first estimate is \eqref{eq:intro-avoid}. By
Proposition~\ref{prop:ground} we have
\[
 \Pp\bigl(\text{the loops of all }x\in A\text{ avoid }D\bigr)\leq\bigl(C|A|\beta^{-d/2}\bigr)^{|A|}
 \qquad(\varnothing\neq A\subseteq\T\setminus D).
\]
The second one is needed in Section~\ref{sec:torus}. It concerns the probability $c_{xy}$ that the trajectory from $(x,0)$ visits $(y,0)$ before it
returns to $(x,0)$ or visits $D$, see \eqref{eq:cxy-def}. Proposition~\ref{prop:hit} states that
\[
 c_{xy}\leq C_{d,\beta}\bigl(r^{-49/50}+M^{-1}\bigr)\qquad\bigl(x,y\notin D,\ \dist(x,y)\geq4r,\ 2\leq r\leq(\log L)^2\bigr).
\]

Sections~\ref{sec:field} and~\ref{sec:ground} adapt the arguments of~\cite[Sections~5 to~7]{OAI}
from the boundary of a box to the set $D$. The numerical parameters that we take from there are
named when they are introduced.

We proceed as follows. By Lemmas~\ref{lem:prod} and~\ref{lem:next} it suffices
to bound the return probability of a Markov walk on the sites that are
not occupied by the loops that avoid $D$ and the starting points. Let $\mathcal O_t$ be the set of the sites that are occupied at time $t$. A
site $x$ is regular at scale $R$ if $|\mathcal O_t\cap B_{16d}(z)|<2d$ for all $z\in B_{11R}(x)$ and if the components of $\mathcal O_t$
outside of $B_{10R}(x)$ have the radii allowed in \eqref{eq:regular}. Suppose that $\Pp(A\subseteq\mathcal O_t)\leq\mathfrak p^{|A|}$ for every
sparse set $A$. By Lemma~\ref{lem:field} we have with an exponent $\alpha_1>0$ that depends only on $d$
\[
 \Pp(x\text{ is not regular at scale }R)\leq C\bigl(R^d\mathfrak p^{2d}+e^{-cR^{\alpha_1}}+L^{-d}\bigr).
\]
If $x$ is regular at scale $R$, Lemma~\ref{lem:routing} provides vector fields $\Gamma_y$ on $\T\setminus\mathcal O_t$ for the available sites $y\in B_R(x)$ with
\[
 \divg\Gamma_y=\delta_y-\lambda,\qquad |\Gamma_y(e)|\leq C_d(1+\dist(e,y))^{1-d+1/100},
\]
where the probability measure $\lambda$ does not depend on $y$. If also at least $M/2$ sites of $D$ are regular, we deduce in Section~\ref{sec:ground} the Nash inequality
\[
 \|h\|_2^{2+4/d}\leq C_d\mathcal D_t(h),\qquad \mathcal D_t(h)=\frac12\sum_{\{z,w\}}\bigl(h(z)-h(w)\bigr)^2 ,
\]
for functions $h\geq0$ on $\T\setminus\mathcal O_t$ that vanish on $D$ and outside of $B_R(x)$ and satisfy $\|h\|_1\leq1$ and
$\|h\|_2^2\geq R^{-d/2}$. Here $\{z,w\}$ runs over the edges with $z,w\notin\mathcal O_t$. An induction over the points $(z,q)$, where $q$ runs
through a finite set of times with gaps at most $\mathfrak p^{4d}$, proves Proposition~\ref{prop:ground} together with the bound
$\Pp(A\subseteq\mathcal O_t)\leq\mathfrak p^{|A|}$ for sparse sets.

In Section~\ref{sec:hit} let $h_t(z)$ be the conditional probability that the Markov walk from the site $z$ at time $t$ reaches $y$
before $D$, and let $a=h_0(x)$, so that $c_{xy}\leq\Ee a$. We show that $\int_0^b\mathcal D_t(\min\{h_t,a\})\,\mathrm dt\leq a$, and with the vector
fields we bound $a^2$ by $C_{d,\beta}(r^{-49/50}+M^{-1})\mathcal D_t(\min\{h_t,a\})$ on an event $E_t$ with $\Pp(E_t^c)\leq C_{d,\beta}r^{-3}$. By
integration over $t$ this implies Proposition~\ref{prop:hit}. The event $E_t$ is constructed by a multiscale argument, see
Lemma~\ref{lem:hit-crossing}.

\subsection{Occupied sites and vector fields}\label{sec:field}
We use the doubled time scale of Section~\ref{sec:setting}, with period
$b=2\beta$, and $G=\T$. Put
\[
 h_L=\lceil4d\log L\rceil,\qquad q_L=\lceil h_L^{1/d}\rceil,\qquad M=q_L^d .
\]
We will consider sets of up to $h_L$ sites. The factor $4d$ gives
$L^d\exp(-h_L/2)\leq L^{-d}$, which we use when we sum over the $L^d$ sites.
The number $M$ satisfies $h_L\leq M$ and $M/(4d\log L)\to1$, and it is the
number of points of the grid $D_0$ defined in \eqref{eq:grid-def}. The bound $h_L\leq M$ is
needed because a random walk whose position is uniformly distributed on $\T$ visits one of $m$ given
points $(x,t_0)$ before $D\times\mathbb T_b$ with probability of order $m/(bM)$. A set $D\subseteq\T$ is
admissible if for all $v,w\in D$ with $v\neq w$
\begin{equation}\label{eq:admissible}
 |D|=M,\qquad \dist(v,w)\geq(\log L)^{1/2},\qquad
 \sum_{w'\in D\setminus\{v\}}(1+\dist(v,w'))^{-49/50}\leq1 .
\end{equation}
The set
\begin{equation}\label{eq:grid-def}
 D_0=\bigl\{\lfloor jL/q_L\rfloor:0\leq j<q_L\bigr\}^d
\end{equation}
and all its translates are admissible for large $L$. The exponent $49/50$
is the value for $d=3$ of the number $\kappa=d-2-1/50$ introduced before
Lemma~\ref{lem:routing}, see \eqref{eq:sink-energy}. The lower bound on distances is used in the
proof of Lemma~\ref{lem:hit-sinks}. In each coordinate
the cyclic distance of two consecutive elements of
$\{\lfloor jL/q_L\rfloor:0\leq j<q_L\}$ is at least $\lfloor L/q_L\rfloor$, so
that for $v\neq w$ in $D_0$ and large $L$
\[
 \dist(v,w)\geq\lfloor L/q_L\rfloor>(\log L)^{1/2},\qquad
 \sum_{w'\in D_0\setminus\{v\}}(1+\dist(v,w'))^{-49/50}
 \leq M\Bigl(\frac{q_L}L\Bigr)^{49/50}\longrightarrow0 .
\]

Let $0<\mathfrak p<1$ and let $\mathcal Q=\{q_1<\cdots<q_n\}\subseteq[0,b)$ be a finite set
of times with $q_1=0$. We say that the gaps of $\mathcal Q$ modulo $b$ are at most
$\mathfrak p^{4d}$ if
\[
 q_{l+1}-q_l\leq\mathfrak p^{4d}\quad(1\leq l<n),\qquad b-q_n\leq\mathfrak p^{4d} ,
\]
and we assume this from now on. For an interval $I$ of length at most $\mathfrak p^{4d}$ and a site $z$ we have
\[
 \Pp\bigl(\omega_e\cap I\neq\varnothing\text{ for some }e\ni z\bigr)\leq d\mathfrak p^{4d},
\]
which is negligible compared to $\mathfrak p^{2d}$, see \eqref{eq:field-local}. This is the reason for the
exponent $4d$.
Until Proposition~\ref{prop:ground}, $P$ denotes a set
$(D\times\mathbb T_b)\cup\mathcal M$ with an admissible $D$ and
$\mathcal M\subseteq\T\times\mathcal Q$, and
\[
 \mathcal O_t=\{z\in\T:\mathcal L(z,t)\cap P=\varnothing\}
\]
is the set of occupied sites at time $t$, as in Section~\ref{sec:markov}.

A set $A\subseteq\T$ is sparse if
\[
 |A\cap B_a(z)|\leq2d(1+a)^\alpha\quad(z\in\T,\ a\geq0),\qquad \alpha=1/100 .
\]
Every subset of a sparse set is sparse, and because of the factor $2d$ so is every set with at most $2d$
sites. As to $\alpha$, only the inequality $0<\alpha<\min\{\kappa,(d-2)/2\}$ matters, which is used at the end
of the proof of Proposition~\ref{prop:ground}. We say that $P$ satisfies $I_{\mathfrak p}$ if
\begin{equation}\label{eq:field-test}
 \Pp(A\subseteq\mathcal O_q)\leq\mathfrak p^{|A|}
\end{equation}
for every $q\in\mathcal Q$ and every sparse $A$ with $1\leq|A|\leq h_L$, where $\Pp$ is the law of $(\omega_e)_e$
without any conditioning. If $A\times\{q\}$
contains a point of $P$, the event in \eqref{eq:field-test} is empty.

The restriction to sparse sets is necessary, since \eqref{eq:field-test} fails for large balls. Let
$P=D\times\mathbb T_b$ and $A=B_a(z)$ with $A\cap D=\varnothing$. Let $F_A$ be the event that no edge between $A$ and $\T\setminus A$ has a Poisson point. On $F_A$ all loops that start in
$A$ stay in $A$ and do not visit $D$, so that $\Pp(A\subseteq\mathcal O_q)\geq\Pp(F_A)\geq e^{-C\beta a^{d-1}}$. For
$a$ much larger than $\beta$ this is larger than $\mathfrak p^{|A|}\leq e^{-ca^d\log\beta}$.

We regard $\mathcal O_t$ as a graph in which $z,z'\in\mathcal O_t$ are neighbours if $0<\dist(z,z')\leq8$. The proof of
Lemma~\ref{lem:routing} needs
that this number is at least three. For $z\in\mathcal O_t$ let $\mathrm{rad}_t(z)=\max_{z'}\dist(z,z')$, where $z'$ runs over the connected component of
$z$ in $\mathcal O_t$, and put $\mathrm{rad}_t(z)=0$ for $z\notin\mathcal O_t$. Let
$M_*=16d$ and $\nu=1/(100d)$. For $x\in\T$, $R\geq1$ and a time $t$ let
$\mathrm{Reg}_R(x,t)$ be the event that
\begin{equation}\label{eq:regular}
 |\mathcal O_t\cap B_{M_*}(z)|<2d\quad(z\in B_{11R}(x)),\qquad
 \mathrm{rad}_t(z)\leq(1+\dist(z,x))^\nu\quad(z\notin B_{10R}(x)).
\end{equation}
On $\mathrm{Reg}_R(x,t)$ we call $x$ regular at scale $R$ and time $t$. The
exponents $\alpha=1/100$ and $\nu=1/(100d)$, the gaps $\mathfrak p^{4d}$, the distance eight and the
two conditions in \eqref{eq:regular} are taken from~\cite[Section~5]{OAI}. Only the radius $M_*=16d$ is
our own choice. Since $M_*\geq8(2d-1)$, a set of $2d$ sites that are joined by steps of sup length at most
eight lies in a ball of radius $M_*$. The value of $\nu$ enters through the exponents
$d-1-d\nu=d-1-1/100$ and $d-2-2d\nu=d-2-1/50$ in Lemma~\ref{lem:routing} and
Corollary~\ref{cor:overlap}, as in~\cite[Section~6]{OAI}.

The two conditions in \eqref{eq:regular} have the following consequences. Let $x$ be regular at scale $R$ and time $t$, and let
$\mathcal K$ be a connected component of $\mathcal O_t$. If $\mathcal K$ contains a site $z\in B_{10R}(x)$, then $|\mathcal K|<2d$,
since otherwise $|\mathcal O_t\cap B_{M_*}(z)|\geq2d$. We regard a neighbourhood of $\mathcal K$ as a subset of $\mathbb Z^d$. For every
available site $y$ in it at least one of the $2d$ half-lines
$\{y+n\mathbf s:n\geq1\}$, $\mathbf s\in\{\pm\mathbf e_1,\ldots,\pm\mathbf e_d\}$, is disjoint from $\mathcal K$, because these are
disjoint sets and $\mathcal K$ has at most $2d-1$ elements. If
$\mathcal K\cap B_{10R}(x)=\varnothing$, the second condition states that
\[
 \mathcal K\subseteq B_{(1+k)^\nu}(z)\qquad(z\in\mathcal K,\ k=\dist(z,x)).
\]
A path that meets such a component $\mathcal K$ can be replaced by a path around $\mathcal K$ with at most $C_d(1+k)^{d\nu}$ additional
steps. This is the reason for the exponent $\vartheta=d-1-d\nu$ in Lemma~\ref{lem:routing}, whose proof uses the first condition
for the occupied sites in $B_{10R}(x)$ and the second condition for all other occupied sites.

Put $\alpha_1=\nu\alpha=10^{-4}/d$. In \eqref{eq:obstacle-tail} we shall bound $\Pp(z\in\mathcal O_t,\ \mathrm{rad}_t(z)\geq a)$ by
$C\exp(-ca^\alpha)+\exp(-h_L/2)$. For $a=(1+\dist(z,x))^\nu$ we have $a^\alpha=(1+\dist(z,x))^{\alpha_1}$,
which explains the exponent $\alpha_1$ in the following lemma.

\begin{lemma}\label{lem:field}
There are constants $\mathfrak p_0,c,C>0$ depending only on $d$ such that
\[
 \Pp\bigl(\mathrm{Reg}_R(x,t)^c\bigr)
 \leq CR^d\mathfrak p^{2d}+C\exp(-cR^{\alpha_1})+CL^d\exp(-h_L/2)
\]
for all sufficiently large $L$, all $0<\mathfrak p\leq\mathfrak p_0$, all $P$ that satisfy
$I_{\mathfrak p}$, all times $t$, all $x\in\T$ and all $R\geq1$.
\end{lemma}

Let $\delta_{R,L}$ be the right-hand side. Since $h_L\geq4d\log L$, its last term is at most $CL^{-d}$.

\begin{proof}
By periodicity we may take $t\in[0,b)$. Let $q=\max\{q'\in\mathcal Q:q'\leq t\}$, so that
$t-q\leq\mathfrak p^{4d}$. We first compare $\mathcal O_t$ with $\mathcal O_q$. For $z\in\T$ let
\[
 J_z=\bigl\{\omega_e\cap(q,t]\neq\varnothing\text{ for some }e\ni z\bigr\},\qquad
 \Pp(J_z)\leq2d\bigl(1-e^{-(t-q)/2}\bigr)\leq d\mathfrak p^{4d}.
\]
If $J_z$ does not occur, then $(z,t)$ lies on the trajectory from $(z,q)$. In this case
$\mathcal L(z,q)=\mathcal L(z,t)$, and $z\in\mathcal O_t$ if and only if $z\in\mathcal O_q$. For a set $A$ with $|A|=2d$,
which is sparse and satisfies $|A|\leq h_L$, it follows from \eqref{eq:field-test} that
\begin{equation}\label{eq:field-local}
 \Pp(A\subseteq\mathcal O_t)
 \leq\Pp(A\subseteq\mathcal O_q)+\sum_{z\in A}\Pp(J_z)
 \leq\mathfrak p^{2d}+2d^2\mathfrak p^{4d}.
\end{equation}
Now let $A$ be sparse with $1\leq j=|A|\leq h_L$. Every $z\in A\cap\mathcal O_t$
satisfies $z\in\mathcal O_q$ or $J_z$, so
\[
 \{A\subseteq\mathcal O_t\}\subseteq\bigl\{|A\cap\mathcal O_q|\geq\lceil j/2\rceil\bigr\}
 \cup\bigl\{|\{z\in A:J_z\}|\geq\lceil j/2\rceil\bigr\}.
\]
Let $\mathsf c(n)=n\bmod2$ for $0\leq n\leq L-2$, let $\mathsf c(L-1)=1$ if $L$
is even and $\mathsf c(L-1)=2$ if $L$ is odd, and put
$\mathsf c(x)=\mathsf c(x_1)+\cdots+\mathsf c(x_d)\bmod3$ for
$x\in\{0,\ldots,L-1\}^d=\T$. We have $\mathsf c(n)\neq\mathsf c(n')$ if
$n'\equiv n\pm1\bmod L$. If $\{x,y\}$ is an edge, then $x$ and $y$ differ in
exactly one coordinate $k$, and
$\mathsf c(x)-\mathsf c(y)\equiv\mathsf c(x_k)-\mathsf c(y_k)\not\equiv0\bmod3$.
For $z\neq z'$ with $\mathsf c(z)=\mathsf c(z')$ the edges at $z$ and at $z'$
are therefore distinct, and for $i\in\{0,1,2\}$ the events $J_z$,
$z\in A$, $\mathsf c(z)=i$, are independent. If
$|\{z\in A:J_z\}|\geq\lceil j/2\rceil$, then
$|\{z\in A:J_z,\ \mathsf c(z)=i\}|\geq\lceil j/6\rceil$ for some $i$. The subsets
of $A$ are sparse, so \eqref{eq:field-test} for the subsets of size
$\lceil j/2\rceil$ and independence for the subsets of size $\lceil j/6\rceil$
give, for $d\mathfrak p^{4d}\leq1$,
\begin{equation}\label{eq:field-interpolate}
 \Pp(A\subseteq\mathcal O_t)
 \leq2^j\mathfrak p^{\lceil j/2\rceil}+3\cdot2^j(d\mathfrak p^{4d})^{\lceil j/6\rceil}
 \leq(C_d\sqrt{\mathfrak p})^j ,
\end{equation}
where we used $(d\mathfrak p^{4d})^{\lceil j/6\rceil}\leq d^{j/6}\mathfrak p^{2dj/3}$
and $2d/3\geq1/2$.

To bound the radii of the components of $\mathcal O_t$ we select sparse subsets of long sequences of
occupied sites, as in the proof of~\cite[Lemma~5.2]{OAI}. An $8$-sequence is a sequence
$(v_0,\ldots,v_n)$ of sites with
$\dist(v_{l-1},v_l)\leq8$ for $1\leq l\leq n$. It is in $\mathcal O_t$ if $v_0,\ldots,v_n\in\mathcal O_t$, and it has scale $r>0$ if
\[
 \dist(v_l,v_0)<r\quad(l<n),\qquad \dist(v_n,v_0)\geq r .
\]
In this case $\dist(v_l,v_0)<r+8$ for all $l\leq n$. If an $8$-sequence satisfies
$\dist(v_l,v_0)\geq r$ for some $l$ and $l'$ is the smallest such $l$, then
$(v_0,\ldots,v_{l'})$ is an $8$-sequence of scale $r$. We use the scales $H_k$ defined by
\[
 \Theta=2^{1/\alpha}=2^{100},\qquad H_k=16\Theta^k\quad(k\geq0).
\]
By the choice of $\Theta$ we have $\Theta^\alpha=2$. The definition of a sparse set therefore
allows $2^k=\Theta^{k\alpha}\leq(1+H_k/8)^\alpha$ sites in a ball of radius $H_k/8$, and
from every $8$-sequence of scale $H_k$ we shall select a sparse set of exactly $2^k$ sites. We also note that
$H_k/8\geq\Theta^k$ and, for $k\geq1$,
\[
 H_k/2-8\geq H_{k-1},\qquad H_k/2-2(H_{k-1}+8)\geq H_k/4 .
\]

Let $k\geq1$ and let $\mathsf p=(v_0,\ldots,v_n)$ be an $8$-sequence of scale
$H_k$. Put
\[
 \begin{aligned}
 l_1&=\min\{l:\dist(v_l,v_0)\geq H_{k-1}\},\qquad
 m=\min\{l:\dist(v_l,v_0)\geq H_k/2\},\\
 l_2&=\min\{l\geq m:\dist(v_l,v_m)\geq H_{k-1}\}.
 \end{aligned}
\]
The index $l_2$ exists, because $\dist(v_m,v_0)<H_k/2+8$ and
\[
 \dist(v_n,v_m)\geq\dist(v_n,v_0)-\dist(v_m,v_0)>H_k-H_k/2-8\geq H_{k-1}.
\]
The sequences
\[
 \mathsf p_1=(v_0,\ldots,v_{l_1}),\qquad \mathsf p_2=(v_m,\ldots,v_{l_2})
\]
are $8$-sequences of scale $H_{k-1}$, which lie in $B_{H_{k-1}+8}(v_0)$ and in
$B_{H_{k-1}+8}(v_m)$, respectively. From $\dist(v_m,v_0)\geq H_k/2$ we obtain
\begin{equation}\label{eq:children-apart}
 \dist(y,y')\geq H_k/2-2(H_{k-1}+8)\geq H_k/4
 \qquad(y\in\mathsf p_1,\ y'\in\mathsf p_2).
\end{equation}
The set $\mathcal Y(\mathsf p)$ of selected sites is defined by recursion on $k$,
\[
 \mathcal Y(\mathsf p)=\{v_0\}\quad(k=0),\qquad
 \mathcal Y(\mathsf p)=\mathcal Y(\mathsf p_1)\cup\mathcal Y(\mathsf p_2)\quad(k\geq1).
\]
By induction on $k$ and \eqref{eq:children-apart},
$|\mathcal Y(\mathsf p)|=2^k$. If $\mathsf p$ is in $\mathcal O_t$, then
$\mathcal Y(\mathsf p)\subseteq\mathcal O_t$. Let
$1\leq k'\leq k$, $y\in\T$ and $\varrho<H_{k'}/8$. Two sites of $B_\varrho(y)$
have distance at most $2\varrho<H_k/4$, so by \eqref{eq:children-apart}
$\mathcal Y(\mathsf p)\cap B_\varrho(y)$ lies in $\mathcal Y(\mathsf p_1)$ or in
$\mathcal Y(\mathsf p_2)$. By induction on $k\geq k'$ we get
\begin{equation}\label{eq:leaves-ball}
 |\mathcal Y(\mathsf p)\cap B_\varrho(y)|\leq2^{k'-1}
 \qquad(\varrho<H_{k'}/8,\ 1\leq k'\leq k).
\end{equation}
Hence $\mathcal Y(\mathsf p)$ is sparse. For $\varrho<H_1/8$ the bound
\eqref{eq:leaves-ball} is $1$. If $H_{k'-1}/8\leq\varrho<H_{k'}/8$ with
$2\leq k'\leq k$, then $1+\varrho\geq\Theta^{k'-1}$ and
$2^{k'-1}=\Theta^{(k'-1)\alpha}\leq(1+\varrho)^\alpha$. If $\varrho\geq H_k/8$, then
$2^k=\Theta^{k\alpha}\leq(1+\varrho)^\alpha$. Finally $2d\geq1$.

Let $N_k$ be the largest number, over $z\in\T$, of sets $\mathcal Y(\mathsf p)$
for $8$-sequences $\mathsf p$ of scale $H_k$ from $z$. We have $N_0=1$. For
$k\geq1$ the sequence $\mathsf p_1$ starts at $z$ and $\mathsf p_2$ at a site of
$B_{H_k/2+8}(z)$, a ball with at most $(3H_k)^d$ sites. Hence
$N_k\leq(3H_k)^dN_{k-1}^2$ and
\[
 N_j\leq\prod_{k=1}^j(3H_k)^{d\,2^{j-k}}\leq C_0^{2^j},\qquad
 \log C_0=\sum_{k\geq1}2^{-k}d\log(3H_k)<\infty .
\]

Let $16\leq a\leq(1+L/2)^\nu$ and
\[
 j=\min\bigl\{\lfloor\log_\Theta(a/16)\rfloor,\ \lfloor\log_2h_L\rfloor\bigr\},
\]
so that $H_j\leq a$ and $2^j\leq h_L$. If $z\in\mathcal O_t$ and $\mathrm{rad}_t(z)\geq a$, there is an
$8$-sequence $(v_0,\ldots,v_n)$ in $\mathcal O_t$ with $v_0=z$ and
$\dist(v_n,z)\geq a\geq H_j$. It contains an $8$-sequence $\mathsf p$ from $z$ of scale $H_j$, and
$\mathcal Y(\mathsf p)\subseteq\mathcal O_t$ is a sparse set with $2^j$ elements. Let
$\mathfrak p_0$ be so small that $d\mathfrak p_0^{4d}\leq1$ and
$C_0C_d\sqrt{\mathfrak p_0}\leq e^{-1}$. A union
bound over the possible sets $\mathcal Y(\mathsf p)$ and \eqref{eq:field-interpolate} with
$|A|=2^j$ now show
\[
 \Pp\bigl(z\in\mathcal O_t,\ \mathrm{rad}_t(z)\geq a\bigr)
 \leq\bigl(C_0C_d\sqrt{\mathfrak p}\bigr)^{2^j}\leq\exp(-2^j).
\]
By the definition of $j$ we have $\Theta^{j+1}>a/16$ or $2^{j+1}>h_L$, and with $\Theta^\alpha=2$ it follows that
\[
 2^j=\Theta^{\alpha j}\geq\Bigl(\frac a{16\Theta}\Bigr)^\alpha\qquad\text{or}\qquad 2^j\geq\frac{h_L}2 .
\]
With $c=(16\Theta)^{-\alpha}$ we get $\exp(-2^j)\leq\exp(-ca^\alpha)+\exp(-h_L/2)$. Let $C=\exp(c16^\alpha)$. For $0<a<16$ we have
$C\exp(-ca^\alpha)\geq1$, and hence
\begin{equation}\label{eq:obstacle-tail}
 \Pp\bigl(z\in\mathcal O_t,\ \mathrm{rad}_t(z)\geq a\bigr)
 \leq C\exp(-ca^\alpha)+\exp(-h_L/2)\qquad(0<a\leq(1+L/2)^\nu) .
\end{equation}

Let $u\geq1$ and $a_z=(1+\dist(z,x))^\nu$ for $z\in\T$, so that $a_z\leq(1+L/2)^\nu$ and $a_z^\alpha=(1+\dist(z,x))^{\alpha_1}$. By
\eqref{eq:obstacle-tail}
\[
 \sum_{z\notin B_u(x)}\Pp\bigl(z\in\mathcal O_t,\ \mathrm{rad}_t(z)\geq a_z\bigr)
 \leq\sum_{z\notin B_u(x)}\Bigl(Ce^{-c(1+\dist(z,x))^{\alpha_1}}+e^{-h_L/2}\Bigr).
\]
At most $C_d(1+k)^{d-1}$ sites have distance $k$ from $x$. The first terms on the right-hand side therefore add up to at most
\[
 C\sum_{k>u}(1+k)^{d-1}e^{-c(1+k)^{\alpha_1}}
 \leq Ce^{-cu^{\alpha_1}/2}\sum_{k\geq0}(1+k)^{d-1}e^{-c(1+k)^{\alpha_1}/2}
 \leq C'e^{-cu^{\alpha_1}/2}.
\]
The second terms add up to at most $L^d\exp(-h_L/2)$. After a change of the constants
\begin{equation}\label{eq:obstacle-remote}
\begin{aligned}
 \Pp\bigl(\exists z\notin B_u(x):\ \mathrm{rad}_t(z)>(1+\dist(z,x))^\nu\bigr)
 &\leq C\exp(-cu^{\alpha_1})+L^d\exp(-h_L/2)\\
 &\leq C\exp(-cu^{\alpha_1})+L^{-d}.
\end{aligned}
\end{equation}
For $u=10R$ the left-hand side is the probability that the second condition in
\eqref{eq:regular} fails. The first condition fails if and only if
$A\subseteq\mathcal O_t$ for some $z\in B_{11R}(x)$ and some $A\subseteq B_{M_*}(z)$
with $|A|=2d$. There are at most $C_dR^d$ such $z$ and at most
$\binom{(2M_*+1)^d}{2d}$ such $A$ for each $z$. Summing \eqref{eq:field-local}
over these choices gives at most $CR^d\mathfrak p^{2d}$.
\end{proof}

Next we construct vector fields on the available sites.
Let $W$ be a subset of $\T$ or of $\mathbb Z^d$. A vector field on $W$ assigns to every ordered pair $(y,y')$ of
neighbours in $W$ a real number $\Gamma(y,y')$ such that $\Gamma(y,y')=-\Gamma(y',y)$. We call it finitely supported if
$\Gamma(y,y')\neq0$ for only finitely many pairs. For vector fields
$\Gamma,\Gamma'$ and functions $v,v'$ on $W$ let
\[
 \begin{gathered}
 \divg\Gamma(y)=\sum_{y'}\Gamma(y,y'),\qquad
 \langle\Gamma,\Gamma'\rangle=\sum_{\{y,y'\}}\Gamma(y,y')\Gamma'(y,y'),\qquad
 \|\Gamma\|_2^2=\langle\Gamma,\Gamma\rangle,\\
 \nabla v(y,y')=v(y)-v(y'),\qquad
 \langle v,v'\rangle=\sum_yv(y)v'(y),
 \end{gathered}
\]
where $\{y,y'\}$ runs over the edges with both endpoints in $W$. The products
$\Gamma(y,y')\Gamma'(y,y')$ and $\Gamma(y,y')\nabla v(y,y')$ do not change if $y$ and
$y'$ are exchanged, so these sums are well defined. For functions on sites we also use the norms
$\|v\|_p=(\sum_y|v(y)|^p)^{1/p}$, $p\geq1$, and $\|v\|_\infty=\sup_y|v(y)|$. For a finitely
supported $\Gamma$,
\begin{equation}\label{eq:ibp}
 \langle\divg\Gamma,v\rangle
 =\frac12\sum_{(y,y')}\bigl(\Gamma(y,y')v(y)+\Gamma(y',y)v(y')\bigr)
 =\sum_{\{y,y'\}}\Gamma(y,y')\,\nabla v(y,y') .
\end{equation}
A nearest-neighbour path is a sequence $\mathsf P=(y_0,\ldots,y_n)$ such that
$\{y_{l-1},y_l\}$ is an edge for $1\leq l\leq n$. Put
\[
 [\mathsf P](y,y')=|\{l<n:(y_l,y_{l+1})=(y,y')\}|-|\{l<n:(y_l,y_{l+1})=(y',y)\}| .
\]
We have $\divg[\mathsf P]=\sum_{l<n}(\delta_{y_l}-\delta_{y_{l+1}})=\delta_{y_0}-\delta_{y_n}$. We say that
$\mathsf P$ uses the edge $f$ if $f=\{y_l,y_{l+1}\}$ for some $l<n$. For an edge $e=\{y',y''\}$ and a
site $y$ put $\dist(e,y)=\min\{\dist(y',y),\dist(y'',y)\}$, and let
\[
 \vartheta=d-1-d\nu,\qquad \kappa=2\vartheta-d=d-2-1/50 .
\]

\begin{lemma}\label{lem:routing}
Fix a time $t$ and put $W=W_t=\T\setminus\mathcal O_t$. Suppose that some
$x_0\in\T$ is regular at scale $R$ and time $t$. For $R\geq R_0(d)$ and all
sufficiently large $L$ depending on $R$, there is a probability measure
$\lambda$ on $W$ with the following property. For every $x\in\T$ that is
regular at scale $R$ and time $t$ and every $y\in B_R(x)\cap W$ there is a
vector field $\Gamma_y$ on $W$ with $\divg\Gamma_y=\delta_y-\lambda$ and
\[
 |\Gamma_y(e)|\leq C_d(1+\dist(e,y))^{-\vartheta}
\]
for all edges $e$ of $W$. If $e$ has an endpoint in $B_{2R}(x)$, then
\begin{equation}\label{eq:near-flow}
 |\Gamma_y(e)|\leq C_d(1+\dist(e,y))^{1-d}.
\end{equation}
The constant $C_d$ depends only on $d$.
\end{lemma}

On $\mathbb Z^d$ without occupied sites one can take $\lambda=0$ and $\Gamma_y=\nabla v_y$, where $v_y$ is the Green function, that is,
the solution of $\divg\nabla v_y=\delta_y$ that vanishes at infinity. It satisfies
$|\nabla v_y(e)|\leq C_d(1+\dist(e,y))^{1-d}$. In the lemma the exponent $1-d$ is replaced by $-\vartheta=1-d+1/100$. Since
$\lambda$ is the same for all $y$, we have
\[
 \divg(\Gamma_y-\Gamma_{y'})=\delta_y-\delta_{y'} .
\]

\begin{proof}
The construction is as follows. We define a vector field $\Gamma^0_a$ on $\mathbb Z^d$ as an
average over random paths from a site $a$ to a cube at distance of order $L$. It satisfies
$|\Gamma^0_a(e)|\leq C_d(1+\dist_{\mathbb Z^d}(e,a))^{1-d}$, but the paths can visit occupied sites. For this reason we replace every
edge $e$ by a path $\mathsf P_e$ which avoids the occupied sites, and $\Gamma^0_a$ by $\sum_e\Gamma^0_a(e)[\mathsf P_e]$. For an edge $f$ with $\dist_{\mathbb Z^d}(f,a)=k$ we show in \eqref{eq:congestion} that
$|\{e:\mathsf P_e\text{ uses }f\}|\leq C_d(1+k)^{d\nu}$. The new vector field is therefore bounded at $f$ by
\[
 C_d(1+k)^{d\nu}(1+k)^{1-d}=C_d(1+k)^{-\vartheta} .
\]
If $f$ is at distance at most $2R$ from $x$, the number of these edges $e$ is even bounded by a constant, which gives \eqref{eq:near-flow}.

For $v,v'\in\mathbb Z^d$ and $F\subseteq\mathbb Z^d$, in particular for an edge $F$, let
\[
 \begin{gathered}
 \mathrm{pr}(v)=(v_1\bmod L,\ldots,v_d\bmod L)\in\T,\qquad \|v\|_\infty=\max_k|v_k|,\\
 \dist_{\mathbb Z^d}(v,v')=\|v-v'\|_\infty,\qquad \dist_{\mathbb Z^d}(F,v)=\min_{v'\in F}\|v'-v\|_\infty .
 \end{gathered}
\]
A path $(w_0,\ldots,w_n)$ is simple if $w_l\neq w_{l'}$ for $l\neq l'$, and its reversal is $(w_n,\ldots,w_0)$. Put
\[
 \mathcal O^\sharp=\mathrm{pr}^{-1}(\mathcal O_t)\cap[-10dL,10dL]^d,\qquad
 \mathcal O^\sharp_1=\{v\in\mathbb Z^d:\dist_{\mathbb Z^d}(\mathcal O^\sharp,v)\leq1\}.
\]
The set $\mathcal O^\sharp$ is finite, and
$\mathcal O^\sharp\cap[-L,4L]^d=\mathrm{pr}^{-1}(\mathcal O_t)\cap[-L,4L]^d$. These are
the two properties of the box $[-10dL,10dL]^d$ that we use.

For $F\subseteq\mathbb Z^d$, a component of $F$ is a maximal set $F'\subseteq F$
such that any two sites of $F'$ are joined by a nearest-neighbour path in
$F'$. Let $\mathsf C$ run over the components of $\mathcal O^\sharp_1$. Every cube
$\{v':\|v'-v\|_\infty\leq1\}$ is connected in this sense, so
\[
 \mathsf C=\bigcup_{v\in\mathsf C\cap\mathcal O^\sharp}\{v':\|v'-v\|_\infty\leq1\}.
\]
Let $\overline{\mathsf C}$ be the union of $\mathsf C$ with the finite components of
$\mathbb Z^d\setminus\mathsf C$. For a finite set $F\subset\mathbb Z^d$ let
\[
 \mathrm{box}(F)=\prod_{k=1}^d\Bigl[\min_{v\in F}v_k,\ \max_{v\in F}v_k\Bigr]\cap\mathbb Z^d ,
 \qquad \operatorname{diam}F=\max_{v,v'\in F}\|v-v'\|_\infty .
\]
For $d\geq2$ the complement of a finite box is connected. Hence
$\mathbb Z^d\setminus\mathrm{box}(\mathsf C)$ lies in one component of $\mathbb Z^d\setminus\mathsf C$.
This is the only infinite component of $\mathbb Z^d\setminus\mathsf C$, and
\[
 \mathbb Z^d\setminus\overline{\mathsf C}\ \text{is this component},\qquad
 \overline{\mathsf C}\subseteq\mathrm{box}(\mathsf C),\qquad
 \operatorname{diam}\overline{\mathsf C}\leq\operatorname{diam}\mathsf C\leq\operatorname{diam}(\mathsf C\cap\mathcal O^\sharp)+2 .
\]
Every finite component of $\mathbb Z^d\setminus\mathsf C$ contains a neighbour of a site
of $\mathsf C$, so $\overline{\mathsf C}$ is connected. If $\{v,v'\}$ is an edge with
$v\in\overline{\mathsf C}$ and $v'\notin\overline{\mathsf C}$, then $v\in\mathsf C$, since otherwise $v$ and
$v'$ would lie in the same component of $\mathbb Z^d\setminus\mathsf C$.

We call $\overline{\mathsf C}$ maximal if $\overline{\mathsf C}\subseteq\overline{\mathsf C'}$ for a component $\mathsf C'$
implies $\overline{\mathsf C}=\overline{\mathsf C'}$. Let $\mathsf C\neq\mathsf C'$ be components of $\mathcal O^\sharp_1$.
Since $\mathsf C'$ is connected and disjoint from $\mathsf C$, it lies in one component
of $\mathbb Z^d\setminus\mathsf C$, so $\mathsf C'\subseteq\overline{\mathsf C}$ or $\mathsf C'\cap\overline{\mathsf C}=\varnothing$. In the first case $\mathbb Z^d\setminus\overline{\mathsf C}$ is connected, infinite and
disjoint from $\mathsf C'$. It is therefore contained in the infinite component
$\mathbb Z^d\setminus\overline{\mathsf C'}$ of $\mathbb Z^d\setminus\mathsf C'$, which means
$\overline{\mathsf C'}\subseteq\overline{\mathsf C}$. Now suppose that neither
$\mathsf C'\subseteq\overline{\mathsf C}$ nor $\mathsf C\subseteq\overline{\mathsf C'}$. The connected
set $\overline{\mathsf C}$ does not meet $\mathsf C'$ and contains
$\mathsf C\subseteq\mathbb Z^d\setminus\overline{\mathsf C'}$, so it lies in the component
$\mathbb Z^d\setminus\overline{\mathsf C'}$, that is,
$\overline{\mathsf C}\cap\overline{\mathsf C'}=\varnothing$. If
$\overline{\mathsf C}\neq\overline{\mathsf C'}$ are both maximal, only this second possibility
remains. If an edge $\{v,v'\}$
had $v\in\overline{\mathsf C}$ and $v'\in\overline{\mathsf C'}$ for two different maximal sets, then
$v\in\mathsf C$ and $v'\in\mathsf C'$, and $\mathsf C\cup\mathsf C'\subseteq\mathcal O^\sharp_1$ would be
connected, contradicting $\mathsf C\neq\mathsf C'$. Since $\mathcal O^\sharp\subseteq\mathcal O^\sharp_1$, every site of $\mathcal O^\sharp$
belongs to a component $\mathsf C$ and therefore to a maximal set.

Let $\overline{\mathsf C}$ be maximal. The outer boundary of $\overline{\mathsf C}$ is
\[
 \partial\overline{\mathsf C}=\{v'\notin\overline{\mathsf C}:\{v,v'\}\text{ is an edge for some }v\in\overline{\mathsf C}\}.
\]
Both $\overline{\mathsf C}$ and $\mathbb Z^d\setminus\overline{\mathsf C}$ are connected, and
$\overline{\mathsf C}$ is finite. A theorem of Tim\'ar~\cite[Lemma~2]{Timar} states that in
this situation any two sites of $\partial\overline{\mathsf C}$ are joined by a sequence in
$\partial\overline{\mathsf C}$ whose consecutive sites have $\dist_{\mathbb Z^d}\leq1$. Let
$y\in\partial\overline{\mathsf C}$. As shown above, $y$ has a neighbour in $\mathsf C$, but it
does not belong to $\mathsf C$. If $y$ were in $\mathcal O^\sharp_1$, it would belong to the
component $\mathsf C$, so $y\notin\mathcal O^\sharp_1$ and $\dist_{\mathbb Z^d}(\mathcal O^\sharp,y)\geq2$.
Hence
\[
 \{v:\|v-y\|_\infty\leq1\}\cap\mathcal O^\sharp=\varnothing\qquad(y\in \partial\overline{\mathsf C}).
\]
For consecutive sites $y,y'$ of the sequence above we insert a
nearest-neighbour path from $y$ to $y'$ in
$\{v:\min(y_k,y'_k)\leq v_k\leq\max(y_k,y'_k)\ (1\leq k\leq d)\}$, a subset of
$\{v:\|v-y\|_\infty\leq1\}$. Next we remove repetitions. If the path
$(w_0,\ldots,w_n)$ has $w_l=w_{l'}$ with $l<l'$, we delete $w_{l+1},\ldots,w_{l'}$,
and we repeat this. For $y,y'\in \partial\overline{\mathsf C}$ this gives a simple
nearest-neighbour path $\mathsf Q_{\overline{\mathsf C}}(y,y')$ from $y$ to $y'$ with
\begin{equation}\label{eq:Q-path}
 \mathsf Q_{\overline{\mathsf C}}(y,y')\cap\mathcal O^\sharp=\varnothing,\qquad
 \mathsf Q_{\overline{\mathsf C}}(y,y')\subseteq\mathrm{box}(\overline{\mathsf C})+\{-1,0,1\}^d .
\end{equation}

We choose for every maximal $\overline{\mathsf C}$ a site
$y(\overline{\mathsf C})\in \partial\overline{\mathsf C}$ and define
\[
 \mathsf m(v)=\begin{cases} y(\overline{\mathsf C}) & \text{if $v\in\overline{\mathsf C}$ for a maximal $\overline{\mathsf C}$,}\\
 v & \text{otherwise.}\end{cases}
\]
We also replace every edge that has an endpoint in a maximal set by a path outside $\mathcal O^\sharp$. For an ordered pair $e=(e^-,e^+)$ of neighbours let
\[
 \mathsf P_e=\begin{cases}
 (e^-,e^+) & \text{if $e^-,e^+$ lie in no maximal set,}\\
 (y(\overline{\mathsf C})) & \text{if $e^-,e^+\in\overline{\mathsf C}$,}\\
 \mathsf Q_{\overline{\mathsf C}}(y(\overline{\mathsf C}),e^+) & \text{if $e^-\in\overline{\mathsf C}$, $e^+\notin\overline{\mathsf C}$,}\\
 \text{the reversal of }\mathsf P_{(e^+,e^-)} & \text{if $e^-\notin\overline{\mathsf C}$, $e^+\in\overline{\mathsf C}$.}
 \end{cases}
\]
Exactly one of these cases applies to $e$, because no edge joins two different maximal sets.
By \eqref{eq:Q-path} and since every site of $\mathcal O^\sharp$ lies in a maximal set,
$\mathsf P_e$ is a simple path from $\mathsf m(e^-)$ to $\mathsf m(e^+)$ in
$\mathbb Z^d\setminus\mathcal O^\sharp$. If $e^-\in\overline{\mathsf C}$ or $e^+\in\overline{\mathsf C}$, we say that $e$
is rerouted at $\overline{\mathsf C}$. Note that $\mathsf m$ and all paths $\mathsf P_e$ depend only on
$\mathcal O^\sharp$.

For a signed measure $\phi$ on $\mathbb Z^d$ let
$(\mathsf m_*\phi)(v)=\sum_{v':\,\mathsf m(v')=v}\phi(v')$. Let $F$ be a finitely supported
vector field on $\mathbb Z^d$, and fix an orientation $(e^-,e^+)$ of every edge $e$,
so that $\divg F=\sum_eF(e)(\delta_{e^-}-\delta_{e^+})$. Since
$\divg[\mathsf P_e]=\delta_{\mathsf m(e^-)}-\delta_{\mathsf m(e^+)}$, we have
\begin{equation}\label{eq:route-div}
 \divg\Bigl(\sum_eF(e)[\mathsf P_e]\Bigr)
 =\sum_eF(e)\bigl(\delta_{\mathsf m(e^-)}-\delta_{\mathsf m(e^+)}\bigr)
 =\mathsf m_*(\divg F).
\end{equation}

Let $x$ be regular at scale $R$ and time $t$, let $y\in B_R(x)\cap W$, and let
$a\in\{0,\ldots,L-1\}^d$ with $\mathrm{pr}\,a=y$. For every maximal $\overline{\mathsf C}$ we
choose a component $\mathsf C$ with this $\overline{\mathsf C}$ and a site
$v=v(\overline{\mathsf C})\in\mathsf C\cap\mathcal O^\sharp$. Let $\mathcal K_v$ be the set of sites of
$\mathcal O^\sharp$ that are joined to $v$ by a sequence in $\mathcal O^\sharp$ with
steps of sup length at most eight. Two cubes $\{v':\|v'-w\|_\infty\leq1\}$ that
contain neighbouring sites have centres at sup distance at most three,
so $\mathsf C\cap\mathcal O^\sharp\subseteq\mathcal K_v$ and
$\operatorname{diam}\overline{\mathsf C}\leq\operatorname{diam}\mathcal K_v+2$.

Suppose first that $\dist(\mathrm{pr}\,v,x)\leq10R$. In this case $|\mathcal K_v|<2d$.
Otherwise there are distinct $w_1=v,w_2,\ldots,w_{2d}\in\mathcal K_v$ with
$\min_{j'<j}\|w_j-w_{j'}\|_\infty\leq8$ for $2\leq j\leq2d$. We have
$\|w_j-v\|_\infty\leq8(2d-1)\leq M_*$, the sites $\mathrm{pr}\,w_j$ are distinct for
large $L$, and
\[
 |\mathcal O_t\cap B_{M_*}(\mathrm{pr}\,v)|\geq2d,\qquad \mathrm{pr}\,v\in B_{11R}(x),
\]
which contradicts the first condition of \eqref{eq:regular}. Two sites of $\mathcal K_v$ are joined by at most $|\mathcal K_v|-1$ steps
of length at most eight, so that $\operatorname{diam}\mathcal K_v\leq8(|\mathcal K_v|-1)\leq8(2d-2)$ and
\begin{equation}\label{eq:diam-near}
 \operatorname{diam}\overline{\mathsf C}\leq8(2d-2)+2\qquad\text{if }\dist(\mathrm{pr}\,v,x)\leq10R .
\end{equation}
Suppose next that $\dist(\mathrm{pr}\,v,x)>10R$, and put
$h=(1+\dist(\mathrm{pr}\,v,x))^\nu$. The second condition of \eqref{eq:regular} is $\mathrm{rad}_t(\mathrm{pr}\,v)\leq h$. Since
$\mathrm{pr}(\mathcal K_v)$ is contained in the component of $\mathrm{pr}\,v$ in $\mathcal O_t$, it follows that
\[
 \mathrm{pr}(\mathcal K_v)\subseteq B_h(\mathrm{pr}\,v),\qquad\text{that is,}\qquad
 \mathcal K_v\subseteq\bigcup_{w\in\mathbb Z^d}B_h(v+Lw).
\]
For large $L$ and $w\neq w'$ we have $\dist_{\mathbb Z^d}(y,y')\geq L-2h>8$ for all $y\in B_h(v+Lw)$ and $y'\in B_h(v+Lw')$. A
sequence in $\mathcal K_v$ that starts at $v$ and has steps of length at most eight therefore stays in $B_h(v)$. This shows
$\mathcal K_v\subseteq B_h(v)$ and
$\operatorname{diam}\overline{\mathsf C}\leq2h+2$. In this case
\[
 \|v-a\|_\infty\geq\dist(\mathrm{pr}\,v,y)\geq\dist(\mathrm{pr}\,v,x)-R>9R,\qquad
 \dist(\mathrm{pr}\,v,x)\leq\|v-a\|_\infty+R\leq2\|v-a\|_\infty .
\]
In both cases
\begin{equation}\label{eq:diam-C}
 1+\operatorname{diam}\overline{\mathsf C}\leq C_d(1+\|v-a\|_\infty)^\nu .
\end{equation}
Since $\nu<1$, \eqref{eq:diam-C} gives
$1+\|v'-a\|_\infty\asymp1+\|v-a\|_\infty$ for every
$v'\in\mathrm{box}(\overline{\mathsf C})+\{-1,0,1\}^d$.

Fix an edge $f$ of $\mathbb Z^d$ with $\dist_{\mathbb Z^d}(f,a)=k$. If $\mathsf P_e$ uses
$f$ and $e$ is rerouted at $\overline{\mathsf C}$, then by \eqref{eq:Q-path}
$e,f\subseteq\mathrm{box}(\overline{\mathsf C})+\{-1,0,1\}^d$, and by \eqref{eq:diam-C}
$\dist_{\mathbb Z^d}(e^-,f)\leq C_d(1+k)^\nu$. If $e$ is not rerouted, the only edge of $\mathsf P_e$ is $e$ itself. Counting the
edges $e$ for which $\mathsf P_e$ uses $f$ by their endpoint $e^-$ we find
\begin{equation}\label{eq:congestion}
 \bigl|\{e:\mathsf P_e\text{ uses }f\}\bigr|\leq C_d(1+k)^{d\nu},\qquad
 1+\dist_{\mathbb Z^d}(e,a)\asymp1+k\quad(\mathsf P_e\text{ uses }f).
\end{equation}
The paths $\mathsf P_e$ are simple, hence $[\mathsf P_e](f)\in\{-1,0,1\}$ and
\[
 \Bigl|\sum_eF(e)[\mathsf P_e](f)\Bigr|\leq\sum_{e:\,\mathsf P_e\text{ uses }f}|F(e)| .
\]

We also need a path from $a$ to $\mathsf m(a)$. Suppose that $a$ lies in a maximal set
$\overline{\mathsf C}$. By \eqref{eq:diam-C},
$\|v-a\|_\infty\leq\operatorname{diam}\overline{\mathsf C}\leq C_d(1+\|v-a\|_\infty)^\nu$, which implies
$\|v-a\|_\infty\leq C_d$ because $\nu<1$. For $R\geq R_0(d)$ we get
$\dist(\mathrm{pr}\,v,x)\leq C_d+R\leq10R$, so that \eqref{eq:diam-near} applies and
$\overline{\mathsf C}\subseteq B_{16d}(a)$, since $8(2d-2)+2<16d$. The first condition of
\eqref{eq:regular} for the ball around $\mathrm{pr}\,a=y$ now shows
$|\overline{\mathsf C}\cap\mathcal O^\sharp|<2d$. Among the $2d$ disjoint sets
$\{a+n\mathbf s:n\geq1\}$, $\mathbf s\in\{\pm\mathbf e_1,\ldots,\pm\mathbf e_d\}$, there is
therefore one that does not intersect $\overline{\mathsf C}\cap\mathcal O^\sharp$. We fix the
corresponding $\mathbf s$. Put
$n_0=\min\{n\geq1:a+n\mathbf s\notin\overline{\mathsf C}\}$. We have $a+n_0\mathbf s\in \partial\overline{\mathsf C}$, and
\[
 \mathsf P_a=(a,a+\mathbf s,\ldots,a+n_0\mathbf s)\ \text{followed by}\ \mathsf Q_{\overline{\mathsf C}}(a+n_0\mathbf s,y(\overline{\mathsf C}))
\]
is a path from $a$ to $\mathsf m(a)=y(\overline{\mathsf C})$ that avoids $\mathcal O^\sharp$. Its
length and the distances of its sites from $a$ are at most $C_d$. If $a$
lies in no maximal set, then $\mathsf P_a=(a)$ and $\mathsf m(a)=a$.

Let $\mathcal U_L=\{2L,\ldots,3L-1\}^d$ and let $\eta$ be the uniform distribution
on $\mathcal U_L$. For $v\in\mathcal U_L$ every coordinate of $v-a$ lies in $[L+1,3L]$.
For $k\in\mathbb N^d$ put $|k|_1=k_1+\cdots+k_d$. The following random path from $a$ to
$\mathcal U_L$ is that of~\cite[Section~6.2]{OAI}. On an auxiliary probability
space with probability $\mathbb P^\circ$ and expectation $\mathbb E^\circ$ let $(\mathsf y_n)_{n\geq0}$
be the Markov chain with $\mathsf y_0=a$ and
\[
 \mathbb P^\circ\bigl(\mathsf y_{n+1}=a+k+\mathbf e_i\bigm|\mathsf y_n=a+k\bigr)=\frac{k_i+1}{n+d}
 \qquad(k\in\mathbb N^d,\ |k|_1=n,\ 1\leq i\leq d).
\]
We have $|\mathsf y_n-a|_1=n$, and $\mathsf y_n$ is uniformly distributed on the sites
$a+k$ with $k\in\mathbb N^d$ and $|k|_1=n$, that is,
\[
 \mathbb P^\circ(\mathsf y_n=a+k)=\binom{n+d-1}{d-1}^{-1}\qquad(|k|_1=n).
\]
This is clear for $n=0$. The step from $n-1$ to $n$ is the computation
\[
\begin{aligned}
 \mathbb P^\circ(\mathsf y_n=a+k)&=\sum_{i:\,k_i\geq1}\binom{n+d-2}{d-1}^{-1}\frac{k_i}{n+d-1}\\
 &=\binom{n+d-2}{d-1}^{-1}\frac n{n+d-1}=\binom{n+d-1}{d-1}^{-1}
\end{aligned}
\]
for $|k|_1=n$. We stop the chain at a random time $N$ which is uniform on $\{dL,\ldots,3dL\}$ and
independent of $(\mathsf y_n)_n$. Let $\mu_a$ be the law of $\mathsf y_N$. For $v\in\mathcal U_L$ we have $v-a\in\mathbb N^d$ and
$dL<|v-a|_1<3dL$, and hence
\[
 \mu_a(v)=\frac1{2dL+1}\binom{|v-a|_1+d-1}{d-1}^{-1}\geq c_dL^{-d},\qquad
 \frac{\eta(v)}{\mu_a(v)}\leq C_d .
\]
The vector field $\Gamma^0_a$ is the average of $[\mathsf Y]$, $\mathsf Y=(\mathsf y_0,\ldots,\mathsf y_N)$,
with the weight $\eta(\mathsf y_N)/\mu_a(\mathsf y_N)$,
\[
 \Gamma^0_a(y',y'')=\mathbb E^\circ\Bigl[\frac{\eta(\mathsf y_N)}{\mu_a(\mathsf y_N)}\,[\mathsf Y](y',y'')\Bigr].
\]
We have $\divg[\mathsf Y]=\delta_a-\delta_{\mathsf y_N}$ and
$\mathbb E^\circ[\phi(\mathsf y_N)\eta(\mathsf y_N)/\mu_a(\mathsf y_N)]=\sum_v\phi(v)\eta(v)$ for every
function $\phi$ on $\mathbb Z^d$. With $\phi=1$ and $\phi=\ind_{\{v\}}$, $v\in\mathbb Z^d$, it follows that
\[
 \divg\Gamma^0_a=\mathbb E^\circ\Bigl[\frac{\eta(\mathsf y_N)}{\mu_a(\mathsf y_N)}\Bigr]\delta_a
 -\mathbb E^\circ\Bigl[\frac{\eta(\mathsf y_N)}{\mu_a(\mathsf y_N)}\delta_{\mathsf y_N}\Bigr]=\delta_a-\eta .
\]
Every edge is $e=\{y',y'+\mathbf e_i\}$ for some $y'$ and $i$. If $y'\notin a+\mathbb N^d$,
then $\Gamma^0_a(e)=0$. Otherwise put $n=|y'-a|_1$. Every step of $\mathsf Y$
increases $|\cdot-a|_1$ by one, so $|[\mathsf Y](y',y'+\mathbf e_i)|\leq\ind_{\{\mathsf y_n=y'\}}$ and
\[
 |\Gamma^0_a(e)|\leq C_d\binom{n+d-1}{d-1}^{-1}\leq C_d(1+n)^{1-d}
 \leq C_d(1+\dist_{\mathbb Z^d}(e,a))^{1-d}.
\]
If $\Gamma^0_a(e)\neq0$, then $a\leq y'\leq \mathsf y_N$ coordinatewise for some value
$\mathsf y_N\in\mathcal U_L$, so $e\subseteq[0,3L]^d$. Now put
\[
 \Gamma^\sharp_a=[\mathsf P_a]+\sum_e\Gamma^0_a(e)[\mathsf P_e].
\]
By \eqref{eq:route-div},
$\divg\Gamma^\sharp_a=\delta_a-\delta_{\mathsf m(a)}+\mathsf m_*(\delta_a-\eta)=\delta_a-\mathsf m_*\eta$.
For an edge $f$ with $k=\dist_{\mathbb Z^d}(f,a)$ we have $[\mathsf P_a](f)=0$ for $k>C_d$. By \eqref{eq:congestion} we get
\[
 |\Gamma^\sharp_a(f)|\leq C_d\ind_{\{k\leq C_d\}}+C_d(1+k)^{d\nu}(1+k)^{1-d}
 \leq C'_d(1+k)^{-\vartheta}.
\]

Let $\Gamma^0_a(e)\neq0$ and let $\mathsf P_e$ use $f$. We have $e\subseteq[0,3L]^d$. If $e$ is rerouted at $\overline{\mathsf C}$, one endpoint $e^\pm$ of $e$ is in
$\overline{\mathsf C}$. By \eqref{eq:diam-C},
\[
 \|v-a\|_\infty\leq\operatorname{diam}\overline{\mathsf C}+\|e^\pm-a\|_\infty\leq C_d(1+\|v-a\|_\infty)^\nu+3L ,
\]
hence $\|v-a\|_\infty\leq C_dL$, and the distance of $f$ from $[0,3L]^d$ is at most
$\operatorname{diam}\overline{\mathsf C}+2\leq C_d(1+L)^\nu$. If $L$ is large, this shows
$f\subseteq[-L,4L]^d$. In this cube $\mathcal O^\sharp$ and $\mathrm{pr}^{-1}(\mathcal O_t)$ are
equal, and $\mathsf P_e$ avoids $\mathcal O^\sharp$, so both endpoints of $\mathrm{pr}\,f$ are
in $W$. The measure $\eta$ is supported in $\mathcal U_L$, and $\mathsf m$
maps a site of a maximal $\overline{\mathsf C}$ to $y(\overline{\mathsf C})\in \partial\overline{\mathsf C}$ and fixes the
other sites, which are not in $\mathcal O^\sharp$. Hence $\mathsf m_*\eta$ is supported
in $[-L,4L]^d\setminus\mathcal O^\sharp$.

For a vector field $\Gamma$ on $\mathbb Z^d$ and a signed measure $\phi$ on
$\mathbb Z^d$, both supported in $[-L,4L]^d$, put
\[
 (\mathrm{pr}_*\Gamma)(y',y'')=\sum_{\substack{\mathrm{pr}\,v'=y',\ \mathrm{pr}\,v''=y''\\ \{v',v''\}\text{ an edge}}}\Gamma(v',v''),
 \qquad (\mathrm{pr}_*\phi)(y')=\sum_{\mathrm{pr}\,v'=y'}\phi(v').
\]
If $L\geq3$, the $2d$ neighbours of $v'$ are mapped bijectively to the $2d$
neighbours of $\mathrm{pr}\,v'$, and hence
\[
 \divg(\mathrm{pr}_*\Gamma)(y')=\sum_{\mathrm{pr}\,v'=y'}\ \sum_{v'':\,\{v',v''\}\text{ an edge}}\Gamma(v',v'')
 =\mathrm{pr}_*(\divg\Gamma)(y').
\]
We define
\[
 \Gamma_y=\mathrm{pr}_*\Gamma^\sharp_a,\qquad \lambda=\mathrm{pr}_*\mathsf m_*\eta
\]
and obtain $\divg\Gamma_y=\mathrm{pr}_*(\delta_a-\mathsf m_*\eta)=\delta_y-\lambda$. Neither
$\eta$ nor $\mathsf m$ depends on $a$. Therefore $\lambda$ is the same for all $y$, and it
is a probability measure on $W$. The interval $[-L,4L]$ contains at most $6$
elements of each residue class modulo $L$, so that an ordered pair of
neighbouring sites of $\T$ has at most $6^d$ preimages in $[-L,4L]^d$.
With $\dist(\mathrm{pr}\,f,y)\leq\dist_{\mathbb Z^d}(f,a)$ we get
\[
 |\Gamma_y(e)|\leq\sum_{f:\,\mathrm{pr}\,f=e}|\Gamma^\sharp_a(f)|\leq6^dC'_d(1+\dist(e,y))^{-\vartheta},
\]
which is the first bound of the lemma. All choices in this proof are
made by a fixed order of $\mathbb Z^d$, so $\lambda$ and $\Gamma_y$ are functions of
$W$ and $y$.

It remains to prove \eqref{eq:near-flow}. Let $f\subseteq[-L,4L]^d$ be an edge
such that $\mathrm{pr}\,f$ has an endpoint in $B_{2R}(x)$. By the definition of
$\Gamma^\sharp_a$,
\begin{equation}\label{eq:near-split}
 |\Gamma^\sharp_a(f)|\leq|[\mathsf P_a](f)|+|\Gamma^0_a(f)|+\sum_e|\Gamma^0_a(e)|,
\end{equation}
where $e$ runs over the edges that are rerouted at a maximal set and
whose path $\mathsf P_e$ uses $f$. Let $e$ be such an edge, rerouted at $\overline{\mathsf C}$
with $v=v(\overline{\mathsf C})$. By \eqref{eq:Q-path} and since $\mathrm{pr}$ does not increase
distances,
\[
 \dist(\mathrm{pr}\,v,x)\leq2R+\operatorname{diam}\overline{\mathsf C}+1 .
\]
If $\dist(\mathrm{pr}\,v,x)>10R$, we can use the bound
$\operatorname{diam}\overline{\mathsf C}\leq2h+2$ and get
\[
 \dist(\mathrm{pr}\,v,x)\leq2R+2(1+\dist(\mathrm{pr}\,v,x))^\nu+3,
\]
which is impossible for $R\geq R_0(d)$ since $\nu<1$. Hence
$\operatorname{diam}\overline{\mathsf C}\leq8(2d-2)+2$ by \eqref{eq:diam-near}. It follows that
$\dist_{\mathbb Z^d}(e,f)\leq C_d$ for every edge $e$ in the sum in \eqref{eq:near-split}.
There are at most $C_d$ such edges, and for each of them
$|\Gamma^0_a(e)|\leq C_d(1+\dist_{\mathbb Z^d}(f,a))^{1-d}$. Since also $[\mathsf P_a](f)=0$ if
$\dist_{\mathbb Z^d}(f,a)>C_d$, we arrive at
\[
 |\Gamma^\sharp_a(f)|\leq C_d(1+\dist_{\mathbb Z^d}(f,a))^{1-d}
 \leq C_d(1+\dist(\mathrm{pr}\,f,y))^{1-d}.
\]
At most $6^d$ edges $f\subseteq[-L,4L]^d$ have the same image $\mathrm{pr}\,f=e$, and
\eqref{eq:near-flow} follows by summation over these $f$.
\end{proof}

To estimate scalar products of these vector fields we use the following bound, see
also~\cite[Lemma~6.3]{OAI}. Let
$d/2<\theta<d$, where in this paragraph the constants may also depend on $\theta$. For $y,z\in\T$
with $\ell=\dist(y,z)$ we have
\begin{equation}\label{eq:convolution}
 \sum_{w\in\T}(1+\dist(w,y))^{-\theta}(1+\dist(w,z))^{-\theta}\leq C(1+\ell)^{d-2\theta}.
\end{equation}
For the proof note that at most $C(1+k)^{d-1}$ sites have distance $k$ from $y$. If
$\dist(w,y)\leq\ell/2$, then $\dist(w,z)\geq\ell/2$, and since $\theta<d$ these $w$ contribute at most
\[
 C(1+\ell)^{-\theta}\sum_{0\leq k\leq\ell/2}(1+k)^{d-1-\theta}\leq C'(1+\ell)^{d-2\theta}.
\]
The same holds for the $w$ with $\dist(w,z)\leq\ell/2$. If both distances are larger than $\ell/2$,
then $\dist(w,y)\leq\dist(w,z)+\ell\leq3\dist(w,z)$, and since $2\theta>d$ the contribution of these
$w$ is at most
\[
 C\sum_{k>\ell/2}(1+k)^{d-1-2\theta}\leq C'(1+\ell)^{d-2\theta}.
\]

\begin{corollary}\label{cor:overlap}
Let $t$, $W$, $R$ and $L$ be as in Lemma~\ref{lem:routing}, let $x$ and $x'$ be regular at scale
$R$ and time $t$, and let $y\in B_R(x)\cap W$, $z\in B_R(x')\cap W$. The sum over the edges $e$ with
both endpoints in $W$ satisfies
\[
 \sum_e|\Gamma_y(e)\Gamma_z(e)|\leq C_d(1+\dist(y,z))^{-\kappa}.
\]
\end{corollary}

\begin{proof}
For an endpoint $w$ of $e$ we have $\dist(w,y)\leq1+\dist(e,y)$ and hence
$1+\dist(e,y)\geq\frac12(1+\dist(w,y))$, and the same with $z$ in place of $y$. By the first bound in
Lemma~\ref{lem:routing} and by \eqref{eq:convolution} with $\theta=\vartheta\in(d/2,d)$,
\[
 \sum_e|\Gamma_y(e)\Gamma_z(e)|
 \leq C_d\sum_{w\in\T}(1+\dist(w,y))^{-\vartheta}(1+\dist(w,z))^{-\vartheta}
 \leq C'_d(1+\dist(y,z))^{d-2\vartheta},
\]
and $d-2\vartheta=-\kappa$.
\end{proof}

Let $x$ be regular at scale $R$ and time $t$, and let $\mu\geq0$ be a function on $W$ that vanishes
outside $B_R(x)$. We put
\[
 \Gamma_\mu=\sum_y\mu(y)\Gamma_y .
\]

By Corollary~\ref{cor:overlap} we have $\|\Gamma_\mu\|_2^2\leq C_d\sum_{y,z}\mu(y)\mu(z)(1+\dist(y,z))^{-\kappa}$. The next lemma bounds this norm in terms of $\|\mu\|_2$ and $R$. For the law $\mu$ of a simple random walk at time $s$ we have $\|\mu\|_2^2\leq C_ds^{-d/2}$, and the first term in
\eqref{eq:diffuse} is at most $C_ds^{-(d-2)/2}$.

\begin{lemma}\label{lem:diffuse}
Let $t$, $W$, $R$ and $L$ be as in Lemma~\ref{lem:routing}, let $x$ be regular at scale $R$ and time
$t$, and let $\mu\geq0$ be a function on $W$ with $\mu=0$ outside $B_R(x)$ and $\|\mu\|_1\leq1$. Then
\begin{equation}\label{eq:diffuse}
 \divg\Gamma_\mu=\mu-\|\mu\|_1\lambda,\qquad
 \|\Gamma_\mu\|_2^2\leq C_d\bigl(\|\mu\|_2^{2(d-2)/d}+R^{-\kappa}\bigr).
\end{equation}
\end{lemma}

\begin{proof}
The divergence follows from $\divg\Gamma_y=\delta_y-\lambda$. For $\mu=0$ we have $\Gamma_\mu=0$, and \eqref{eq:diffuse} holds. Let $\mathcal E_1$ be the set of edges with an endpoint
in $B_{2R}(x)$, and $\mathcal E_2$ the set of the other edges with both
endpoints in $W$. Let $y,z\in B_R(x)\cap W$. For $e\in\mathcal E_1$ we have $|\Gamma_y(e)|\leq C_d(1+\dist(e,y))^{1-d}$ by \eqref{eq:near-flow},
and the same with $z$ in place of $y$. As in the proof of Corollary~\ref{cor:overlap}, but with
$\theta=d-1$ in \eqref{eq:convolution}, it follows that $\sum_{e\in\mathcal E_1}|\Gamma_y(e)\Gamma_z(e)|\leq C_d(1+\dist(y,z))^{2-d}$, and
hence
\[
 \sum_{e\in\mathcal E_1}\Gamma_\mu(e)^2
 \leq C_d\sum_{y,z}\mu(y)\mu(z)(1+\dist(y,z))^{2-d}.
\]
Let $u\geq1$. We split this sum into the pairs with $\dist(y,z)>u$ and the pairs with $\dist(y,z)\leq u$, for which we write $z=y+w$,
\begin{align*}
 \sum_{\dist(y,z)>u}\mu(y)\mu(z)(1+\dist(y,z))^{2-d}&\leq u^{2-d}\|\mu\|_1^2\leq u^{2-d},\\
 \sum_{\dist(y,z)\leq u}\mu(y)\mu(z)(1+\dist(y,z))^{2-d}
 &=\sum_{\dist(w,0)\leq u}(1+\dist(w,0))^{2-d}\sum_y\mu(y)\mu(y+w)\\
 &\leq\|\mu\|_2^2\,C_d\sum_{0\leq k\leq u}(1+k)\leq C'_du^2\|\mu\|_2^2 .
\end{align*}
In the last line we used the Cauchy-Schwarz inequality and that at most $C_d(1+k)^{d-1}$ sites have distance $k$ from $0$. Altogether
\[
 \sum_{e\in\mathcal E_1}\Gamma_\mu(e)^2\leq C_d\bigl(u^2\|\mu\|_2^2+u^{2-d}\bigr).
\]
Since $\|\mu\|_2\leq\|\mu\|_1\leq1$, we may take $u=\|\mu\|_2^{-2/d}$, for which both terms
are equal to $\|\mu\|_2^{2(d-2)/d}$.

If $e\in\mathcal E_2$, then $\dist(e,y)>R$ for all $y\in B_R(x)$. By the Cauchy-Schwarz
inequality for the measure $\mu$ and the first bound of Lemma~\ref{lem:routing},
\[
 \sum_{e\in\mathcal E_2}\Gamma_\mu(e)^2
 \leq\sum_y\mu(y)\sum_{e:\,\dist(e,y)>R}\Gamma_y(e)^2
 \leq C_d\sum_{k\geq R}(1+k)^{d-1-2\vartheta}\leq C'_dR^{-\kappa}.
 \qedhere
\]
\end{proof}

\subsection{Return probabilities by induction}\label{sec:ground}

In this subsection we prove the bound \eqref{eq:ground-return} for the return probabilities by
induction over the points of $\T\times\mathcal Q$. As a consequence we obtain
\eqref{eq:field-test} for all times, see \eqref{eq:sparse-any}. Let
\[
 s=b/5,\qquad \mathfrak p=s^{-10/11},\qquad R=\lceil8d\mathrm e\,s\rceil .
\]
The exponent $10/11$, the condition $5s\leq b$ and a radius $R$ that is a constant multiple of $s$ are
those of~\cite[Section~5]{OAI}, and we recall what they are used for. The times $s$ and $2s$ after and
before a given time occur in the proof, and $s=b/5$ gives $4s<b$. The exponent $10/11$ lies in $(3/4,1)$. The
upper bound $10/11<1$ gives $\mathfrak p\geq C_d/s$ for large $s$, which completes the
induction step, and the lower bound $10/11>3/4$ gives
$R^d\mathfrak p^{2d}\leq C_ds^{-d/2}$ in \eqref{eq:ind-thresholds}. Up to a constant, $R^d\mathfrak p^{2d}$ is a bound for
$\Pp(|\mathcal O_t\cap B_{M_*}(z)|\geq2d\text{ for some }z\in B_{11R}(x))$, see \eqref{eq:regular}.
Any other exponent in $(3/4,1)$ could be used as well. The radius $R$
is chosen such that
\[
 \Ee\,\widetilde{\mathbb P}\bigl(\text{the Markov walk from }x\text{ leaves }B_R(x)\text{ during a time interval of length }2s\bigr)
 \leq2^{-R},
\]
see the proof of \eqref{eq:ground-localise}. For
a nonempty set $A$ of $m$ sites
\begin{equation}\label{eq:bA-def}
 b_A=\begin{cases}
      \min\{\mathfrak p,\ C_dms^{-d/2}\} & \text{if $A$ is sparse and $m\leq h_L$,}\\
      C_dms^{-d/2} & \text{otherwise,}
     \end{cases}
\end{equation}
with a constant $C_d$ that depends only on $d$ and is fixed in the
following proof. For a point $i$ we write $\tau^+_T(i)$ and $\tau_E(i)$ for
the hitting times of Section~\ref{sec:setting} for the trajectory $X^i$.

\begin{proposition}\label{prop:ground}
For every sufficiently large $\beta$ there is $L_1(d,\beta)$ such that the
following holds for all $L\geq L_1(d,\beta)$. Let $D$ be admissible, let
$\mathcal Q\ni0$ be a finite set of times with gaps modulo $b$ at most
$\mathfrak p^{4d}$, let $E=(D\times\mathbb T_b)\cup\mathcal M$ with $\mathcal M\subseteq\T\times\mathcal Q$,
let $t_0\in\mathcal Q$, and let $A$ be a nonempty set of $m$ sites such that
$T=A\times\{t_0\}$ is disjoint from $E$. Then
\begin{align}
 \frac1m\sum_{i\in T}\Pp\bigl(\tau^+_T(i)<\tau_E(i)\bigr)&\leq b_A,
 \label{eq:ground-return}\\
 \Pp\bigl(\mathcal L(i)\cap E=\varnothing\text{ for all }i\in T\bigr)&\leq b_A^m .
 \label{eq:ground-avoid}
\end{align}
\end{proposition}

\begin{proof}
Fix $D$ and $\mathcal Q$, and put $n(E)=|(\T\times\mathcal Q)\setminus E|$. We prove
\eqref{eq:ground-return} and \eqref{eq:ground-avoid} by induction on $n(E)$, for
all $A$ and $t_0$ as in Proposition~\ref{prop:ground}. If $n(E)=0$, there is no such $A$. In the
induction step put $P=E\cup T$, so that $n(P)=n(E)-m$. In the notation of
Section~\ref{sec:setting}, $\Lambda_E=D$ and $E'=\mathcal M\setminus(D\times\mathbb T_b)$. For
$q\in\mathcal Q$ and a sparse set $A'$ with $1\leq|A'|\leq h_L$ we have
$\{A'\subseteq\mathcal O_q\}=\{\mathcal L(i)\cap P=\varnothing\text{ for all }i\in A'\times\{q\}\}$.
This event is empty if $A'\times\{q\}$ meets $P$, and otherwise
\eqref{eq:ground-avoid} for $P$ bounds its probability by
$b_{A'}^{|A'|}\leq\mathfrak p^{|A'|}$. Hence $P$ satisfies $I_{\mathfrak p}$.

Put $r_i=\Pp(\tau^+_T(i)<\tau_E(i))$ and $\bar r=m^{-1}\sum_{i\in T}r_i$.
Lemma~\ref{lem:prod} bounds the probability in \eqref{eq:ground-avoid} by
$\prod_{i\in T}r_i$. If all $r_i$ are positive, then
$\sum_i\log(r_i/\bar r)\leq\sum_i(r_i/\bar r-1)=0$, so $\prod_ir_i\leq\bar r^m$. It
therefore suffices to show $\bar r\leq b_A$.

We use $\mathcal R=(\mathsf L^\circ,(\gamma_x)_{x\in\mathsf L^\circ})$ of Section~\ref{sec:markov} for $P$, with the
sets $\mathcal O_t$ and $W_t=\T\setminus\mathcal O_t$. If $\mathfrak p\leq\mathfrak p_0$, we can apply Lemma~\ref{lem:field} and get
\[
 \Pp\bigl(\mathrm{Reg}_R(x,t)^c\bigr)\leq\delta=\delta_{R,L}\qquad(x\in\T,\ t\in\mathbb T_b).
\]
We take $\beta$ so large that $\mathfrak p\leq\mathfrak p_0$ and $R\geq R_0(d)$ in
Lemma~\ref{lem:routing}, and then $L$ so large that Lemma~\ref{lem:routing}
applies at this $R$, that $L^{-d}\leq s^{-d/2}$ and that $M\geq s^{(d-2)/2}$.
Since $R\asymp s$ and $R^d\mathfrak p^{2d}\leq C_ds^{-9d/11}$, we get
\begin{equation}\label{eq:ind-thresholds}
 \delta\leq C_ds^{-d/2},\qquad R^{-\kappa}+M^{-1}\leq C_ds^{-(d-2)/2},
\end{equation}
since $\kappa=d-2-1/50>(d-2)/2$. In the rest of the induction step no constant depends on $L$, $\beta$ or $E$.

From now on we condition on $\mathcal R$, which determines all transports. Let
$\widetilde X$ be the Markov walk of Section~\ref{sec:markov} and $\tau_D$ its hitting time of
$D\times\mathbb T_b$. For $0\leq u_1\leq u_2$ we consider the matrix with the entries
\[
 K(u_1,u_2)_{z'z}=\widetilde{\mathbb P}\bigl(\widetilde X^{(z,t_0+u_1)}_{u_2-u_1}=z',\ \tau_D>u_2-u_1\bigr),
\]
where times are taken modulo $b$. It maps a function $h$ on $W_{t_0+u_1}\setminus D$ to the
function
\[
 \bigl(K(u_1,u_2)h\bigr)(z')=\sum_zK(u_1,u_2)_{z'z}h(z)
\]
on $W_{t_0+u_2}\setminus D$. The processes $\widetilde\omega_e$
are Poisson processes on $(0,\infty)$ and the transports repeat with period
$b$, so $K(u_1,u_3)=K(u_2,u_3)K(u_1,u_2)$ for $u_1\leq u_2\leq u_3$ and
$K(u_1+b,u_2+b)=K(u_1,u_2)$. Put $U=K(0,b)$ and
\begin{equation}\label{eq:f-def}
 f(z)=\widetilde{\mathbb P}\bigl(\widetilde X^{(z,t_0)}_{kb}\in A\text{ and }\tau_D>kb
 \text{ for some }k\geq0\bigr).
\end{equation}
We have $0\leq f\leq1$ and $f=1$ on $A$. By the Markov property at time $b$,
\[
 (U^*f)(z)=\widetilde{\mathbb P}\bigl(\widetilde X^{(z,t_0)}_{kb}\in A\text{ and }\tau_D>kb
 \text{ for some }k\geq1\bigr),
\]
and $U^*f=f$ on $(W_{t_0}\setminus D)\setminus A$. For $i=(x_i,t_0)\in T$ we have
$r_i=\Pp(X^i[P]\in T)$, and since $D\times\mathbb T_b\subseteq P$,
\[
 \bigl\{\widetilde X^i[P]\in T\bigr\}\subseteq\bigl\{\widetilde X^i_{kb}\in A
 \text{ and }\tau_D>kb\text{ for some }k\geq1\bigr\}.
\]
Lemma~\ref{lem:next} therefore gives $r_i\leq\Ee(U^*f)(x_i)$. As $f-U^*f$ vanishes
outside $A$ and $f=1$ on $A$,
\begin{equation}\label{eq:ground-upper}
 \Ee\langle f,(I-U)f\rangle=\Ee\langle(I-U^*)f,f\rangle
 =\Ee\sum_{i\in T}\bigl(1-(U^*f)(x_i)\bigr)\leq m(1-\bar r).
\end{equation}
For $0\leq u\leq2s$ put
\[
 K^+_u=K(0,u),\qquad K^-_u=K(b-u,b)^*,\qquad t^\pm_u=t_0\pm u\pmod b .
\]
We speak of forward time for the sign $+$ and of reverse time for the sign $-$,
and we drop the sign in estimates that hold for both directions of time. In \eqref{eq:Psi-both} below we show that
\[
 \langle f,(I-U)f\rangle\geq\tfrac12\bigl(\|f\|_2^2-\|K^+_{2s}f\|_2^2\bigr)+\tfrac12\bigl(\|f\|_2^2-\|K^-_{2s}f\|_2^2\bigr),
\]
and we bound the expectation of both brackets from below by $m-C_dmB_A/s$ with $B_A$ defined in \eqref{eq:BA-def}. For this we write
$f=\ind_A+(f-\ind_A)$, where $\|\ind_A\|_2^2=m$. By \eqref{eq:ground-spread} we have $\Ee\|K_u\ind_A\|_2^2\leq C_dmB_A/s$ for $s\leq u\leq2s$, and
the scalar products $\langle K_u\ind_A,K_u(f-\ind_A)\rangle$ are estimated with vector fields, see \eqref{eq:ground-cross}.

For $0\leq u\leq2s$ put $W=W_{t_u}$ and let $V_u=W\setminus D$, or $V_u=(W\setminus D)\cap B_R(x_i)$ for
some $i\in T$. For a function $h_0$ on $V_0$ the evolution $(h_u)_{0\leq u\leq2s}$
consists of functions $h_u$ on $V_u$, extended by zero to $\T$, with the
following properties. If $t_u$ is not the time of a transport,
\begin{equation}\label{eq:heat-V}
 \frac{\mathrm d}{\mathrm du}h_u(z)=\frac12\sum_{w\in W:\,\{z,w\}\text{ an edge}}\bigl(h_u(w)-h_u(z)\bigr)
 \qquad(z\in V_u).
\end{equation}
If $t_u$ is the time of a transport $\mathsf T:W_{t_u-}\to W_{t_u}$, then
$h_u=(h_{u-}\circ\mathsf T^{-1})\ind_{V_u}$ in forward time and
$h_{u+}=(h_u\circ\mathsf T)\ind_{V_{u+}}$ in reverse time, where $V_{u+}$ is
defined with $W_{t_u-}$ in place of $W_{t_u}$. (The value of $h_u$ at the time of a transport is irrelevant, since a fixed
time is almost surely not the time of a transport.) If $V_u=W\setminus D$, then
$h_u=K^\pm_uh_0$. In forward time
$h_u(z)=\sum_y\widetilde{\mathbb P}(\widetilde X^{(y,t_0)}_u=z,\ \tau_D>u)h_0(y)$, and
\eqref{eq:heat-V} is the forward equation of the walk, which crosses each edge
$e\subseteq W$ at the points of the process $\widetilde\omega_e$ of rate $1/2$. For reverse time we take
adjoints and use that the matrix in \eqref{eq:heat-V} is symmetric and that
$\mathsf T^{\mathsf T}=\mathsf T^{-1}$. If $V_u=(W\setminus D)\cap B_R(x_i)$, we only count the
paths of the walk that stay in $B_R(x_i)$, see \eqref{eq:psi-path}. Recall that
transports fix the sites of $D$. In all cases the map $h_0\mapsto h_u$ is a product of matrices with nonnegative
entries whose row sums and column sums are at most one. This implies
\[
 \|K^\pm_uh\|_1\leq\|h\|_1,\qquad \|K^\pm_uh\|_\infty\leq\|h\|_\infty .
\]
For a time $t$ and a function $h$ on $W_t$ let
\[
 \mathcal D_t(h)=\frac12\sum_{\{z,w\}\subseteq W_t,\ \{z,w\}\text{ an edge}}\bigl(h(z)-h(w)\bigr)^2
\]
be the Dirichlet form of $h$. Suppose first that $t_u$ is not the time of a transport. Since $h_u$ satisfies \eqref{eq:heat-V} and vanishes on
$W\setminus V_u$, we have
\begin{equation}\label{eq:norm-derivative}
 \frac{\mathrm d}{\mathrm du}\|h_u\|_2^2
 =\sum_{(z,w)}h_u(z)\bigl(h_u(w)-h_u(z)\bigr)
 =-\frac12\sum_{(z,w)}\bigl(h_u(z)-h_u(w)\bigr)^2=-2\mathcal D_{t_u}(h_u),
\end{equation}
where the sums are over the ordered pairs $(z,w)$ of neighbours in $W$. Now let $t_u$ be the time of a transport
$\mathsf T:W_{t_u-}\to W_{t_u}$. Since $\mathsf T$ is a bijection, we have in forward time
\[
 \|h_u\|_2^2=\sum_{z\in V_u}h_{u-}(\mathsf T^{-1}(z))^2\leq\sum_{w\in W_{t_u-}}h_{u-}(w)^2=\|h_{u-}\|_2^2 ,
\]
and in the same way $\|h_{u+}\|_2\leq\|h_u\|_2$ in reverse time. By integration of \eqref{eq:norm-derivative} we obtain, in both directions
and for both choices of $V_u$,
\begin{equation}\label{eq:ground-dissipation}
 \|h_0\|_2^2-\|h_u\|_2^2\geq2\int_0^u\mathcal D_{t_v}(h_v)\,\mathrm dv .
\end{equation}

Now let $g=f-\ind_A$. By \eqref{eq:f-def} we have $g=0$ on $A$ and $0\leq g\leq1$. Put
\[
 g_u=K_ug,\qquad \psi_u=K_u\ind_A ,
\]
and for $i\in T$ let $\psi_{i,u}$ be the evolution of $\delta_{x_i}$ in the same direction with
$V_u=(W\setminus D)\cap B_R(x_i)$. Put $\psi'_u=\sum_{i\in T}\psi_{i,u}$, and note that $\psi_u=\sum_{i\in T}K_u\delta_{x_i}$. From $0\leq\psi_{i,u}\leq K_u\delta_{x_i}$ we get
\[
 \|\psi_{i,u}\|_1\leq1,\qquad 0\leq\psi'_u\leq\psi_u\leq1,\qquad 0\leq g_u\leq1 .
\]
For $0\leq u\leq2s$ we show
\begin{equation}\label{eq:ground-localise}
 \Ee\|\psi_u-\psi'_u\|_1\leq Cme^{-cs}.
\end{equation}
Let $Z$ be the walk that starts at $x_i$ at time $t_0$, runs through the
times $t_0\pm v$, $0<v\leq u$, crosses an edge $e\subseteq W$ at the points of
$\widetilde\omega_e$ and is moved by the transports, in reverse time by their
inverses. In reverse time $t_0-v$ stands for $t_0+b-v$, a time in $(0,\infty)$
at which $\widetilde\omega_e$ is defined. The matrices of \eqref{eq:heat-V} are symmetric and
$\mathsf T^{\mathsf T}=\mathsf T^{-1}$ for a transport, so
\begin{equation}\label{eq:psi-path}
 (K_u\delta_{x_i})(z)=\widetilde{\mathbb P}(Z_u=z,\ \tau_D>u),\qquad
 \psi_{i,u}(z)=\widetilde{\mathbb P}\bigl(Z_u=z,\ \tau_D>u,\ Z_v\in B_R(x_i)\ (v\leq u)\bigr),
\end{equation}
where $\tau_D$ is the hitting time of $D$ by $Z$. A move of $Z$ is a time $v$ with
$Z_v\neq Z_{v-}$. Each move changes $\dist(Z_v,x_i)$ by at most one, so $Z$ makes at
least $R$ moves before it leaves $B_R(x_i)$. Hence
\[
\begin{aligned}
 \|K_u\delta_{x_i}-\psi_{i,u}\|_1&\leq\widetilde{\mathbb P}(Z_v\notin B_R(x_i)\text{ for some }v\leq u)\\
 &\leq\widetilde{\mathbb P}(Z\text{ makes at least }R\text{ moves during }(0,u]).
\end{aligned}
\]
At a
move $Z$ crosses an edge $e$, and $t_0\pm v$ is a point of
$\widetilde\omega_e$ or of $\omega_e$. A sequence of $R$ moves is therefore
determined by directions $\mathbf s_1,\ldots,\mathbf s_R\in\{\pm\mathbf e_1,\ldots,\pm\mathbf e_d\}$
and processes $\mathcal N_l\in\{\widetilde\omega_{e_l},\omega_{e_l}\}$, where $e_l$ is the edge
from $x_i+\mathbf s_1+\cdots+\mathbf s_{l-1}$ to $x_i+\mathbf s_1+\cdots+\mathbf s_l$. There
are $(4d)^R$ such choices. Since $u\leq2s<b$, the times $t_0\pm v$,
$0<v\leq u$, are distinct. Let $\mathcal N_1,\ldots,\mathcal N_J$ be independent Poisson point
processes of rate $1/2$, let $j(1),\ldots,j(R)\in\{1,\ldots,J\}$ and let $F\geq0$
be measurable. The multivariate Mecke formula states
\[
 \Ee\sum F(v_1,\ldots,v_R)=2^{-R}\int F(v_1,\ldots,v_R)\,\mathrm dv_1\cdots\mathrm dv_R ,
\]
where the sum runs over the pairwise distinct $v_1,\ldots,v_R$ with
$v_l\in\mathcal N_{j(l)}$. For given directions and processes we obtain
\[
 \Ee\,\bigl|\{(v_1,\ldots,v_R):0<v_1<\cdots<v_R\leq u,\ t_0\pm v_l\in\mathcal N_l\}\bigr|
 =\int_{0<v_1<\cdots<v_R\leq u}2^{-R}\,\mathrm dv=\frac{(u/2)^R}{R!}.
\]
We sum over the $(4d)^R$ choices of the directions and processes. With $R!\geq(R/\mathrm e)^R$, $u\leq2s$ and
$R\geq8d\mathrm e\,s$ this gives
\[
 \Ee\|K_u\delta_{x_i}-\psi_{i,u}\|_1\leq(4d)^R\frac{(u/2)^R}{R!}
 \leq\Bigl(\frac{4d\mathrm e\,s}R\Bigr)^R\leq2^{-R}.
\]
Summation over the $m$ points $x_i$ proves \eqref{eq:ground-localise}.

Let $D_u=\{z\in D:\mathrm{Reg}_R(z,t_u)\}$, and for $i\in T$ let
\[
 \mathcal U_i=\bigl\{u\in[0,2s]:|D_u|\geq M/2\text{ and }\mathrm{Reg}_R(x_i,t_u)\text{ holds}\bigr\}.
\]
All sites of $D$ are available at all times. By Markov's inequality we have for every fixed $u$
\[
 \Pp(u\notin\mathcal U_i)\leq\Pp\bigl(|D\setminus D_u|>M/2\bigr)+\delta
 \leq\frac2M\sum_{z\in D}\Pp\bigl(\mathrm{Reg}_R(z,t_u)^c\bigr)+\delta\leq3\delta .
\] If $\mathrm{Reg}_R(x_i,t_u)$ holds,
Lemma~\ref{lem:routing} with $x=x_i$ applies to every $y\in B_R(x_i)\cap W_{t_u}$,
also if $x_i\notin W_{t_u}$. For a vector field $\Gamma$ and a
function $h$ on $W_{t_u}$ we have, by \eqref{eq:ibp} and the Cauchy-Schwarz inequality,
\begin{equation}\label{eq:ground-pair}
 |\langle\divg\Gamma,h\rangle|^2
 =\Bigl|\sum_{\{z,w\}}\Gamma(z,w)\nabla h(z,w)\Bigr|^2
 \leq2\|\Gamma\|_2^2\,\mathcal D_{t_u}(h).
\end{equation}
Let $|D_u|\geq M/2$. For $z\in D_u$ let $\Gamma_z$ be the vector field of
Lemma~\ref{lem:routing} with $x=y=z$, and define
\[
 \Gamma_D=\frac1{|D_u|}\sum_{z\in D_u}\Gamma_z,\qquad
 \bar\delta_u=\frac1{|D_u|}\sum_{z\in D_u}\delta_z.
\]
Since $\kappa\geq49/50$, we can combine Corollary~\ref{cor:overlap} with the last
condition in \eqref{eq:admissible} and get
\begin{equation}\label{eq:sink-energy}
 \divg\Gamma_D=\bar\delta_u-\lambda,\qquad
 \|\Gamma_D\|_2^2\leq\frac{C_d}{|D_u|^2}\sum_{z,w\in D_u}(1+\dist(z,w))^{-\kappa}
 \leq\frac{2C_d}{|D_u|}\leq\frac{4C_d}M .
\end{equation}
For $i\in T$ let $a_i=\|\psi_{i,u}\|_1\leq1$ and $v_i(u)=\|\psi_{i,u}\|_2^2$. Let $u\in\mathcal U_i$, and let $\Gamma_i=\Gamma_{\psi_{i,u}}$ be the vector field of
Lemma~\ref{lem:diffuse} with $x=x_i$. By \eqref{eq:diffuse} and
\eqref{eq:sink-energy},
\[
 \divg(\Gamma_i-a_i\Gamma_D)=(\psi_{i,u}-a_i\lambda)-a_i(\bar\delta_u-\lambda)=\psi_{i,u}-a_i\bar\delta_u .
\]
The measure $\bar\delta_u$ is supported in $D$ and $\psi_{i,u}=0$ on $D$, so
$\langle\divg(\Gamma_i-a_i\Gamma_D),\psi_{i,u}\rangle=\|\psi_{i,u}\|_2^2=v_i(u)$. Now
\eqref{eq:ground-pair}, $\|\Gamma_i-a_i\Gamma_D\|_2^2\leq2\|\Gamma_i\|_2^2+2\|\Gamma_D\|_2^2$,
\eqref{eq:diffuse} and \eqref{eq:sink-energy} give
\begin{equation}\label{eq:nash}
 v_i(u)^2\leq2\|\Gamma_i-a_i\Gamma_D\|_2^2\,\mathcal D_{t_u}(\psi_{i,u})
 \leq C_d\bigl(v_i(u)^{(d-2)/d}+R^{-\kappa}+M^{-1}\bigr)\,\mathcal D_{t_u}(\psi_{i,u}).
\end{equation}
This inequality is useful as long as $v_i(u)\geq s^{-d/2}$. In this case $s^{-(d-2)/2}\leq v_i(u)^{(d-2)/d}$, and the second bound in
\eqref{eq:ind-thresholds} shows that $R^{-\kappa}+M^{-1}\leq C_dv_i(u)^{(d-2)/d}$. We insert this into \eqref{eq:nash}, divide by
$v_i(u)^{(d-2)/d}$ and get $\mathcal D_{t_u}(\psi_{i,u})\geq c_dv_i(u)^{1+2/d}$. If $t_u$ is not the time of a transport, it follows from
\eqref{eq:norm-derivative} with $h_u=\psi_{i,u}$ that
\begin{equation}\label{eq:v-decay}
 v_i'(u)=-2\mathcal D_{t_u}(\psi_{i,u})\leq-2c_dv_i(u)^{1+2/d}\qquad\text{if }u\in\mathcal U_i\text{ and }v_i(u)\geq s^{-d/2}.
\end{equation}
For the other $u$ we only use that $v_i$ is nonincreasing on $[0,2s]$ by \eqref{eq:ground-dissipation}.

The set $W_{t_u}$ changes only at finitely many $u$, and hence $\mathcal U_i$ is a finite union of intervals. By Fubini's theorem the
expected length of its complement in $[0,s]$ is
\[
 \Ee\,\bigl|[0,s]\setminus\mathcal U_i\bigr|=\int_0^s\Pp(u\notin\mathcal U_i)\,\mathrm du\leq3s\delta .
\]
Let $G_i=\{|[0,s]\cap\mathcal U_i|\geq s/2\}$ be the event that $\mathcal U_i$ contains at least half of $[0,s]$. By Markov's inequality
$\Pp(G_i^c)\leq6\delta$. We claim that
\begin{equation}\label{eq:v-on-G}
 v_i(s)\leq C_ds^{-d/2}\qquad\text{on }G_i .
\end{equation}
Suppose $v_i(s)>s^{-d/2}$. Since $v_i$ is nonincreasing, $v_i(u)>s^{-d/2}$ for
$u\in[0,s]$. The function $v_i^{-2/d}$ is nondecreasing on $[0,s]$, and by
\eqref{eq:v-decay}
\[
 \frac{\mathrm d}{\mathrm du}v_i(u)^{-2/d}=-\frac2dv_i(u)^{-1-2/d}v_i'(u)\geq\frac{4c_d}d
\]
for all $u\in[0,s]\cap\mathcal U_i$ for which $t_u$ is not the time of a transport. On $G_i$ this gives
$v_i(s)^{-2/d}\geq(4c_d/d)(s/2)$, which is \eqref{eq:v-on-G}. If
$v_i(s)\leq s^{-d/2}$, then \eqref{eq:v-on-G} holds with $C_d\geq1$. For $s\leq u\leq2s$
we have $v_i(u)\leq v_i(s)$, and $v_i\leq1$ on $G_i^c$. With $\delta\leq C_ds^{-d/2}$
from \eqref{eq:ind-thresholds} we get
\begin{equation}\label{eq:ground-single}
 \Ee v_i(u)\leq C_ds^{-d/2}+\Pp(G_i^c)\leq C_ds^{-d/2}+6\delta\leq C'_ds^{-d/2}\qquad(s\leq u\leq2s).
\end{equation}

Put
\begin{equation}\label{eq:BA-def}
 n_A=\max_{x\in A}|A\cap B_{4R}(x)|,\qquad
 B_A=n_As^{-(d-2)/2}
 +\max_{x\in A}\sum_{y\in A:\,\dist(x,y)>4R}(1+\dist(x,y))^{-\kappa}+\frac mM .
\end{equation}
The three terms of $B_A$ come from the pairs $x_i,x_j$ with
$\dist(x_i,x_j)\leq4R$, from the pairs with $\dist(x_i,x_j)>4R$, and from
$\Gamma_D$. For $y\in\T$ let
$I(y)=\{i\in T:\psi_{i,u}(y)\neq0\}$. Since $\psi_{i,u}$ vanishes outside
$B_R(x_i)$, every $i\in I(y)$ has $x_i\in B_R(y)$. For $i_0\in I(y)$ this gives
$\{x_i:i\in I(y)\}\subseteq A\cap B_{2R}(x_{i_0})$, so $|I(y)|\leq n_A$. The
Cauchy-Schwarz inequality gives
\[
 \psi'_u(y)^2=\Bigl(\sum_{i\in I(y)}\psi_{i,u}(y)\Bigr)^2\leq n_A\sum_i\psi_{i,u}(y)^2,
 \qquad \|\psi'_u\|_2^2\leq n_A\sum_iv_i(u).
\]
Since $0\leq\psi'_u\leq\psi_u\leq1$, we have
$\psi_u^2-\psi_u'^2=(\psi_u-\psi'_u)(\psi_u+\psi'_u)\leq2(\psi_u-\psi'_u)$. With
\eqref{eq:ground-localise}, \eqref{eq:ground-single}, $n_A\geq1$ and
$e^{-cs}\leq C_ds^{-d/2}$,
\begin{equation}\label{eq:ground-spread}
 \Ee\|\psi_u\|_2^2\leq n_A\sum_i\Ee v_i(u)+2\Ee\|\psi_u-\psi'_u\|_1
 \leq C_dm(n_As^{-d/2}+e^{-cs})\leq C'_dmB_A/s
\end{equation}
for $s\leq u\leq2s$.

Let $I_u=\{i\in T:u\in\mathcal U_i\}$ and $\mu_u=\sum_{i\in I_u}\psi_{i,u}$. We have $0\leq\mu_u\leq\psi'_u\leq\psi_u$ and
$\|\psi'_u-\mu_u\|_1\leq|T\setminus I_u|$. Since $\Pp(i\notin I_u)\leq3\delta$,
\begin{equation}\label{eq:ground-omit}
 \Ee\|\psi_u-\mu_u\|_1\leq\Ee\|\psi_u-\psi'_u\|_1+\sum_{i\in T}\Pp(i\notin I_u)
 \leq Cm(e^{-cs}+\delta).
\end{equation}
If $I_u\neq\varnothing$, then $|D_u|\geq M/2$, so $\Gamma_D$ is defined, and we put
\[
 \Gamma_+=\sum_{i\in I_u}\Gamma_i,\qquad
 \Gamma=\Gamma_+-\|\mu_u\|_1\Gamma_D .
\]
Since $\sum_{i\in I_u}a_i=\|\mu_u\|_1$, \eqref{eq:diffuse} and \eqref{eq:sink-energy} give
\[
 \divg\Gamma=\sum_{i\in I_u}(\psi_{i,u}-a_i\lambda)-\|\mu_u\|_1(\bar\delta_u-\lambda)
 =\mu_u-\|\mu_u\|_1\bar\delta_u .
\]
If $I_u=\varnothing$ we put $\Gamma_+=\Gamma=0$. We show that
\begin{equation}\label{eq:Gamma-energy}
 \Ee\|\Gamma\|_2^2\leq C_dmB_A\qquad(s\leq u\leq2s).
\end{equation}
We put $\Gamma_i=0$ for $i\notin I_u$. By \eqref{eq:diffuse}, Jensen's inequality for
the concave function $x\mapsto x^{(d-2)/d}$, \eqref{eq:ground-single} and
\eqref{eq:ind-thresholds},
\[
 \Ee\|\Gamma_i\|_2^2\leq C_d\bigl((\Ee v_i(u))^{(d-2)/d}+R^{-\kappa}\bigr)
 \leq C'_ds^{-(d-2)/2}.
\]
We write $\|\Gamma_+\|_2^2=\sum_{i,j\in T}\langle\Gamma_i,\Gamma_j\rangle$ and begin with the pairs for which $\dist(x_i,x_j)\leq4R$. For each $i$ there are
at most $n_A$ such $j$, and the Cauchy-Schwarz inequality gives
\[
 \Ee|\langle\Gamma_i,\Gamma_j\rangle|\leq\bigl(\Ee\|\Gamma_i\|_2^2\,\Ee\|\Gamma_j\|_2^2\bigr)^{1/2}
 \leq C_ds^{-(d-2)/2}.
\]
Now let $i,j\in I_u$ with $\dist(x_i,x_j)>4R$. By definition $\Gamma_i=\sum_y\psi_{i,u}(y)\Gamma_y$ and $\Gamma_j=\sum_z\psi_{j,u}(z)\Gamma_z$, where $y$ runs
over sites of $B_R(x_i)$ and $z$ over sites of $B_R(x_j)$. The distance of $y$ and $z$ is at least $\dist(x_i,x_j)-2R\geq\dist(x_i,x_j)/2$, and hence
$\sum_e|\Gamma_y(e)\Gamma_z(e)|\leq C_d(1+\dist(x_i,x_j))^{-\kappa}$ by Corollary~\ref{cor:overlap}. Since $\|\psi_{i,u}\|_1\leq1$ and
$\|\psi_{j,u}\|_1\leq1$, we get
\[
 |\langle\Gamma_i,\Gamma_j\rangle|\leq\sum_{y,z}\psi_{i,u}(y)\psi_{j,u}(z)\sum_e|\Gamma_y(e)\Gamma_z(e)|
 \leq C_d(1+\dist(x_i,x_j))^{-\kappa}.
\]
We sum both bounds over $i,j\in T$. For each of the $m$ indices $i$ the first bound is used for at most $n_A$ indices $j$, so that
\[
 \Ee\|\Gamma_+\|_2^2\leq C_dm\Bigl(n_As^{-(d-2)/2}
 +\max_{x\in A}\sum_{y\in A:\,\dist(x,y)>4R}(1+\dist(x,y))^{-\kappa}\Bigr)\leq C_dmB_A .
\]
The other part of $\Gamma$ is $\|\mu_u\|_1\Gamma_D$. Here $\|\mu_u\|_1\leq m$, and with \eqref{eq:sink-energy} we get
\[
 \Ee\|\Gamma\|_2^2\leq2\,\Ee\|\Gamma_+\|_2^2+2m^2\,\frac{4C_d}M\leq C'_dm\Bigl(B_A+\frac mM\Bigr).
\]
Since $m/M$ is one of the three terms of $B_A$, this proves \eqref{eq:Gamma-energy}.

Let $I_u\neq\varnothing$. The function $g_u$ vanishes on $D$, and $\bar\delta_u$ is a measure on $D$. Hence
$\langle\divg\Gamma,g_u\rangle=\langle\mu_u,g_u\rangle-\|\mu_u\|_1\langle\bar\delta_u,g_u\rangle=\langle\mu_u,g_u\rangle$, and \eqref{eq:ground-pair} with $h=g_u$ reads
\begin{equation}\label{eq:ground-cross}
 |\langle\mu_u,g_u\rangle|^2\leq2\|\Gamma\|_2^2\,\mathcal D_{t_u}(g_u).
\end{equation}
For $I_u=\varnothing$ both sides are zero.

We now consider $\Psi(u)=\|f\|_2^2-\|K_uf\|_2^2$ for $0\leq u\leq2s$ in either direction of time. By
\eqref{eq:ground-dissipation}, applied to the evolution from $K_{u_1}f$ to $K_{u_2}f$ for $u_1<u_2$, the
function $\Psi$ is nondecreasing. We insert $f=\ind_A+g$. The functions $\ind_A$ and $g$ have disjoint
supports, so that
\[
 \|f\|_2^2=m+\|g\|_2^2,\qquad
 \|K_uf\|_2^2=\|\psi_u\|_2^2+2\langle\psi_u,g_u\rangle+\|g_u\|_2^2 .
\]
We estimate $\|g\|_2^2-\|g_u\|_2^2$ from below by \eqref{eq:ground-dissipation} and get
\begin{equation}\label{eq:Psi-lower}
 \Psi(u)\geq m-\|\psi_u\|_2^2-2\langle\psi_u,g_u\rangle+2\int_0^u\mathcal D_{t_v}(g_v)\,\mathrm dv .
\end{equation}
To bound the pairing $\langle\psi_u,g_u\rangle$ by $\mathcal D_{t_u}(g_u)$ we average
\eqref{eq:Psi-lower} over $u\in[s,2s]$ with the weight
\[
 w(u)=\frac{2(2s-u)}{s^2},\qquad
 \bar w(u)=\int_u^{2s}w(v)\,\mathrm dv=\frac{(2s-u)^2}{s^2}\qquad(s\leq u\leq2s).
\]
Since $\int_s^{2s}w(u)\,\mathrm du=\bar w(s)=1$ and $\Psi$ is nondecreasing, the average of
$\Psi$ is at most $\Psi(2s)$. The average of the last term in \eqref{eq:Psi-lower} is given by
\begin{equation}\label{eq:w-fubini}
 \int_s^{2s}w(u)\int_0^u\mathcal D_{t_v}(g_v)\,\mathrm dv\,\mathrm du
 =\int_0^s\mathcal D_{t_v}(g_v)\,\mathrm dv+\int_s^{2s}\bar w(v)\mathcal D_{t_v}(g_v)\,\mathrm dv 
\end{equation}
according to Fubini's theorem. From $0\leq\mu_u\leq\psi_u$ and $0\leq g_u\leq1$ it follows that
\begin{equation}\label{eq:pair-split}
 2\langle\psi_u,g_u\rangle\leq2|\langle\mu_u,g_u\rangle|+2\|\psi_u-\mu_u\|_1 .
\end{equation}
Let $s\leq u<2s$. The inequality $2xy\leq x^2+y^2$ with
$x=(2\bar w(u)\mathcal D_{t_u}(g_u))^{1/2}$ and $y=w(u)\|\Gamma\|_2\bar w(u)^{-1/2}$, together
with \eqref{eq:ground-cross}, shows
\begin{equation}\label{eq:w-cross}
 2w(u)|\langle\mu_u,g_u\rangle|\leq2\bar w(u)\mathcal D_{t_u}(g_u)
 +\frac{w(u)^2}{\bar w(u)}\|\Gamma\|_2^2,\qquad
 \frac{w(u)^2}{\bar w(u)}=\frac4{s^2}.
\end{equation}
Now we take the average of \eqref{eq:Psi-lower} with the weight $w$ and insert
\eqref{eq:w-fubini}, \eqref{eq:pair-split} and \eqref{eq:w-cross}. The two integrals of
$2\bar w(u)\mathcal D_{t_u}(g_u)$ cancel, and we are left with
\[
 \Psi(2s)\geq m-\int_s^{2s}w(u)\bigl(\|\psi_u\|_2^2+2\|\psi_u-\mu_u\|_1\bigr)\,\mathrm du
 -\frac4{s^2}\int_s^{2s}\|\Gamma\|_2^2\,\mathrm du+2\int_0^s\mathcal D_{t_v}(g_v)\,\mathrm dv .
\]
Now we take expectations. We have $\delta+e^{-cs}\leq C_ds^{-d/2}\leq C_dB_A/s$, since $n_A\geq1$, and therefore \eqref{eq:ground-spread},
\eqref{eq:ground-omit} and \eqref{eq:Gamma-energy} imply
\[
 \Ee\|\psi_u\|_2^2+2\,\Ee\|\psi_u-\mu_u\|_1\leq C_dm\frac{B_A}s,\qquad
 \frac4{s^2}\,\Ee\|\Gamma\|_2^2\leq C_dm\frac{B_A}{s^2}\qquad(s\leq u\leq2s).
\]
The weight $w$ has integral one and the interval $[s,2s]$ has length $s$. In both directions of time we obtain
\begin{equation}\label{eq:ground-loss}
 \Ee\Psi(2s)\geq m-C_dmB_A/s+2\,\Ee\int_0^s\mathcal D_{t_v}(g_v)\,\mathrm dv .
\end{equation}

We divide the period into $[0,2s]$, $[2s,b-2s]$ and $[b-2s,b]$ and put $K_1=K(0,2s)$, $K_2=K(2s,b-2s)$ and $K_3=K(b-2s,b)$. With this notation
$U=K_3K_2K_1$, and $K_1=K^+_{2s}$ and $K_3^*=K^-_{2s}$ are the evolutions of duration $2s$ in forward and in reverse time. By \eqref{eq:ground-dissipation},
$\|K_2h\|_2\leq\|h\|_2$, and
\[
 \langle f,Uf\rangle=\langle K_3^*f,K_2K_1f\rangle\leq\|K_3^*f\|_2\|K_1f\|_2
 \leq\tfrac12\bigl(\|K_3^*f\|_2^2+\|K_1f\|_2^2\bigr).
\]
We subtract this from $\|f\|_2^2$ and obtain
\begin{equation}\label{eq:Psi-both}
 \langle f,(I-U)f\rangle\geq\tfrac12\bigl(\Psi^-(2s)+\Psi^+(2s)\bigr).
\end{equation}
With \eqref{eq:ground-upper}, \eqref{eq:Psi-both} and \eqref{eq:ground-loss},
\[
 m(1-\bar r)\geq m-C_dmB_A/s,\qquad \bar r\leq C_dB_A/s .
\]
For every $A$ we have $n_A\leq m$ and
$\sum_{y\in A:\,\dist(x,y)>4R}(1+\dist(x,y))^{-\kappa}\leq mR^{-\kappa}$. Together with \eqref{eq:ind-thresholds} this shows
\[
 B_A\leq m\bigl(s^{-(d-2)/2}+R^{-\kappa}+M^{-1}\bigr)\leq C_dms^{-(d-2)/2},\qquad
 \bar r\leq C_dms^{-d/2}.
\]
Let $A$ be sparse with $m\leq h_L$. In this case $m/M\leq1$,
$n_A\leq2d(1+4R)^\alpha\leq C_dR^\alpha$ and
$|A\cap B_{2^{k+1}R}(x)|\leq2d(1+2^{k+1}R)^\alpha\leq C_d(2^kR)^\alpha$. Splitting
the sum in $B_A$ over the sets $\{y:2^kR<\dist(x,y)\leq2^{k+1}R\}$, $k\geq2$, we get
\[
 B_A\leq C_dR^\alpha s^{-(d-2)/2}+C_d\sum_{k\geq2}(2^kR)^{\alpha}(2^kR)^{-\kappa}+1\leq C'_d ,
\]
since $\alpha<\min\{\kappa,(d-2)/2\}$ and $R\asymp s$. Hence
$\bar r\leq C_d/s\leq s^{-10/11}=\mathfrak p$ for all sufficiently large $s$. In both
cases $\bar r\leq b_A$, where $C_d$ in \eqref{eq:bA-def} is the constant
of this proof. We choose the lower threshold on $\beta$ such that
$\bar r\leq\mathfrak p$ holds together with the conditions on $\mathfrak p$ and $R$
before \eqref{eq:ind-thresholds}, and then $L_1(d,\beta)$ so large that the
conditions on $L$ before \eqref{eq:ind-thresholds} hold. The constants do not depend on $E$,
$T$, $D$ and $\mathcal Q$. This completes the induction.
\end{proof}

Let $\beta$ and $L$ be as in Proposition~\ref{prop:ground}, let
$P=(D\times\mathbb T_b)\cup\mathcal M$ with $\mathcal M\subseteq\T\times\mathcal Q$, and let $t$ be a
time. The set $\mathcal Q\cup\{t\}$ again has gaps modulo $b$ at most
$\mathfrak p^{4d}$. Let $A$ be sparse with $1\leq|A|\leq h_L$. If $A\times\{t\}$ intersects $P$, the event
$\{A\subseteq\mathcal O_t\}$ is empty. Otherwise we apply \eqref{eq:ground-avoid} with
$E=P$, $t_0=t$ and the set of times $\mathcal Q\cup\{t\}$, and in both cases
\begin{equation}\label{eq:sparse-any}
 \Pp(A\subseteq\mathcal O_t)
 =\Pp\bigl(\mathcal L(i)\cap P=\varnothing\text{ for all }i\in A\times\{t\}\bigr)
 \leq b_A^{|A|}\leq\mathfrak p^{|A|} .
\end{equation}
In other words, \eqref{eq:field-test} holds for every time and not only for $q\in\mathcal Q$.

\subsection{Reaching a second site before $D$}\label{sec:hit}
Time is still doubled, that is, $b=2\beta$. In this subsection $D$ is an
admissible set, see \eqref{eq:admissible}, so that $M=|D|=q_L^d\asymp\log L$, and
$\tau_D=\tau_{D\times\mathbb T_b}$. For distinct sites $x,y\notin D$ put
\begin{equation}\label{eq:cxy-def}
 c_{xy}=\Pp\bigl(\tau_{\{(y,0)\}}<
        \min\{\tau_D,\tau^+_{\{(x,0)\}}\}\bigr),
\end{equation}
where the hitting times refer to the trajectory from $(x,0)$ as in
Section~\ref{sec:setting}. Put $c_{xy}=0$ if $x=y$, $x\in D$ or $y\in D$, and
$\kappa_0=49/50$.

For distinct $x,y\notin D$ we use $\mathcal R$, $W_t$, the transports and the
Markov walk of Section~\ref{sec:markov} for
\[
 P=(D\times\mathbb T_b)\cup\{(x,0),(y,0)\}.
\]
Given $\mathcal R$, for a time $t$ and $z\in W_t\setminus D$ let $h_t(z)$ be the
conditional probability of $\{\tau_{\{(y,0)\}}<\tau_D\}$ for the Markov walk from $(z,t)$, where
$\tau_{\{(y,0)\}}=0$ is allowed. This definition does not involve the point $(x,0)$. For $z\in D\cup\mathcal O_t$ put $h_t(z)=0$.
Put $a=h_0(x)$.

\begin{proposition}\label{prop:hit}
Let $d\geq3$ and let $\beta$ be large enough depending on $d$. There is a
constant $C_{d,\beta}$ such that for all large $L$ depending on $d,\beta$,
all admissible $D$, all distinct $x,y\notin D$ and all integers
$2\leq r\leq(\log L)^2$ with $\dist(x,y)\geq4r$,
\begin{equation}\label{eq:point-hit}
 c_{xy}\leq\Ee a
 \leq C_{d,\beta}\Bigl(r^{-\kappa_0}+\frac1M\Bigr).
\end{equation}
\end{proposition}

The two terms on the right have the following meaning. A simple random walk on $\mathbb Z^d$ visits a
site at distance $r$ with probability of order $r^{2-d}$, and a walk whose position is uniformly
distributed on $\T$ visits $(y,0)$ before $D\times\mathbb T_b$ with probability of order $1/(bM)$. For
$d=3$ the exponent $\kappa_0=49/50$ is slightly smaller than the exponent $d-2=1$ of the simple random walk.

The event in \eqref{eq:cxy-def} is $\{X^{(x,0)}[P]=(y,0)\}$. By
Lemma~\ref{lem:next} its conditional probability given $\mathcal R$ is the
probability that the Markov walk from $(x,0)$ has $(y,0)$ as its next point
of $P$. This event implies $\tau_{\{(y,0)\}}<\tau_D$ for the Markov walk,
which gives the first inequality in \eqref{eq:point-hit}. The second
inequality is proved in three steps. For a fixed value of $\mathcal R$ with
$a>0$, Lemma~\ref{lem:hit-path} gives sites $z_l$ and times $u_l$ with
$h_{u_l}(z_l)\geq a/2$ along a path from $x$ to $y$. For a fixed time $t$ it also
gives sites $z'_l\in W_t\setminus D$ with $h_t(z'_l)\geq e^{-db}a/2$, the images of the $z_l$
under inverse transports. Lemmas~\ref{lem:hit-sinks}
and~\ref{lem:hit-sources} provide an event $E_t$ with $\Pp(E_t^c)\leq C_{d,\beta}r^{-3}$ on which at least $M/2$ sites of $D$ are regular, and also at
least $cr/w_*$ of the sites $z'_l$, whose mutual distances are at least $w_*$. The number $w_*$ is defined before
Lemma~\ref{lem:hit-sources}. The function $\min\{h_t,a\}$ is at least $e^{-db}a/2$
at the sites $z'_l$ and zero on $D$. At the end of this subsection we deduce with vector fields that
\[
 a^2\leq C_{d,\beta}\bigl(r^{-\kappa_0}+M^{-1}\bigr)\,\mathcal D_t\bigl(\min\{h_t,a\}\bigr)\qquad\text{on }E_t .
\]
Since $\int_0^b\mathcal D_t(\min\{h_t,a\})\,\mathrm dt\leq a$ by \eqref{eq:truncated-energy}, integration over $t$ gives \eqref{eq:point-hit}.

Let $\mathcal D_t$ be the Dirichlet form of Section~\ref{sec:ground} on $W_t$,
which includes the edges with an endpoint in $D$. A transport maps
$W_{t-}$ onto $W_t$ and fixes the sites of $D$, since no loop that avoids
$P$ visits $D$. Almost surely each $\omega_e$ has finitely many points in
$[0,b)$, and these points are distinct and different from $0$.

Fix a value of $\mathcal R$ and put $v_t=\min\{h_t,a\}$. For $t\in(0,b)$ that is
not the time of a transport and $u\geq0$ let $u^{(t)}$ be the largest number
with $u^{(t)}\leq u$ and $u^{(t)}\equiv t$ modulo $b$. Let
$\theta_1<\cdots<\theta_k$ be the times of the transports in $(u^{(t)},u]$, and
$\mathsf T_{\theta}:W_{\theta-}\to W_\theta$ the transport at $\theta$. For $z\in W_u$ put
\begin{equation}\label{eq:b-def}
 \mathsf b_t(z,u)=\mathsf T_{\theta_1}^{-1}\circ\cdots\circ\mathsf T_{\theta_k}^{-1}(z)\in W_t .
\end{equation}

\begin{lemma}\label{lem:hit-path}
We have
\begin{equation}\label{eq:truncated-energy}
 \int_0^b\mathcal D_t(v_t)\,\mathrm dt\leq a .
\end{equation}
If $a>0$, there are sites $z_0=x,z_1,\ldots,z_n=y$ and numbers
$0=u_0\leq u_1\leq\cdots\leq u_n$ with $u_n\in b\mathbb Z$ such that $\{z_{l-1},z_l\}$
is an edge and $h_{u_l}(z_l)\geq a/2$ for $1\leq l\leq n$, with times taken
modulo $b$. For every $t\in(0,b)$ that is not the time of a transport and
every $l$, the site $z'_l=\mathsf b_t(z_l,u_l)$ satisfies $z'_l\in W_t\setminus D$ and
\begin{equation}\label{eq:high-transfer}
 v_t(z'_l)\geq e^{-db}a/2 .
\end{equation}
\end{lemma}

\begin{proof}
Let $I$ be an interval of times that contains neither $0$ modulo $b$ nor
the time of a transport. For $t\in I$ the Markov property at the right end
of $I$ shows that $h_t$ solves the equation \eqref{eq:heat-V} in reverse
time on $W_t\setminus D$ with $h_t=0$ on $D$. With $t=t_1-\varsigma$ for the
right end $t_1$ of $I$,
\[
 \frac{\mathrm d}{\mathrm d\varsigma}h_t(z)=\frac12\sum_{w\in W_t:\,\{z,w\}\text{ an edge}}\bigl(h_t(w)-h_t(z)\bigr)
 \qquad(z\in W_t\setminus D).
\]
Let $F(u)=\int_0^u\min\{q,a\}\,\mathrm dq$ for $0\leq u\leq1$, so that $F'(h_t)=v_t$, and put
\[
 \varphi(t)=\sum_{z\in W_t}F(h_t(z)).
\]
For real numbers $q,q'\geq0$ we have
$(q-q')(\min\{q,a\}-\min\{q',a\})\geq(\min\{q,a\}-\min\{q',a\})^2$. We multiply the equation for $h_t(z)$ by $v_t(z)$, which is zero for
$z\in D$, and sum over $z\in W_t$. Since $\frac{\mathrm d}{\mathrm dt}=-\frac{\mathrm d}{\mathrm d\varsigma}$, this gives
\[
 \varphi'(t)=\frac12\sum_{\{z,w\}\subseteq W_t}\bigl(h_t(z)-h_t(w)\bigr)\bigl(v_t(z)-v_t(w)\bigr)
 \geq\frac12\sum_{\{z,w\}\subseteq W_t}\bigl(v_t(z)-v_t(w)\bigr)^2=\mathcal D_t(v_t)
\]
for $t\in I$, where the sums run over the edges in $W_t$. At the time $\theta$ of a transport $\mathsf T_\theta$ we have
$h_{\theta-}=h_\theta\circ\mathsf T_\theta$, and therefore $\varphi(\theta-)=\varphi(\theta)$. At the time $0$ we have $h_{b-}=h_0$, and
$h_{0+}(z)=h_0(z)$ for all $z\neq y$, while $h_0(y)=1$. It follows that
\[
 \int_0^b\mathcal D_t(v_t)\,\mathrm dt\leq \varphi(b-)-\varphi(0+)=F(1)-F(h_{0+}(y))\leq F(1)=a-\frac{a^2}2\leq a .
\]
This proves \eqref{eq:truncated-energy}.

Let $a>0$, let $\widetilde X$ be the Markov walk from $(x,0)$ and put $\tau=\min\{\tau_{\{(y,0)\}},\tau_D\}$. The moves of $\widetilde X$ are the jumps
across edges at the points of $\widetilde\omega_e$ and the moves by transports. Let
\[
 S=\inf\bigl\{u<\tau:\ u\text{ is the time of a move and }h_u(\widetilde X_u)<a/2\bigr\},\qquad
 \mathcal A=\{\tau_{\{(y,0)\}}<\tau_D\},
\]
where the time index of $h_u$ is taken modulo $b$. For $u<\tau$ the Markov property shows that $h_u(\widetilde X_u)$ is the conditional probability of
$\mathcal A$ given the path up to time $u$, since the later points of $(\widetilde\omega_e)_e$ are independent of the past. With $u=S$ it follows that
\[
 \widetilde{\mathbb P}\bigl(\mathcal A\cap\{S<\infty\}\bigr)=\widetilde{\mathbb E}\bigl[\ind_{\{S<\infty\}}h_S(\widetilde X_S)\bigr]
 \leq\frac a2<a=\widetilde{\mathbb P}(\mathcal A).
\]
Hence there is a realisation in $\mathcal A$ with $S=\infty$. The walk crosses edges at the points of $(\widetilde\omega_e)_e$ at rate at most
$d$, and the transports in a bounded interval are finite in number, so we may choose a realisation
with finitely many moves. Let $n$ be the number of its moves, $z_l$ the site after the
$l$th move, and $u_l$ the time of the $l$th move for $l<n$. The last site is
$z_n=y$, and we let $u_n\in b\mathbb Z$ be the time at which the walk is at
$(y,0)$. We have $h_{u_l}(z_l)\geq a/2$ for $l<n$ since $S=\infty$, and
$h_{u_n}(z_n)=h_0(y)=1$.

Let $\Delta=u_l-u_l^{(t)}\in[0,b)$. The inverse transports map available sites to available sites and
fix the sites of $D$, so $z'_l\in W_t\setminus D$. Let
$\mathcal A_l$ be the event that the Markov walk from $(z'_l,t)$ makes no jump across an edge during a time interval of length
$\Delta$. Since its jump rate is at most $d$, we have $\widetilde{\mathbb P}(\mathcal A_l)\geq e^{-d\Delta}$. On $\mathcal A_l$ it
is moved only by the transports, so that it does not visit $D$ and is at $z_l$ at time $u_l$. If it reaches $(y,0)$ before time $u_l$, the event in the definition of
$h_t(z'_l)$ occurs. Otherwise, by the Markov property at time $u_l$, this
event has conditional probability $h_{u_l}(z_l)$.
Hence $h_t(z'_l)\geq e^{-d\Delta}h_{u_l}(z_l)\geq e^{-db}a/2$, and
\eqref{eq:high-transfer} follows since $e^{-db}a/2\leq a$.
\end{proof}

Next we bound the probability that a site is not regular. For this we use
certificates, the sets of sites defined in (i) and (ii) below. Fix a time $t$. From here to the end of the proof of
Lemma~\ref{lem:hit-crossing} all probabilities refer to the unconditional law $\Pp$. We apply \eqref{eq:sparse-any} with $t$ added
to the set of times and obtain, with $\mathfrak p=(2\beta/5)^{-10/11}$,
\begin{equation}\label{eq:hit-tests}
 \Pp(A\subseteq\mathcal O_t)\leq \mathfrak p^{|A|}
 \qquad(A\text{ sparse},\ |A|\leq h_L).
\end{equation}
Fix an integer $R_0$, depending only on $d$, such that
Lemma~\ref{lem:routing} applies at scale $R_0$ and such that for all integers
$s>10R_0$
\[
 j(s)=\Bigl\lfloor\log_\Theta\frac{(1+s)^\nu}{16}\Bigr\rfloor\geq0,\qquad
 n(s)=2^{j(s)}\geq2d,\qquad
 (1+s)^\nu+8\leq s .
\]
Here $\Theta=2^{1/\alpha}$ is the number defined in the proof of Lemma~\ref{lem:field}.
Since $\Theta^\alpha=2$ and $\alpha_1=\nu\alpha$, we have
$c(1+s)^{\alpha_1}\leq n(s)\leq C(1+s)^{\alpha_1}$. We call a site $w$ regular if
$\mathrm{Reg}_{R_0}(w,t)$ holds. For $u\geq10R_0$ let $\mathrm{Far}_w(u)$ be the event
that some site $z$ with $\dist(z,w)>u$ has $\mathrm{rad}_t(z)>(1+\dist(z,w))^\nu$.
By \eqref{eq:obstacle-remote} and $L^de^{-h_L/2}\leq L^{-d}$,
\begin{equation}\label{eq:remote-failure}
 \Pp\bigl(\mathrm{Far}_w(u)\bigr)\leq Ce^{-cu^{\alpha_1}}+CL^{-d}\qquad(u\geq10R_0).
\end{equation}

Put $\Lambda_L=\log(2+\log L)$ and let $10R_0\leq U\leq A_0\Lambda_L^{K_0}$ with
constants $A_0,K_0>0$. A certificate at $w$ is a set of sites of one of the
following two kinds.
\begin{itemize}
\item[(i)] A set of $2d$ sites in $B_{M_*}(z)$ for some $z\in B_{11R_0}(w)$.
\item[(ii)] For an integer $s$ with $10R_0<s\leq U$, a set $\mathcal Y(\mathsf p)$ of the
proof of Lemma~\ref{lem:field}, where $\mathsf p$ is an $8$-sequence of scale
$H_{j(s)}$ from a site $z$ with $\dist(z,w)=s$. We say that this
certificate has distance $s$.
\end{itemize}
A certificate of kind (ii) with distance $s$ has $n(s)$ sites, and they lie
in $B_{(1+s)^\nu+8}(z)\subseteq B_{2s}(w)$. The weight of a set $S$ of sites is
$\mathfrak p^{3|S|/4}$. The exponent $3/4$ comes from the inequality
$\min\{x,y\}\leq x^{3/4}y^{1/4}$, $x,y\geq0$, in the proof of
Lemma~\ref{lem:hit-crossing}.

\begin{lemma}\label{lem:hit-certificates}
Let $\beta$ and $L$ be large, and let $10R_0\leq U\leq A_0\Lambda_L^{K_0}$.
\begin{itemize}
\item[(a)] If $w$ is not regular, then $\mathrm{Far}_w(U)$ occurs, or $S\subseteq\mathcal O_t$
for some certificate $S$ at $w$.
\item[(b)] Every certificate is sparse and has at most $h_L$ sites.
\item[(c)] For every site $w$ and every $u\geq10R_0$,
\[
 \sum_{S}\mathfrak p^{3|S|/4}\leq C\mathfrak p^{3d/2},\qquad
 \sum_{S\text{ of distance }s>u}\mathfrak p^{3|S|/4}\leq Ce^{-cu^{\alpha_1}},
\]
where $S$ runs over the certificates at $w$.
\end{itemize}
The constants depend only on $d$.
\end{lemma}

\begin{proof}
(a) If the first condition of \eqref{eq:regular} fails at $w$, then
$|\mathcal O_t\cap B_{M_*}(z)|\geq2d$ for some $z\in B_{11R_0}(w)$, and a certificate of
kind (i) lies in $\mathcal O_t$. Now suppose that the second condition fails, that is,
$\mathrm{rad}_t(z)>(1+s)^\nu$ for some $z$ with $s=\dist(z,w)>10R_0$. If $s>U$, this is the
event $\mathrm{Far}_w(U)$. If $s\leq U$, then
$\mathrm{rad}_t(z)>(1+s)^\nu\geq16\Theta^{j(s)}=H_{j(s)}$, and as in the proof of
Lemma~\ref{lem:field} there is an $8$-sequence $\mathsf p$ from $z$ in $\mathcal O_t$ which has
scale $H_{j(s)}$. The set $\mathcal Y(\mathsf p)\subseteq\mathcal O_t$ is a certificate of kind (ii).

(b) Sets of $2d$ sites are always sparse, and for the sets $\mathcal Y(\mathsf p)$ this
was shown in the proof of Lemma~\ref{lem:field}. Moreover
$n(s)\leq C(1+U)^{\alpha_1}\leq C\Lambda_L^{C}\leq h_L$ for large $L$.

(c) There are at most $C_d$ certificates of kind (i), each of weight
$\mathfrak p^{3d/2}$. For a given $s$ there are at most $C(1+s)^{d-1}$ sites $z$
with $\dist(z,w)=s$, and by the proof of Lemma~\ref{lem:field} at most
$C_0^{n(s)}$ sets $\mathcal Y(\mathsf p)$ for each $z$. Let $\beta$ be so large that
$x:=C_0\mathfrak p^{3/4}\leq e^{-1}$. With $n(s)\geq2d$ and $n(s)\geq c(1+s)^{\alpha_1}$,
\[
 \sum_{s>u}C(1+s)^{d-1}x^{n(s)}
 \leq Cx^{2d}\sum_{s>u}(1+s)^{d-1}e^{-(n(s)-2d)}
 \leq Cx^{2d}e^{-cu^{\alpha_1}} .
\]
For $u=10R_0$ this gives the first bound, since $x^{2d}\leq C\mathfrak p^{3d/2}$, and
for general $u$ it gives the second bound.
\end{proof}

We now divide space into blocks of side length $\mathsf n=\lceil16d\mathrm e\beta\rceil$,
where $\beta$ is so large that $\mathsf n\geq11R_0+M_*+10$. All blocks that we need
lie in a box of $\T$ of side length $o(L)$, and we identify this box, together with
its distances, with a box of $\mathbb Z^d$. For $i\in\mathbb Z^d$ let
\[
 \mathsf Q_i=\mathsf ni+\{0,\ldots,\mathsf n-1\}^d\quad(i\in\mathbb Z^d),\qquad
 \|\mathsf Q_i-\mathsf Q_{i'}\|=\|i-i'\|_\infty .
\]
We call $\|\mathsf Q_i-\mathsf Q_{i'}\|$ the block distance. If it is equal to $k\geq1$, sites of the two
blocks have distance at least $\mathsf n(k-1)$.

There will be two reasons for which we call a block bad. It may contain a site that is not
regular, or a site $z$ such that $\dist(\mathsf b_t(z,u),z)\geq\mathsf n$ for some $u$, with the maps $\mathsf b_t$ of
\eqref{eq:b-def}. For the
second one we define a monotone path of length $\mathsf n$ as a nearest-neighbour path
$(z_0,\ldots,z_{\mathsf n})$ together with distinct points $u_l\in\omega_{\{z_{l-1},z_l\}}$,
$1\leq l\leq\mathsf n$, whose representatives in $[t_0,t_0+b)$ are, for some $t_0$, either
increasing in $l$ or decreasing in $l$. We say that it starts in $\mathsf Q_i$ if
$z_0\in\mathsf Q_i$. Whether there is a monotone path of length $\mathsf n$ that starts in
$\mathsf Q_i$ depends only on the processes of the edges within distance $\mathsf n+1$ of
$\mathsf Q_i$.
We count the possible orders of its points in $[0,b)$. Let $0\leq t_0<b$, let the
representatives in $[t_0,t_0+b)$ be increasing, and let $n'$ be the number of
the $u_l$ in $[t_0,b)$. In $[0,b)$ this means
\[
 u_{n'+1}<\cdots<u_{\mathsf n}<u_1<\cdots<u_{n'} ,
\]
and $n'=0$ and $n'=\mathsf n$ give the same order. Together with the decreasing
case there are at most $2\mathsf n$ orders. For a fixed starting site, fixed
steps and a fixed order, the multivariate Mecke formula of
Section~\ref{sec:ground} gives the expected number $(b/2)^{\mathsf n}/\mathsf n!$ of
tuples $(u_1,\ldots,u_{\mathsf n})$. With $b=2\beta$, $\mathsf n!\geq(\mathsf n/\mathrm e)^{\mathsf n}$ and
$\mathsf n\geq16d\mathrm e\beta$,
\begin{equation}\label{eq:hot}
 \Pp(\text{a monotone path of length }\mathsf n\text{ starts in }\mathsf Q_i)
 \leq\mathsf n^d\cdot(2d)^{\mathsf n}\cdot2\mathsf n\cdot\frac{\beta^{\mathsf n}}{\mathsf n!}
 \leq2\mathsf n^{d+1}\Bigl(\frac{2d\mathrm e\beta}{\mathsf n}\Bigr)^{\mathsf n}
 \leq e^{-c_1\mathsf n}
\end{equation}
with a constant $c_1>0$. A block is bad if a monotone path of length $\mathsf n$
starts in it or if it contains a site that is not regular. A chain of bad
blocks from $\mathsf Q$ is a finite sequence $(\mathsf Q^{(0)},\ldots,\mathsf Q^{(l_*)})$ of bad blocks with
$\mathsf Q^{(0)}=\mathsf Q$ and
$\|\mathsf Q^{(l)}-\mathsf Q^{(l-1)}\|\leq8$ for $1\leq l\leq l_*$. For $\mathsf h>0$ we consider the event
\begin{equation}\label{eq:Ch-def}
 \mathrm{Ch}_t(\mathsf Q,\mathsf h)=\bigl\{\text{there is a chain }(\mathsf Q^{(0)},\ldots,\mathsf Q^{(l_*)})\text{ of bad blocks from }\mathsf Q
 \text{ with }\|\mathsf Q^{(l_*)}-\mathsf Q\|\geq\mathsf h\bigr\}.
\end{equation}
By definition $\mathrm{Ch}_t(\mathsf Q,\mathsf h)\subseteq\mathrm{Ch}_t(\mathsf Q,\mathsf h')$ for $\mathsf h'\leq\mathsf h$.
Put $\alpha_2=\alpha_1/2$.

\begin{lemma}\label{lem:hit-crossing}
Let $A_0,K_0>0$, let $\beta$ be large depending on $d$, and let $L$ be large
depending on $d,\beta,A_0,K_0$. For every block $\mathsf Q$ and every
$1\leq\mathsf h\leq A_0\Lambda_L^{K_0}$,
\begin{equation}\label{eq:bad-cross}
 \Pp\bigl(\mathrm{Ch}_t(\mathsf Q,\mathsf h)\bigr)
 \leq Ce^{-c\mathsf h^{\alpha_2}}+C(\mathsf n\mathsf h)^dL^{-d},
\end{equation}
with constants $c,C$ that depend only on $d$. The bound is uniform in
$t,D,x,y$.
\end{lemma}

\begin{proof}
The events that different blocks are bad are not independent, since one large component of
$\mathcal O_t$ can be the reason that many blocks are bad. We therefore select from a chain a
few blocks that are bad because of disjoint sets of occupied sites or edges. Let $T'<T$ be block distances such that $T'/T$ is
small. A chain with $\|\mathsf Q^{(l_*)}-\mathsf Q^{(0)}\|\geq T$ contains two shorter chains, one from $\mathsf Q^{(0)}$ and one from a
block $\mathsf Q^{(l_0)}$ with $\|\mathsf Q^{(l_0)}-\mathsf Q^{(0)}\|\geq T/2$, and in each of them the first and the last block have
block distance at least $T'$. There are at most $CT^d$ possible blocks $\mathsf Q^{(l_0)}$. For the numbers $T_k$ defined below we
obtain in this way numbers $\mathcal W_k$ with
\[
 \Pp\bigl(\mathrm{Ch}_t(\mathsf Q,T_j)\bigr)\leq\Pp(F_j)+\mathcal W_j,
\]
where $F_j$ is the event defined in Step~1. They satisfy the recursion
$\mathcal W_k\leq CT_k^d\mathcal W_{k-1}^2+C(\mathsf nT_k)^de^{-c(\mathsf nT_k)^{\alpha_1}}$ in \eqref{eq:W-recursion}, and we deduce $\mathcal W_j\leq e^{-AT_j^{\alpha_2}}$ with a constant $A>0$ by induction.

Let
\[
 \Theta_{\rm b}=\Theta^3,\qquad T_k=100\Theta_{\rm b}^k,\qquad U_k=\mathsf nT_k/100\qquad(k\geq0).
\]
In the recursion below $T_k$ is a block distance, and $U_k$ is the largest distance that
certificates may have at the $k$th step. Since $\Theta^\alpha=2$, $\alpha_1=\nu\alpha$ and
$\alpha_2=\alpha_1/2$, we have
\begin{equation}\label{eq:scale-ratio}
 2\Theta_{\rm b}^{\alpha_1-\alpha}=2^{3\nu-2}<1,\qquad
 2\Theta_{\rm b}^{-\alpha_2}=2^{1-3\nu/2}>1 .
\end{equation}
The first inequality will show in Step~3 that certain sets are sparse, and the second one
is needed in Step~4. We assume first that $\mathsf h=T_j$ for some $j\geq0$.

\emph{Step 1.} Let $\mathcal Q_j$ be the set of blocks within block distance $T_j+8$ of
$\mathsf Q$. On $\mathrm{Ch}_t(\mathsf Q,T_j)$ we take a chain of bad blocks from $\mathsf Q$ as in \eqref{eq:Ch-def} and omit all blocks
after the first index $l_*$ with $\|\mathsf Q^{(l_*)}-\mathsf Q\|\geq T_j$. The remaining blocks belong to $\mathcal Q_j$. Let $F_j$
be the event that $\mathrm{Far}_w(U_j)$ occurs for some site $w$ of a block of
$\mathcal Q_j$. These blocks contain at most $C(\mathsf nT_j)^d$ sites, so that by \eqref{eq:remote-failure}
\begin{equation}\label{eq:hit-top}
 \Pp(F_j)\leq C(\mathsf nT_j)^d\bigl(e^{-c(\mathsf nT_j)^{\alpha_1}}+L^{-d}\bigr).
\end{equation}
On $F_j^c$ we choose for every bad block $\mathsf Q'\in\mathcal Q_j$ by a fixed rule an
assignment $\mathsf a(\mathsf Q')$, which is a monotone path event or a certificate. If a monotone path of length $\mathsf n$ starts in $\mathsf Q'$,
then $\mathsf a(\mathsf Q')$ is this event. Otherwise $\mathsf Q'$ contains a site $w$ that is
not regular, and by Lemma~\ref{lem:hit-certificates}(a) with $U=U_j$ the
assignment $\mathsf a(\mathsf Q')$ is a certificate $S$ at $w$ with $S\subseteq\mathcal O_t$. Here
$U_j\leq C_\beta A_0\Lambda_L^{K_0}$, so Lemma~\ref{lem:hit-certificates} applies after
an increase of $A_0$. A certificate of kind (i) has distance $0$.

\emph{Step 2.} For $k\geq0$, a chain of scale $T_k$ is a chain of bad
blocks $\mathcal S=(\mathsf Q^{(0)},\ldots,\mathsf Q^{(l_*)})$ with assignments as in Step~1, such
that $l_*$ is the first index with $\|\mathsf Q^{(l_*)}-\mathsf Q^{(0)}\|\geq T_k$ and all
assigned certificates have distances at most $U_{k+1}$. On $\mathrm{Ch}_t(\mathsf Q,T_j)\setminus F_j$ the
chain of Step~1 has scale $T_j$. The record $\rho(\mathcal S)$ of a chain of scale
$T_k$ is defined by recursion on $k$.
\begin{itemize}
\item If $k=0$, then $\rho(\mathcal S)=\bigl(\mathsf Q^{(0)},\mathsf a(\mathsf Q^{(0)})\bigr)$.
\item Let $k\geq1$. If some $\mathsf a(\mathsf Q^{(l)})$ is a certificate of distance larger
than $U_k$, then $\rho(\mathcal S)=\bigl(\mathsf Q^{(l)},\mathsf a(\mathsf Q^{(l)})\bigr)$ for the smallest
such $l$.
\item Otherwise put
\[
 \begin{aligned}
 l_1&=\min\{l:\|\mathsf Q^{(l)}-\mathsf Q^{(0)}\|\geq T_{k-1}\},\qquad
 l_0=\min\{l:\|\mathsf Q^{(l)}-\mathsf Q^{(0)}\|\geq T_k/2\},\\
 l_2&=\min\{l\geq l_0:\|\mathsf Q^{(l)}-\mathsf Q^{(l_0)}\|\geq T_{k-1}\},
 \end{aligned}
\]
$\mathcal S_1=(\mathsf Q^{(0)},\ldots,\mathsf Q^{(l_1)})$, $\mathcal S_2=(\mathsf Q^{(l_0)},\ldots,\mathsf Q^{(l_2)})$ and
$\rho(\mathcal S)=\bigl(\mathsf Q^{(0)},\mathsf Q^{(l_0)},\rho(\mathcal S_1),\rho(\mathcal S_2)\bigr)$.
\end{itemize}
In the third case $l_2$ exists, since
$\|\mathsf Q^{(l_0)}-\mathsf Q^{(0)}\|<T_k/2+8$ and
$\|\mathsf Q^{(l_*)}-\mathsf Q^{(l_0)}\|>T_k/2-8>T_{k-1}$. All certificates of $\mathcal S$ have
distances at most $U_k$, so $\mathcal S_1$ and $\mathcal S_2$ are chains of scale $T_{k-1}$.
We say that $\rho(\mathcal S)$ splits at scale $T_k$ into the parts $\rho(\mathcal S_1)$ and
$\rho(\mathcal S_2)$. The pairs $(\mathsf Q,\mathsf a(\mathsf Q))$ that occur in $\rho(\mathcal S)$ are its
entries. By induction on $k$, a record of scale $T_k$ has at most $2^k$
entries.

\emph{Step 3.} The support of an entry
$(\mathsf Q',\mathsf a(\mathsf Q'))$ is the set of sites within distance $\mathsf n+1$ of $\mathsf Q'$ if
$\mathsf a(\mathsf Q')$ is a monotone path event, and the certificate $\mathsf a(\mathsf Q')$
otherwise. A monotone path event is determined by the edges with both
endpoints in its support. A certificate of kind (i) at a site of $\mathsf Q'$
lies within distance $11R_0+M_*\leq\mathsf n$ of $\mathsf Q'$, and a certificate of
distance $s\leq U_k$ lies within distance $2U_k$ of $\mathsf Q'$. Let $\rho(\mathcal S)$ split
at scale $T_k$. By the definition of the third case all certificates of its
entries have distances at most $U_k$, so the support of each entry lies within
distance $2U_k+2\mathsf n$ of its block. The blocks of the entries
of $\rho(\mathcal S_1)$ and of $\rho(\mathcal S_2)$ lie within block distance $T_{k-1}+8$ of
$\mathsf Q^{(0)}$ and of $\mathsf Q^{(l_0)}$, and $\|\mathsf Q^{(l_0)}-\mathsf Q^{(0)}\|\geq T_k/2$. Let $\mathsf S_1$ and
$\mathsf S_2$ be the supports of an entry of $\rho(\mathcal S_1)$ and of an entry of $\rho(\mathcal S_2)$. With $U_k=\mathsf nT_k/100$, $T_{k-1}=T_k/\Theta_{\rm b}$ and $T_k\geq100\Theta_{\rm b}$ we get
for all $w_1\in\mathsf S_1$ and $w_2\in\mathsf S_2$
\begin{equation}\label{eq:parts-apart}
 \dist(w_1,w_2)\geq
 \mathsf n\bigl(T_k/2-2(T_{k-1}+8)-1\bigr)-2(2U_k+2\mathsf n)\geq\mathsf nT_k/4 .
\end{equation}
By induction on $k$ it follows that the certificates of different entries of a record are disjoint sets of sites, and
that the monotone path events of different entries depend on disjoint sets of edges.

Let $\rho$ be a record of scale $T_k$ with the entries $(\mathsf Q_i,\mathsf a_i)$, $i\in I$, where $|I|\leq2^k$. Recall that
$\mathsf a_i$ is either a monotone path event or a certificate, and that a certificate is a finite set of sites. We define the set
\[
 \mathcal C(\rho)=\bigcup\{\mathsf a_i:\ i\in I,\ \mathsf a_i\text{ is a certificate}\}\subseteq\T .
\]
The distances of the certificates in $\rho$ are at most $U_{k+1}$, and hence each of them has at most
$C(\mathsf nT_{k+1})^{\alpha_1}$ sites. This implies
\begin{equation}\label{eq:record-size}
 |\mathcal C(\rho)|\leq C2^k(\mathsf nT_{k+1})^{\alpha_1}.
\end{equation}
We claim that $\mathcal C(\rho)$ is sparse.
Let $B$ be a ball of radius $\varrho$ that meets $\mathcal C(\rho)$, and consider the sub-records of $\rho$, which are
$\rho$, its parts, the parts of its parts, and so on. If neither of two sub-records contains the other, they belong to
different parts of a third one, and their certificates are disjoint. Hence any
two sub-records $\rho'$ with $B\cap\mathcal C(\rho)\subseteq\mathcal C(\rho')$ contain one
another, and we take the smallest one. If
$\rho'$ is an entry, then $B\cap\mathcal C(\rho)$ lies in one certificate, which is
sparse. Suppose that $\rho'$ splits at scale $T_{k'}$ with $k'\leq k$. By the minimality of $\rho'$ the
ball $B$ meets the certificates of both parts of $\rho'$, and \eqref{eq:parts-apart} shows
$2\varrho\geq\mathsf nT_{k'}/4$. For large $\beta$ it follows from \eqref{eq:record-size} for
$\rho'$ and from \eqref{eq:scale-ratio} that
\[
 \frac{|B\cap\mathcal C(\rho)|}{(1+\varrho)^\alpha}
 \leq\frac{C2^{k'}(\mathsf nT_{k'+1})^{\alpha_1}}{(1+\mathsf nT_{k'}/8)^\alpha}
 \leq C\mathsf n^{\alpha_1-\alpha}\Theta_{\rm b}^{\alpha_1}(2\Theta_{\rm b}^{\alpha_1-\alpha})^{k'}\leq2d .
\]
This proves the claim. For $k=j$ we have $2^j=\Theta^{\alpha j}=(T_j/100)^{\alpha/3}$, and
\eqref{eq:record-size} becomes $|\mathcal C(\rho)|\leq C_\beta T_j^{\alpha/3+\alpha_1}$, which is
at most $h_L$ since $T_j\leq A_0\Lambda_L^{K_0}$.

\emph{Step 4.} Let $n(\rho)=|\mathcal C(\rho)|$, and let $m(\rho)$ be the number of entries of
$\rho$ that are monotone path events. The weight of $\rho$ is
\[
 \mathsf w(\rho)=\mathfrak p^{3n(\rho)/4}e^{-c_1\mathsf nm(\rho)/4}.
\]
Suppose that there is a chain with record $\rho$. In this case $\mathcal C(\rho)\subseteq\mathcal O_t$, and the $m(\rho)$ monotone
path events among the entries of $\rho$ occur. Since $\mathcal C(\rho)$ is sparse, \eqref{eq:hit-tests} shows
$\Pp(\mathcal C(\rho)\subseteq\mathcal O_t)\leq\mathfrak p^{n(\rho)}$. The monotone path events depend on disjoint sets of edges, and by
\eqref{eq:hot} we have
$\Pp(\text{all of them occur})\leq e^{-c_1\mathsf nm(\rho)}$. With
$\min\{x,y\}\leq x^{3/4}y^{1/4}$ we get
\[
 \Pp(\text{a chain with record }\rho\text{ exists})
 \leq\min\bigl\{\mathfrak p^{n(\rho)},e^{-c_1\mathsf nm(\rho)}\bigr\}\leq\mathsf w(\rho).
\]
If $\rho$ splits into $\rho_1$ and $\rho_2$, then $n(\rho)=n(\rho_1)+n(\rho_2)$ and
$m(\rho)=m(\rho_1)+m(\rho_2)$, and therefore $\mathsf w(\rho)=\mathsf w(\rho_1)\mathsf w(\rho_2)$. Let
\[
 \mathcal W_k=\max_{\mathsf Q'}\sum_{\rho}\mathsf w(\rho),
\]
where the sum is over all possible records of chains of scale $T_k$ from the block $\mathsf Q'$. For $k=0$ the entry is a monotone path event with weight
$e^{-c_1\mathsf n/4}$, or a certificate at one of
the $\mathsf n^d$ sites of $\mathsf Q'$. By Lemma~\ref{lem:hit-certificates}(c),
\[
 \mathcal W_0\leq e^{-c_1\mathsf n/4}+C\mathsf n^d\mathfrak p^{3d/2}\leq C\beta^{-4d/11}.
\]
Let $k\geq1$. In the second case of the recursion the entry consists of a
block within block distance $T_k+8$ of $\mathsf Q'$, a site of this block and a
certificate at this site of distance larger than $U_k$. By
Lemma~\ref{lem:hit-certificates}(c) these entries contribute at most
$C(\mathsf nT_k)^de^{-c(\mathsf nT_k)^{\alpha_1}}$. In the third case
$\rho=(\mathsf Q',\mathsf Q'',\rho_1,\rho_2)$, where $\mathsf Q''$ is one of at most $CT_k^d$ blocks,
and $\rho_1$ and $\rho_2$ are records of chains of scale $T_{k-1}$ from $\mathsf Q'$ and
from $\mathsf Q''$. Since $\mathsf w(\rho)=\mathsf w(\rho_1)\mathsf w(\rho_2)$, these records contribute at most
\[
 \sum_{\mathsf Q''}\Bigl(\sum_{\rho_1}\mathsf w(\rho_1)\Bigr)\Bigl(\sum_{\rho_2}\mathsf w(\rho_2)\Bigr)
 \leq CT_k^d\mathcal W_{k-1}^2 .
\]
Hence
\begin{equation}\label{eq:W-recursion}
 \mathcal W_k\leq C(\mathsf nT_k)^de^{-c(\mathsf nT_k)^{\alpha_1}}+CT_k^d\mathcal W_{k-1}^2 .
\end{equation}
By \eqref{eq:scale-ratio} we have $2\Theta_{\rm b}^{-\alpha_2}-1>0$, and therefore
\[
 \lim_{A\to\infty}\ \sup_{T\geq100}CT^d\exp\bigl(-A(2\Theta_{\rm b}^{-\alpha_2}-1)T^{\alpha_2}\bigr)=0 .
\]
We fix $A>0$, depending only on $d$, such that the supremum is at most $\frac12$. Since $T_k\geq1$ and $\alpha_2<\alpha_1$,
we have $T_k^{\alpha_1}\geq T_k^{\alpha_2}$, and for large $\beta$ and all $k\geq1$
\[
 C(\mathsf nT_k)^de^{-c(\mathsf nT_k)^{\alpha_1}}\leq C'e^{-\frac c2\mathsf n^{\alpha_1}T_k^{\alpha_2}}
 \leq\tfrac12e^{-AT_k^{\alpha_2}},\qquad
 \mathcal W_0\leq C\beta^{-4d/11}\leq e^{-AT_0^{\alpha_2}} .
\] If $\mathcal W_{k-1}\leq e^{-AT_{k-1}^{\alpha_2}}$, then, since $T_{k-1}^{\alpha_2}=\Theta_{\rm b}^{-\alpha_2}T_k^{\alpha_2}$,
\[
 CT_k^d\mathcal W_{k-1}^2\leq CT_k^de^{-2A\Theta_{\rm b}^{-\alpha_2}T_k^{\alpha_2}}
 \leq\tfrac12e^{-AT_k^{\alpha_2}},
\]
and $\mathcal W_k\leq e^{-AT_k^{\alpha_2}}$. Hence $\mathcal W_j\leq e^{-AT_j^{\alpha_2}}$.

\emph{Step 5.} Let first $\mathsf h=T_j$. On $\mathrm{Ch}_t(\mathsf Q,T_j)\setminus F_j$ there is a chain of scale $T_j$ from
$\mathsf Q$, and the sum of the probabilities over its possible records is at most $\mathcal W_j$. With \eqref{eq:hit-top} we get
\[
 \Pp\bigl(\mathrm{Ch}_t(\mathsf Q,T_j)\bigr)\leq\Pp(F_j)+\mathcal W_j
 \leq Ce^{-cT_j^{\alpha_2}}+C(\mathsf nT_j)^dL^{-d}.
\]
Now let $\mathsf h\geq100$, and choose $j$ with $T_j\leq\mathsf h<T_{j+1}=\Theta_{\rm b}T_j$. We have
$\mathrm{Ch}_t(\mathsf Q,\mathsf h)\subseteq\mathrm{Ch}_t(\mathsf Q,T_j)$ and $T_j>\mathsf h/\Theta_{\rm b}$, so that
\[
 \Pp\bigl(\mathrm{Ch}_t(\mathsf Q,\mathsf h)\bigr)
 \leq Ce^{-cT_j^{\alpha_2}}+C(\mathsf nT_j)^dL^{-d}
 \leq Ce^{-c\Theta_{\rm b}^{-\alpha_2}\mathsf h^{\alpha_2}}+C(\mathsf n\mathsf h)^dL^{-d}.
\]
This is \eqref{eq:bad-cross} with $c\,\Theta_{\rm b}^{-\alpha_2}$ in place of $c$. If $\mathsf h<100$, the right side of
\eqref{eq:bad-cross} is at least $Ce^{-c100^{\alpha_2}}$, which is at least one if $C\geq e^{c100^{\alpha_2}}$.
\end{proof}

We apply these lemmas to the sites of $D$ and to the sites $z'_l=\mathsf b_t(z_l,u_l)$ of
Lemma~\ref{lem:hit-path}. Let $2\leq r\leq(\log L)^2$ and
\[
 \ell=\lceil 8\log(2+r)\rceil,\qquad
 u=11R_0+M_*+\lceil \ell^{2/\alpha_1}\rceil,\qquad
 \mathsf h=100+\lceil \ell^{2/\alpha_2}\rceil .
\]
The reason for this choice is that
\[
 2^{-\ell}\leq r^{-3},\qquad
 e^{-cu^{\alpha_1}}+e^{-c\mathsf h^{\alpha_2}}\leq2e^{-c\ell^2}=O(r^{-K})\quad\text{for every }K .
\]
Since $\ell\leq C\Lambda_L$, there are constants $A_0,K_0$ with $\max\{u,\mathsf h\}\leq A_0\Lambda_L^{K_0}$, and we can apply
Lemmas~\ref{lem:hit-certificates} and~\ref{lem:hit-crossing} with $U=u$ and this $\mathsf h$. For fixed $\beta$ we also have
$\mathsf n\mathsf h/r\to0$ as $r\to\infty$. Let $D_t=\{w\in D:\mathrm{Reg}_{R_0}(w,t)\text{ holds}\}$ be the set of the regular sites of $D$.

\begin{lemma}\label{lem:hit-sinks}
Under the assumptions of Proposition~\ref{prop:hit},
$\Pp(|D_t|<M/2)\leq Cr^{-3}$.
\end{lemma}

\begin{proof}
Let $L$ be so large that $\ell\leq M/6$, and let $w_1,\ldots,w_\ell$ be distinct sites of $D$ that are chosen uniformly at random and
independently of $(\omega_e)_e$. We have
\[
 \mathbb P\bigl(w_1,\ldots,w_\ell\notin D_t\bigm|(\omega_e)_e\bigr)=\prod_{i=0}^{\ell-1}\frac{|D\setminus D_t|-i}{M-i} .
\]
If $|D_t|<M/2$, then $|D\setminus D_t|>M/2$, and each factor is at least $(M/2-i)/(M-i)\geq1/3$, since $i\leq M/4$. Taking expectations
we get
\[
 3^{-\ell}\,\Pp(|D_t|<M/2)\leq\mathbb P(w_1,\ldots,w_\ell\notin D_t).
\]
It suffices to bound $\Pp(w_1,\ldots,w_\ell\notin D_t)$ for fixed $w_1,\ldots,w_\ell$.

By \eqref{eq:remote-failure},
\[
 \Pp\Bigl(\bigcup_{i=1}^\ell\mathrm{Far}_{w_i}(u)\Bigr)\leq C\ell\bigl(e^{-cu^{\alpha_1}}+L^{-d}\bigr).
\]
Suppose that none of the events $\mathrm{Far}_{w_i}(u)$ occurs and that no $w_i$ is regular. By
Lemma~\ref{lem:hit-certificates}(a) with $U=u$ there are certificates $S_i$ at $w_i$ with
$S_i\subseteq\mathcal O_t\cap B_{2u}(w_i)$ for $1\leq i\leq\ell$. The sites $w_i$ have mutual
distances at least $g_L=(\log L)^{1/2}$ by \eqref{eq:admissible}, whereas $u=o(g_L)$. The sets
$S_i$ are therefore disjoint, and every ball that meets two of them has radius at least
$(g_L-4u)/2\geq g_L/3$. We show that $S=\bigcup_iS_i$ is sparse. Since each $S_i$ is
sparse, it is enough to consider a ball that meets at least two of the $S_i$. It contains at most
$|S|\leq C\ell(1+u)^{\alpha_1}\leq C\Lambda_L^3=o(g_L^\alpha)$ sites of $S$, which is less than
$2d(1+g_L/3)^\alpha$. In particular $|S|\leq h_L$, and \eqref{eq:hit-tests} yields
$\Pp(S\subseteq\mathcal O_t)\leq\mathfrak p^{|S|}\leq\prod_i\mathfrak p^{3|S_i|/4}$. We sum over
all choices of $S_1,\ldots,S_\ell$. If $\beta$ is so large that $C\mathfrak p^{3d/2}\leq1/6$ in
Lemma~\ref{lem:hit-certificates}(c), we obtain
\[
 \Pp(w_1,\ldots,w_\ell\notin D_t) \leq C\ell(e^{-cu^{\alpha_1}}+L^{-d})+6^{-\ell}.
\]
Hence $\Pp(|D_t|<M/2)\leq2^{-\ell}+C3^\ell\ell(e^{-cu^{\alpha_1}}+L^{-d})$. We have
$2^{-\ell}\leq(2+r)^{-8\log2}\leq r^{-3}$, $3^\ell e^{-cu^{\alpha_1}}\leq3^\ell e^{-c\ell^2}$, and
$3^\ell\ell L^{-d}=o(r^{-3})$ uniformly in $r\leq(\log L)^2$.
\end{proof}

We consider the event
\begin{equation}\label{eq:Et-def}
 E_t=\bigl\{|D_t|\geq M/2\bigr\}\cap\bigcap_{\mathsf Q:\,\mathsf Q\cap B_{3r}(x)\neq\varnothing}\mathrm{Ch}_t(\mathsf Q,\mathsf h)^c .
\end{equation}
Whether $\mathrm{Ch}_t(\mathsf Q,\mathsf h)$ occurs depends only on the blocks at block distance at most $\mathsf h+8$ from $\mathsf Q$.
For the $\mathsf Q$ in \eqref{eq:Et-def} these blocks and the supports in the proof of Lemma~\ref{lem:hit-crossing} lie within distance
$3r+C\mathsf n\mathsf h=o(L)$ of $x$, in one box that we identify with a box of $\mathbb Z^d$. There are at most $C_dr^d$
blocks that meet $B_{3r}(x)$. By
Lemmas~\ref{lem:hit-crossing} and~\ref{lem:hit-sinks}, and since $\mathsf h^{\alpha_2}\geq\ell^2$ and
$r\leq(\log L)^2$, we have
\begin{equation}\label{eq:hit-slice}
 \Pp(E_t^c)\leq Cr^{-3}
       +Cr^d\bigl(e^{-c\mathsf h^{\alpha_2}}+(\mathsf n\mathsf h)^d L^{-d}\bigr)
       \leq C_{d,\beta} r^{-3}.
\end{equation}
The event $E_t$ is determined by $(\omega_e)_e$. Put $w_*=10\mathsf n\mathsf h$.

\begin{lemma}\label{lem:hit-sources}
Let $a>0$ and $\dist(x,y)\geq4r$, and let $E_t$ hold for a time $t\in(0,b)$
that is not the time of a transport. For $r\geq r_0(d,\beta)$ there are
$m\geq cr/w_*$ regular sites $z'_1,\ldots,z'_m\in W_t\setminus D$ with
\[
 v_t(z'_i)\geq e^{-db}a/2,\qquad \dist(z'_i,z'_k)\geq w_*|i-k| .
\]
\end{lemma}

\begin{proof}
Let $\mathcal B^+$ be the set of blocks at block distance at most two from a
bad block. We first show that a nearest-neighbour path
$(\hat z_0,\ldots,\hat z_q)$ in $B_{2r}(x)$ whose sites lie in blocks of $\mathcal B^+$
satisfies
\begin{equation}\label{eq:plus-diam}
 \operatorname{diam}\{\hat z_0,\ldots,\hat z_q\}\leq\mathsf n(2\mathsf h+5)<w_* .
\end{equation}
To each $\hat z_l$ we assign a bad block at block distance at most two from
the block of $\hat z_l$ and call it $\mathsf Q^{(l)}$, $0\leq l\leq q$. For $r\geq3\mathsf n$ the block $\mathsf Q^{(0)}$ meets
$B_{3r}(x)$. The blocks of $\hat z_{l-1}$ and $\hat z_l$ have block distance at most one, so that
$\|\mathsf Q^{(l)}-\mathsf Q^{(l-1)}\|\leq5$. Hence $(\mathsf Q^{(0)},\ldots,\mathsf Q^{(l)})$ is a chain of bad blocks from
$\mathsf Q^{(0)}$ for every $l\leq q$, and on $E_t$ it follows that $\|\mathsf Q^{(l)}-\mathsf Q^{(0)}\|<\mathsf h$. The blocks of
$\hat z_l$ and $\hat z_{l'}$ therefore have block distance less than $2\mathsf h+4$ for all $l,l'\leq q$, and
\eqref{eq:plus-diam} follows.

Let $z$ be a site whose block is not in $\mathcal B^+$, let $(z,u_l)$ be one of the
pairs of Lemma~\ref{lem:hit-path}, and let $z'=\mathsf b_t(z,u_l)$. The inverse
transports in \eqref{eq:b-def} move $z$ along a nearest-neighbour
path, at points of the Poisson processes at decreasing times in an
interval of length less than $b$. This is a monotone path. The block of $z$
is not bad, so the path has fewer than $\mathsf n$ steps. Hence $\dist(z',z)<\mathsf n$,
the block of $z'$ is at block distance at most one from the block of $z$,
the block of $z'$ is not bad, and $z'$ is regular. With \eqref{eq:high-transfer},
\begin{equation}\label{eq:good-move}
 z'\text{ is regular},\qquad\dist(z',z)<\mathsf n,\qquad v_t(z')\geq e^{-db}a/2 .
\end{equation}

The path $z_0=x,\ldots,z_n=y$ of Lemma~\ref{lem:hit-path} reaches distance $2r$
from $x$, since $\dist(x,y)\geq4r$, and its distance from $x$ changes by at
most one at each step. For each integer $i\geq0$ with $(3i+1)w_*\leq2r$ let
\[
 l_i=\min\{l:\dist(z_l,x)=(3i+1)w_*\},\qquad l'_i=\max\{l\leq l_i:\dist(z_l,x)=3iw_*\}
\]
and $\Pi_i=(z_{l'_i},\ldots,z_{l_i})$.
We have $3iw_*\leq\dist(z,x)\leq(3i+1)w_*$ for all sites $z$ of $\Pi_i$, and
$\operatorname{diam}\Pi_i\geq w_*$. By \eqref{eq:plus-diam} the block of at least one site $\hat z_i$ of $\Pi_i$ is not in
$\mathcal B^+$. Let $z'_i$ be the regular site that \eqref{eq:good-move} provides for $\hat z_i$, so that
$\dist(z'_i,\hat z_i)<\mathsf n$ and $v_t(z'_i)\geq e^{-db}a/2$. For $i\neq k$ we get
\[
 \dist(z'_i,z'_k)\geq(3|i-k|-1)w_*-2\mathsf n\geq|i-k|w_* .
\]
The condition $(3i+1)w_*\leq2r$ holds for at least $cr/w_*$ values of $i$, since $w_*=o(r)$.
\end{proof}

\begin{proof}[Proof of the second inequality in \eqref{eq:point-hit}]
Let $r\geq r_0(d,\beta)$, fix $(\omega_e)_e$ and a time $t$ as in
Lemma~\ref{lem:hit-sources}, and let $a>0$. The sites $z'_i$ and the sites of
$D_t$ are available and regular at scale $R_0$. Lemma~\ref{lem:routing} provides a probability measure $\lambda$ on $W_t$ and for each of
these sites $z$ a vector field $\Gamma_z$ on $W_t$ with $\divg\Gamma_z=\delta_z-\lambda$. Since $\kappa\geq\kappa_0$, any two of these vector fields satisfy
\[
 \sum_e |\Gamma_z(e)\Gamma_w(e)|\leq C_d(1+\dist(z,w))^{-\kappa_0}
\]
by Corollary~\ref{cor:overlap}. Let
\[
 J_+=\frac1m\sum_{i=1}^m \Gamma_{z'_i},\qquad
 J_-=\frac1{|D_t|}\sum_{w\in D_t} \Gamma_w,\qquad J=J_+-J_- .
\]
Since $\divg J_+$ and $\divg J_-$ both contain $-\lambda$, we have
\[
 \divg J=\frac1m\sum_{i=1}^m\delta_{z'_i}-\frac1{|D_t|}\sum_{w\in D_t}\delta_w .
\]
We estimate $J_+$ with $\dist(z'_i,z'_k)\geq w_*|i-k|$ and $\kappa_0<1$,
\[
 \|J_+\|_2^2
 \leq \frac{C_d}m+\frac{2C_d}{m}\sum_{k=1}^{m-1}(kw_*)^{-\kappa_0}
 \leq C_d\bigl(m^{-1}+(mw_*)^{-\kappa_0}\bigr)
 \leq C_{d,\beta} r^{-\kappa_0},
\]
where we used $mw_*\geq cr$ and $m^{-1}\leq Cw_*/r\leq C_\beta(\log(2+r))^{2/\alpha_2}/r$. For $J_-$ we use $|D_t|\geq M/2$ and the last
condition in \eqref{eq:admissible},
\[
 \|J_-\|_2^2\leq \frac{C_d}{|D_t|^2}\sum_{z\in D_t}
 \Bigl(1+\sum_{w\in D\setminus\{z\}}(1+\dist(z,w))^{-\kappa_0}\Bigr)
 \leq\frac{4C_d}{M}.
\]
With $Q=C_{d,\beta}(r^{-\kappa_0}+M^{-1})$ the two bounds give $\|J\|_2^2\leq2\|J_+\|_2^2+2\|J_-\|_2^2\leq Q$.

Now we take the scalar product of $\divg J$ and $v_t$. Since $v_t=0$ on $D$, only the sites $z'_i$ contribute, and on $E_t$ we have $v_t(z'_i)\geq e^{-db}a/2$ for each of
them. By \eqref{eq:ibp} and the Cauchy-Schwarz inequality
\[
 \frac{e^{-db}a}{2}\leq\frac1m\sum_{i=1}^m v_t(z'_i)
   =\langle \divg J,v_t\rangle
   \leq \|J\|_2\sqrt{2\mathcal D_t(v_t)}
   \leq \sqrt{2Q\mathcal D_t(v_t)} .
\]
Hence $a^2\leq8e^{2db}Q\,\mathcal D_t(v_t)$ on $E_t$, and since $a\leq1$ we have for $a>0$
\[
 a\leq\frac{8e^{2db}Q}a\,\mathcal D_t(v_t)+\ind_{E_t^c}
\]
for all $t\in(0,b)$ outside the finite set of the times of transports. For fixed $(\omega_e)_e$ the indicator $\ind_{E_t^c}$ depends on $t$ only through
$\mathcal O_t$ and is therefore piecewise constant. We integrate over $t\in(0,b)$, divide by $b$ and use \eqref{eq:truncated-energy},
\[
 a\leq\frac{8e^{2db}Q}{ab}\int_0^b\mathcal D_t(v_t)\,\mathrm dt+\frac1b\int_0^b\ind_{E_t^c}\,\mathrm dt
 \leq\frac{8e^{2db}}bQ+\frac1b\int_0^b\ind_{E_t^c}\,\mathrm dt .
\]
This is also true for $a=0$. By \eqref{eq:hit-slice} we obtain
\[
 \Ee a\leq\frac{8e^{2db}}bQ+\frac1b\int_0^b\Pp(E_t^c)\,\mathrm dt\leq C_{d,\beta}\bigl(Q+r^{-3}\bigr)
 \leq C_{d,\beta}\bigl(r^{-\kappa_0}+M^{-1}\bigr),
\]
which is \eqref{eq:point-hit} for $r\geq r_0(d,\beta)$. For $r<r_0(d,\beta)$ the inequality holds if
$C_{d,\beta}\geq r_0(d,\beta)^{\kappa_0}$, because $\Ee a\leq1$.
\end{proof}
\section{Infinite cycles on $\mathbb Z^d$}\label{sec:lattice}
In this section we prove Theorems~\ref{th:lattice} and~\ref{th:finite-constant}. On $\mathbb Z^d$ let $\pi_u$, $u\geq0$, be defined from
the processes $\omega_e$ on $[0,b)$, repeated with period $b$ as in Section~\ref{sec:setting}. For $h\geq1$ let
$Q_h=[-h,h]^d\cap\mathbb Z^d$, let $\partial Q_h$ be the set of sites of $Q_h$ with a neighbour outside $Q_h$, and for a nonempty finite set
$S\subset\mathbb Z^d$ let
\begin{equation}\label{eq:Fh-def}
 F_h(S)=\bigl\{\pi_u(x)\in Q_h\setminus\partial Q_h\text{ for all }u\geq0\text{ and }x\in S\bigr\}.
\end{equation}
In Section~\ref{sec:proof-lattice} we show that $F_h(S)$ increases to $\{S\cap\mathcal I_\beta=\varnothing\}$ as $h\to\infty$ and that
\[
 \mathbb P(F_h(S))\leq(C_d|S|\beta^{-d/2})^{|S|}
\]
with a constant that does not depend on $h$. This gives \eqref{eq:joint}. For the proof of the bound we regard $Q_h$ as a subset of a torus and
choose a translate $D$ of $D_0$ with $D\cap Q_h=\varnothing$. On $F_h(S)$ the loops of all $x\in S$ avoid $D$, and we can apply
\eqref{eq:ground-avoid}.

For Theorem~\ref{th:finite-constant} we need the limit of $\mathbb P(F_h(\{0\}))$ as $h\to\infty$ up to an error $O(\beta^{7/8-d})$. We follow the
proof of Bloch's law in~\cite{Bloch}. By Lemma~\ref{lem:next} we have $\mathbb P(F_h(\{0\}))=\Ee q$, where $q$ is the probability that the
Markov walk from $(0,0)$ returns to $(0,0)$ before it visits $D\cup\partial Q_h$. Let $q_i$ be the probability that this return
takes place after $i$ periods, and let $d_j$ be the probability that the walk is at $0$ after $j$ periods and has not visited
$D\cup\partial Q_h$ before. With $d_0=1$ and $q=\sum_{i\geq1}q_i$ we have
\[
 d_j=\sum_{i=1}^jq_i\,d_{j-i}\quad(j\geq1),\qquad\text{and hence}\qquad
 \sum_{j\geq1}d_j=q\sum_{j\geq0}d_j=\frac q{1-q} .
\]
In Section~\ref{sec:proof-finite} we derive a version of this identity in which the sum is over $j\leq H$, where $H=\lceil\beta^{5/4}\rceil$
for $d=3$ and $H=\lceil\beta^2\rceil$ for $d\geq4$. Let $\mu(z)$ be the probability that the walk is at $z$ at time $t$ and has visited neither
$D\cup\partial Q_h$ nor the complement of the ball $B_r(0)$ with $r=\lceil32d\mathrm e\,H\beta\rceil$ before. In Section~\ref{sec:good-times} we define an
event $\mathcal G$ with $\Pp(\mathcal G^c)\leq C\beta^{7/8-d}$ and show that for $\beta^{7/8}\leq t\leq2H\beta$
\[
 \sup_z\mu(z)\leq Ct^{-d/2}\ \text{ on }\mathcal G,\qquad
 \Ee\Bigl[\ind_{\mathcal G}\sum_z|\mu(z)-p_{t/2}(z)|\Bigr]\leq C\beta^{-d/2}\bigl(\beta^{7/8}+\sqrt t\,(\log\beta)^d\bigr).
\]
By the Markov property $d_j$ is a scalar product of two such functions $\mu$ with $t=j\beta$, up to an error whose expectation is at most
$Ce^{-c\beta}$, while
$p_{j\beta}(0)=\sum_zp_{j\beta/2}(z)^2$. In Section~\ref{sec:proof-constant} we deduce
\[
 \Ee\Bigl[\ind_{\mathcal G}\sum_{j=1}^H|d_j-p_{j\beta}(0)|\Bigr]\leq C\beta^{7/8-d}
\]
and
\[
 \Ee\Bigl[\ind_{\mathcal G}\sum_{i>H}q_i\Bigr]\leq C\beta^{7/8-d}
\]
for the returns after more than $H$ periods.

\subsection{Proof of Theorem~\ref{th:lattice}}\label{sec:proof-lattice}
Fix $\beta$ as in Proposition~\ref{prop:ground}. Let $S\subset\mathbb Z^d$ be finite and nonempty, put $m=|S|$ and
$F_\beta(S)=\{S\cap\mathcal I_\beta=\varnothing\}$, and let $h$ be so large that $S\subseteq Q_h\setminus\partial Q_h$. We write $F_h$ for
the event $F_h(S)$ in \eqref{eq:Fh-def}. Up to a null set,
\begin{equation}\label{eq:exhaust}
 F_h\uparrow F_\beta(S)\qquad(h\to\infty).
\end{equation}
For the proof note that $\pi_{kb+u}(x)=\pi_u(\pi^k(x))$ for $k\geq0$ and $u\in[0,b)$.
On $F_h$ we have $\pi^k(x)\in Q_h$ for all $k\geq0$ and $x\in S$. Since $Q_h$ is
finite, $\pi^k(x)=\pi^{k'}(x)$ for some $k<k'$, and $\pi^{k'-k}(x)=x$ because
$\pi$ is a bijection. Hence $F_h\subseteq F_\beta(S)$. On $F_\beta(S)$,
\[
 \{\pi_u(x):u\geq0\}=\bigcup_{0\leq k<n_x(\pi)}\{\pi_u(\pi^k(x)):u\in[0,b)\}\qquad(x\in S),
\]
a finite union of sets that are almost surely finite. Hence these sets lie
in $Q_h\setminus\partial Q_h$ for large $h$, and \eqref{eq:exhaust} follows.

Let $L>2h+2$. We identify $Q_h$ with its image in $\T$ and use the same
processes $\omega_e$ for the edges with both endpoints in $Q_h$ on $\mathbb Z^d$ and on
$\T$. Every edge at a site of $Q_h\setminus\partial Q_h$ has both endpoints in
$Q_h$. For $x\in S$ the paths $u\mapsto\pi_u(x)$ on $\mathbb Z^d$ and on $\T$
therefore agree up to the first time at which they reach $\partial Q_h$.
Hence $F_h$ is the same event on $\mathbb Z^d$ and on $\T$, and on $F_h$ the loops
$\mathcal L(x,0)$, $x\in S$, on $\T$ lie in $(Q_h\setminus\partial Q_h)\times\mathbb T_b$.

We have $M=O_d(\log L)$ and $N=L^d$. For large $L$ this implies
\[
 \bigl|\{z\in\T:(D_0+z)\cap Q_h\neq\varnothing\}\bigr|\leq|D_0|\,|Q_h|=M|Q_h|<N ,
\]
and hence there is a translate $D$ of $D_0$ with $D\cap Q_h=\varnothing$. On $F_h$ we have
$\mathcal L(x,0)\cap(D\times\mathbb T_b)=\varnothing$ for all $x\in S$. By \eqref{eq:ground-avoid} with $A=S$, $t_0=0$,
$E=D\times\mathbb T_b$ and $\mathcal Q=\{k\mathfrak p^{4d}:k\geq0,\ k\mathfrak p^{4d}<b\}$ we get
\[
 \mathbb P(F_h)\leq(C_dms^{-d/2})^m
\]
with $s=b/5$ from Section~\ref{sec:ground}. The right side does not depend on $h$. Letting $h\to\infty$ in
\eqref{eq:exhaust} we obtain \eqref{eq:joint} after changing $C_d$. With $S=\{0\}$
we obtain the upper bound in \eqref{eq:fixed-point}. For the original
Poisson processes of rate one, without time doubling and periodic
repetition, $(\pi_t(0))_{t\geq0}$ is the walk with transition probabilities
$p_t$, so
$\mathbb P(\pi(0)=0)=p_\beta(0)$, and $\pi(0)=0$ implies $n_0(\pi)=1$. This gives the
lower bound in \eqref{eq:fixed-point}.

After increasing the lower threshold on $\beta$ we have
$\rho_\beta\geq1-C_d\beta^{-d/2}>0$. For $y\in\mathbb Z^d$ let $\theta_y$ act on
$\omega=(\omega_e)_e$ by $(\theta_y\omega)_e=\omega_{e+y}$. We have
$\ind_{\{n_{x+y}(\pi)=\infty\}}(\omega)=\ind_{\{n_x(\pi)=\infty\}}(\theta_y\omega)$. The processes $\omega_e$
of different edges are independent and identically distributed, so the
action $(\theta_y)_{y\in\mathbb Z^d}$ is ergodic. By the ergodic theorem for this action
\[
 \lim_{h\to\infty}\frac1{|Q_h|}\sum_{x\in Q_h}\ind_{\{n_x(\pi)=\infty\}}=\rho_\beta
 \qquad\text{almost surely},
\]
and in particular $\pi$ has an infinite cycle almost surely. This completes the proof of
Theorem~\ref{th:lattice}.

\subsection{Reduction to a Markov walk}\label{sec:proof-finite}
In the rest of this section $a=d/2$.

We begin with the asymptotic behaviour of $p_t(0)$. Let $\langle\mathbf k,z\rangle=\sum_i\mathbf k_iz_i$ and $|\mathbf k|^2=\sum_i\mathbf k_i^2$. The
transition probabilities of the simple random walk are
\[
 p_t(z)=(2\pi)^{-d}\int_{[-\pi,\pi]^d}e^{\mathrm i\langle\mathbf k,z\rangle-t\varphi(\mathbf k)}\,\mathrm d\mathbf k,
 \qquad \varphi(\mathbf k)=2\sum_{i=1}^d(1-\cos\mathbf k_i)\geq c|\mathbf k|^2 ,
\]
and hence
\[
 \sup_zp_t(z)\leq(2\pi)^{-d}\int_{\mathbb R^d}e^{-ct|\mathbf k|^2}\,\mathrm d\mathbf k=Ct^{-a},\qquad
 p_t(0)=(2\pi)^{-d}t^{-a}\int_{[-\pi\sqrt t,\pi\sqrt t]^d}e^{-t\varphi(\mathbf k'/\sqrt t)}\,\mathrm d\mathbf k',
\]
where we substituted $\mathbf k=\mathbf k'/\sqrt t$. From $x^2/2-x^4/24\leq1-\cos x\leq x^2/2$ we get
$0\leq|\mathbf k'|^2-t\varphi(\mathbf k'/\sqrt t)\leq|\mathbf k'|^4/(12t)$. Since $t\varphi(\mathbf k'/\sqrt t)\geq c|\mathbf k'|^2$ for
$\max_i|\mathbf k'_i|\leq\pi\sqrt t$, it follows that
\[
 \bigl|e^{-t\varphi(\mathbf k'/\sqrt t)}-e^{-|\mathbf k'|^2}\bigr|\leq Ct^{-1}|\mathbf k'|^4e^{-c|\mathbf k'|^2}.
\]
With $\int_{\mathbb R^d}e^{-|\mathbf k'|^2}\mathrm d\mathbf k'=\pi^{a}$ and
$\int_{\max_i|\mathbf k'_i|>\pi\sqrt t}e^{-|\mathbf k'|^2}\mathrm d\mathbf k'\leq Ce^{-ct}$
we obtain
\begin{equation}\label{eq:heat-zero}
 p_t(0)=(2\pi)^{-d}t^{-a}\bigl(\pi^a+O_d(t^{-1})\bigr)=(4\pi t)^{-a}+O_d(t^{-a-1})
 \qquad(t\geq1).
\end{equation}

Now we express the return to the origin through the Markov walk.
With $b=2\beta$ and $s=b/5$ put $\varepsilon=\beta^{7/8-a}$ and
\[
 H=\begin{cases}\lceil\beta^{5/4}\rceil & d=3,\\
                 \lceil\beta^2\rceil & d\geq4,\end{cases}
 \qquad r=\lceil 16d\mathrm e\,Hb\rceil .
\]
In the rest of this section all constants depend only on $d$. We use \eqref{eq:exhaust} with $S=\{0\}$
and fix $h>2r+2$. Let $L>2h+2$ be so large that Proposition~\ref{prop:ground}
and Lemma~\ref{lem:routing} hold at the scales $R=\lceil8d\mathrm e\,s\rceil$
and $r$, and that
\[
 M\geq(Hb)^{a-1},\qquad L^{-d}\leq\beta^{-2d},\qquad M|Q_h|<L^d .
\]
The number $H$ of periods is chosen such that $H^{1-a}\leq\varepsilon$ and
$\sum_{j>H}p_{j\beta}(0)\leq C\beta^{-a}\varepsilon$, see the end of the proof. For
$d=3$ we have $H^{1-a}=H^{-1/2}\leq\beta^{-5/8}=\varepsilon$. The exponents $7/8$ and $5/4$ are obtained as follows. In
Section~\ref{sec:good-times} we construct the Markov walk and a simple random walk from the same Poisson points, choose a
time $u_*$ and show that $\mathbb P(\text{the two walks differ before the time }u_*)\leq Cu_*\beta^{-a}$. For $t\geq u_*$ we use
that the transition probabilities of the Markov walk are at most $Ct^{-a}$ on an event $\mathcal G$, see \eqref{eq:finite-G} and
\eqref{eq:finite-sup}. Up to constants the three main errors are
\[
 u_*\beta^{-a}\cdot\beta^{-a},\qquad \frac{\beta}{u_*}(H\beta)^d\beta^{-d^2},\qquad \beta^{-a}H^{1-a} .
\]
The first one bounds the product of $\mathbb P(\text{the two walks differ before the time }u_*)$ and $\sup_zp_\beta(z)$, the second one
$\Pp(\mathcal G^c)$, and the third one $\sum_{j>H}p_{j\beta}(0)$. For $d=3$ the choice $u_*=\beta^{7/8}$, $H=\beta^{5/4}$ makes all of
them equal to $\beta^{7/8-3}$. For $d\geq4$ we take the same $u_*$ and $H=\beta^2$, and the last two errors are at most $\beta^{7/8-d}$. The radius $r$ is chosen such that $\Ee\,\widetilde{\mathbb P}(\tau_{\rm out}\leq Hb)\leq Ce^{-c\beta}$, where $\tau_{\rm out}$ is the
first time at which the Markov walk from $(0,0)$ is outside $B_r(0)$, see \eqref{eq:finite-exit}. The first two conditions
on $L$ give $M^{-1}\leq(Hb)^{1-a}$ and $L^{-d}\leq\beta^{-a}\varepsilon$, and the
third is used for the choice of $D$. We identify $Q_h$ with its image
in $\T$. As in the proof of Theorem~\ref{th:lattice} there is a translate $D$ of $D_0$ with $D\cap Q_h=\varnothing$, and we fix such a $D$.

Put $D^\dagger=D\cup\partial Q_h$. We apply Sections~\ref{sec:setting} and~\ref{sec:markov} with
\[
 \Lambda_E=D^\dagger,\qquad E'=\varnothing,\qquad T=\{(0,0)\},\qquad
 P=(D^\dagger\times\mathbb T_b)\cup\{(0,0)\},
\]
and condition on $\mathcal R$. Let $K(u_1,u_2)$, $U=K(0,b)$ and
$f$ be as in the proof of Proposition~\ref{prop:ground}, with the hitting time
$\tau_{D^\dagger}$ of $D^\dagger\times\mathbb T_b$ in place of $\tau_D$ in the definition of
$K$, $A=\{0\}$ and $t_0=0$. We have $K(0,jb)=U^j$ for
$j\geq1$. Put
\[
 g=f-\delta_0,\qquad q=(U^*f)(0).
\]
By \eqref{eq:f-def}, the number $q=(U^*f)(0)$ is the probability that
the Markov walk from $(0,0)$ is at $0$ at a time $kb$, $k\geq1$, before it
reaches $D^\dagger\times\mathbb T_b$. In other words
$q=\widetilde{\mathbb P}(\widetilde X^{(0,0)}[P]=(0,0))$. On the other hand $X^{(0,0)}[P]=(0,0)$ means that the trajectory from
$(0,0)$ does not visit $D^\dagger\times\mathbb T_b$. A trajectory can leave $Q_h\setminus\partial Q_h$ only through
$\partial Q_h$, and $D\cap Q_h=\varnothing$. It follows that
\[
 \{X^{(0,0)}[P]=(0,0)\}=\bigl\{\mathcal L(0,0)\subseteq(Q_h\setminus\partial Q_h)\times\mathbb T_b\bigr\}.
\]
Since the trajectories on $\mathbb Z^d$ and on $\T$ agree until they reach $\partial Q_h\times\mathbb T_b$, this is the event $F_h$
for $S=\{0\}$. By Lemma~\ref{lem:next}
\[
 \mathbb P(F_h)=\Pp\bigl(X^{(0,0)}[P]=(0,0)\bigr)=\Ee q .
\]

From $U^*f=f$ outside $\{0\}$, $f(0)=1$ and $(U^*f)(0)=q$ we get the equation $f=(1-q)\delta_0+U^*f$. We iterate it $H$
times,
\[
 f=(1-q)\sum_{j=0}^{H-1}(U^*)^j\delta_0+(U^*)^Hf,
\]
and take the value at $0$. With $d_j=(U^j)_{00}$, $B_H=\langle U^H\delta_0,g\rangle$ and $f=\delta_0+g$ the last term is
$\langle U^H\delta_0,f\rangle=d_H+B_H$, and the equation becomes
\[
 q=(1-q)\sum_{j=1}^{H-1}d_j+d_H+B_H .
\]
Letting $H\to\infty$ we recover the renewal identity $q/(1-q)=\sum_{j\geq1}d_j$, in which $\sum_{j\geq1}d_j$ is the expected
number of returns. For finite $H$ we have by \eqref{eq:f-def}
\[
 B_H=\widetilde{\mathbb P}\bigl(\widetilde X_{Hb}\neq0\text{ and }\widetilde X_{kb}=0,\ \tau_{D^\dagger}>kb\text{ for some }k>H\bigr)
\]
for the walk $\widetilde X$ from $(0,0)$. In particular $B_H$ is at least the probability $\sum_{i>H}q_i$ of a first return after more than $H$ periods.
Let $S_H=\sum_{j=1}^Hd_j$ and $P_H=\sum_{j=1}^Hp_{j\beta}(0)$. From $B_H\geq0$ and $0\leq q\leq1$ we
get $(1-q)S_H\leq q\leq S_H+B_H$, that is, the first part of
\begin{equation}\label{eq:finite-bracket}
 \frac{S_H}{1+S_H}\leq q\leq S_H+B_H,\qquad
 |q-P_H|\leq|S_H-P_H|+P_H^2+B_H.
\end{equation}
The second part follows from the first one, because $x\mapsto x/(1+x)$ is $1$-Lipschitz on $[0,\infty)$
and $0\leq x-x/(1+x)\leq x^2$ for $x=P_H$.

We also need upper bounds for $\Pp(B\subseteq\mathcal O_t)$. For a set $P_1$ of points let
$\mathcal O_t(P_1)=\{z\in\T:\mathcal L(z,t)\cap P_1=\varnothing\}$. We have
$\mathcal O_t=\mathcal O_t(P)\subseteq\mathcal O_t(D\times\mathbb T_b)$, since
$D\times\mathbb T_b\subseteq P$. Let $B\subseteq\T$ with $1\leq|B|\leq2d$. The sites of $D$ are never
occupied, and for $B\cap D=\varnothing$ we apply \eqref{eq:ground-avoid} with $E=D\times\mathbb T_b$,
$A=B$, $t_0=t$ and a set of times that contains $t$. In both cases
\begin{equation}\label{eq:finite-obstacles}
 \Pp(B\subseteq\mathcal O_t)\leq(C|B|\beta^{-a})^{|B|} .
\end{equation} For sparse $B$ with $1\leq|B|\leq h_L$,
\eqref{eq:sparse-any} with $P=D\times\mathbb T_b$ and $\mathfrak p=s^{-10/11}$ gives
\begin{equation}\label{eq:finite-sparse}
 \Pp(B\subseteq\mathcal O_t)\leq\Pp\bigl(B\subseteq\mathcal O_t(D\times\mathbb T_b)\bigr)\leq\mathfrak p^{|B|} .
\end{equation} We also use estimates from the proof of Proposition~\ref{prop:ground}
with $\tau_{D^\dagger}$ in place of $\tau_D$. They hold for the following reasons. A
loop that avoids $P$ does not visit $D^\dagger$, so all transports fix the sites of
$D^\dagger$. Hence the functions $K(u_1,u_2)h$ satisfy \eqref{eq:heat-V} with
$V_u=W_{t_u}\setminus D^\dagger$, and they vanish on $D^\dagger$. This equation gives
\eqref{eq:norm-derivative} and \eqref{eq:ground-dissipation}. The bound
\eqref{eq:ground-pair} holds for every vector field and every function on
$W_{t_u}$. We define $\Gamma_D$ and $\bar\delta_u$ in \eqref{eq:sink-energy} with the sites of
$D$ alone. As in the proof of Proposition~\ref{prop:ground}, $\langle\bar\delta_u,K(u_1,u_2)h\rangle=0$, because
$K(u_1,u_2)h$ vanishes on $D^\dagger\supseteq D$.

\subsection{Heat kernel bounds and coupling}\label{sec:good-times}
In this subsection we bound the transition probabilities of the Markov walk by $Ct^{-a}$, see \eqref{eq:finite-sup}, and compare them
with those of a simple random walk, see \eqref{eq:finite-couple}. We call a time $t$ good if $\mathrm{Reg}_r(0,t)$ holds and
$|\{z\in D:\mathrm{Reg}_r(z,t)\}|\geq M/2$, and bad otherwise. Let $z\in\T$. We
estimate the probabilities that the two conditions in \eqref{eq:regular} fail at scale $r$. For the first one,
\eqref{eq:finite-obstacles} and a union bound over $z'$ and over the subsets of $B_{M_*}(z')$ with $2d$ sites yield
\[
 \Pp\bigl(|\mathcal O_t\cap B_{M_*}(z')|\geq2d\text{ for some }z'\in B_{11r}(z)\bigr)\leq Cr^d\beta^{-d^2}.
\]
For the second condition we use \eqref{eq:obstacle-remote} with $u=10r$. This is
possible since the proof of \eqref{eq:obstacle-remote} uses only the bound \eqref{eq:field-interpolate} for
sparse sets with at most $h_L$ sites, which follows for $\mathcal O_t$ from \eqref{eq:finite-sparse}. The number of
$z\in D$ for which $\mathrm{Reg}_r(z,t)$ fails is controlled by Markov's inequality,
\[
 \Pp\bigl(|\{z\in D:\mathrm{Reg}_r(z,t)^c\}|>M/2\bigr)
 \leq\frac2M\sum_{z\in D}\Pp\bigl(\mathrm{Reg}_r(z,t)^c\bigr)
 \leq2\max_{z\in D}\Pp\bigl(\mathrm{Reg}_r(z,t)^c\bigr).
\]
These estimates show that, uniformly in $t$,
\begin{equation}\label{eq:finite-bad}
 \Pp(t\text{ is bad})\leq
 \Delta=C\bigl(r^d\beta^{-d^2}+\exp(-cr^{\alpha_1})+L^{-d}\bigr).
\end{equation}
Here $r\asymp Hb$, so that
\[
 r^d\beta^{-d^2}=
 \begin{cases}
  O(\beta^{-9/4}) & \text{if }d=3,\\
  O(\beta^{-d(d-3)}) & \text{if }d\geq4.
 \end{cases}
\]
Let $u_*=\beta^{7/8}$, write $|I|$ for the Lebesgue measure of a set $I$ of times, and put
\[
 \mathcal G=\bigl\{|\{t\in[0,b):t\text{ is bad}\}|\leq u_*/32\bigr\}.
\]
By Fubini's theorem and \eqref{eq:finite-bad} we have $\Ee|\{t\in[0,b):t\text{ is bad}\}|\leq b\Delta$, and Markov's inequality yields
\begin{equation}\label{eq:finite-G}
 \Pp(\mathcal G^c)\leq\frac{32b\Delta}{u_*}=64\beta^{1/8}\Delta
 \leq C\beta^{7/8-d}=C\beta^{-a}\varepsilon .
\end{equation}
The last inequality holds because $1/8-9/4=7/8-3$ for $d=3$, $1/8-d(d-3)\leq7/8-d$ for $d\geq4$, and $L^{-d}\leq\beta^{-2d}$.

We also need the bad times in longer intervals. Let $I$ be an interval of length $t\geq u_*/2$. For every $v\in[0,b)$ at most
$t/b+1$ elements of $I$ are equal to $v$ modulo $b$. Since $u_*\leq b$ and $u_*\leq2t$, we have on $\mathcal G$
\[
 |\{v\in I:v\bmod b\text{ is bad}\}|\leq\Bigl(\frac tb+1\Bigr)\frac{u_*}{32}\leq\frac t{32}+\frac t{16}\leq\frac t2.
\]

For a matrix $\mathsf A$ let $\|\mathsf A\|_{p\to p'}=\sup\{\|\mathsf Ah\|_{p'}:\|h\|_p\leq1\}$. Let
$\tau_{\rm out}=\inf\{u\geq0:\widetilde X_u\notin B_r(0)\}$ for the Markov walk $\widetilde X$, and for $u_1\leq u_2$ let
\[
 K_r(u_1,u_2)_{z'z}=\widetilde{\mathbb P}\bigl(\widetilde X^{(z,u_1)}_{u_2-u_1}=z',\
 \tau_{D^\dagger}\wedge\tau_{\rm out}>u_2-u_1\bigr).
\]
We show that on $\mathcal G$, for every
time $t_1$ and $u_*/2\leq t\leq Hb$,
\begin{equation}\label{eq:finite-spread}
 \|K_r(t_1,t_1+t)\|_{1\to2}+\|K_r(t_1,t_1+t)^*\|_{1\to2}\leq Ct^{-d/4} .
\end{equation}
We fix a site $y\in B_r(0)$ that is available at the starting time. In forward
time we put $\mathbf w_u=K_r(t_1,t_1+u)\delta_y$ and $t_2=t_1+u$ for $0\leq u\leq t$. In
reverse time we put $\mathbf w_u=K_r(t_1+t-u,t_1+t)^*\delta_y$ and $t_2=t_1+t-u$. We have $\|\mathbf w_u\|_1\leq1$ and
$\mathbf w_u=0$ outside $B_r(0)\setminus D$. Put $v(u)=\|\mathbf w_u\|_2^2$. Let $t_2$ be
good. Lemma~\ref{lem:diffuse} at scale $r$ with $x=0$ gives $\Gamma_{\mathbf w_u}$,
and \eqref{eq:sink-energy} at scale $r$ gives $\Gamma_D$ and a probability measure $\bar\delta$ on $D$ with
$\divg\Gamma_D=\bar\delta-\lambda$. For $\Gamma=\Gamma_{\mathbf w_u}-\|\mathbf w_u\|_1\Gamma_D$ we obtain
\[
 \divg\Gamma=\mathbf w_u-\|\mathbf w_u\|_1\bar\delta,\qquad
 \langle\divg\Gamma,\mathbf w_u\rangle=\|\mathbf w_u\|_2^2=v(u),
\]
because $\mathbf w_u=0$ on $D$. From \eqref{eq:ground-pair}, \eqref{eq:diffuse} and \eqref{eq:sink-energy} we get
\[
 v(u)^2\leq C\bigl(v(u)^{(d-2)/d}+r^{-\kappa}+M^{-1}\bigr)\mathcal D_{t_2}(\mathbf w_u).
\]
We may assume that $v(t)>t^{-a}$. Since $v$ does not increase, we have $v(u)>t^{-a}$ for all $u\leq t$, and with $\kappa>a-1$, $r\geq Hb$ and
$M\geq(Hb)^{a-1}$ this gives
\[
 r^{-\kappa}+M^{-1}\leq2(Hb)^{1-a}\leq2t^{1-a}\leq2v(u)^{(d-2)/d}\qquad(0\leq u\leq t).
\]
Let $I'\subseteq[0,t]$ be the set of all $u$ for which $t_2$ is good and not the time of a transport. We have seen that $|I'|\geq t/2$ on
$\mathcal G$. For $u\in I'$ the last two bounds and \eqref{eq:norm-derivative} yield $v'(u)=-2\mathcal D_{t_2}(\mathbf w_u)\leq-cv(u)^{1+2/d}$, and
hence
\[
 \frac{\mathrm d}{\mathrm du}v(u)^{-2/d}=-\frac2dv(u)^{-1-2/d}v'(u)\geq\frac{2c}d .
\]
Since $v^{-2/d}$ is nondecreasing, integration yields $v(t)^{-2/d}\geq(2c/d)|I'|\geq ct/d$, that is, $v(t)\leq Ct^{-a}$. Hence
$\|\mathbf w_t\|_2^2\leq Ct^{-a}$ for every $y$, which is \eqref{eq:finite-spread}. With $K_r(t_1,t_1+t)=K_r(t_1+t/2,t_1+t)K_r(t_1,t_1+t/2)$ and
$\|\mathsf A\mathsf B\|_{1\to\infty}\leq\|\mathsf A^*\|_{1\to2}\|\mathsf B\|_{1\to2}$ we deduce
\begin{equation}\label{eq:finite-sup}
 \|K_r(t_1,t_1+t)\|_{1\to\infty}\leq Ct^{-a}\qquad(u_*\leq t\leq Hb).
\end{equation}

Next we bound $\widetilde{\mathbb P}(\tau_{\rm out}\leq Hb)$ and the expected number of transports. For the Markov walk from $(0,0)$, in either
direction of time, we claim that
\begin{equation}\label{eq:finite-exit}
 \Ee\,\widetilde{\mathbb P}\bigl(\tau_{\rm out}\leq Hb\bigr)\leq Ce^{-c\beta}.
\end{equation}
As in the proof of \eqref{eq:ground-localise} we count moves. Each move changes the distance from $0$ by at most one, so that the Markov walk makes at least $r$ moves in
$(0,\tau_{\rm out}]$. If $\tau_{\rm out}\leq Hb$, at least one of the $H$ intervals $(kb,(k+1)b]$, $0\leq k<H$, contains
$n=\lfloor r/H\rfloor$ or more of these moves. For this $k$ we have $kb<\tau_{\rm out}$ and therefore
$z=\widetilde X_{kb}\in B_r(0)$. An
interval of length $b$ contains every point of $\omega_e$ modulo $b$ once. The
count in the proof of \eqref{eq:ground-localise} with $n$ in place of $R$ and
$b$ in place of $u$ therefore gives, for fixed $k$ and $z$,
\[
 \Ee\,\widetilde{\mathbb P}\bigl(\text{the walk from }(z,kb)\text{ makes at least }n\text{ moves during }(kb,(k+1)b]\bigr)
 \leq(4d)^n\frac{(b/2)^n}{n!}.
\]
By the Markov property at time $kb$ and the union bound over $k$ and $z$,
\[
 \Ee\,\widetilde{\mathbb P}\bigl(\tau_{\rm out}\leq Hb\bigr)
 \leq H|B_r(0)|(4d)^n\frac{(b/2)^n}{n!}
 \leq H(2r+1)^d\Bigl(\frac{2d\mathrm e\,b}n\Bigr)^n\leq Ce^{-c\beta},
\]
since $n\geq16d\mathrm e\,b-1$.

For an edge $e=\{z,z'\}$ let $N_e$ be the counting measure of the times
$v\in\omega_e+b\mathbb Z_{\geq0}$ at which a transport occurs. We show
\begin{equation}\label{eq:finite-transports}
 \Ee N_e(I)\leq Ct\beta^{-a}\qquad(I\text{ an interval of length }t).
\end{equation}
The transports repeat with period $b$, so it suffices to take $I\subseteq[0,b)$.
If $e$ meets $D^\dagger$, then $N_e(I)=0$, since the sites of $D^\dagger$ are available
at all times. Let $e\cap D^\dagger=\varnothing$. For $v\in[0,b)\setminus\omega_e$ let $\omega^{e,v}$
arise from $\omega=(\omega_{e'})_{e'}$ by adding $v$ to $\omega_e$. A prime denotes an
object defined from $\omega^{e,v}$ in place of $\omega$, such as $\pi'_t$, $X'$,
$\mathcal L'$ and $\mathsf L^{\circ\prime}$. Let $\mathcal T_{e,v}$ be the event that a transport
occurs at $v$ for $\omega^{e,v}$. The Mecke formula
\[
 \Ee\sum_{v\in\omega_e}F(v,\omega)=\frac12\int_0^b\Ee F(v,\omega^{e,v})\,\mathrm dv
 \qquad(F\geq0\text{ measurable}),
\]
with $F(v,\omega)=\ind_I(v)\ind_{\{\text{a transport occurs at }v\}}$, gives
\[
 \Ee N_e(I)=\frac12\int_I\Pp(\mathcal T_{e,v})\,\mathrm dv .
\]
Hence \eqref{eq:finite-transports} follows if $\Pp(\mathcal T_{e,v})\leq C\beta^{-a}$ for all $v$.

Suppose that $\mathcal T_{e,v}$ occurs, and let $x\in\mathsf L^{\circ\prime}$ be the site that crosses $e$ at
time $v$, so that $\pi'_{v-}(x)$ and $\pi'_v(x)$ are the two endpoints of $e$. We follow the trajectory
$X'^p$ from the point $p=(\pi'_v(x),v)$ until it is again at an endpoint of $e$ at the time $v$ modulo $b$. With
$T_e=\{z,z'\}\times\{v\}$ this happens after the time
\[
 u_0=\inf\bigl\{u>0:(X'^p_u,v+u)\in T_e\bigr\}.
\]
The trajectory $X'^p$ is periodic and its points form the loop $\mathcal L'(x,0)$, which does not meet
$D\times\mathbb T_b$. This shows that $u_0$ is finite and that $X'^p$ never visits $D$. We compare $X'^p$ with
the trajectory $X^p$ from $p$ that is defined from $\omega$. After periodic extension $\omega^{e,v}$ has the
additional points $v+kb$, $k\geq0$, on the edge $e$, and otherwise agrees with $\omega$. For $0<kb<u_0$ we have
$X'^p_{kb-}\notin e$, since otherwise $(X'^p_{kb},v+kb)\in T_e$ in contradiction to the definition
of $u_0$. The additional points do not move $X'^p$ before the time $u_0$, and it follows that
$X^p_u=X'^p_u$ for $0\leq u<u_0$. The time coordinate of the points of $T_e$ is $v$. Therefore
$u_0\in b\mathbb Z$, and $v+u_0$ is a point at which $z$ and $z'$ are exchanged. Only this point moves
$X'^p$ at the time $u_0$, and it does not belong to $\omega$. Hence
\[
 X^p_{u_0}=X'^p_{u_0-}\in\{z,z'\}.
\]
Since $z,z'\notin D$, the trajectory $X^p$
visits $T_e$ at the time $u_0$ and does not visit $D\times\mathbb T_b$ during
$[0,u_0]$. Hence
\[
 \mathcal T_{e,v}\subseteq\bigcup_{p\in T_e}
 \bigl\{\tau^+_{T_e}(p)<\tau_{D\times\mathbb T_b}(p)\bigr\}.
\]
By \eqref{eq:ground-return} with $A=\{z,z'\}$, $t_0=v$ added to the set of
times and $E=D\times\mathbb T_b$, we get $\Pp(\mathcal T_{e,v})\leq2b_A\leq C\beta^{-a}$. This proves
\eqref{eq:finite-transports}. The inverse transports in reverse time occur
at the same times, so \eqref{eq:finite-transports} holds for them as well.

Now we couple the Markov walk with the simple random walk. Let $u_*\leq t\leq Hb$, and let $\mu=K_r(0,t)\delta_0$ in forward time
and $\mu=K_r(Hb-t,Hb)^*\delta_0$ in reverse time, extended by zero to $\mathbb Z^d$. We
show that
\begin{equation}\label{eq:finite-couple}
 \Ee\bigl[\ind_{\mathcal G}\|\mu-p_{t/2}\|_1\bigr]
 \leq C\bigl(\beta^{7/8-a}+\sqrt t\,\beta^{-a}(\log\beta)^d\bigr).
\end{equation}
The Markov walk $Z$ and a simple random walk $Y$ will be constructed from the same Poisson processes. We bound the expected number
of times $u\leq t$ at which $Z-Y$ changes, and we show that each of them contributes at most $C(1+t-u)^{-1/2}$ to
$\|\mu-p_{t/2}\|_1$. We consider forward time only, since the proof in reverse time is the same with the inverse transports and with
$-u$ modulo $b$ in place of $u$.

Given $\mathcal R$, let $\widehat\omega_{\mathbf s}$, $\mathbf s\in\{\pm\mathbf e_1,\ldots,\pm\mathbf e_d\}$, be independent Poisson point
processes of rate $1/2$ on $[0,\infty)$ which are also independent of $(\omega_e)_e$. Put $Z_0=Y_0=0$ and
\[
\begin{aligned}
 Y_u&=Y_{u-}+\mathbf s,&\quad Z_u&=\begin{cases}Z_{u-}+\mathbf s & \text{if }Z_{u-}+\mathbf s\in W_u,\\ Z_{u-} & \text{otherwise,}\end{cases}
 &\quad&(u\in\widehat\omega_{\mathbf s}),\\
 Y_u&=Y_{u-},&\quad Z_u&=\mathsf T_u(Z_{u-})&&(u\text{ is the time of a transport}).
\end{aligned}
\]
Between these times $Y$ and $Z$ are constant. The walk $Y$ is independent of $(\omega_e)_e$, and $Y_u$ has the law $p_{u/2}$. The walk $Z$
crosses every edge $\{z,z+\mathbf s\}\subseteq W_u$ at its position $z$ at rate $1/2$ and is moved by the transports. It therefore has the law of
$\widetilde X^{(0,0)}$. Until it leaves $B_r(0)$ we regard $Z$ as a walk on $\mathbb Z^d$. We consider the times
\[
\begin{aligned}
 \mathcal J_1&=\bigcup_{\mathbf s}\bigl\{u\in\widehat\omega_{\mathbf s}:Z_{u-}+\mathbf s\notin W_u\bigr\},\\
 \mathcal J_2&=\bigl\{u:u\text{ is the time of a transport and }\mathsf T_u(Z_{u-})\neq Z_{u-}\bigr\}.
\end{aligned}
\]
Let $\mathcal J=\mathcal J_1\cup\mathcal J_2$. We have
\[
 (Z-Y)_u-(Z-Y)_{u-}\in\{\pm\mathbf e_1,\ldots,\pm\mathbf e_d\}\quad(u\in\mathcal J),\qquad (Z-Y)_u=(Z-Y)_{u-}\quad(u\notin\mathcal J).
\] Put
\[
 \mathsf r(u)=\log\beta\,\sqrt{\max\{u,u_*\}},\qquad
 \sigma=\inf\bigl(\mathcal J\cap[0,u_*]\bigr)\wedge\inf\bigl\{u\leq Hb:\|Z_u\|_\infty>\mathsf r(u)\bigr\}.
\]
The ball $B_{\mathsf r(Hb)+1}(0)$ lies in $B_r(0)$ and does not meet $D^\dagger$. For an interval $I$ let
$J(I)=|\mathcal J\cap[0,\sigma]\cap I|$, and let $\widetilde{\mathbb E}$ be the expectation with
respect to $(\widehat\omega_{\mathbf s})_{\mathbf s}$ for given $\mathcal R$. If $Z_{u-}=z$, the points of $\mathcal J_1$ occur at rate
$\frac12|\{\mathbf s:z+\mathbf s\in\mathcal O_u\}|$, and a point of $\mathcal J_2$ is one of the times that are counted by $N_e$
for the edges $e\ni z$. Hence
\begin{equation}\label{eq:J-rate}
 \widetilde{\mathbb E}J(\mathrm du)\leq\sum_z\widetilde{\mathbb P}(\sigma\geq u,\ Z_{u-}=z)
 \Bigl(\frac12\sum_{\mathbf s}\ind_{\{z+\mathbf s\in\mathcal O_u\}}\,\mathrm du
 +\sum_{e\ni z}N_e(\mathrm du)\Bigr).
\end{equation}
Let $u\leq u_*$. On $\{\sigma\geq u\}$ we have $\mathcal J\cap[0,u)=\varnothing$ and therefore $Z_{u-}=Y_{u-}$. It follows
that
\[
 \widetilde{\mathbb P}(\sigma\geq u,\ Z_{u-}=z)\leq\widetilde{\mathbb P}(Y_{u-}=z)=p_{u/2}(z).
\]
The right side does not depend on $(\omega_e)_e$. With \eqref{eq:J-rate}, \eqref{eq:finite-obstacles} for $|B|=1$ and
\eqref{eq:finite-transports} we get
\begin{equation}\label{eq:early-count}
 \Ee\,\widetilde{\mathbb E}J([0,u_*])\leq\int_0^{u_*}\sum_zp_{u/2}(z)\Bigl(\frac12\sum_{\mathbf s}\Pp(z+\mathbf s\in\mathcal O_u)+2dC\beta^{-a}\Bigr)\mathrm du
 \leq C\beta^{7/8-a}.
\end{equation}
For $u_*<u\leq t$ we show
\begin{equation}\label{eq:discrepancy-intensity}
 \Ee\bigl[\ind_{\mathcal G}\widetilde{\mathbb E}J(\mathrm du)\bigr]
 \leq C(\log\beta)^d\beta^{-a}\,\mathrm du .
\end{equation}
On $\{\sigma\geq u\}$ the walk stays in $B_{\mathsf r(u)}(0)\subseteq B_r(0)\setminus D^\dagger$ before $u$. Since $u$ can be the time of a
transport, we use the matrices $K_r(0,v)$ for $v<u$. From $Z_{u-}=\lim_{v\uparrow u}Z_v$ and \eqref{eq:finite-sup} we get on $\mathcal G$
\[
 \widetilde{\mathbb P}(\sigma\geq u,\ Z_{u-}=z)\leq\ind_{\{z\in B_{\mathsf r(u)}(0)\}}\lim_{v\uparrow u}K_r(0,v)_{z0}
 \leq Cu^{-a}\ind_{\{z\in B_{\mathsf r(u)}(0)\}} .
\]
We insert this into \eqref{eq:J-rate}. The factor $Cu^{-a}$ does not depend on
$(\omega_e)_e$, so \eqref{eq:finite-obstacles}, \eqref{eq:finite-transports} and
$|B_{\mathsf r(u)}(0)|\leq C(\log\beta)^du^a$ give \eqref{eq:discrepancy-intensity}.

Next we bound the probability that $\sigma\leq t$. We show
\begin{equation}\label{eq:tube-exit}
 \Ee\bigl[\ind_{\mathcal G}\widetilde{\mathbb P}(\sigma\leq t)\bigr]
 \leq C\bigl(\beta^{7/8-a}+(\log\beta)^d\sqrt t\,\beta^{-a}\bigr).
\end{equation}
Since $Z-Y$ changes only at the times in $\mathcal J$, by a vector $\pm\mathbf e_k$, we have $\|Z_u-Y_u\|_\infty\leq J([0,u])$ for
$u\leq\sigma$. Consider the events
\[
 \begin{aligned}
 E_1&=\{J([0,u_*])\geq1\},\qquad
 E_2=\{\|Y_u\|_\infty>\mathsf r(u)/2\text{ for some }u\leq t\},\\
 E_3(v)&=\bigl\{J\bigl((u_*,\min\{2v,t\}]\bigr)\geq\tfrac12\log\beta\,\sqrt v\bigr\}\qquad(v=2^iu_*\leq t,\ i\geq0).
 \end{aligned}
\]
Let $\sigma\leq t$, and suppose that $E_1$ and $E_2$ fail. Since $J([0,u_*])=0$, the time $\sigma$ is the first time $u$ with $\|Z_u\|_\infty>\mathsf r(u)$. If
$\sigma<u_*$, then $Z_\sigma=Y_\sigma$ and $\|Y_\sigma\|_\infty>\mathsf r(\sigma)$, which contradicts the
failure of $E_2$. Hence $\sigma\geq u_*$, and $\sigma\in[v,2v]$ for some $v=2^iu_*\leq t$.
Since $E_2$ does not occur, $\|Y_\sigma\|_\infty\leq \mathsf r(\sigma)/2$. We also have
$\mathsf r(\sigma)\geq\log\beta\,\sqrt v$ and get
\[
 J\bigl((u_*,\sigma]\bigr)\geq\|Z_\sigma-Y_\sigma\|_\infty\geq\|Z_\sigma\|_\infty-\|Y_\sigma\|_\infty
 >\frac{\mathsf r(\sigma)}2\geq\tfrac12\log\beta\,\sqrt v ,
\]
that is, $E_3(v)$ occurs. We have shown that
\[
 \{\sigma\leq t\}\subseteq E_1\cup E_2\cup\bigcup_{v}E_3(v).
\]

By Markov's inequality and \eqref{eq:early-count},
$\Ee\widetilde{\mathbb P}(E_1)\leq\Ee\widetilde{\mathbb E}J([0,u_*])\leq C\beta^{7/8-a}$.

We turn to $E_2$. The coordinates $Y^{(k)}$, $1\leq k\leq d$, of $Y$ are random walks on $\mathbb Z$ that jump by $+1$ and by $-1$ at rate $1/2$
each. For $0\leq\lambda\leq1$ the process $\exp(\lambda Y^{(k)}_u-u(\cosh\lambda-1))$ is a martingale and $\cosh\lambda-1\leq\lambda^2$. Doob's maximal inequality with $\lambda=x/(4v)$, and the same argument for $-Y^{(k)}$, yield
\[
 \widetilde{\mathbb P}\Bigl(\max_{u\leq2v}|Y^{(k)}_u|>x\Bigr)\leq2e^{-\lambda x+2v\lambda^2}=2e^{-x^2/(8v)}\qquad(0<x\leq4v).
\]
If $E_2$ occurs, there are $u\leq t$ and $k$ with $|Y^{(k)}_u|>\mathsf r(u)/2$. Let $v=u_*$ for $u\leq2u_*$, and otherwise let $v$ be the number of the form
$2^iu_*$ with $v\leq u<2v$. In both cases $u\leq2v$ and $\mathsf r(u)\geq\log\beta\,\sqrt v$. We can therefore use the last bound with
$x=\tfrac12\log\beta\,\sqrt v$, which is at most $4v$ for large $\beta$, since $v\geq\beta^{7/8}$. In this case $x^2/(8v)=(\log\beta)^2/32$. There are at most
$C\log\beta$ numbers $v=2^iu_*\leq t$, because $t\leq Hb\leq C\beta^3$. Summation over $v$ and $k$ yields for large $\beta$
\[
 \widetilde{\mathbb P}(E_2)\leq C\log\beta\,e^{-(\log\beta)^2/32}\leq C\beta^{-a} .
\]

For the events $E_3(v)$ we use \eqref{eq:discrepancy-intensity} on the interval $(u_*,\min\{2v,t\}]$, which has at most the length $2v$. By Markov's inequality
\[
 \Ee\bigl[\ind_{\mathcal G}\widetilde{\mathbb P}(E_3(v))\bigr]
 \leq\frac{2}{\log\beta\,\sqrt v}\,\Ee\bigl[\ind_{\mathcal G}\widetilde{\mathbb E}J\bigl((u_*,\min\{2v,t\}]\bigr)\bigr]
 \leq C(\log\beta)^{d-1}\sqrt v\,\beta^{-a}.
\]
Writing $v=2^{-i}v_{\max}$ with the largest value $v_{\max}\leq t$, we get
$\sum_v\sqrt v\leq\sqrt t\sum_{i\geq0}2^{-i/2}\leq4\sqrt t$. With the bounds for $E_1$ and $E_2$,
\[
 \Ee\bigl[\ind_{\mathcal G}\widetilde{\mathbb P}(\sigma\leq t)\bigr]
 \leq C\beta^{7/8-a}+C\beta^{-a}+C(\log\beta)^{d-1}\sqrt t\,\beta^{-a},
\]
which proves \eqref{eq:tube-exit}.

We come to the law of $Z_t$. For a function $\Phi$ on $\mathbb Z^d$ with $|\Phi|\leq1$ put
\[
 \Phi_u(z)=\sum_wp_{(t-u)/2}(w)\Phi(z+w)=\widetilde{\mathbb E}\,\Phi(z+Y_{t-u})\qquad(0\leq u\leq t).
\]
The operator $G\varphi(z)=\frac12\sum_{\mathbf s}(\varphi(z+\mathbf s)-\varphi(z))$ is the generator
of $Y$, and hence
\begin{equation}\label{eq:backward-F}
 \partial_u\Phi_u(z)=-\frac12\sum_{\mathbf s}\bigl(\Phi_u(z+\mathbf s)-\Phi_u(z)\bigr).
\end{equation}
Moreover, for $z\in\mathbb Z^d$ and $z'=z+\mathbf e_k$,
\begin{equation}\label{eq:free-gradient}
 |\Phi_u(z)-\Phi_u(z')|\leq C(1+t-u)^{-1/2}.
\end{equation}
To prove this let $\bar p=p_{(t-u)/2}$. We have $\Phi_u(z')=\sum_w\bar p(w-\mathbf e_k)\Phi(z+w)$ and therefore
\[
 |\Phi_u(z)-\Phi_u(z')|\leq\sum_w\bigl|\bar p(w)-\bar p(w-\mathbf e_k)\bigr| .
\]
The right side is the $\ell^1$ distance between the laws of $Y_{t-u}$ and $Y_{t-u}+\mathbf e_k$. The coordinate
$Y^{(k)}_{t-u}$ is a difference $N_1-N_2$ of Poisson variables with mean $(t-u)/2$ such that $N_1$, $N_2$ and the other
coordinates of $Y_{t-u}$ are independent, and it suffices to estimate the $\ell^1$ distance between the laws of $N_1$ and
$N_1+1$. Let $g(n)=\widetilde{\mathbb P}(N_1=n)$ and $g(-1)=0$. We have $g(n)\geq g(n-1)$ if and only if $n\leq(t-u)/2$. With
$n_*=\lfloor(t-u)/2\rfloor$ and Stirling's formula
\[
 \sum_{n\geq0}|g(n)-g(n-1)|=\sum_{n\leq n_*}\bigl(g(n)-g(n-1)\bigr)+\sum_{n>n_*}\bigl(g(n-1)-g(n)\bigr)
 =2g(n_*)\leq C(1+t-u)^{-1/2} .
\]
This proves \eqref{eq:free-gradient}.

For $u\leq t\wedge\sigma$ the walk $Z$ is in $B_{\mathsf r(Hb)+1}(0)\subseteq B_r(0)$, and we regard it
as a walk on $\mathbb Z^d$. For $v\in\widehat\omega_{\mathbf s}$ let
$\mathrm I_v=\Phi_v(Z_{v-}+\mathbf s)-\Phi_v(Z_{v-})$, and for the time $v$ of a transport let
$\mathrm I'_v=\Phi_v(\mathsf T_v(Z_{v-}))-\Phi_v(Z_{v-})$. The function $u\mapsto\Phi_u(Z_u)$ has the jumps
\[
 \Phi_v(Z_v)-\Phi_v(Z_{v-})=\begin{cases}
  \mathrm I_v & \text{if }v\in\bigcup_{\mathbf s}\widehat\omega_{\mathbf s}\setminus\mathcal J_1,\\
  0 & \text{if }v\in\mathcal J_1,\\
  \mathrm I'_v & \text{if $v$ is the time of a transport,}
 \end{cases}
\]
where $\mathrm I'_v=0$ for $v\notin\mathcal J_2$, and between the jumps its derivative is $\partial_v\Phi_v(Z_v)$, which is given by
\eqref{eq:backward-F}. With
\[
 M_u=\sum_{\mathbf s}\sum_{v\in\widehat\omega_{\mathbf s}\cap[0,u]}\mathrm I_v
 -\frac12\int_0^u\sum_{\mathbf s}\bigl(\Phi_v(Z_v+\mathbf s)-\Phi_v(Z_v)\bigr)\,\mathrm dv
\]
this means
\[
 \Phi_u(Z_u)-\Phi_0(0)=M_u-\sum_{v\in\mathcal J_1\cap[0,u]}\mathrm I_v +\sum_{v\in\mathcal J_2\cap[0,u]}\mathrm I'_v\qquad(u\leq t\wedge\sigma).
\]
The summands $\mathrm I_v$ depend only on $v$, $\mathbf s$ and $Z_{v-}$, and $|\mathrm I_v|\leq2$. Since the $\widehat\omega_{\mathbf s}$ are, for given
$\mathcal R$, independent Poisson processes of rate $1/2$, the process $(M_{u\wedge\sigma})_{0\leq u\leq t}$ is a martingale that starts at zero, and
$\widetilde{\mathbb E}M_{t\wedge\sigma}=0$. Each summand of the two other sums is the difference of $\Phi_v$ at two neighbouring sites and is therefore
bounded by $C(1+t-v)^{-1/2}$, see \eqref{eq:free-gradient}. We obtain
\[
 \bigl|\widetilde{\mathbb E}\Phi_{t\wedge\sigma}(Z_{t\wedge\sigma})-\Phi_0(0)\bigr|
 \leq C\,\widetilde{\mathbb E}\int_{[0,t]}(1+t-u)^{-1/2}J(\mathrm du).
\]

We express both terms on the left by $\mu$ and $p_{t/2}$. By definition
\[
 \sum_z\mu(z)\Phi(z)=\widetilde{\mathbb E}\bigl[\Phi(Z_t)\ind_{\{\tau_{D^\dagger}\wedge\tau_{\rm out}>t\}}\bigr],\qquad
 \Phi_0(0)=\sum_zp_{t/2}(z)\Phi(z).
\]
If $\sigma>t$, then $Z_u\in B_{\mathsf r(t)}(0)\subseteq B_r(0)\setminus D^\dagger$ for all $u\leq t$, and
hence $\tau_{D^\dagger}\wedge\tau_{\rm out}>t$. In this case both $\Phi(Z_t)\ind_{\{\tau_{D^\dagger}\wedge\tau_{\rm out}>t\}}$
and $\Phi_{t\wedge\sigma}(Z_{t\wedge\sigma})$ are equal to $\Phi(Z_t)$. Since their absolute values are at most one,
\[
 \Bigl|\sum_z\mu(z)\Phi(z)-\widetilde{\mathbb E}\Phi_{t\wedge\sigma}(Z_{t\wedge\sigma})\Bigr|
 \leq2\widetilde{\mathbb P}(\sigma\leq t),
\]
and therefore
\[
 \Bigl|\sum_z\bigl(\mu(z)-p_{t/2}(z)\bigr)\Phi(z)\Bigr|
 \leq2\widetilde{\mathbb P}(\sigma\leq t)+C\,\widetilde{\mathbb E}\int_{[0,t]}(1+t-u)^{-1/2}J(\mathrm du).
\]
The right side does not depend on $\Phi$, and the supremum of the left side over $|\Phi|\leq1$ is
$\|\mu-p_{t/2}\|_1$. We
have $(1+t-u)^{-1/2}\leq1$ for $u\leq u_*$ and $\int_{u_*}^t(1+t-u)^{-1/2}\,\mathrm du\leq2\sqrt t$.
From \eqref{eq:early-count} and \eqref{eq:discrepancy-intensity} we therefore obtain
\[
 \Ee\bigl[\ind_{\mathcal G}\|\mu-p_{t/2}\|_1\bigr]
 \leq2\,\Ee\bigl[\ind_{\mathcal G}\widetilde{\mathbb P}(\sigma\leq t)\bigr]+C\beta^{7/8-a}+C(\log\beta)^d\beta^{-a}\sqrt t .
\]
In view of \eqref{eq:tube-exit} this proves \eqref{eq:finite-couple}.

\subsection{Proof of Theorem~\ref{th:finite-constant}}\label{sec:proof-constant}
We first estimate $S_H-P_H$. Let $1\leq j\leq H$. We have $K_r(u_1+b,u_2+b)=K_r(u_1,u_2)$ and $Hb-jb/2=jb/2+(H-j)b$. Together with the Markov property at time
$jb/2$ this shows
\[
 K_r(0,jb)=K_r(jb/2,jb)\,K_r(0,jb/2)=K_r(Hb-jb/2,Hb)\,K_r(0,jb/2).
\]
For the simple random walk
$p_{j\beta}(0)=\sum_zp_{j\beta/2}(z)\,p_{j\beta/2}(-z)=\sum_zp_{j\beta/2}(z)^2$ by the Chapman-Kolmogorov
equation and by symmetry. In terms of scalar products,
\[
 K_r(0,jb)_{00}=\bigl\langle K_r(0,jb/2)\delta_0,\ K_r(Hb-jb/2,Hb)^*\delta_0\bigr\rangle,\qquad
 p_{j\beta}(0)=\langle p_{j\beta/2},p_{j\beta/2}\rangle .
\]
Let $\mu^+=K_r(0,jb/2)\delta_0$, $\mu^-=K_r(Hb-jb/2,Hb)^*\delta_0$ and $p=p_{j\beta/2}$. For $t=jb/2=j\beta$ the functions $\mu^+$ and
$\mu^-$ are the functions $\mu$ of \eqref{eq:finite-couple} in forward and in reverse time.
We have $u_*\leq j\beta\leq Hb$. On $\mathcal G$ both of them have sup norm at most
$C(j\beta)^{-a}$ by \eqref{eq:finite-sup}, since $\|\mathsf A\|_{1\to\infty}=\|\mathsf A^*\|_{1\to\infty}$,
and $\|p\|_\infty\leq C(j\beta)^{-a}$. With
\[
 |\langle\mu^+,\mu^-\rangle-\langle p,p\rangle|\leq\|\mu^+-p\|_1\|\mu^-\|_\infty+\|p\|_\infty\|\mu^--p\|_1
\]
and \eqref{eq:finite-couple} we obtain
\[
 \Ee\bigl[\ind_{\mathcal G}|K_r(0,jb)_{00}-p_{j\beta}(0)|\bigr]
 \leq C(j\beta)^{-a}\bigl(\beta^{7/8-a}+\sqrt{j\beta}\,\beta^{-a}(\log\beta)^d\bigr).
\]
The number $d_j=K(0,jb)_{00}$ differs from $K_r(0,jb)_{00}$ by at most
$\widetilde{\mathbb P}(\tau_{\rm out}\leq Hb)$. By \eqref{eq:finite-exit}
\[
 \Ee\bigl[\ind_{\mathcal G}|d_j-p_{j\beta}(0)|\bigr]
 \leq C(j\beta)^{-a}\bigl(\beta^{7/8-a}
     +\sqrt{j\beta}\,\beta^{-a}(\log\beta)^d\bigr)+Ce^{-c\beta}.
\]
It remains to sum over $j\leq H$. The series $\sum_jj^{-a}$ converges because of $a\geq3/2$, and since $H\leq C\beta^2$, we have
$\sum_{j\leq H}j^{1/2-a}\leq\sum_{j\leq H}j^{-1}\leq C\log\beta$. Hence
\begin{equation}\label{eq:finite-sum-error}
 \Ee\bigl[\ind_{\mathcal G}|S_H-P_H|\bigr]
 \leq C\beta^{-a}\bigl(\beta^{7/8-a}+\beta^{1/2-a}(\log\beta)^{d+1}\bigr)+C\beta^2e^{-c\beta}
 \leq C'\beta^{-a}\varepsilon .
\end{equation}
For the second inequality recall that $\varepsilon=\beta^{7/8-a}$, and note that $(\log\beta)^{d+1}\leq\beta^{3/8}$ if $\beta$ is large.

Next we bound the remainder $B_H=\langle U^H\delta_0,g\rangle$, with $g=f-\delta_0$.
For $0\leq u\leq Hb$ put $A_u=K(Hb-u,Hb)^*$. This is the evolution in reverse
time from time $Hb$ to time $Hb-u$, and $A_{jb}=(U^*)^j$ by periodicity. Put
\[
 \bar\Psi(v)=\Ee\bigl[\ind_{\mathcal G}(\|g\|_2^2-\|A_vg\|_2^2)\bigr]\qquad(0\leq v\leq Hb).
\]
By \eqref{eq:ground-dissipation} in reverse time, $\bar\Psi$ is nondecreasing and
\begin{equation}\label{eq:H-dissipation}
 2\,\Ee\Bigl[\ind_{\mathcal G}\int_0^v\mathcal D_{-u}(A_ug)\,\mathrm du\Bigr]\leq\bar\Psi(v),
\end{equation}
where $\mathcal D_{-u}$ is the Dirichlet form at the time $-u$ modulo $b$.

For $0\leq u\leq Hb$ we have $K(0,Hb)=K(Hb-u,Hb)K(0,Hb-u)$, and hence
\begin{equation}\label{eq:BH-u}
 B_H=\langle K(0,Hb)\delta_0,g\rangle=\langle K(0,Hb-u)\delta_0,A_ug\rangle .
\end{equation}
Let $1\leq j\leq\lfloor H/2\rfloor$ and $\mathsf c_j=\Ee[\ind_{\mathcal G}\langle g,A_{jb}\delta_0\rangle]$. We estimate $B_H$ and
$\mathsf c_j$ through averages $v^{-1}\int_0^v\langle w_u,A_ug\rangle\,\mathrm du$, in which $\|w_u\|_2^2$ is bounded by
\eqref{eq:finite-spread} and the integral of $\mathcal D_{-u}(A_ug)$ by \eqref{eq:H-dissipation}. To define the functions $w_u$ let
$b/2\leq t_*\leq Hb$ and $0<v\leq Hb$, and for $0\leq u\leq v$ let either
\[
 w_u=K(0,Hb-u)\delta_0\quad\text{with }Hb-v\geq t_*,\qquad\text{or}\qquad
 w_u=A_{jb+u}\delta_0\quad\text{with }jb\geq t_*,\ jb+v\leq Hb.
\]
In both cases $w_u$ is a function on the available sites at the time $-u$ modulo $b$, and it arises from $\delta_0$ by an
evolution of duration in $[t_*,Hb]$.
We show
\begin{equation}\label{eq:average-backward}
 \frac1v\int_0^v\Ee\bigl[\ind_{\mathcal G}\langle w_u,A_ug\rangle\bigr]\,\mathrm du
 \leq C\Bigl(\Delta+e^{-c\beta}+\sqrt{t_*^{1-a}\bar\Psi(v)/v}\Bigr).
\end{equation}
Let $\nu_u$ be $w_u$ with $K_r$ in place of $K$. Since $0\leq A_ug\leq1$,
\eqref{eq:finite-exit} gives
$\Ee|\langle w_u,A_ug\rangle-\langle\nu_u,A_ug\rangle|\leq Ce^{-c\beta}$. On $\mathcal G$,
\eqref{eq:finite-spread} gives $\|\nu_u\|_2^2\leq Ct_*^{-a}$. Let the time $-u$ be
good. The vector field $\Gamma=\Gamma_{\nu_u}-\|\nu_u\|_1\Gamma_D$ at scale $r$ and time $-u$
satisfies $\divg\Gamma=\nu_u-\|\nu_u\|_1\bar\delta$ with a measure $\bar\delta$ on $D$, so
$\langle\divg\Gamma,A_ug\rangle=\langle\nu_u,A_ug\rangle$, since $A_ug=0$ on $D$. By \eqref{eq:ground-pair}, \eqref{eq:diffuse}, \eqref{eq:sink-energy} and the inequality
$r^{-\kappa}+M^{-1}\leq2(Hb)^{1-a}\leq2t_*^{1-a}$,
\[
 \langle\nu_u,A_ug\rangle^2
 \leq C\bigl(t_*^{1-a}+r^{-\kappa}+M^{-1}\bigr)\mathcal D_{-u}(A_ug)
 \leq C't_*^{1-a}\mathcal D_{-u}(A_ug) .
\]
For all $u$ we have $0\leq\langle\nu_u,A_ug\rangle\leq1$, and $\Pp(-u\text{ is bad})\leq\Delta$ by \eqref{eq:finite-bad}. We use this
for the bad times and the last bound for the good times and obtain
\[
 \frac1v\int_0^v\Ee\bigl[\ind_{\mathcal G}\langle w_u,A_ug\rangle\bigr]\,\mathrm du
 \leq Ce^{-c\beta}+\Delta
 +\frac{(C't_*^{1-a})^{1/2}}v\int_0^v\Ee\bigl[\ind_{\mathcal G}\mathcal D_{-u}(A_ug)^{1/2}\bigr]\,\mathrm du .
\]
The Cauchy-Schwarz inequality in $u$ and in probability bounds the last
term by $(C't_*^{1-a})^{1/2}\bigl(v^{-1}\Ee[\ind_{\mathcal G}\int_0^v\mathcal D_{-u}(A_ug)\,\mathrm du]\bigr)^{1/2}$,
and \eqref{eq:H-dissipation} proves \eqref{eq:average-backward}.

To use \eqref{eq:average-backward} we need an upper bound for $\bar\Psi_j=\bar\Psi(jb)$, $1\leq j\leq\lfloor H/2\rfloor$. From
$f=(1-q)\delta_0+U^*f$ and $f=\delta_0+g$ we get $g-A_bg=A_b\delta_0-q\delta_0$. We apply $A_{ib}=A_b^i$, add over $0\leq i<j$, and get
\[
 g-A_{jb}g=\sum_{i=1}^jA_{ib}\delta_0-q\sum_{i=0}^{j-1}A_{ib}\delta_0 .
\]
Moreover $\|g\|_2^2-\|A_{jb}g\|_2^2=2\langle g,g-A_{jb}g\rangle-\|g-A_{jb}g\|_2^2$. The functions $g$ and $A_{ib}\delta_0$ and the
number $q$ are nonnegative, and hence
\[
 \|g\|_2^2-\|A_{jb}g\|_2^2\leq2\langle g,g-A_{jb}g\rangle\leq2\sum_{i=1}^j\langle g,A_{ib}\delta_0\rangle .
\]
We multiply by $\ind_{\mathcal G}$ and take the expectation,
\begin{equation}\label{eq:Hj-Cj}
 \bar\Psi_j\leq2\sum_{i=1}^j\mathsf c_i .
\end{equation}
On the other hand we can bound $\mathsf c_j$ in terms of $\bar\Psi_j$. Let $w=A_{jb}\delta_0$ and
$0\leq u\leq jb$. By periodicity $A_uw=A_{jb+u}\delta_0$. Since $\|A_uh\|_2\leq\|h\|_2$ for all $h$, the matrix $I-A_u^*A_u$ is positive semidefinite. The
Cauchy-Schwarz inequality for the form $(h,h')\mapsto\langle h,(I-A_u^*A_u)h'\rangle$ and
$\|A_ug\|_2\geq\|A_{jb}g\|_2$ yield
\begin{equation}\label{eq:form-cs}
 |\langle w,g\rangle-\langle A_uw,A_ug\rangle|
 =|\langle w,(I-A_u^*A_u)g\rangle|
 \leq\|w\|_2\bigl(\|g\|_2^2-\|A_{jb}g\|_2^2\bigr)^{1/2}.
\end{equation}
We bound $\|w\|_2$ with the help of the function $w_r$ that is defined as $w$, but with $K_r$ in place
of $K$. From $0\leq w_r\leq w\leq1$ we get
\[
 \|w\|_2^2-\|w_r\|_2^2\leq2\|w-w_r\|_1\leq2\widetilde{\mathbb P}(\tau_{\rm out}\leq Hb),
\]
and hence $\Ee[\ind_{\mathcal G}\|w\|_2^2]\leq C(jb)^{-a}$ by \eqref{eq:finite-spread} and
\eqref{eq:finite-exit}. Now we take the average of \eqref{eq:form-cs} over $u\in[0,jb]$ and the
expectation on $\mathcal G$. By the Cauchy-Schwarz inequality for $\Ee$,
\[
 \mathsf c_j\leq\frac1{jb}\int_0^{jb}\Ee\bigl[\ind_{\mathcal G}\langle A_uw,A_ug\rangle\bigr]\,\mathrm du
 +\bigl(\Ee[\ind_{\mathcal G}\|w\|_2^2]\,\bar\Psi_j\bigr)^{1/2}.
\]
The first term is of the form considered in \eqref{eq:average-backward}, with $v=t_*=jb$ and
$w_u=A_uw=A_{jb+u}\delta_0$. Let $\Delta'=\Delta+e^{-c\beta}$. We conclude that
\[
 \mathsf c_j\leq C\bigl(\Delta'+\sqrt{(jb)^{-a}\bar\Psi_j}\bigr).
\]
We insert this into \eqref{eq:Hj-Cj}. Since $\bar\Psi_i\leq\bar\Psi_j$ for $i\leq j$, we get with $\eta_j=\sum_{i=1}^ji^{-a/2}$
\[
 \bar\Psi_j\leq C\sum_{i=1}^j\bigl(\Delta'+(ib)^{-a/2}\bar\Psi_j^{1/2}\bigr)
 \leq C\bigl(j\Delta'+\beta^{-a/2}\eta_j\bar\Psi_j^{1/2}\bigr).
\]
The product $C\beta^{-a/2}\eta_j\bar\Psi_j^{1/2}$ is at most $\frac12\bar\Psi_j+\frac12C^2\beta^{-a}\eta_j^2$. As $\bar\Psi_j$ is finite, we can subtract $\frac12\bar\Psi_j$ on
both sides and obtain
\[
 \bar\Psi_j\leq C'\bigl(j\Delta'+\beta^{-a}\eta_j^2\bigr).
\]

To estimate $B_H$ we choose $v=\lfloor H/2\rfloor b$, $t_*=Hb-v$ and $w_u=K(0,Hb-u)\delta_0$ in \eqref{eq:average-backward}. By
\eqref{eq:BH-u} we have $\langle w_u,A_ug\rangle=B_H$ for all $u\in[0,v]$, so that the left side of \eqref{eq:average-backward} is
$\Ee[\ind_{\mathcal G}B_H]$. Since $v$ and $t_*$ are of order $H\beta$,
\[
 \frac{t_*^{1-a}}v\leq C(H\beta)^{-a},\qquad
 \bar\Psi(v)=\bar\Psi_{\lfloor H/2\rfloor}\leq C\bigl(H\Delta'+\beta^{-a}\eta_H^2\bigr).
\]
With $\sqrt{x+y}\leq\sqrt x+\sqrt y$ and $\sqrt{(H\beta)^{-a}H\Delta'}\leq\Delta'+\beta^{-a}H^{1-a}$ we get
\[
\begin{aligned}
 \Ee[\ind_{\mathcal G}B_H]
 &\leq C\bigl(\Delta'+\sqrt{(H\beta)^{-a}H\Delta'}+\beta^{-a}H^{-a/2}\eta_H\bigr)\\
 &\leq C'\bigl(\Delta'+\beta^{-a}(H^{1-a}+H^{-a/2}\eta_H)\bigr)
 \leq C''\beta^{-a}\varepsilon .
\end{aligned}
\]
In the last step we used $\Delta'=\Delta+e^{-c\beta}\leq C\beta^{-a}\varepsilon$, see \eqref{eq:finite-G}, and the following bounds. We have
$\eta_H=\sum_{i=1}^Hi^{-d/4}\leq CH^{1/4}$ for $d=3$ and $\eta_H\leq C\log(2H)$ for $d\geq4$, and therefore
\[
 H^{1-a}+H^{-a/2}\eta_H\leq
 \begin{cases}
  H^{-1/2}+CH^{-3/4}H^{1/4}\leq C\beta^{-5/8}=C\varepsilon & \text{if }d=3,\\
  \beta^{2-d}+C\beta^{-a}\log\beta\leq C\varepsilon & \text{if }d\geq4.
 \end{cases}
\]

We can now estimate $\mathbb P(F_h)=\Ee q$. On $\mathcal G$ we use \eqref{eq:finite-bracket}, and on $\mathcal G^c$ we use $0\leq q\leq1$ and
\eqref{eq:finite-G}. Since $P_H=O_d(\beta^{-a})$, we have $P_H^2\leq C\beta^{-2a}\leq C\beta^{-a}\varepsilon$. With \eqref{eq:finite-sum-error}
and the bound for $\Ee[\ind_{\mathcal G}B_H]$ we get
\[
 \bigl|\mathbb P(F_h)-P_H\bigr|
 \leq\Ee\bigl[\ind_{\mathcal G}\bigl(|S_H-P_H|+P_H^2+B_H\bigr)\bigr]+\Pp(\mathcal G^c)
 \leq C\beta^{-a}\varepsilon
\]
uniformly in $h>2r+2$. For $h\to\infty$ we have $\mathbb P(F_h)\to1-\rho_\beta$ by \eqref{eq:exhaust} with
$S=\{0\}$. Moreover
$\sum_{j>H}p_{j\beta}(0)\leq C\beta^{-a}H^{1-a}\leq C\beta^{-a}\varepsilon$, so
\[
 \Bigl|1-\rho_\beta-\sum_{j\geq1}p_{j\beta}(0)\Bigr|\leq C\beta^{-a}\varepsilon=C\beta^{7/8-d}.
\]
By \eqref{eq:heat-zero} we have
$\sum_{j\geq1}p_{j\beta}(0)=(4\pi\beta)^{-a}\zeta(a)+O_d(\beta^{-a-1})$ with the Riemann zeta function
$\zeta$, and \eqref{eq:finite-constant} follows.
\section{Macroscopic cycles on the torus}\label{sec:torus}
In this section we prove Theorems~\ref{th:main} and~\ref{th:pd}. We assume that $d\geq3$ and that $\beta$ is so large that
Propositions~\ref{prop:ground} and~\ref{prop:hit} hold and
$\mathfrak p=(2\beta/5)^{-10/11}<1/2$. We use the original time scale again, that is, $\omega_e$ has
rate one on $[0,\beta]$ and is repeated with period $\beta$. Neither $\pi_L$ nor the order in which a
trajectory visits the sites depends on the time scale, and hence the probabilities
$c_{xy}=c_{xy}(D)$ of \eqref{eq:cxy-def} do not depend on it either. By the trajectory of a site $x$ we now mean the path
$(\pi_t(x))_{0\leq t\leq\beta}$, which is the first period of the trajectory from $(x,0)$ in
Section~\ref{sec:setting}. For a set $D$ of sites put
\[
 \chi_x=\chi_x(D)=\ind_{\{\pi_t(x)\in D\text{ for some }t\in[0,\beta]\}},\qquad
 h_{\mathfrak C}=h_{\mathfrak C}(D)=\sum_{x\in \mathfrak C}\chi_x
\]
for a cycle $\mathfrak C$ of $\pi_L$. We say that $\mathfrak C$ visits $D$ if $h_{\mathfrak C}>0$. Let $A_x=A_x(D)$
be the indicator that the cycle of $x$ visits $D$, and let $F_D$ be the number
of cycles that visit $D$. For a cycle $\mathfrak C$ put $s_{\mathfrak C}=|\mathfrak C|/N$, and for a set $\mathcal A$
of cycles call $\sum_{\mathfrak C\in\mathcal A}s_{\mathfrak C}$ the mass of $\mathcal A$.

By Proposition~\ref{prop:ground} we have $\Ee A_x\geq1-\mathfrak p$ for every admissible set $D$ and every $x\in\T$. In
Section~\ref{sec:weighted-chaining} we show for $K_L=o(N)$ that
\[
 \frac1N\sum_{x\in\T}\Pp\bigl(A_x=1,\ n_x(\pi_L)\leq K_L\bigr)\longrightarrow0,
\]
see Proposition~\ref{prop:counted-small}. For a nonempty set $U$ of sites put $f_U(\mathfrak C)=|\mathfrak C\cap U|/|U|$, so that
$f_{\T}(\mathfrak C)=s_{\mathfrak C}$. We compare the numbers $f_{B_r(z)}(\mathfrak C)$ and $f_{B_r(z')}(\mathfrak C)$ for $r=\lfloor(\log L)^{19/20}\rfloor$ and sites $z,z'$
with $\dist(z,z')\leq(\log L)^{21/20}$, see \eqref{eq:chain-long}, and we deduce from Proposition~\ref{prop:hit} that
\[
 \Ee\sum_{\mathfrak C:h_{\mathfrak C}>0}\frac{f_U(\mathfrak C)^2}{h_{\mathfrak C}}\leq\frac CM
\]
for $U=\T$ and for all balls $U$ of radius $\lfloor(\log L)^{21/20}\rfloor$, see Lemma~\ref{lem:pairs}. In Section~\ref{sec:identify} we replace $D$ by a uniformly chosen translate and show that for every finite set
$S\subset\mathbb Z^d$
\[
 (A_x)_{x\in S}\ \Longrightarrow\ \bigl(\ind_{\{n_x(\pi)=\infty\}}\bigr)_{x\in S}\qquad(L\to\infty).
\]
This is based on Lemma~\ref{lem:common}, and Theorem~\ref{th:main} follows from the two statements. In Section~\ref{sec:pd-extra} we choose $j$
random sites of a ball of radius $\lfloor(\log L)^{19/20}\rfloor$ and a uniform permutation $\tau$ of these sites. By \eqref{eq:chain-bounded}
\[
 \bigl|\mathbb E F(\tau\pi_L)-\Ee F(\pi_L)\bigr|\leq C(\log L)^{-2}
\]
for all functions $F$ of the cycle lengths with $|F|\leq1$. The $j$ sites divide the cycles of $\pi_L$ through them into $j$ arcs with
$Nb_1,\ldots,Nb_j$ sites, and in $\tau\pi_L$ these arcs are joined according to a uniform permutation of $\{1,\ldots,j\}$. We show that
\[
 \mathbb E\sum_{i=1}^j\Bigl(b_i-\frac{\rho_\beta}j\Bigr)^2\longrightarrow0 .
\]
Theorem~\ref{th:pd} follows, since the ordered cycle lengths of a uniform permutation of $\{1,\ldots,j\}$, divided by $j$, converge in law to
$\mathrm{PD}(1)$ as $j\to\infty$.

\subsection{Cycles that visit $D$}\label{sec:weighted-chaining}
Let $D$ be an admissible set, see \eqref{eq:admissible}. The constants in this subsection may
depend on $d$ and $\beta$, but not on the choice of $D$. For a function $\phi$ on $\T$ let
$\mathbb E_z\phi(z)=N^{-1}\sum_{z\in\T}\phi(z)$ be its average. Put
\[
 l=\log L,\qquad r=\lfloor l^{19/20}\rfloor,\qquad
 R=\lfloor l^{21/20}\rfloor,\qquad j_L=\lfloor l^{1/40}\rfloor,\qquad V=|B_r(0)|,
\]
and let $\mathfrak C(x)$ be the cycle of $x$ under $\pi_L$. We shall prove that
\[
 \mathbb P\bigl(A_{z+X}=1,\ |\mathfrak C(z+X)\cap B_r(z)|<|B_r(z)|/j\bigr)\leq \frac Cj
 \qquad(2\leq j\leq j_L),
\]
where $\mathbb P$ is the joint law of $(\omega_e)_e$, a uniform site $z$ of $\T$ and a uniform
$X\in B_R(0)$, all independent, see \eqref{eq:chain-large-rate}.
Outside an event of probability at most $C/j$ we therefore have $A_{z+X}=0$, or $z+X$ lies on one of the at most $j$ cycles $\mathfrak C$ with
$h_{\mathfrak C}>0$ and $|\mathfrak C\cap B_r(z)|\geq|B_r(z)|/j$. The radii are chosen such that
\[
 j_L\,r\log l=o(\log N),\qquad R^{-49/50}\leq\frac CM.
\]
The first relation is needed in the proof of \eqref{eq:chain-terminal}, where the permutation is changed inside $B_{2r}(z)$, and the
second one gives the bound $C/M$ in \eqref{eq:chain-occupation}.

We first average the bound of Proposition~\ref{prop:hit} over balls.
For every integer $2\leq u\leq l^2$, uniformly in $x$ and $z$,
\begin{equation}\label{eq:ballavg}
 \frac1{|B_u(0)|}\sum_{y\in B_u(z)}c_{xy}
 \leq C\Bigl(u^{-49/50}+\frac1M\Bigr).
\end{equation}
Let $k=\dist(x,y)$. For $k<8$ we use $c_{xy}\leq1$. For $8\leq k\leq4u$ we use
\eqref{eq:point-hit} at scale $\lfloor k/4\rfloor\geq2$, and for $k>4u$ at scale $u$.
Since there are at most $C_dk^{d-1}$ sites at distance $k$ from $x$, the terms
$\lfloor k/4\rfloor^{-49/50}$ with $k\leq4u$ contribute at most
$C_d\sum_{k=1}^{4u}k^{d-1-49/50}\leq C_du^{d-49/50}$ to the sum over $y$, and the terms $1/M$ contribute
at most $C|B_u(0)|/M$. This proves \eqref{eq:ballavg}, because $|B_u(0)|=(2u+1)^d$. Now let $u=r$ or
$u=R$. We have $M\asymp l$, $(19/20)(49/50)>3/10$ and $(21/20)(49/50)>1$, and hence
\begin{equation}\label{eq:chain-occupation}
 \sup_{x,z}\frac1V\sum_{y\in B_r(z)}c_{xy}
 \leq C l^{-3/10}=:\epsilon_L,\qquad
 \sup_{x,z}\frac1{|B_R(0)|}\sum_{y\in B_R(z)}c_{xy}
 \leq \frac{C}M .
\end{equation}
The value $3/10$ is not important. We only need that $\epsilon_L(R/r)^2$ in
\eqref{eq:chain-long} and $\epsilon_Lj^2$ in \eqref{eq:G-g} tend to zero, where
$(R/r)^2\leq Cl^{1/5}$ and $j^2\leq l^{1/20}$.

Let $t_z=V^{-1}\sum_{x\in B_r(z)}A_x$ be the fraction of the sites of $B_r(z)$ on cycles that
visit $D$, and let $\bar t_z=\Ee t_z$. By \eqref{eq:ground-avoid} with $A=\{x\}$ and
$E=D\times\mathbb T_b$ we have $\Ee A_x\geq1-\mathfrak p$ for $x\notin D$, and $A_x=1$ for $x\in D$, so
that $1/2<1-\mathfrak p\leq\bar t_z\leq1$. We show
\begin{equation}\label{eq:chain-variance}
 \sup_z\Ee(t_z-\bar t_z)^2\leq C\epsilon_L .
\end{equation}
For this let $x,y\notin D$ be distinct and apply Lemma~\ref{lem:prod} to
$T=\{(x,0),(y,0)\}$ and $E=D\times\mathbb T_b$. Let $Y_x,Y_y$ be the variables of
Section~\ref{sec:setting} for $(x,0),(y,0)$, and put $B_x=1-A_x$, $B_y=1-A_y$.
Lemma~\ref{lem:prod} gives $B_xB_y=Y_xY_y$. A loop that avoids
$D\times\mathbb T_b$ returns to its starting point before $E$, so $B_x\leq Y_x$. Suppose
that $Y_x=1$ and $B_x=0$, and consider the first point of $T$ that the trajectory from $(x,0)$ visits after
time zero. If this were $(x,0)$, then by periodicity the trajectory would never visit $D$, in contradiction to
$B_x=0$. The first point is therefore $(y,0)$, so that $\{Y_x=1,B_x=0\}$ is contained in the event in \eqref{eq:cxy-def}. Hence
$0\leq\Ee(Y_x-B_x)\leq c_{xy}$ and, by symmetry, $0\leq\Ee(Y_y-B_y)\leq c_{yx}$. We write
$\operatorname{Cov}$ for the covariance under $\Pp$. Since
$\Ee[B_xB_y]=\Ee[Y_xY_y]\leq(\Ee Y_x)(\Ee Y_y)$ by Lemma~\ref{lem:prod},
\begin{align*}
 \operatorname{Cov}(A_x,A_y)
 =\operatorname{Cov}(B_x,B_y)
 &\leq(\Ee Y_x)(\Ee Y_y)-(\Ee B_x)(\Ee B_y)\\
 &=\Ee(Y_x-B_x)\,\Ee Y_y+\Ee B_x\,\Ee(Y_y-B_y)
 \leq c_{xy}+c_{yx}.
\end{align*}
For $x\in D$ or $y\in D$ the covariance is zero, because $A_x=1$ for $x\in D$. Summing over ordered pairs in
$B_r(z)$ and using \eqref{eq:chain-occupation} gives
$\Ee(t_z-\bar t_z)^2\leq V^{-1}+2\epsilon_L$, which proves \eqref{eq:chain-variance}.

Next we compare the cycles of $\pi_L$ and of $\tau\pi_L$ for a permutation $\tau$ of $\T$.
For a permutation $\sigma$ of $\T$ and $\chi=(\chi_x)_x$ let $F_D(\sigma,\chi)$ be the
number of cycles of $\sigma$ that contain a site $x$ with $\chi_x=1$. Hence
$F_D=F_D(\pi_L,\chi)$. Put
\[
 \Delta_\tau F_D=F_D(\tau\pi_L,\chi)-F_D(\pi_L,\chi),
\]
where $\chi$ is not changed. Let $U$ be a nonempty set of sites that
contains all sites moved by $\tau$. For $x\in U$ let
$b(x)=\min\{k\geq1:\pi_L^k(x)\in U\}$ and $\sigma_U(x)=\pi_L^{b(x)}(x)$. The arc of
$x$ is the list $(x,\pi_L(x),\ldots,\pi_L^{b(x)-1}(x))$. Let $(w_1,\ldots,w_n)$ be a cycle of $\pi_L$ with $w_1\in U$ and
$\pi_L(w_i)=w_{i+1}$, $w_{n+1}=w_1$. Let $1=i_1<\cdots<i_m\leq n$ be the indices $i$ with
$w_i\in U$, and put $i_{m+1}=n+1$. We have
\[
 \sigma_U(w_{i_k})=w_{i_{k+1}},\qquad
 \text{the arc of }w_{i_k}\text{ is }(w_{i_k},w_{i_k+1},\ldots,w_{i_{k+1}-1})\qquad(1\leq k\leq m).
\]
Hence $\sigma_U$ is a permutation of $U$, and the arcs partition the cycles that
meet $U$. Since $\tau$ fixes the sites outside
$U$,
\begin{equation}\label{eq:arc-rule}
 \tau\pi_L(w)=\pi_L(w)\quad(w\text{ not the last site of an arc}),\qquad
 \tau\pi_L\bigl(\pi_L^{b(x)-1}(x)\bigr)=\tau\sigma_U(x)\quad(x\in U).
\end{equation}
Hence in $\tau\pi_L$ each arc has the same sites, in the same order and with
the same values of $\chi$, and the arc of $x$ is followed by the arc of $\tau\sigma_U(x)$. A cycle
$(x_1,\ldots,x_k)$ of $\tau\sigma_U$ therefore corresponds to the cycle of $\tau\pi_L$
that consists of the arcs of $x_1,\ldots,x_k$ in this order. This is a
bijection between the cycles of $\tau\sigma_U$ and the cycles of $\tau\pi_L$ that
meet $U$, and the cycles that do not meet $U$ do not change.

For a permutation $\sigma$ and distinct sites $x,y$ the cycles of $(x\,y)\sigma$ are
the following. If $x$ and $y$ lie on different cycles $\mathfrak C_1,\mathfrak C_2$ of $\sigma$, then
$\mathfrak C_1\cup \mathfrak C_2$ is a cycle of $(x\,y)\sigma$. If $y=\sigma^k(x)$ with $1\leq k<n_x(\sigma)$, then
\[
 \{x,\sigma(x),\ldots,\sigma^{k-1}(x)\}\quad\text{and}\quad
 \{y,\sigma(y),\ldots,\sigma^{n_x(\sigma)-k-1}(y)\}
\]
are cycles of $(x\,y)\sigma$. All other cycles of $\sigma$ are cycles of $(x\,y)\sigma$.
In the first case we say that $\mathfrak C_1$ and $\mathfrak C_2$ are joined, and in the second case
that the cycle of $x$ is cut. In the first case $F_D((x\,y)\sigma,\chi)-F_D(\sigma,\chi)$ is equal to $-1$ if each of the
cycles $\mathfrak C_1$ and $\mathfrak C_2$ contains a site $w$ with $\chi_w=1$, and equal to $0$ otherwise. In the second case it is $0$ or $1$. A permutation that moves at
most $j$ sites is a product of at most $j$ transpositions, so
$|\Delta_\tau F_D|\leq j$. We also have
\begin{equation}\label{eq:chain-count-moment}
 \Ee F_D^2\leq C M^2 .
\end{equation}
Let $J_y=\sum_{e\ni y}|\omega_e\cap[0,\beta]|$. The set $\{x:\pi_t(x)=y\text{ for some }t\in[0,\beta]\}$ has at most $1+J_y$ elements, and every
cycle that visits $D$ contains an element of one of these sets with $y\in D$. Hence $F_D\leq\sum_{y\in D}(1+J_y)$ and, by the Cauchy-Schwarz
inequality, $F_D^2\leq M\sum_{y\in D}(1+J_y)^2$. Each $J_y$ is Poisson with mean
$2d\beta$, so $\Ee(1+J_y)^2\leq C$.

Now we change the permutation by Poisson points at the end of the period.
Let $1\leq j\leq j_L$, let $\tau$ be a permutation
that moves at most $j$ sites, all in $B_{2r}(0)$, and let $\tau_z$ be its
translate by $z$. We show that $\Ee F_D$ and the expectation of every bounded function of $\pi_L$ change, on average over $z$, by at most
$Cl^{-2}$ if $\pi_L$ is multiplied by $\tau_z$. More generally, let $(u_z)_{z\in\T}$ be deterministic real numbers with $|u_z|\leq4$, and let
$F$ be a real function of a permutation with $|F|\leq1$, which may depend on $L$. We have
\begin{align}
 \Bigl|\mathbb E_z\,u_z\,\Ee\Delta_{\tau_z} F_D\Bigr|&\leq Cl^{-2},\label{eq:chain-terminal}\\
 \Bigl|\mathbb E_z\,u_z\,\Ee\bigl[F(\tau_z\pi_L)-F(\pi_L)\bigr]\Bigr|&\leq Cl^{-2}\label{eq:chain-bounded}
\end{align}
with a constant $C$ that does not depend on $j$, $\tau$, $(u_z)_z$ and $F$. In Section~\ref{sec:pd-extra} the second bound is applied to
functions of the ordered cycle lengths divided by $N$.

The proof is a comparison of two events $G_z$ and $W_z$, which are defined below. Both of them depend only on the Poisson points of the edges with an endpoint in $B_{2r}(z)$ in the last part
$(\beta-l^{-4},\beta]$ of the period, and they satisfy
\[
 \Ee[F(\pi_L)\mid W_z]=\Ee[F(\tau_z\pi_L)\mid G_z],\qquad \Pp(G_z)\geq1-Cl^{-3},\qquad \Pp(W_z)\geq N^{-1/3} .
\]
On $G_z$ the edges near $z$ have no Poisson points in this time interval, and on $W_z$ the product of the corresponding transpositions is $\tau_z$. The average of the left side over $z$ is
\[
 \mathbb E_z\Ee[F(\pi_L)\mid W_z]=\Ee\Bigl[F(\pi_L)\,\mathbb E_z\frac{\ind_{W_z}}{\Pp(W_z)}\Bigr].
\]
The number $\Pp(W_z)$ does not depend on $z$, and the events $W_z$ and $W_{z'}$ are independent if $\dist(z,z')>5r$. For large $L$ the variance of the
average over $z$ is therefore bounded by
\[
 \Ee\Bigl(\mathbb E_z\frac{\ind_{W_z}}{\Pp(W_z)}-1\Bigr)^2\leq\frac{(10r+1)^d}{N\,\Pp(W_0)}\leq N^{-1/2},
\]
and it follows that $|\mathbb E_z\Ee[F(\pi_L)\mid W_z]-\Ee F(\pi_L)|\leq N^{-1/4}$. Together with $\Pp(G_z^c)\leq Cl^{-3}$ this
gives \eqref{eq:chain-bounded} in the case $u_z=1$.

Let $\tau$ be different from the identity. We join each site moved by $\tau$ to $0$ by a shortest
nearest-neighbour path, with at most $2dr$ edges, and let $\Gamma$ be the set
of the sites of these paths. Hence $|\Gamma|\leq1+2djr$. For a path
$y_0,y_1,\ldots,y_t$ of distinct sites with edges $f_i=\{y_{i-1},y_i\}$,
\[
 (f_1)\cdots(f_{t-1})(f_t)(f_{t-1})\cdots(f_1)=(y_0\,y_t).
\]
Two sites moved by $\tau$ are joined by a path of distinct sites of $\Gamma$ with at most
$4dr$ edges, and $\tau$ is a product of at most $j$ transpositions of
sites moved by $\tau$. Hence there are edges $f_1,\ldots,f_k$ with both endpoints in $\Gamma$ and
$k\leq8djr$ such that
\begin{equation}\label{eq:tau-word}
 \tau=(f_k)\cdots(f_2)(f_1).
\end{equation}

Let $\delta=l^{-4}$. Let $\mathcal E(\Gamma)$ be the set of edges with at least one
endpoint in $\Gamma$, and put $b_0=|\mathcal E(\Gamma)|\leq2d|\Gamma|$. For $z\in\T$ put
$\Gamma_z=z+\Gamma$ and $\mathcal E(\Gamma_z)=z+\mathcal E(\Gamma)$. Let
\[
 \mathcal N_z=\bigl\{(e,t):e\in\mathcal E(\Gamma_z),\ t\in\omega_e\cap(\beta-\delta,\beta]\bigr\}
\]
be the Poisson points of these edges in the time interval $(\beta-\delta,\beta]$. Consider the events
\[
 G_z=\{\mathcal N_z=\varnothing\},\qquad
 W_z=\bigl\{\mathcal N_z=\{(z+f_i,t_i):1\leq i\leq k\}\text{ for some }t_1<\cdots<t_k\bigr\}.
\]
Since $\mathcal N_z$ is a Poisson process on $\mathcal E(\Gamma_z)\times(\beta-\delta,\beta]$ whose
intensity measure has mass $b_0\delta$, they have the probabilities
\[
 p_G=\Pp(G_z)=e^{-b_0\delta},\qquad p_W=\Pp(W_z)=e^{-b_0\delta}\,\frac{\delta^k}{k!}.
\]
On $W_z$ the times $t_1<\cdots<t_k$ are determined by $\mathcal N_z$, also if some of the $f_i$ are
equal, and conditionally on $W_z$ the vector $(t_1,\ldots,t_k)$ is uniformly distributed on
$\{\beta-\delta<t_1<\cdots<t_k\leq\beta\}$. It has the same law as the ordered values
$\vartheta_1<\cdots<\vartheta_k$ of $k$ independent uniform variables on $(\beta-\delta,\beta]$. The Poisson points
outside $\mathcal E(\Gamma_z)\times(\beta-\delta,\beta]$ are independent of $\mathcal N_z$. We can therefore pass
from $G_z$ to $W_z$ by adding points. Let $\omega=(\omega_e)_e$ have the law $\Pp(\cdot\mid G_z)$, let
$\vartheta_1<\cdots<\vartheta_k$ be independent of $\omega$, and let $\omega'$ arise from $\omega$ by adding the
point $\vartheta_i$ to the process of the edge $z+f_i$ for $1\leq i\leq k$. The configuration
$\omega'$ has the law $\Pp(\cdot\mid W_z)$.

Let $\pi_t,\chi$ and $\pi'_t,\chi'$ be defined from $\omega$ and $\omega'$. Since $\omega$ has no points on
the edges of $\mathcal E(\Gamma_z)$ during $(\beta-\delta,\beta]$, we have for these times
\[
 \pi_t(x)=\pi_{\beta-\delta}(x)\ \text{ if }\pi_{\beta-\delta}(x)\in\Gamma_z,\qquad
 \pi_t(x)\notin\Gamma_z\ \text{ if }\pi_{\beta-\delta}(x)\notin\Gamma_z .
\]
Both endpoints of the edges $z+f_i$ are in $\Gamma_z$. The added points therefore act only on the
sites with $\pi_{\beta-\delta}(x)\in\Gamma_z$, and by \eqref{eq:tau-word} the product of the added
transpositions is $\tau_z$. In other words, for every site $x$
\[
 \pi'_\beta(x)=
 \begin{cases}
  \pi_\beta(x) & \text{if }\pi_{\beta-\delta}(x)\notin\Gamma_z,\\
  \tau_z(\pi_{\beta-\delta}(x))=\tau_z(\pi_\beta(x)) & \text{if }\pi_{\beta-\delta}(x)\in\Gamma_z .
 \end{cases}
\]
Since $\tau_z$ fixes the sites outside $\Gamma_z$, we get $\pi'_\beta=\tau_z\pi_\beta$. Moreover
$\pi'_t(x)=\pi_t(x)$ if $t\leq\beta-\delta$ or $\pi_{\beta-\delta}(x)\notin\Gamma_z$, and otherwise
$\pi_t(x)$ and $\pi'_t(x)$ lie in $\Gamma_z$ for $t\in(\beta-\delta,\beta]$. Hence $\chi'=\chi$ if
$\Gamma_z\cap D=\varnothing$. Let $f$ be a real function of a permutation of $\T$ and of
$\chi\in\{0,1\}^{\T}$, and let $\mathbb E$ be the expectation for $\omega$ and
$\vartheta_1,\ldots,\vartheta_k$. We get
\begin{equation}\label{eq:chain-coupling}
 \frac{p_G}{p_W}\Ee[\ind_{W_z} f(\pi_L,\chi)]
 =p_G\,\mathbb E f(\pi'_\beta,\chi')
 =p_G\,\mathbb E f(\tau_z\pi_\beta,\chi)
 =\Ee[\ind_{G_z} f(\tau_z\pi_L,\chi)]
\end{equation}
if $\Gamma_z\cap D=\varnothing$, and for every $z$ if $f$ does not depend on $\chi$. The same proof gives \eqref{eq:chain-coupling} for every $\delta\in(0,\beta)$, every finite set $\Gamma$ that contains the sites moved by $\tau$,
and all edges $f_1,\ldots,f_k$ with endpoints in $\Gamma$ that satisfy \eqref{eq:tau-word}, on $\T$ as well as on $\mathbb Z^d$. We shall need this
in Section~\ref{sec:identify}.

We prove \eqref{eq:chain-terminal} and \eqref{eq:chain-bounded}. In \eqref{eq:chain-terminal} we have to omit the sites $z$ with $\Gamma_z\cap D\neq\varnothing$, for which \eqref{eq:chain-coupling} is not available if $f$ depends on $\chi$. Let
\[
 \mathsf Z_D=\{z\in\T:\Gamma_z\cap D\neq\varnothing\}=\{w-y:w\in D,\ y\in\Gamma\},
 \qquad |\mathsf Z_D|\leq M|\Gamma|\leq C_djrM .
\]
For \eqref{eq:chain-terminal} let $\widetilde u_z=u_z\ind_{\{z\notin\mathsf Z_D\}}$. Since
$|\Delta_{\tau_z}F_D|\leq j$,
\[
 \Bigl|\mathbb E_z(u_z-\widetilde u_z)\Ee\Delta_{\tau_z}F_D\Bigr|
 \leq\frac{4j|\mathsf Z_D|}N\leq\frac{C_dj^2rM}N .
\]
For \eqref{eq:chain-bounded} let $\widetilde u_z=u_z$. Put
\[
 \Upsilon_z=\frac{p_G}{p_W}\ind_{W_z}-\ind_{G_z},\qquad
 \bar\Upsilon=\frac1N\sum_{z\in\T}\widetilde u_z\Upsilon_z .
\]
Since $G_z\cap W_z=\varnothing$, we have $\Ee\Upsilon_z=0$ and
$\Ee\Upsilon_z^2=p_G^2/p_W+p_G\leq2/p_W$. The variable $\Upsilon_z$ is a function of the
points of the edges of $\mathcal E(\Gamma_z)$ in $(\beta-\delta,\beta]$. If
$\mathcal E(\Gamma_z)\cap\mathcal E(\Gamma_{z'})=\varnothing$, then $\Upsilon_z$ and $\Upsilon_{z'}$ are independent and
$\Ee\Upsilon_z\Upsilon_{z'}=0$. Otherwise the translation by $z'-z$ maps an edge of
$\mathcal E(\Gamma)$ to an edge of $\mathcal E(\Gamma)$. For two given edges at most two
translations do this, so for fixed $z$ at most $2b_0^2$ sites $z'$ remain.
With $|\Ee\Upsilon_z\Upsilon_{z'}|\leq2/p_W$ and $|\widetilde u_z|\leq4$,
\[
 \Ee\bar\Upsilon^2
 =\frac1{N^2}\sum_{z,z'\in\T}\widetilde u_z\widetilde u_{z'}\Ee[\Upsilon_z\Upsilon_{z'}]
 \leq\frac{64b_0^2}{Np_W}\leq\frac{C_dj^2r^2}{Np_W}.
\]
For a real function $f$ of a permutation and of $\chi$ put
$\Delta_{\tau_z}f=f(\tau_z\pi_L,\chi)-f(\pi_L,\chi)$. If $\widetilde u_z\neq0$, then
\eqref{eq:chain-coupling} applies to $f=F_D$ and to $f=F$, and it gives
$\Ee[\ind_{G_z}\Delta_{\tau_z}f]=\Ee[\Upsilon_zf(\pi_L,\chi)]$. By the Cauchy-Schwarz
inequality,
\[
 \Bigl|\mathbb E_z\widetilde u_z\Ee[\ind_{G_z}\Delta_{\tau_z}f]\Bigr|
 =\bigl|\Ee[f(\pi_L,\chi)\bar\Upsilon]\bigr|
 \leq\bigl(\Ee f(\pi_L,\chi)^2\bigr)^{1/2}\bigl(\Ee\bar\Upsilon^2\bigr)^{1/2}.
\]
We have $\Ee F_D^2\leq CM^2$ by \eqref{eq:chain-count-moment} and $F^2\leq1$. Moreover
$\Pp(G_z^c)=1-p_G\leq b_0\delta$, $|\Delta_{\tau_z}F_D|\leq j$ and $|\Delta_{\tau_z}F|\leq2$.
Altogether
\[
\begin{aligned}
 \Bigl|\mathbb E_z u_z\Ee\Delta_{\tau_z}F_D\Bigr|
 &\leq C\Bigl(\frac{Mjr}{\sqrt{Np_W}}+jb_0\delta+\frac{j^2rM}{N}\Bigr),\\
 \Bigl|\mathbb E_z u_z\Ee\Delta_{\tau_z}F\Bigr|
 &\leq C\Bigl(\frac{jr}{\sqrt{Np_W}}+b_0\delta\Bigr).
\end{aligned}
\]
It remains to insert the parameters. We have $jr\leq l^{39/40}$, $k\leq8djr$, $\delta=l^{-4}$ and
$\log N=dl$, so that
\[
 \log\frac1{p_W}=b_0\delta+k\log\frac1\delta+\log(k!)
       \leq C_d l^{39/40}\log l ,
\]
which is $o(\log N)$. For large $L$ this implies $(Np_W)^{-1/2}\leq N^{-1/3}$, uniformly in $j$,
$\tau$ and the edges $f_i$. Since $M\leq Cl$, all terms without $\delta$ are therefore smaller than $l^{-2}$. For the terms with $\delta$ we use $b_0\leq C_djr$ and $j^2r\leq l$, which imply
$jb_0\delta\leq C_dl^{-3}$. This proves \eqref{eq:chain-terminal} and \eqref{eq:chain-bounded}. If $\tau$ is itself random, but independent of $(\omega_e)_e$
and $z$, we may take the expectation over $\tau$ in both bounds, since they hold for each value of $\tau$ with the same constant.

The first application of \eqref{eq:chain-terminal} is to transpositions. Let $\mathcal C_L$ be the set of cycles of $\pi_L$. For
$v,w\in\mathbb R^{\mathcal C_L}$ let
$\langle v,w\rangle=\sum_{\mathfrak C}v(\mathfrak C)w(\mathfrak C)$ and $\|v\|_2=\langle v,v\rangle^{1/2}$. We consider the vectors
\[
 v_z(\mathfrak C)=\ind_{\{h_{\mathfrak C}>0\}}\frac{|\mathfrak C\cap B_r(z)|}{V},
 \qquad w_z(\mathfrak C)=\frac{v_z(\mathfrak C)}{\bar t_z}\qquad(\mathfrak C\in\mathcal C_L).
\]
We have $\sum_{\mathfrak C}v_z(\mathfrak C)=t_z$ and $\sum_{\mathfrak C}w_z(\mathfrak C)=t_z/\bar t_z$. We shall prove that
$\mathbb E_z\Ee\|w_z-w_{z+\mathbf a}\|_2^2\leq C\epsilon_L$ for $\|\mathbf a\|_\infty\leq r$. For this we first show that for all
$\mathbf a\in\mathbb Z^d$ with $\|\mathbf a\|_\infty\leq r$ and all deterministic numbers
$|u_z|\leq4$,
\begin{equation}\label{eq:chain-weighted}
 \Bigl|2\mathbb E_z\,u_z\,\Ee\langle v_z,v_{z+\mathbf a}\rangle
 -\mathbb E_z\,u_z\,\bar t_z\bar t_{z+\mathbf a}\Bigr|\leq C\epsilon_L .
\end{equation}

We first prove a bound that we use several times. For distinct sites $x,y$
let $\mathcal H_{xy}$ be the event that $\pi_L^k(x)=y$ and $\chi_{\pi_L^i(x)}=0$ for
$0\leq i<k$, for some $1\leq k<n_x(\pi_L)$. We show
\begin{equation}\label{eq:arc-c}
 \Pp(\mathcal H_{xy})\leq c_{xy}.
\end{equation}
We have $\pi_{i\beta+t}=\pi_t\pi_L^i$. The trajectory from $(x,0)$ of
Section~\ref{sec:setting} therefore follows the trajectory of $\pi_L^i(x)$
during $[i\beta,(i+1)\beta]$, and it is at $(\pi_L^i(x),0)$ at time $i\beta$. On
$\mathcal H_{xy}$ it does not visit $D$ during $[0,k\beta]$, and it is at $(y,0)$ at time
$k\beta$. It does not return to $(x,0)$ before, since $\pi_L^i(x)\neq x$ for
$1\leq i\leq k$. Moreover $x\notin D$, since $\chi_x=0$, and $y\notin D$, since $y$ is
the position of $\pi_L^{k-1}(x)$ at time $\beta$. This is the event in
\eqref{eq:cxy-def}.

Let $I_{xy}$ be the indicator that $x$ and $y$ lie on one cycle of $\pi_L$
that visits $D$. We sum over the cycles and get
\begin{equation}\label{eq:chain-pair-sums}
 \frac1{V^2}\sum_{x\in B_r(z)}\sum_{y\in B_r(z+\mathbf a)}I_{xy}
 =\langle v_z,v_{z+\mathbf a}\rangle,\qquad
 \frac1{V^2}\sum_{x\in B_r(z)}\sum_{y\in B_r(z+\mathbf a)}A_xA_y=t_zt_{z+\mathbf a}.
\end{equation}
Let $x\neq y$, and let $\mathfrak C(x),\mathfrak C(y)$ be their cycles. We use the description of
the cycles of $(x\,y)\pi_L$ after \eqref{eq:arc-rule}. If
$\mathfrak C(x)\neq \mathfrak C(y)$, the two cycles are joined, and $F_D$ changes by
$\ind_{\{h_{\mathfrak C(x)}+h_{\mathfrak C(y)}>0\}}-A_x-A_y=-A_xA_y$. If $\mathfrak C(x)=\mathfrak C(y)$, let
$\pi_L^k(x)=y$ with $1\leq k<n_x(\pi_L)$. The cycle is cut into
$\mathfrak C'=\{x,\ldots,\pi_L^{k-1}(x)\}$ and $\mathfrak C''=\mathfrak C(x)\setminus \mathfrak C'$. If $h_{\mathfrak C(x)}=0$, then $F_D$
does not change. If $h_{\mathfrak C(x)}>0$, then at least one of $\mathfrak C',\mathfrak C''$ visits $D$, and
$F_D$ changes by $1-E_{xy}$, where $E_{xy}=1$ if $\mathfrak C'$ or $\mathfrak C''$ contains no site $w$
with $\chi_w=1$, and $E_{xy}=0$ otherwise. In the other cases put $E_{xy}=0$. In all cases
\begin{equation}\label{eq:chain-transposition}
 \Delta_{(x\,y)}F_D=2I_{xy}-A_xA_y-E_{xy}.
\end{equation}
If $E_{xy}=1$ because of $\mathfrak C'$, the event $\mathcal H_{xy}$ occurs with this $k$. If
$E_{xy}=1$ because of $\mathfrak C''=\{y,\ldots,\pi_L^{n_x(\pi_L)-k-1}(y)\}$, the event $\mathcal H_{yx}$
occurs. By \eqref{eq:arc-c},
\[
 0\leq\Ee E_{xy}\leq c_{xy}+c_{yx}.
\]

For $x=y$ we have $2I_{xx}-A_x^2=A_x\leq1$. We sum \eqref{eq:chain-transposition} over $x\in B_r(z)$ and $y\in B_r(z+\mathbf a)$ with $x\neq y$.
By \eqref{eq:chain-pair-sums} the result can be written as
\[
 2\langle v_z,v_{z+\mathbf a}\rangle-t_zt_{z+\mathbf a}
 =\frac1{V^2}\sum_{\substack{x\in B_r(z),\,y\in B_r(z+\mathbf a)\\x\neq y}}
   \bigl(\Delta_{(x\,y)}F_D+E_{xy}\bigr)
 +\frac1{V^2}\sum_{x\in B_r(z)\cap B_r(z+\mathbf a)}A_x .
\]
Now we multiply by $u_z$, take $\Ee$ and average over $z$. To estimate the terms
$\Delta_{(x\,y)}F_D$ let $x=z+x'$ and $y=z+\mathbf a+y'$ with $x',y'\in B_r(0)$. If
$x'\neq\mathbf a+y'$ is fixed, $(x\,y)$ is the translate by $z$ of the transposition
$(x'\ \,\mathbf a+y')$ of two sites of $B_{2r}(0)$, and \eqref{eq:chain-terminal} with $j=2$ shows that
these terms contribute at most $Cl^{-2}$. For the terms $E_{xy}$ we have
$\Ee E_{xy}\leq c_{xy}+c_{yx}$ and, by \eqref{eq:chain-occupation} for the sum over $y$ of $c_{xy}$ and the sum
over $x$ of $c_{yx}$,
\[
 \frac1{V^2}\sum_{x\in B_r(z)}\sum_{y\in B_r(z+\mathbf a)}(c_{xy}+c_{yx})\leq2\epsilon_L .
\]
The last sum is at most $1/V$. We conclude that
\[
 \Bigl|2\mathbb E_z\,u_z\,\Ee\langle v_z,v_{z+\mathbf a}\rangle
 -\mathbb E_z\,u_z\,\Ee[t_z t_{z+\mathbf a}]\Bigr|
 \leq C\bigl(l^{-2}+\epsilon_L+V^{-1}\bigr)\leq C\epsilon_L .
\]
Finally $\Ee[t_zt_{z+\mathbf a}]=\bar t_z\bar t_{z+\mathbf a}+\operatorname{Cov}(t_z,t_{z+\mathbf a})$, and
\eqref{eq:chain-variance} with the Cauchy-Schwarz inequality gives
$|\operatorname{Cov}(t_z,t_{z+\mathbf a})|\leq C\epsilon_L$. This proves \eqref{eq:chain-weighted}.

In the case $\mathbf a=0$, $u_z=1/\bar t_z$ the estimate \eqref{eq:chain-weighted} reads
\begin{equation}\label{eq:chain-single}
 \Bigl|2\mathbb E_z\Ee\frac{\|v_z\|_2^2}{\bar t_z}-\mathbb E_z\bar t_z\Bigr|\leq C\epsilon_L .
\end{equation}
Since $\bar t_z>1/2$ and these numbers do not depend on $(\omega_e)_e$, we may take
$u_z=1/(\bar t_z\bar t_{z+\mathbf a})$ in \eqref{eq:chain-weighted}. This gives
\begin{equation}\label{eq:chain-cross}
 \Bigl|\mathbb E_z\Ee\langle w_z,w_{z+\mathbf a}\rangle-\tfrac12\Bigr|\leq C\epsilon_L
 \qquad(\|\mathbf a\|_\infty\leq r).
\end{equation}
By \eqref{eq:chain-cross} for $0$ and for $\mathbf a$, and since $z+\mathbf a$ is uniform on
$\T$,
\[
 \mathbb E_z\Ee\|w_z-w_{z+\mathbf a}\|_2^2
 =\mathbb E_z\Ee\bigl(\|w_z\|_2^2+\|w_{z+\mathbf a}\|_2^2-2\langle w_z,w_{z+\mathbf a}\rangle\bigr)
 \leq C\epsilon_L\qquad(\|\mathbf a\|_\infty\leq r).
\]
If only $\|\mathbf a\|_\infty\leq R$ is known, we pass from $z$ to $z+\mathbf a$ in $n=\lceil R/r\rceil$ steps. We choose $\mathbf a_1,\ldots,\mathbf a_n$ with
$\|\mathbf a_i\|_\infty\leq r$ and $\mathbf a_1+\cdots+\mathbf a_n=\mathbf a$ and put $z_i=z+\mathbf a_1+\cdots+\mathbf a_i$. The previous bound applies to each step, since $z_{i-1}$ is
uniform on $\T$, and with the Cauchy-Schwarz inequality we get
\[
 \mathbb E_z\Ee\|w_z-w_{z+\mathbf a}\|_2^2
 \leq n\sum_{i=1}^n\mathbb E_z\Ee\|w_{z_{i-1}}-w_{z_i}\|_2^2\leq Cn^2\epsilon_L .
\]
Here $n\leq Cl^{1/10}$ and $\epsilon_L=Cl^{-3/10}$, and hence
\begin{equation}\label{eq:chain-long}
 \sup_{\|\mathbf a\|_\infty\leq R}
 \mathbb E_z\Ee\|w_z-w_{z+\mathbf a}\|_2^2\leq Cl^{-1/10}.
\end{equation}

Next we bound the sum of $v_z(\mathfrak C)$ over the cycles with $v_z(\mathfrak C)<\mathfrak w$.
For $0<\mathfrak w<1$ put $\mathcal V_z=\{\mathfrak C\in\mathcal C_L:v_z(\mathfrak C)\geq \mathfrak w\}$. Since
$\mathfrak w|\mathcal V_z|\leq\sum_{\mathfrak C}v_z(\mathfrak C)=t_z\leq1$, we have $|\mathcal V_z|\leq1/\mathfrak w$. Put
$\mathfrak h_0=0$ and $\mathfrak h_n=\sum_{k=1}^n1/k$ for $n\geq1$. For every $2\leq j\leq j_L$ we show
\begin{equation}\label{eq:chain-light}
 \mathbb E_z\Ee\sum_{\mathfrak C\notin\mathcal V_z}v_z(\mathfrak C)
 \leq \frac{1/j+Cl^{-1/4}}{(1-\mathfrak w)^{j-1}} .
\end{equation}

For the proof we choose sites of $B_r(z)$ at random. Let $\mathsf x_k=z+\mathsf x'_k$, where $\mathsf x'_1,\mathsf x'_2,\ldots$ are uniform on $B_r(0)$ and
independent of each other, of $z$ and of $(\omega_e)_e$, and let $\mathsf X_i=\{\mathsf x_1,\ldots,\mathsf x_i\}$ for $1\leq i\leq j_L$. We are interested in the
numbers
\[
 \mathsf K_i=\bigl|\{\mathfrak C\in\mathcal C_L:h_{\mathfrak C}>0,\ \mathfrak C\cap\mathsf X_i\neq\varnothing\}\bigr|,\qquad
 \mathsf G_i=\sum_{k=1}^iA_{\mathsf x_k}
\]
of the cycles that visit $D$ and contain one of the sites $\mathsf x_1,\ldots,\mathsf x_i$, and of the indices $k\leq i$ for which the cycle of $\mathsf x_k$ visits $D$. We
write $\mathbb E_{\rm all}$ for the expectation over $(\omega_e)_e$, $z$, the sites $\mathsf x'_k$
and the uniform permutation $\tau$ of $\mathsf X_i$ defined below. By \eqref{eq:chain-terminal} the multiplication of $\pi_L$ by $\tau$ changes $\mathbb E_{\rm all}\mathsf K_i$ by at most
$Cl^{-2}$, and we deduce that $|\mathbb E_{\rm all}(\mathsf K_i-\mathfrak h_{\mathsf G_i})|\leq Cl^{-1/4}$, see \eqref{eq:K-harmonic}. On the other hand we shall see that
\[
 \mathbb E_{\rm all}(\mathfrak h_{\mathsf G_j}-\mathfrak h_{\mathsf G_{j-1}})\leq\frac1j,\qquad
 \mathbb E_{\rm all}(\mathsf K_j-\mathsf K_{j-1})=\mathbb E_z\Ee\sum_{\mathfrak C}v_z(\mathfrak C)(1-v_z(\mathfrak C))^{j-1} .
\]
The two statements together give \eqref{eq:chain-light}.

We use two facts about a uniform permutation $\varsigma$ of a finite set $U$. For
a nonempty set $U'\subseteq U$ let $\varsigma_{U'}$ be the permutation of $U'$ defined
as $\sigma_U$ before \eqref{eq:arc-rule},
\[
 \varsigma_{U'}(x)=\varsigma^{m(x)}(x),\qquad m(x)=\min\{m\geq1:\varsigma^m(x)\in U'\}
 \qquad(x\in U').
\]
Its cycles are the nonempty sets $\mathfrak c\cap U'$, where $\mathfrak c$ runs over the cycles
of $\varsigma$. First,
\begin{equation}\label{eq:induced-uniform}
 \varsigma_{U'}\text{ is a uniform permutation of }U'.
\end{equation}
It suffices to take $|U\setminus U'|=1$. Every permutation of $U'$ comes from
exactly $|U'|+1$ permutations of $U$, obtained by inserting the element of
$U\setminus U'$ as a fixed point or directly after one of the elements of $U'$ in
its cycle. Second, with $|U|=n$,
\begin{equation}\label{eq:harmonic}
 \mathbb E\bigl[\text{number of cycles of }\varsigma\bigr]=\mathfrak h_n .
\end{equation}
We number the elements of $U$ by $1,\ldots,n$ and put $[k]=\{1,\ldots,k\}$.
The permutation $\varsigma_{[k]}$ has one cycle more than $\varsigma_{[k-1]}$ if $k$ is a fixed point of $\varsigma_{[k]}$, and
otherwise the same number of cycles. Since $\mathbb P(\varsigma_{[k]}(k)=k)=1/k$ by \eqref{eq:induced-uniform}, summation over $k$
gives \eqref{eq:harmonic}.

We take the arcs for $U=\mathsf X_i$ and put
\[
 \mathsf X_i^\chi=\{x\in\mathsf X_i:\chi_y=1\text{ for a site $y$ of the arc of }x\},\qquad
 \mathsf g_i=|\mathsf X_i^\chi| .
\]
The cycle of a site $x\in\mathsf X_i^\chi$ visits $D$, and therefore $\mathsf g_i\leq\mathsf G_i$.

Given $z$ and $\mathsf X_i$, let $\tau$ be a uniform permutation of $\mathsf X_i$ with
$\tau(x)=x$ for $x\notin\mathsf X_i$, independent of $(\omega_e)_e$. Let $\mathsf K'_i$ be the
number of cycles of $\tau\pi_L$ that visit $D$ and meet $\mathsf X_i$. The cycles that do
not meet $\mathsf X_i$ are the same for $\pi_L$ and $\tau\pi_L$, so
$\mathsf K'_i-\mathsf K_i=\Delta_\tau F_D$. The permutation $\tau$ is the translate by $z$ of a
uniform permutation of $\{\mathsf x'_1,\ldots,\mathsf x'_i\}\subseteq B_r(0)$, which is
independent of $z$ and $(\omega_e)_e$. Hence, by \eqref{eq:chain-terminal} with $u_z=1$,
\begin{equation}\label{eq:K-change}
 |\mathbb E_{\rm all}(\mathsf K'_i-\mathsf K_i)|\leq Cl^{-2}.
\end{equation}
By \eqref{eq:arc-rule}, the cycles of $\tau\pi_L$ that meet $\mathsf X_i$
correspond to the cycles of $\tau\sigma_{\mathsf X_i}$. Such a cycle visits $D$ if and only if
the corresponding cycle of $\tau\sigma_{\mathsf X_i}$ meets $\mathsf X_i^\chi$. Hence $\mathsf K'_i$ is the
number of cycles of the permutation of $\mathsf X_i^\chi$ induced by $\tau\sigma_{\mathsf X_i}$. Given
$(\omega_e)_e$, $z$ and $\mathsf X_i$, the permutation $\tau\sigma_{\mathsf X_i}$ of $\mathsf X_i$ is uniform.
By \eqref{eq:induced-uniform} and \eqref{eq:harmonic},
\begin{equation}\label{eq:K-cond}
 \mathbb E_{\rm all}\bigl[\mathsf K'_i\bigm|(\omega_e)_e,z,\mathsf X_i\bigr]=\mathfrak h_{\mathsf g_i}.
\end{equation}

Next we compare $\mathsf g_i$ with $\mathsf G_i$. Let $x\in\mathsf X_i$ with $A_x=1$ and
$x\notin\mathsf X_i^\chi$. The arc of $x$ does not contain all sites of the cycle of $x$, since this cycle
visits $D$. Hence the arc ends before a site $y=\sigma_{\mathsf X_i}(x)\neq x$, and with
$k$ the number of sites of the arc the event $\mathcal H_{xy}$ of \eqref{eq:arc-c}
occurs. Counting the indices $k$ with $\mathsf x_k\in\{\mathsf x_1,\ldots,\mathsf x_{k-1}\}$
separately, we get
\[
 0\leq\mathsf G_i-\mathsf g_i\leq\sum_{1\leq k'<k\leq i}\ind_{\{\mathsf x_k=\mathsf x_{k'}\}}
 +\sum_{\substack{1\leq k,k'\leq i\\ \mathsf x_k\neq\mathsf x_{k'}}}\ind_{\mathcal H_{\mathsf x_k\mathsf x_{k'}}} .
\]
For $k\neq k'$ we have $\mathbb P(\mathsf x_k=\mathsf x_{k'})=1/V$, and by \eqref{eq:arc-c} and
\eqref{eq:chain-occupation}
\[
 \mathbb E_{\rm all}\ind_{\mathcal H_{\mathsf x_k\mathsf x_{k'}}}\leq\mathbb E_z\frac1{V^2}\sum_{x,y\in B_r(z)}c_{xy}\leq\epsilon_L .
\]
Since $\mathfrak h_n-\mathfrak h_m\leq n-m$ for $m\leq n$ and $i^2\leq l^{1/20}$,
\begin{equation}\label{eq:G-g}
 0\leq\mathbb E_{\rm all}(\mathfrak h_{\mathsf G_i}-\mathfrak h_{\mathsf g_i})
 \leq\mathbb E_{\rm all}(\mathsf G_i-\mathsf g_i)
 \leq i(i-1)(V^{-1}+\epsilon_L)\leq Cl^{-1/4}.
\end{equation}
By \eqref{eq:K-change}, \eqref{eq:K-cond} and \eqref{eq:G-g},
\begin{equation}\label{eq:K-harmonic}
 |\mathbb E_{\rm all}(\mathsf K_i-\mathfrak h_{\mathsf G_i})|\leq Cl^{-1/4}\qquad(1\leq i\leq j_L).
\end{equation}

Given $z$ and $(\omega_e)_e$, the variables $A_{\mathsf x_k}$ are independent with mean
$t_z$, so $\mathsf G_{j-1}$ is binomial with parameters $j-1$ and $t_z$. Since
$\mathfrak h_{\mathsf G_j}-\mathfrak h_{\mathsf G_{j-1}}=A_{\mathsf x_j}/(\mathsf G_{j-1}+1)$ and
$\frac1{k+1}\binom{j-1}k=\frac1j\binom j{k+1}$,
\[
 \mathbb E[\mathfrak h_{\mathsf G_j}-\mathfrak h_{\mathsf G_{j-1}}\mid z,(\omega_e)_e]
 =t_z\sum_{k=0}^{j-1}\frac{1}{k+1}
        \binom{j-1}{k}t_z^k(1-t_z)^{j-1-k}
 =\frac{1-(1-t_z)^j}{j}\leq\frac1j .
\]
On the other hand $\mathsf K_j-\mathsf K_{j-1}=1$ if $\mathsf x_j$ lies on a cycle $\mathfrak C$ with
$h_{\mathfrak C}>0$ and $\mathfrak C\cap\mathsf X_{j-1}=\varnothing$, and $\mathsf K_j-\mathsf K_{j-1}=0$ otherwise. This means
\[
 \mathbb E\bigl[\mathsf K_j-\mathsf K_{j-1}\bigm|z,(\omega_e)_e\bigr]=\sum_{\mathfrak C}v_z(\mathfrak C)(1-v_z(\mathfrak C))^{j-1}.
\]
By \eqref{eq:K-harmonic} for $i=j$ and $i=j-1$,
\[
 \mathbb E_z\Ee\sum_{\mathfrak C} v_z(\mathfrak C)(1-v_z(\mathfrak C))^{j-1}
 =\mathbb E_{\rm all}(\mathsf K_j-\mathsf K_{j-1})\leq \frac1j+Cl^{-1/4}.
\]
For $\mathfrak C\notin\mathcal V_z$ we have $(1-v_z(\mathfrak C))^{j-1}\geq(1-\mathfrak w)^{j-1}$, and this proves
\eqref{eq:chain-light}.

Let $X$ be uniform in $B_R(0)$, independent of $(\omega_e)_e$ and $z$, let $\mathbb P$ be the
joint law of $(\omega_e)_e$, $z$ and $X$, and put
\[
 P_L(\mathfrak w)=\mathbb P\bigl(A_{z+X}=1,\ \mathfrak C(z+X)\notin\mathcal V_z\bigr).
\]
Uniformly in $2\leq j\leq j_L$ and $0<\mathfrak w<1$,
\begin{equation}\label{eq:chain-large-box}
 P_L(\mathfrak w)\leq
 \frac{2(1/j+Cl^{-1/4})}{(1-\mathfrak w)^{j-1}}
 + C\bigl(\mathfrak w^{-1/2}l^{-1/20}+l^{-1/10}\bigr).
\end{equation}
Let $\|\mathbf a\|_\infty\leq R$. Since $\bar t_{z+\mathbf a}\leq1$, $\bar t_z>1/2$ and
$|\mathcal V_z|\leq1/\mathfrak w$, we have $v_{z+\mathbf a}\leq w_{z+\mathbf a}$, $w_z\leq2v_z$ and
$\sum_{\mathfrak C\in\mathcal V_z}|w_{z+\mathbf a}(\mathfrak C)-w_z(\mathfrak C)|\leq\mathfrak w^{-1/2}\|w_{z+\mathbf a}-w_z\|_2$. Hence
\begin{align*}
 \sum_{\mathfrak C\notin\mathcal V_z}v_{z+\mathbf a}(\mathfrak C)
 &\leq \frac{t_{z+\mathbf a}}{\bar t_{z+\mathbf a}}
       -\sum_{\mathfrak C\in\mathcal V_z}w_{z+\mathbf a}(\mathfrak C)
 \leq\frac{t_{z+\mathbf a}}{\bar t_{z+\mathbf a}}
       -\sum_{\mathfrak C\in\mathcal V_z}w_z(\mathfrak C)+\mathfrak w^{-1/2}\|w_{z+\mathbf a}-w_z\|_2\\
 &\leq 2\sum_{\mathfrak C\notin\mathcal V_z}v_z(\mathfrak C)
       +\Bigl|\frac{t_{z+\mathbf a}}{\bar t_{z+\mathbf a}}-\frac{t_z}{\bar t_z}\Bigr|
       +\mathfrak w^{-1/2}\|w_{z+\mathbf a}-w_z\|_2 .
\end{align*}
By \eqref{eq:chain-variance}, $\Ee|t_z/\bar t_z-1|\leq2(C\epsilon_L)^{1/2}\leq Cl^{-3/20}$ for
every $z$. By \eqref{eq:chain-long} and the Cauchy-Schwarz inequality the last
term has expectation at most $C\mathfrak w^{-1/2}l^{-1/20}$. With
\eqref{eq:chain-light} we obtain
\[
 \mathbb E_z\Ee\sum_{\mathfrak C\notin\mathcal V_z}v_{z+\mathbf a}(\mathfrak C)
 \leq\frac{2(1/j+Cl^{-1/4})}{(1-\mathfrak w)^{j-1}}+C\bigl(\mathfrak w^{-1/2}l^{-1/20}+l^{-3/20}\bigr)
 \qquad(\|\mathbf a\|_\infty\leq R).
\]
We put $\mathbf a=X$ and write the left side as an average over $y\in B_r(0)$,
\[
 \sum_{\mathfrak C\notin\mathcal V_z}v_{z+X}(\mathfrak C)
 =\frac1V\sum_{y\in B_r(0)}\ind_{\{A_{z+X+y}=1,\ \mathfrak C(z+X+y)\notin\mathcal V_z\}} .
\]
For $y\in B_r(0)$ and every set $S$ of sites,
\[
 |\mathbb P(X+y\in S)-\mathbb P(X\in S)|
 \leq\frac{|B_R(0)\setminus(y+B_R(0))|}{|B_R(0)|}
 =1-\prod_{k=1}^d\Bigl(1-\frac{|y_k|}{2R+1}\Bigr)\leq\frac{dr}{2R+1}.
\]
We apply this for fixed $z$ and $(\omega_e)_e$. Since $r/R\leq l^{-1/10}$, we may replace
$X+y$ by $X$ with an error of at most $Cl^{-1/10}$, and this proves \eqref{eq:chain-large-box}.
For $\mathfrak w=1/j$ we use $(1-1/j)^{j-1}\geq e^{-1}$,
$j^{1/2}l^{-1/20}=j^{-1}j^{3/2}l^{-1/20}\leq j^{-1}$ and $l^{-1/4}\leq l^{-1/10}\leq l^{-1/40}\leq 1/j$,
since $j\leq j_L\leq l^{1/40}$. This gives
\begin{equation}\label{eq:chain-large-rate}
 P_L(1/j)\leq C/j\qquad (2\leq j\leq j_L).
\end{equation}

Now we bound the mass of the short cycles that visit $D$.
The next lemma bounds the numbers $f_U(\mathfrak C)=|\mathfrak C\cap U|/|U|$ on the cycles that visit $D$ by
$h_{\mathfrak C}$, for a ball $U$ and for $U=\T$.
The sites whose trajectories visit $D$ divide $\mathfrak C$ into $h_{\mathfrak C}$ pieces. If two sites $x$ and $y$ lie in the same piece, one of their
particles visits the other site before it visits $D$, and hence
\[
 \Pp(x\text{ and }y\text{ lie in the same piece})\leq c_{xy}+c_{yx}.
\]
On the other hand, if $n_i$ is the number of sites of $U$ in the $i$th piece, then $|\mathfrak C\cap U|^2\leq h_{\mathfrak C}\sum_in_i^2$ by the Cauchy-Schwarz
inequality, and $\sum_in_i^2$ is the number of the pairs $(x,y)\in(\mathfrak C\cap U)^2$ that lie in the same piece. In the lemma and in its applications,
$\mathbb P$ and $\mathbb E$ refer to $(\omega_e)_e$ and to additional random variables that
are independent of $(\omega_e)_e$, such as $z$. A random set of cycles is a set
$\mathcal A\subseteq\mathcal C_L$ that is a function of $(\omega_e)_e$ and of these additional
variables.

\begin{lemma}\label{lem:pairs}
For every admissible set $D$ and every nonempty set $U\subseteq\T$,
\begin{equation}\label{eq:pairs}
 \Ee\sum_{\mathfrak C:h_{\mathfrak C}>0}\frac{f_U(\mathfrak C)^2}{h_{\mathfrak C}}
 \leq \frac{1}{|U|}+\frac{2}{|U|^2}\sum_{x,y\in U}c_{xy}(D).
\end{equation}
For $U=\T$ and for $U=B_R(z)$ the right side is at most
$C/M$, uniformly in $z$ and $D$. If $(D,U)$ is random and independent of
$(\omega_e)_e$, with $D$ admissible and $U=\T$ or $U=B_R(z)$ for some $z$, then for
every random set $\mathcal A$ of cycles
\begin{equation}\label{eq:flag-cs}
 \mathbb E\sum_{\substack{\mathfrak C\in\mathcal A\\h_{\mathfrak C}>0}} f_U(\mathfrak C)
 \leq \Bigl(\frac{C}M\,
                   \mathbb E\sum_{\mathfrak C\in\mathcal A}h_{\mathfrak C}\Bigr)^{1/2}.
\end{equation}
\end{lemma}

\begin{proof}
Fix $(\omega_e)_e$ and a cycle $\mathfrak C$ with $h_{\mathfrak C}>0$. We write $\mathfrak C=(x_1,\ldots,x_n)$ with
$x_{i+1}=\pi_L(x_i)$ and $\chi_{x_n}=1$. Let $a_1<\cdots<a_{h_{\mathfrak C}}=n$ be the indices $a$
with $\chi_{x_a}=1$, and put $a_0=0$. The pieces of $\mathfrak C$ are the sets
$\{x_{a_{i-1}+1},\ldots,x_{a_i}\}$, $1\leq i\leq h_{\mathfrak C}$. Let $x=x_a$ and $y=x_b$ lie in
one piece with $a<b$. We have $\pi_L^{b-a}(x)=y$, $1\leq b-a<n$, and $\chi_{x_c}=0$ for
$a\leq c<b$. Hence the event $\mathcal H_{xy}$ of \eqref{eq:arc-c} occurs. Let $n_{\mathfrak C,i}$
be the number of sites of $U$ in the $i$th piece of $\mathfrak C$, and let $T_U$ be the
number of pairs $(x,y)$ of distinct sites of $U$ for which $\mathcal H_{xy}$ occurs.
The number $n_{\mathfrak C,i}^2-n_{\mathfrak C,i}$ is twice the number of pairs of sites of $U$ in
the $i$th piece with $x$ before $y$. With
$|\mathfrak C\cap U|^2=(\sum_in_{\mathfrak C,i})^2\leq h_{\mathfrak C}\sum_in_{\mathfrak C,i}^2$ we get
\[
 \sum_{\mathfrak C:h_{\mathfrak C}>0}\frac{|\mathfrak C\cap U|^2}{h_{\mathfrak C}}
 \leq\sum_{\mathfrak C:h_{\mathfrak C}>0}\sum_{i=1}^{h_{\mathfrak C}}n_{\mathfrak C,i}^2
 \leq\sum_{\mathfrak C,i}n_{\mathfrak C,i}+2T_U\leq|U|+2T_U .
\]
Division by $|U|^2$ and $\Ee T_U\leq\sum_{x\neq y\in U}c_{xy}(D)$, which follows from
\eqref{eq:arc-c}, give \eqref{eq:pairs}.

The right side of \eqref{eq:pairs} is at most
$|U|^{-1}+2\sup_x|U|^{-1}\sum_{y\in U}c_{xy}(D)$. For $U=B_R(z)$ we use
\eqref{eq:chain-occupation} and $|B_R(0)|\geq M$. For $U=\T$, every $y$ lies in
exactly $|B_R(0)|$ balls $B_R(z)$, so
\[
 \frac1N\sum_{y\in\T}c_{xy}(D)
 =\frac1N\sum_{z\in\T}\frac1{|B_R(0)|}\sum_{y\in B_R(z)}c_{xy}(D)\leq\frac CM .
\]

For the proof of \eqref{eq:flag-cs} we fix $(\omega_e)_e$ and write $f_U(\mathfrak C)=h_{\mathfrak C}^{1/2}\cdot f_U(\mathfrak C)h_{\mathfrak C}^{-1/2}$. The
Cauchy-Schwarz inequality for the sum over $\mathfrak C$ yields
\[
 \sum_{\substack{\mathfrak C\in\mathcal A\\h_{\mathfrak C}>0}} f_U(\mathfrak C)
 \leq\Bigl(\sum_{\mathfrak C\in\mathcal A}h_{\mathfrak C}\Bigr)^{1/2}
      \Bigl(\sum_{\mathfrak C:h_{\mathfrak C}>0}\frac{f_U(\mathfrak C)^2}{h_{\mathfrak C}}\Bigr)^{1/2}.
\]
In the second factor we have extended the sum to all cycles that visit $D$. Since $(D,U)$ is independent of
$(\omega_e)_e$, we may apply the first part of the lemma for fixed $(D,U)$, and the expectation of the square of this
factor is at most $C/M$. A second application of the Cauchy-Schwarz inequality, now for $\mathbb E$, completes the
proof.
\end{proof}

\begin{proposition}\label{prop:counted-small}
There is a constant $C$ such that for every admissible set $D$ and $0\leq K\leq N$
\begin{equation}\label{eq:counted-rate}
 \Ee\sum_{\substack{\mathfrak C:h_{\mathfrak C}(D)>0\\ |\mathfrak C|\leq K}}s_{\mathfrak C}
 \leq C\bigl((K/N)^{1/3}+l^{-1/40}\bigr).
\end{equation}
In particular, if $(K_L)_L$ is a deterministic sequence with $K_L\geq0$ and $K_L=o(N)$, then
\begin{equation}\label{eq:goal-counted}
 \sup_{D\text{ admissible}}\frac1N\sum_{x\in\T}
 \Pp\bigl(A_x(D)=1,\ n_x(\pi_L)\leq K_L\bigr)
 \longrightarrow 0 .
\end{equation}
\end{proposition}

\begin{proof}
Let $z$ be uniform on $\T$ and independent of $(\omega_e)_e$. For every site $x$ we have $\mathbb P(x\in B_r(z))=V/N$ and
$\mathbb P(x\in B_R(z))=|B_R(0)|/N$, and therefore, for fixed $(\omega_e)_e$ and every cycle $\mathfrak C$,
\[
 \mathbb E_zv_z(\mathfrak C)=s_{\mathfrak C}\ind_{\{h_{\mathfrak C}>0\}},\qquad \mathbb E_zf_{B_R(z)}(\mathfrak C)=s_{\mathfrak C} .
\]
Let $2\leq j\leq j_L$, $\mathfrak w=1/j$ and $\mathcal A=\{\mathfrak C\in\mathcal V_z:|\mathfrak C|\leq K\}$. By Markov's inequality
$\mathbb E_z\ind_{\{\mathfrak C\in\mathcal V_z\}}\leq\mathfrak w^{-1}\mathbb E_zv_z(\mathfrak C)\leq s_{\mathfrak C}/\mathfrak w$ for every cycle $\mathfrak C$, and hence
\[
 \mathbb E_z\sum_{\mathfrak C\in\mathcal A} h_{\mathfrak C}
 \leq \frac1{\mathfrak w}\sum_{\mathfrak C:|\mathfrak C|\leq K}s_{\mathfrak C} h_{\mathfrak C}
 \leq \frac{K}{\mathfrak wN}\sum_{\mathfrak C} h_{\mathfrak C} .
\]
A site $y\in D$ is the position of at most $1+J_y$ sites during $[0,\beta]$,
with $J_y$ as in \eqref{eq:chain-count-moment}. Hence
$\sum_{\mathfrak C}h_{\mathfrak C}\leq\sum_{y\in D}(1+J_y)$ and $\Ee\sum_{\mathfrak C} h_{\mathfrak C}\leq M(1+2d\beta)$. By
\eqref{eq:flag-cs} with $U=B_R(z)$,
\[
 \mathbb E_z\Ee\sum_{\mathfrak C\in\mathcal A} f_{B_R(z)}(\mathfrak C)
 \leq C\sqrt{jK/N}.
\]
Since $X$ is uniform in $B_R(0)$, we have $\mathbb P(z+X\in \mathfrak C\mid(\omega_e)_e,z)=f_{B_R(z)}(\mathfrak C)$ and therefore
\[
 P_L(1/j)=\mathbb E_z\Ee\sum_{\substack{\mathfrak C\notin\mathcal V_z\\h_{\mathfrak C}>0}}f_{B_R(z)}(\mathfrak C).
\]
A cycle $\mathfrak C$ with $h_{\mathfrak C}>0$ and $|\mathfrak C|\leq K$ either belongs to $\mathcal A$ or is not in $\mathcal V_z$. With
\eqref{eq:chain-large-rate} we get
\[
 \Ee\sum_{\substack{\mathfrak C:h_{\mathfrak C}>0\\ |\mathfrak C|\leq K}}s_{\mathfrak C}
 =\mathbb E_z\Ee\sum_{\substack{\mathfrak C:h_{\mathfrak C}>0\\ |\mathfrak C|\leq K}}f_{B_R(z)}(\mathfrak C)
 \leq C\sqrt{jK/N}+P_L(1/j)
 \leq C\bigl(\sqrt{jK/N}+1/j\bigr).
\]
It remains to choose $j$. We may assume $1\leq K\leq N/8$. For $K=0$ the left side of
\eqref{eq:counted-rate} is zero, and for $K>N/8$ it is at most one, while the right side is at least one if $C\geq2$. For $j=\min\{j_L,\lfloor(N/K)^{1/3}\rfloor\}\geq2$ we have
$\sqrt{jK/N}\leq(K/N)^{1/3}$ and $1/j\leq 2(K/N)^{1/3}+2l^{-1/40}$ if $L$ is large, which proves
\eqref{eq:counted-rate}.
Since each cycle $\mathfrak C$ contains $|\mathfrak C|$ sites,
\[
 \frac1N\sum_{x\in\T}\Pp\bigl(A_x(D)=1,\ n_x(\pi_L)\leq K_L\bigr)
 =\Ee\sum_{\substack{\mathfrak C:h_{\mathfrak C}(D)>0\\ |\mathfrak C|\leq K_L}}s_{\mathfrak C} ,
\]
and \eqref{eq:goal-counted} follows from \eqref{eq:counted-rate}.
\end{proof}

\subsection{The mass of the long cycles and the proof of Theorem~\ref{th:main}}\label{sec:identify}
The goal of this subsection is the following proposition and
Theorem~\ref{th:main}. The uniformity in $D$ is used in the proof of Lemma~\ref{lem:pd-visible} for a set $D_1\subseteq B_{R/2}(z)$.

\begin{proposition}\label{prop:identify}
For every $\eta>0$,
\begin{equation}\label{eq:gridlimit}
 \sup_{D\text{ admissible}}\Bigl|\Ee\sum_{\mathfrak C:h_{\mathfrak C}(D)>0}s_{\mathfrak C}-\rho_\beta\Bigr|\longrightarrow0,\qquad
 \sup_{D\text{ admissible}}\Ee\sum_{\substack{\mathfrak C:s_{\mathfrak C}>\eta\\ h_{\mathfrak C}(D)=0}}s_{\mathfrak C}\longrightarrow0 .
\end{equation}
Moreover $\rho_\beta\geq1-\mathfrak p$.
\end{proposition}

For given $L$ there are only finitely many admissible sets, so that each of the two suprema in \eqref{eq:gridlimit} is attained at some
$D=D_L$. It
therefore suffices to prove \eqref{eq:gridlimit} without the suprema for every
sequence $D=D_L$ of admissible sets, and we fix such a sequence. Let $\Xi$ be uniform on $\T$ and
independent of $(\omega_e)_e$. In this subsection $A_x=A_x(D+\Xi)$ and
$\chi=\chi(D+\Xi)$, and $\widehat{\mathbb P}_L,\widehat{\mathbb E}_L$ denote the joint law of
$(\omega_e)_e$ and $\Xi$ and its expectation. For $x\in\T$ the processes
$(\omega_{e+x})_e$ have the law of $(\omega_e)_e$, and the translation by $-x$ maps
$A_x(D)$ to $A_0(D-x)$ and $n_x(\pi_L)$ to $n_0(\pi_L)$. We average over $x$ and get
\[
\begin{aligned}
 \Ee\sum_{\mathfrak C:h_{\mathfrak C}(D)>0}s_{\mathfrak C}&=\frac1N\sum_{x\in\T}\Pp(A_x(D)=1)=\widehat{\mathbb E}_LA_0,\\
 \Ee\sum_{\substack{\mathfrak C:s_{\mathfrak C}>\eta\\ h_{\mathfrak C}(D)=0}}s_{\mathfrak C}&=\widehat{\mathbb P}_L\bigl(A_0=0,\ n_0(\pi_L)>\eta N\bigr),
\end{aligned}
\]
and by \eqref{eq:goal-counted}
\begin{equation}\label{eq:smallcount}
 \widehat{\mathbb P}_L\bigl(A_0=1,\ n_0(\pi_L)\leq K_L\bigr)\longrightarrow0
 \qquad(K_L=o(N)).
\end{equation}
We first find the limit law of $((\omega_e)_e,(A_x)_x)$.

We extend $(\omega_e)_e$ and $(A_x)_x$ to the edges and sites of
$\mathbb Z^d$ by $\omega_{e+Lv}=\omega_e$ and $A_{x+Lv}=A_x$ for $v\in\mathbb Z^d$. We identify a finite set of times in $[0,\beta]$ with its counting
measure, use the weak topology for finite measures on $[0,\beta]$, and the
product topology for configurations $((\omega_e)_e,(A_x)_x)$. For every integer
$m$ the measures on $[0,\beta]$ with mass at most $m$ form a compact set. Let
$e_1,e_2,\ldots$ be the edges of $\mathbb Z^d$, let $\epsilon>0$, and choose $m_i$ with
$\Pp(|\omega_{e_i}|>m_i)\leq2^{-i}\epsilon$. For every $L$ we have
$\widehat{\mathbb P}_L(|\omega_{e_i}|\leq m_i\text{ for all }i)\geq1-\epsilon$, and the configurations with $|\omega_{e_i}|\leq m_i$
for all $i$ form a compact set. By Prokhorov's theorem every subsequence of $L$ has
a further subsequence along which the law of $((\omega_e)_e,(A_x)_x)$ under
$\widehat{\mathbb P}_L$ converges. We fix such a subsequence, write $\mathbb P_*,\mathbb E_*$ for the
limit law and its expectation, and $(\omega,A^\infty)$ for a configuration with law
$\mathbb P_*$. The law under $\widehat{\mathbb P}_L$ is invariant under the translations of
$\mathbb Z^d$, since $\Xi$ is uniform, and hence so is $\mathbb P_*$. A finite set of edges of
$\mathbb Z^d$ has distinct images in $\T$ for large $L$, so the law of $\omega$ under
$\mathbb P_*$ is the law $\mathbb P$ of the Poisson processes on $\mathbb Z^d$.

We call a function of the configuration local if there are finitely many
sites $x$, a finite set $\mathcal E'$ of edges and finitely many times
$s_1,\ldots,s_n\in(0,\beta)$ with the following property. The function depends only
on the values $A_x$ at these sites, on the edges of $\mathcal E'$ that carry the
points, and on the order of the times of these points and of $s_1,\ldots,s_n$. A local function
is continuous at every configuration in which these times are distinct and
lie in $(0,\beta)$. These configurations have probability one under $\mathbb P$, and
hence under $\mathbb P_*$. For every bounded local function $\Phi$ we therefore have
$\widehat{\mathbb E}_L\Phi\to\mathbb E_*\Phi$ along the subsequence.

Fix a site $x$ and integers $\lambda,k\geq1$. Let $\pi^{(\lambda)}$ be the permutation at
time $\beta$ defined by \eqref{eq:interchange-rule} from the points of the edges with
both endpoints in $B_\lambda(x)$ alone. Let $\mathcal B_{\lambda,k}$ be the event that, for these
points, one of the sites $x,\pi^{(\lambda)}(x),\ldots,(\pi^{(\lambda)})^{k-1}(x)$ has a position
outside $B_{\lambda-1}(x)$ at some time in $[0,\beta]$. As long as the position of a site is in $B_{\lambda-1}(x)$, it can only be changed by points of edges
with both endpoints in $B_\lambda(x)$. By induction over $i$ this implies
\begin{equation}\label{eq:local-perm}
 \pi^i(x)=(\pi^{(\lambda)})^i(x)\quad(0\leq i\leq k)\qquad\text{on }\mathcal B_{\lambda,k}^c ,
\end{equation}
and the positions of the sites $\pi^i(x)$, $0\leq i<k$, during $[0,\beta]$ are the same for $\pi$ and
$\pi^{(\lambda)}$. Conversely, suppose that all these positions for $\pi$, which almost surely form a finite set, are contained
in $B_{\lambda-1}(x)$. By the same induction they are also the positions for $\pi^{(\lambda)}$, and
$\mathcal B_{\lambda,k}$ does not occur. It follows that $\mathbb P(\mathcal B_{\lambda,k})\to0$ as
$\lambda\to\infty$.

If $L>2\lambda+2$, the quotient map $\mathbb Z^d\to\T$ is injective on $B_\lambda(x)$ and maps the edges
with both endpoints in $B_\lambda(x)$ bijectively onto the edges with both endpoints in the image. The
statements above therefore also hold on $\T$, and the local functions $\ind_{\mathcal B_{\lambda,k}}$ and
$\pi^{(\lambda)}$ have the same law on $\mathbb Z^d$ and on $\T$. On $\mathcal B_{\lambda,k}^c$ we have
\[
 \{n_x(\pi)>k\}=\bigl\{(\pi^{(\lambda)})^i(x)\neq x\text{ for }1\leq i\leq k\bigr\}
\]
on $\mathbb Z^d$, and the same with $\pi_L$ in place of $\pi$ on $\T$. The right-hand side has the
same probability in both cases. Consequently
\[
 |\Pp(n_x(\pi_L)>k)-\mathbb P(n_x(\pi)>k)|\leq2\mathbb P(\mathcal B_{\lambda,k})\qquad(L>2\lambda+2) .
\]
Letting first $L\to\infty$ and then $\lambda\to\infty$ we obtain
\begin{equation}\label{eq:local-k}
   \lim_{L\to\infty}\Pp(n_x(\pi_L)>k)=\mathbb P(n_x(\pi)>k).
\end{equation}

Since $x$ and $\pi_L(x)$ lie on the same cycle, we have $A_x=A_{\pi_L(x)}$. To show that $A^\infty_x=A^\infty_{\pi(x)}$ almost surely
we consider the function
\[
 \Phi_\lambda=\Bigl|A_x-\sum_{y\in B_\lambda(x)}\ind_{\{\pi^{(\lambda)}(x)=y\}}A_y\Bigr| .
\]
It is local and takes values in $[0,1]$. By \eqref{eq:local-perm} with $k=1$ it satisfies, on the complement of
$\mathcal B_{\lambda,1}$,
\[
 \Phi_\lambda=|A_x-A_{\pi_L(x)}|=0\quad\text{under }\widehat{\mathbb P}_L,\qquad
 \Phi_\lambda=|A^\infty_x-A^\infty_{\pi(x)}|\quad\text{under }\mathbb P_* .
\]
Hence $\widehat{\mathbb E}_L\Phi_\lambda\leq\mathbb P(\mathcal B_{\lambda,1})$ for large $L$, and along the subsequence
$\widehat{\mathbb E}_L\Phi_\lambda\to\mathbb E_*\Phi_\lambda$. We conclude that
\[
 \mathbb P_*\bigl(A^\infty_x\neq A^\infty_{\pi(x)}\bigr)\leq\mathbb E_*\Phi_\lambda+\mathbb P(\mathcal B_{\lambda,1})
 \leq2\mathbb P(\mathcal B_{\lambda,1})\longrightarrow0\qquad(\lambda\to\infty).
\]

It remains to show that $A^\infty_x=0$ almost surely on $\{\pi^k(x)=x\}$ for every $k\geq1$. Consider the bounded local function
\[
 \Psi_{\lambda,k}=A_x\ind_{\mathcal B_{\lambda,k}^c\cap\{(\pi^{(\lambda)})^k(x)=x\}} .
\]
Suppose that $\Psi_{\lambda,k}=1$ under $\widehat{\mathbb P}_L$. By \eqref{eq:local-perm} the cycle of $x$ consists of sites
$x,\pi_L(x),\ldots,\pi_L^{k-1}(x)$ whose positions during $[0,\beta]$ are in $B_{\lambda-1}(x)$, and since $A_x=1$, one of these
positions is in $D+\Xi$. This implies $(D+\Xi)\cap B_\lambda(x)\neq\varnothing$, and hence
\[
 \mathbb E_*\Psi_{\lambda,k}=\lim_{L}\widehat{\mathbb E}_L\Psi_{\lambda,k}
 \leq\lim_{L}\widehat{\mathbb P}_L\bigl((D+\Xi)\cap B_\lambda(x)\neq\varnothing\bigr)
 \leq\lim_{L}\frac{|B_\lambda(x)|M}N=0 .
\]
Under $\mathbb P_*$ we have $\Psi_{\lambda,k}=A^\infty_x$ on
$\mathcal B_{\lambda,k}^c\cap\{\pi^k(x)=x\}$ by \eqref{eq:local-perm}, so that
$\mathbb P_*(A^\infty_x=1,\ \pi^k(x)=x)\leq\mathbb P(\mathcal B_{\lambda,k})\to0$ as $\lambda\to\infty$. We have shown that
$\mathbb P_*$-almost surely
\begin{equation}\label{eq:limit-flags}
 A^\infty_x=A^\infty_{\pi(x)},\qquad
 A^\infty_x\leq\ind_{\{n_x(\pi)=\infty\}}\qquad\text{for all }x .
\end{equation}

Next we identify the conditional expectation of $A^\infty$ given $\omega$.
For $x\in\mathbb Z^d$ let $\theta_x$ act on configurations of the Poisson processes by
$(\theta_x\omega)_e=\omega_{e+x}$. We have $\pi(\theta_x\omega)(y)=\pi(\omega)(y+x)-x$. Let $\phi_0$ be
a measurable function of $\omega$ with values in $[0,1]$, and put
$\phi_x=\phi_0\circ\theta_x$. The following lemma is due to El Alami, Pete and
Tim\'ar~\cite[Theorem~1.1 and Section~3.1]{EPT}. We include their proof.

\begin{lemma}\label{lem:common}
Let $\beta>0$, and suppose that almost surely $\phi_x=\phi_{\pi(x)}$ for all $x$ and $\phi_x=0$ for
all $x$ with $n_x(\pi)<\infty$. Then there is a number $a\in[0,1]$ with
\[
 \phi_x=a\,\ind_{\{n_x(\pi)=\infty\}}
 \quad\text{for all }x,\quad\mathbb P\text{-almost surely}.
\]
\end{lemma}

The proof is based on the following idea. Suppose that $x$ and $y$ lie on different infinite cycles of $\pi$, and let
$\pi'=(x\,y)\pi$. For $i\geq1$ we have
\[
 \pi'^{\,i}(x)=\pi^i(x),\qquad \pi'^{\,-i}(x)=\pi^{-i}(y).
\]
Let $\phi_u=\phi_0\circ\theta_u$, where $\phi_0$ depends only on the processes of finitely many edges, so that a change of the
processes at finitely many edges changes $\phi_u$ only for finitely many $u$. By the ergodic theorem we have for $\pi'$
\[
 \lim_{k\to\infty}\frac1k\sum_{i=1}^k\phi_{\pi'^{\,i}(x)}=\lim_{k\to\infty}\frac1k\sum_{i=1}^k\phi_{\pi'^{\,-i}(x)},
 \qquad\text{that is,}\qquad
 \lim_{k\to\infty}\frac1k\sum_{i=1}^k\phi_{\pi^i(x)}=\lim_{k\to\infty}\frac1k\sum_{i=1}^k\phi_{\pi^{-i}(y)} .
\]
Hence the averages of $\phi$ along any two infinite cycles of $\pi$ are equal.

\begin{proof}
Let $\Theta\omega=\theta_{\pi(0)}\omega$, which is defined whenever $\pi$ is a bijection of $\mathbb Z^d$ and
hence almost surely. The relation $\pi(\theta_x\omega)(y)=\pi(\omega)(y+x)-x$ implies
$\Theta^i\theta_x\omega=\theta_{\pi^i(x)}\omega$ for $i\in\mathbb Z$. We claim that $\Theta$ preserves
$\mathbb P$. Let $g$ be bounded and measurable. The translations $\theta_{-z}$ preserve $\mathbb P$, and
there is exactly one $z$ with $\pi(-z)=0$, so that
\[
 \mathbb E g(\Theta\omega)
 =\sum_z\mathbb E[\ind_{\{\pi(0)=z\}}g(\theta_z\omega)]
 =\sum_z\mathbb E[\ind_{\{\pi(-z)=0\}}g(\omega)]
 =\mathbb E g(\omega).
\]
This proves the claim. The assumption $\phi_{\pi(0)}=\phi_0$ means that $\phi_0\circ\Theta=\phi_0$.

Let $\mathcal E_1\subseteq\mathcal E_2\subseteq\cdots$ be finite sets of edges whose union is the set
of all edges. Let $\phi^{(n)}$ be a version of the conditional expectation of
$\phi_0$ given the processes $\omega_e$, $e\in\mathcal E_n$, that depends only on these
processes. By the martingale convergence theorem $\phi^{(n)}\to\phi_0$ in
$L^2(\mathbb P)$. Let $\mathcal I$ be the $\sigma$-algebra of the events $I$ with
$\Theta^{-1}I=I$, which are also the events with $\Theta I=I$, and put $\bar\phi^{(n)}=\mathbb E[\phi^{(n)}\mid\mathcal I]$. Since $\phi_0$ is
$\mathcal I$-measurable up to a null set, $\|\bar\phi^{(n)}-\phi_0\|_2\leq\|\phi^{(n)}-\phi_0\|_2$.
The ergodic theorem for $\Theta$ and for $\Theta^{-1}$, applied at $\theta_x\omega$, gives almost
surely for all $x$ and $n$
\begin{equation}\label{eq:two-sided-ergodic}
 \frac1k\sum_{i=1}^{k}\phi^{(n)}(\theta_{\pi^{i}(x)}\omega)\to\bar\phi^{(n)}(\theta_x\omega),\qquad
 \frac1k\sum_{i=1}^{k}\phi^{(n)}(\theta_{\pi^{-i}(x)}\omega)\to\bar\phi^{(n)}(\theta_x\omega).
\end{equation}

Fix distinct sites $x,y$, and let $\mathcal F_{xy}$ be the event that the cycles of
$x$ and $y$ under $\pi$ are infinite and distinct. Let $\tau=(x\,y)$, choose $\Gamma$
and edges $f_1,\ldots,f_k$ for $\tau$ as in \eqref{eq:tau-word}, let $\delta\in(0,\beta)$,
and let $G$ and $W$ be the events $G_0$ and $W_0$ on $\mathbb Z^d$. Let $\omega$ have the
law $\mathbb P(\cdot\mid G)$, and let $\omega'$ be obtained from $\omega$ by adding points as in
the proof of \eqref{eq:chain-coupling}. The configuration $\omega'$ has the law $\mathbb P(\cdot\mid W)$, whose
density with respect to $\mathbb P$ is $\ind_W/p_W$, and $\pi(\omega')=\tau\pi(\omega)$. Almost
surely \eqref{eq:two-sided-ergodic} therefore holds for $\omega$ and for $\omega'$.

On $\mathcal F_{xy}$ for $\omega$, the sites $\pi^i(x)$ and $\pi^{-i}(y)$ differ from $x$ and
$y$ for $i\geq1$. For $\pi'=\tau\pi$ we therefore have
\[
 \pi'^{\,i}(x)=\pi^i(x),\qquad \pi'^{\,-i}(x)=\pi^{-i}(y)\qquad(i\geq1).
\]
The configurations $\omega$ and $\omega'$ differ only on the finitely many edges
with both endpoints in $\Gamma$, so $\phi^{(n)}(\theta_u\omega')=\phi^{(n)}(\theta_u\omega)$ for all
but finitely many sites $u$. The sequences $(\pi^i(x))_{i\geq1}$ and
$(\pi^{-i}(y))_{i\geq1}$ are injective. We apply \eqref{eq:two-sided-ergodic} to $\omega'$ at $x$ and get
\[
\begin{aligned}
 \bar\phi^{(n)}(\theta_x\omega')&=\lim_k\frac1k\sum_{i=1}^k\phi^{(n)}(\theta_{\pi^i(x)}\omega)
 =\bar\phi^{(n)}(\theta_x\omega),\\
 \bar\phi^{(n)}(\theta_x\omega')&=\lim_k\frac1k\sum_{i=1}^k\phi^{(n)}(\theta_{\pi^{-i}(y)}\omega)
 =\bar\phi^{(n)}(\theta_y\omega).
\end{aligned}
\]
Hence $\bar\phi^{(n)}(\theta_x\omega)=\bar\phi^{(n)}(\theta_y\omega)$ for $\mathbb P$-almost every
$\omega\in G\cap\mathcal F_{xy}$. Since $\mathbb P(G)=e^{-b_0\delta}\to1$ as $\delta\downarrow0$, the identity holds almost surely on
$\mathcal F_{xy}$. Now let $n\to\infty$. The maps $\theta_u$ preserve $\mathbb P$, so that
$\bar\phi^{(n)}\circ\theta_u\to\phi_u$ in $L^2(\mathbb P)$ for every $u$, and almost surely along a
subsequence. This shows $\phi_x=\phi_y$ almost surely on $\mathcal F_{xy}$. If $x$ and $y$ are in the
same infinite cycle, $\phi_x=\phi_y$ holds by assumption.

We have proved that almost surely $\phi_x$ has the same value for all $x$ with $n_x(\pi)=\infty$. Since
$\phi_x\geq0$, with $\phi_x=0$ if $n_x(\pi)<\infty$, this value is $a(\omega)=\sup_x\phi_x(\omega)$, and we
have $a(\omega)=0$ if there is no infinite cycle. The function $a$ satisfies $a\circ\theta_u=a$ for all
$u$. The translations act ergodically, because the $\omega_e$ are independent and identically
distributed, and therefore $a$ is almost surely constant.
\end{proof}

We can apply Lemma~\ref{lem:common} to $\phi_0(\omega)=\mathbb E_*[A^\infty_0\mid\omega]$. By translation
invariance $\phi_x$ is a version of $\mathbb E_*[A^\infty_x\mid\omega]$, and since $\pi(x)$ is a function
of $\omega$, \eqref{eq:limit-flags} implies $\phi_x=\phi_{\pi(x)}$ for all $x$ and $\phi_x=0$ if
$n_x(\pi)<\infty$. It follows that there is a number $a\in[0,1]$ with
\begin{equation}\label{eq:cond-A}
 \mathbb E_*[A^\infty_x\mid\omega]=a\,\ind_{\{n_x(\pi)=\infty\}}\qquad\text{for all }x,\ \text{almost surely}.
\end{equation}
For $0\notin D+\Xi$, \eqref{eq:ground-avoid} for $A=\{0\}$ and $E=(D+\Xi)\times\mathbb T_b$ gives
$\Pp(A_0=0)\leq\mathfrak p$. Hence $\widehat{\mathbb E}_LA_0\geq1-\mathfrak p$, and by
\eqref{eq:limit-flags}
\[
 1-\mathfrak p\leq\mathbb E_*A^\infty_0\leq\mathbb P(n_0(\pi)=\infty)=\rho_\beta .
\]

Now let $\tau$ be a fixed permutation of $\mathbb Z^d$ that moves only finitely many sites. For large $L$ we also write $\tau$ for the permutation of $\T$ that maps the image of $x$ to the image of $\tau(x)$ for these sites
$x$ and fixes all other sites. Let $A^\tau_x$ be the indicator that the cycle of $x$
under $\tau\pi_L$ contains a site $y$ with $\chi_y=1$. Along the chosen
subsequence we show
\begin{equation}\label{eq:tilt}
 \lim_{L\to\infty}\widehat{\mathbb P}_L(A_x^\tau=1)
    =a\,\mathbb P\bigl(n_x(\tau\pi)=\infty\bigr)\leq a .
\end{equation}
For $\tau$ the identity this follows from \eqref{eq:cond-A}, since $A_x$ is local.
Otherwise choose $\Gamma$ and edges $f_1,\ldots,f_k$ for $\tau$ as in
\eqref{eq:tau-word}, let $\delta\in(0,\beta)$, and let $G=G_0$ and $W=W_0$. For large $L$
these events and their probabilities $p_G,p_W>0$ are the same on $\mathbb Z^d$ and
on $\T$. Let $f$ be a function of a permutation and of $\chi$ with values in
$[0,1]$. Given $\Xi$ with $(D+\Xi)\cap\Gamma=\varnothing$ the identity
\eqref{eq:chain-coupling} holds. Since $\Xi$ is independent of $(\omega_e)_e$ and
$\widehat{\mathbb P}_L((D+\Xi)\cap\Gamma\neq\varnothing)\leq|\Gamma|M/N$,
\begin{equation}\label{eq:fixedword}
 \Bigl|\widehat{\mathbb E}_L[\ind_G f(\tau\pi_L,\chi)]
  -\frac{p_G}{p_W}\widehat{\mathbb E}_L[\ind_W f(\pi_L,\chi)]\Bigr|
 \leq \frac{2p_G |\Gamma| M}N .
\end{equation}
Let $f(\sigma,\chi)$ be the indicator that the cycle of $x$ under $\sigma$ contains a
site $y$ with $\chi_y=1$, so that $f(\tau\pi_L,\chi)=A^\tau_x$ and $f(\pi_L,\chi)=A_x$.
The function $\ind_WA_x$ is local. By \eqref{eq:cond-A} and by
\eqref{eq:chain-coupling} on $\mathbb Z^d$ for $f(\sigma)=\ind_{\{n_x(\sigma)=\infty\}}$, along the
subsequence,
\[
 \frac{p_G}{p_W}\widehat{\mathbb E}_L[\ind_W A_x]\to
 \frac{p_G}{p_W}\mathbb E_*[\ind_W A_x^\infty]
 =\frac{p_G}{p_W}\,a\,\mathbb P\bigl(W,\ n_x(\pi)=\infty\bigr)
 =a\,\mathbb P\bigl(G,\ n_x(\tau\pi)=\infty\bigr).
\]
With \eqref{eq:fixedword} and $1-p_G\leq b_0\delta$ we get
\[
 \limsup_{L\to\infty}\bigl|\widehat{\mathbb P}_L(A_x^\tau=1)-a\,\mathbb P(n_x(\tau\pi)=\infty)\bigr|\leq2b_0\delta .
\]
The set $\Gamma$, the edges $f_i$ and $b_0$ do not depend on $\delta$. Letting $\delta\downarrow0$
proves \eqref{eq:tilt}.

Finally we show $a=1$. By \eqref{eq:tilt} it suffices to find for every $m\geq1$ a set $S_m$ of $m$ sites with
\[
 \lim_{m\to\infty}\limsup_{L\to\infty}\frac1{m!}\sum_\tau\widehat{\mathbb P}_L(A^\tau_0=0)=0 ,
\]
where $\tau$ runs over the permutations of $S_m$. We shall choose $S_m$ such that \eqref{eq:ground-return} applies to $S_m$. Let $g$ be the number of the arcs for $U=S_m$ that contain a site $y$ with
$\chi_y=1$. In \eqref{eq:many-arcs} we show that
$\widehat{\mathbb P}_L(g<\gamma m)\leq e^{-c_{\mathfrak p}m}+mM/N$ with constants $\gamma,c_{\mathfrak p}>0$ that do not depend on $m$. For a uniform permutation $\tau$ of $S_m$ the conditional probability of
$\{A^\tau_0=0\}$ given $(\omega_e)_e$ and $\Xi$ is at most $1/(g+1)$, and hence the average over $\tau$ above is at most
$1/(1+\gamma m)+\widehat{\mathbb P}_L(g<\gamma m)$.

Let $S_m=\{(ik_m,0,\ldots,0):0\leq i<m\}$, where the integer $k_m\geq1$ is so large that
$2d(1+k_m/2)^\alpha\geq m$. For large $L$ the distances between sites of $S_m$ are the same in $\T$ and in
$\mathbb Z^d$. A ball of radius $a'<k_m/2$ contains at most one site of $S_m$, and a ball of radius
$a'\geq k_m/2$ contains at most $m\leq2d(1+a')^\alpha$ sites of $S_m$. Hence $S_m$ is sparse, and
$|S_m|=m\leq h_L$ for large $L$.

Let $T=S_m\times\{0\}$, and for $i\in S_m$ let $Y_i$ be the indicator of the event that the trajectory from
$(i,0)$ visits $T$ at a positive time before it visits $(D+\Xi)\times\mathbb T_b$. In the doubled time scale these are the variables $Y_i$
of Section~\ref{sec:setting} with $E=(D+\Xi)\times\mathbb T_b$. For every value of $\Xi$ with
$(D+\Xi)\cap S_m=\varnothing$ we can apply \eqref{eq:ground-return} with $A=S_m$, $t_0=0$ and
$\mathcal M=\varnothing$, and get $\sum_{i\in S_m}\Ee Y_i\leq\mathfrak pm$.
Let $u>0$. We use $e^{uY_i}=1+(e^u-1)Y_i$, Lemma~\ref{lem:prod} and the inequality between the
arithmetic and the geometric mean,
\begin{align*}
 \Ee \exp\Bigl(u\sum_{i\in S_m}Y_i\Bigr)
 &= \sum_{J\subseteq S_m}(e^u-1)^{|J|}\,\Ee\prod_{i\in J}Y_i
 \leq\prod_{i\in S_m}\bigl(1+(e^u-1)\Ee Y_i\bigr)\\
 &\leq \Bigl(1+(e^u-1)\frac1m\sum_{i\in S_m}\Ee Y_i\Bigr)^m
 \leq (1-\mathfrak p+\mathfrak pe^u)^m .
\end{align*}

Now consider the arcs for $U=S_m$. The trajectory from $(i,0)$ runs through the trajectories of the sites of the arc of
$i$ and reaches $T$ for the first time at the point $(\sigma_{S_m}(i),0)$. We therefore have $Y_i=1$ if and only if
$\chi_y=0$ for all sites $y$ of this arc. Let $S_m^\chi$ be the set of the other $i\in S_m$, that is, those with $Y_i=0$,
and let $g=|S_m^\chi|=m-\sum_{i\in S_m}Y_i$. To show that $g$ is large we put $\gamma=(1-\mathfrak p)/2$ and
$\Lambda(u)=(1-\gamma)u-\log(1-\mathfrak p+\mathfrak pe^u)$. From $\Lambda(0)=0$ and
$\Lambda'(0)=1-\gamma-\mathfrak p=\gamma>0$ it follows that $c_{\mathfrak p}=\Lambda(u)>0$ if $u>0$ is small, and we fix
such a $u$. We have $\widehat{\mathbb P}_L((D+\Xi)\cap S_m\neq\varnothing)\leq mM/N$, and Markov's inequality for
$\exp(u\sum_iY_i)$ implies
\begin{equation}\label{eq:many-arcs}
 \widehat{\mathbb P}_L(g<\gamma m)
 \leq\widehat{\mathbb P}_L\Bigl(\sum_{i\in S_m}Y_i>(1-\gamma)m\Bigr)
 \leq e^{-c_{\mathfrak p}m}+\frac{mM}N .
\end{equation}

Now let $\tau$ be a uniform permutation of $S_m$ which is independent of $(\omega_e)_e$ and $\Xi$. Given
$(\omega_e)_e$ and $\Xi$, the permutation $\tau\sigma_{S_m}$ of $S_m$ is uniform as well, and by the bijection
after \eqref{eq:arc-rule} we have $A^\tau_0=1$ if and only if the cycle of $0$ under
$\tau\sigma_{S_m}$ contains an element of $S_m^\chi$. This is the case if $0\in S_m^\chi$. Otherwise, by
\eqref{eq:induced-uniform}, the permutation of $S_m^\chi\cup\{0\}$ induced by
$\tau\sigma_{S_m}$ is uniform, and $A^\tau_0=0$ exactly when $0$ is a fixed point of it.
Hence $\mathbb P(A^\tau_0=0\mid(\omega_e)_e,\Xi)\leq1/(g+1)$, and with \eqref{eq:many-arcs}
\[
 \frac1{m!}\sum_{\tau}\widehat{\mathbb P}_L(A_0^\tau=0)
 \leq\widehat{\mathbb E}_L\frac1{g+1}
 \leq\frac1{1+\gamma m}+e^{-c_{\mathfrak p}m}+\frac{mM}N,
\]
and by \eqref{eq:tilt} each term on the left has limit at least $1-a$. Letting $L\to\infty$ and then $m\to\infty$ we obtain
$1-a\leq0$, and hence $a=1$.

\begin{proof}[Proof of Proposition~\ref{prop:identify}]
By \eqref{eq:limit-flags} we have $A^\infty_x\leq\ind_{\{n_x(\pi)=\infty\}}$, and by \eqref{eq:cond-A} with $a=1$ both sides have the same expectation under
$\mathbb P_*$. They are therefore equal $\mathbb P_*$-almost surely for every $x$, which means that $(\omega,A^\infty)$ has under $\mathbb P_*$ the law of
$(\omega,(\ind_{\{n_x(\pi)=\infty\}})_x)$ under $\mathbb P$. Since this law is the same for all convergent subsequences, we have along the full
sequence
\begin{equation}\label{eq:joint-limit}
 \bigl((\omega_e)_e,(A_x)_x\bigr)\text{ under }\widehat{\mathbb P}_L\ \Longrightarrow\
 \bigl(\omega,(\ind_{\{n_x(\pi)=\infty\}})_x\bigr)\text{ under }\mathbb P .
\end{equation}
In particular $\widehat{\mathbb E}_LA_0\to\mathbb P(n_0(\pi)=\infty)=\rho_\beta$, which is the first limit
in \eqref{eq:gridlimit}.

For the second limit let $k,\lambda\geq1$, and let $L$ be so large that $\eta N>k$ and $L>2\lambda+2$. We have
\[
\begin{aligned}
 \widehat{\mathbb P}_L(A_0=0,\ n_0(\pi_L)>\eta N)
 &\leq\widehat{\mathbb P}_L(n_0(\pi_L)>k)-\widehat{\mathbb P}_L(A_0=1,\ n_0(\pi_L)>k)\\
 &=\Pp(n_0(\pi_L)>k)-\widehat{\mathbb E}_L A_0+\widehat{\mathbb P}_L(A_0=1,\ n_0(\pi_L)\leq k).
\end{aligned}
\]
Suppose that $A_0=1$, $n_0(\pi_L)\leq k$ and that $\mathcal B_{\lambda,k}$ does not occur. By \eqref{eq:local-perm} the positions of all sites
of the cycle of $0$ during $[0,\beta]$ are in $B_{\lambda-1}(0)$, and one of them is in $D+\Xi$, since $A_0=1$. Hence
\[
 \widehat{\mathbb P}_L(A_0=1,\ n_0(\pi_L)\leq k)
 \leq\mathbb P(\mathcal B_{\lambda,k})+\widehat{\mathbb P}_L\bigl((D+\Xi)\cap B_\lambda(0)\neq\varnothing\bigr)
 \leq\mathbb P(\mathcal B_{\lambda,k})+\frac{|B_\lambda(0)|M}N .
\]
For $L\to\infty$ we use \eqref{eq:local-k} and $\widehat{\mathbb E}_LA_0\to\rho_\beta$ and get
\[
 \limsup_{L\to\infty}\widehat{\mathbb P}_L(A_0=0,\ n_0(\pi_L)>\eta N)
 \leq\mathbb P(n_0(\pi)>k)-\rho_\beta+\mathbb P(\mathcal B_{\lambda,k}).
\]
The left side does not depend on $\lambda$ and $k$. The right side tends to $\mathbb P(n_0(\pi)>k)-\rho_\beta$ as $\lambda\to\infty$, and this
difference tends to zero as $k\to\infty$.
\end{proof}

\begin{proof}[Proof of Theorem~\ref{th:main}]
Let $D=D_L$ be a sequence of admissible sets. Since
\[
 \Pp(n_0(\pi_L)>K_L)\geq\widehat{\mathbb P}_L(A_0=1,\ n_0(\pi_L)>K_L)
 =\widehat{\mathbb E}_LA_0-\widehat{\mathbb P}_L(A_0=1,\ n_0(\pi_L)\leq K_L),
\]
\eqref{eq:smallcount} and Proposition~\ref{prop:identify} give
$\liminf_L\Pp(n_0(\pi_L)>K_L)\geq\rho_\beta$. For fixed $k$ and $K_L\geq k$ we have
$\Pp(n_0(\pi_L)>K_L)\leq\Pp(n_0(\pi_L)>k)$, which tends to $\mathbb P(n_0(\pi)>k)$ by
\eqref{eq:local-k}. Letting $k\to\infty$ gives $\Pp(n_0(\pi_L)>K_L)\to\rho_\beta$. Hence
\begin{align*}
 \widehat{\mathbb E}_L\bigl|A_0-\ind_{\{n_0(\pi_L)>K_L\}}\bigr|
 &=\widehat{\mathbb P}_L(A_0=0,\ n_0(\pi_L)>K_L)+\widehat{\mathbb P}_L(A_0=1,\ n_0(\pi_L)\leq K_L)\\
 &=\Pp(n_0(\pi_L)>K_L)-\widehat{\mathbb E}_L A_0+2\widehat{\mathbb P}_L(A_0=1,\ n_0(\pi_L)\leq K_L)
 \longrightarrow0.
\end{align*}
As for \eqref{eq:smallcount}, the left side equals
$\Ee\sum_{\mathfrak C}s_{\mathfrak C}|\ind_{\{h_{\mathfrak C}(D)>0\}}-\ind_{\{|\mathfrak C|>K_L\}}|$. On the right, the first term
does not depend on $D$, and by \eqref{eq:gridlimit} and \eqref{eq:goal-counted} the other two converge uniformly over all admissible $D$.
We have thus shown that
\begin{equation}\label{eq:pd-mismatch}
 \sup_{D\text{ admissible}}\Ee\sum_{\mathfrak C} s_{\mathfrak C}
 \bigl|\ind_{\{h_{\mathfrak C}(D)>0\}}-\ind_{\{|\mathfrak C|>K_L\}}\bigr|
 \longrightarrow0 .
\end{equation}

For the convergence in law let $D=D_0$. Under $\widehat{\mathbb P}_L$ the set $D_0+\Xi$ is a uniformly chosen translate of $D_0$, and hence the law of the pair
$(A_x,n_x(\pi_L))$ does not depend on $x$. For every finite set $S\subset\mathbb Z^d$ it follows that
\[
 \widehat{\mathbb P}_L\bigl(A_x\neq\ind_{\{n_x(\pi_L)>K_L\}}\text{ for some }x\in S\bigr)
 \leq|S|\,\widehat{\mathbb E}_L\bigl|A_0-\ind_{\{n_0(\pi_L)>K_L\}}\bigr|\longrightarrow0 .
\]
We can therefore replace $A_x$ by $\ind_{\{n_x(\pi_L)>K_L\}}$ in \eqref{eq:joint-limit}, and this shows that the vectors $(\ind_{\{n_x(\pi_L)>K_L\}})_{x\in S}$ converge in
law to $(\ind_{\{n_x(\pi)=\infty\}})_{x\in S}$, jointly with the Poisson processes of every finite set of edges. The random site $\Xi$ does not enter these variables, so that we may
write $\Pp$ in place of $\widehat{\mathbb P}_L$, and the second statement of Theorem~\ref{th:main} is proved.

The first statement \eqref{eq:full} follows from the second one. Let $Q=\{0,\ldots,n-1\}^d$ with $n\geq1$. The average over $\T$ can be computed by first
averaging over a translate of $Q$ and then over all translates,
\[
 Z_L(K_L)-\rho_\beta=\frac1N\sum_{z\in\T}\Bigl(\frac1{|Q|}\sum_{x\in Q+z}\ind_{\{n_x(\pi_L)>K_L\}}-\rho_\beta\Bigr).
\]
We square this, use Jensen's inequality for the average over $z$ and take the expectation, which is the same for all $z$,
\[
\begin{aligned}
 \Ee[(Z_L(K_L)-\rho_\beta)^2]
 &\leq\Ee\Bigl[\Bigl(\frac1{|Q|}\sum_{x\in Q}\ind_{\{n_x(\pi_L)>K_L\}}-\rho_\beta\Bigr)^2\Bigr]\\
 &\longrightarrow\mathbb E\Bigl[\Bigl(\frac1{|Q|}\sum_{x\in Q}\ind_{\{n_x(\pi)=\infty\}}-\rho_\beta\Bigr)^2\Bigr]\qquad(L\to\infty),
\end{aligned}
\]
where the limit exists by the convergence in law for $S=Q$. For $n\to\infty$ the last expectation tends to zero by the mean ergodic theorem, because
$\ind_{\{n_x(\pi)=\infty\}}=\ind_{\{n_0(\pi)=\infty\}}\circ\theta_x$ and the translations $\theta_x$ act ergodically.
\end{proof}

\subsection{The Poisson-Dirichlet law and the proof of Theorem~\ref{th:pd}}\label{sec:pd-extra}
Let $d$, $\beta$ and $K_L$ be as in Theorem~\ref{th:pd}, let $\rho=\rho_\beta$, let $l,r,R,V$ be as in
Section~\ref{sec:weighted-chaining}, and let $j=j_L$. We choose $z$ uniformly on $\T$ and
$(\mathsf o_1,\ldots,\mathsf o_j)$ uniformly among the sequences of $j$ distinct sites of $B_r(0)$,
independently of each other and of $(\omega_e)_e$. While $\Pp$ and $\Ee$ refer to $(\omega_e)_e$ alone,
$\mathbb P$ and $\mathbb E$ denote the joint law of $(\omega_e)_e$ and all additional random variables. Put
\[
 \mathsf O=\{z+\mathsf o_i:1\leq i\leq j\},\qquad
 \mathsf W=\sum_{\mathfrak C:\mathfrak C\cap\mathsf O\neq\varnothing}s_{\mathfrak C} .
\]

For a finite or summable sequence $x=(x_i)_i$ of nonnegative numbers let
$x^\downarrow$ be its entries in decreasing order, followed by zeros. For every integer
$j\geq1$ let $\mathbf p_j=(p_{j,i})_{i\geq1}$ be the sequence $x^\downarrow$ for the cycle lengths
of a uniform permutation of $\{1,\ldots,j\}$, divided by $j$. We want to compare $\mathbf s_L$ with $\rho\mathbf p_j$ for $j=j_L$. In
Lemma~\ref{lem:pd-couple} we multiply $\pi_L$ by a
uniform permutation of $\mathsf O$. Let $\mathbf s'_L$ be the sequence $x^\downarrow$ for the cycle lengths of the product, divided by $N$. By \eqref{eq:chain-bounded}
we have $|\mathbb EF(\mathbf s'_L)-\Ee F(\mathbf s_L)|\leq Cl^{-2}$ for $|F|\leq1$. The cycles of the product that meet $\mathsf O$ consist of the arcs of the
sites of $\mathsf O$, joined by a uniform permutation of $j$ elements, in which two given elements lie in one cycle with probability $1/2$. If the
arcs have $Nb_1,\ldots,Nb_j$ sites, we have $\sum_ib_i=\mathsf W$ and
\[
 \mathbb E\|\mathbf s'_L\|_2^2=\mathbb E\sum_{\mathfrak C:\mathfrak C\cap\mathsf O=\varnothing}s_{\mathfrak C}^2
 +\frac12\,\mathbb E\sum_{i=1}^jb_i^2+\frac12\,\mathbb E\mathsf W^2 .
\]
Lemma~\ref{lem:pd-visible} gives $\liminf_L\mathbb E\mathsf W\geq\rho$, and
Lemma~\ref{lem:pd-square} gives $\limsup_L\Ee\|\mathbf s_L\|_2^2\leq\rho^2/2$. It follows that the first two terms on the right side tend to zero and
that $\mathbb E(\mathsf W-\rho)^2\to0$. We deduce in Lemma~\ref{lem:pd-couple} that $\mathbf s'_L$ and $\mathbf p_j$ can be constructed on one probability space such that
$\mathbb E\|\mathbf s'_L-\rho\mathbf p_j\|_2^2\to0$.

\begin{lemma}\label{lem:pd-visible}
If $K_L\to\infty$ and $K_L=o(N)$, then
\begin{equation}\label{eq:pd-sample}
 \mathbb E\sum_{\substack{\mathfrak C:|\mathfrak C|>K_L\\ \mathfrak C\cap\mathsf O=\varnothing}}s_{\mathfrak C}\to0 .
\end{equation}
In particular $\liminf_L\mathbb E\mathsf W\geq\rho$.
\end{lemma}

\begin{proof}
Let $\mathcal B=\{\mathfrak C\in\mathcal C_L:|\mathfrak C|>K_L,\ \mathfrak C\cap\mathsf O=\varnothing\}$. We first show with the set $D_0$ that $\mathbb E\sum_{\mathfrak C\in\mathcal B}f_{B_R(z)}(\mathfrak C)\to0$, and deduce
$\mathbb E\sum_{\mathfrak C\in\mathcal B}s_{\mathfrak C}\to0$ with a second admissible set $D_1\subseteq B_{R/2}(z)$.

Let $k\geq2$ be a fixed integer, and let $\mathcal V_z$ be the set of
Section~\ref{sec:weighted-chaining} for $D=D_0$ and $\mathfrak w=1/k$. Given $(\omega_e)_e$
and $z$, a cycle $\mathfrak C\in\mathcal V_z$ has $|\mathfrak C\cap B_r(z)|\geq V/k$, and
\[
 \mathbb P\bigl(\mathfrak C\cap\mathsf O=\varnothing\bigm|(\omega_e)_e,z\bigr)
 =\prod_{i=0}^{j-1}\Bigl(1-\frac{|\mathfrak C\cap B_r(z)|}{V-i}\Bigr)\leq\Bigl(1-\frac1k\Bigr)^j .
\]
We split $\mathcal B$ into the cycles in $\mathcal V_z$, the cycles $\mathfrak C\notin\mathcal V_z$ with
$h_{\mathfrak C}(D_0)>0$, and the cycles with $h_{\mathfrak C}(D_0)=0$. Since $\sum_{\mathfrak C}f_{B_R(z)}(\mathfrak C)=1$, the
first part contributes at most $(1-1/k)^j$ to
$\mathbb E\sum_{\mathfrak C\in\mathcal B}f_{B_R(z)}(\mathfrak C)$. The second part contributes at most
$P_L(1/k)\leq C/k$ by \eqref{eq:chain-large-rate}. The third part consists of
cycles with $|\mathfrak C|>K_L$ and $h_{\mathfrak C}(D_0)=0$. By $\mathbb E_zf_{B_R(z)}(\mathfrak C)=s_{\mathfrak C}$ and
\eqref{eq:pd-mismatch} it contributes $o(1)$. Hence
\[
 \mathbb E\sum_{\mathfrak C\in\mathcal B}f_{B_R(z)}(\mathfrak C)
 \leq \Bigl(1-\frac1k\Bigr)^j+\frac Ck+o(1)\qquad(L\to\infty).
\]
We let $L\to\infty$, so that $j\to\infty$, and then $k\to\infty$. With
$\mathsf S=B_R(z)\cap\bigcup_{\mathfrak C\in\mathcal B}\mathfrak C$ this gives
\begin{equation}\label{eq:pd-missed-local}
 \mathbb E\,|\mathsf S|=o(|B_R(0)|).
\end{equation}

Put $k_0=\lfloor R/(2q_L)\rfloor$. Let $\mathsf y$ be uniform in $\{0,\ldots,k_0-1\}^d$, independent
of $(\omega_e)_e$, $z$ and $(\mathsf o_i)_i$, and put
\[
 D_1=z+\mathsf y+k_0\{0,\ldots,q_L-1\}^d .
\]
We have $D_1\subseteq z+\{0,\ldots,q_Lk_0-1\}^d\subseteq B_{R/2}(z)$. For fixed $z$, each site $y$ of
$z+\{0,\ldots,q_Lk_0-1\}^d$ belongs to $D_1$ for exactly one value of $\mathsf y$, so that
$\mathbb P(y\in D_1\mid z)=k_0^{-d}$.

We check \eqref{eq:admissible} for $D_1$, for all values of $z$ and $\mathsf y$. We
have $|D_1|=q_L^d=M$. Distances in $B_{R/2}(z)$ are the distances in $\mathbb Z^d$, since
$R=o(L)$. Two sites of $D_1$ have distance at least
$k_0\geq c(\log L)^{21/20-1/d}>(\log L)^{1/2}$ for large $L$. At most $C_dh^{d-1}$
sites of $D_1$ have distance $k_0h$ from a given site $v\in D_1$, and no other
distances occur. Since $q_Lk_0\geq R/4$ for large $L$,
\[
\begin{aligned}
 \sum_{w\in D_1\setminus\{v\}}(1+\dist(v,w))^{-49/50}
 &\leq C_d k_0^{-49/50}\sum_{h=1}^{q_L-1}h^{d-1-49/50}\\
 &\leq C_d M (q_Lk_0)^{-49/50}\leq C_dMR^{-49/50},
\end{aligned}
\]
which tends to zero, since $(21/20)(49/50)>1$ and $M\leq Cl$.

Let $\mathsf m_x$ be the number of times $t\in[0,\beta]$ with $\pi_t(x)\neq\pi_{t-}(x)$. It is
Poisson with mean $2d\beta$. During $[0,\beta]$ the site $x$ has at most $1+\mathsf m_x$
positions, and since $\mathsf y$ is independent of $(\omega_e)_e$, $z$ and $(\mathsf o_i)_i$,
\[
 \mathbb P\bigl(\chi_x(D_1)=1\bigm|(\omega_e)_e,z,(\mathsf o_i)_i\bigr)\leq(1+\mathsf m_x)k_0^{-d}.
\]
Put
$\mathsf H=\sum_{\mathfrak C\in\mathcal B}h_{\mathfrak C}(D_1)=\sum_{x\in\bigcup_{\mathfrak C\in\mathcal B}\mathfrak C}\chi_x(D_1)$. The sites
$x\in\mathsf S$ contribute to $\mathbb E\mathsf H$ at most
\[
 k_0^{-d}\,\mathbb E\sum_{x\in\mathsf S}(1+\mathsf m_x)
 \leq k_0^{-d}(\mathbb E |\mathsf S|)^{1/2}
       \Bigl(\mathbb E\sum_{x\in B_R(z)}(1+\mathsf m_x)^2\Bigr)^{1/2}
 =o\bigl(k_0^{-d}|B_R(0)|\bigr)=o(M),
\]
by the Cauchy-Schwarz inequality, \eqref{eq:pd-missed-local},
$\mathbb E(1+\mathsf m_x)^2\leq C_\beta$ and $|B_R(0)|\leq C_dk_0^dM$. If $\dist(x,z)=h>R$ and
$\pi_t(x)\in D_1\subseteq B_{R/2}(z)$ for some $t\leq\beta$, then $\mathsf m_x\geq h-R/2\geq h/2$. With a Poisson variable $\mathsf m$ of mean $2d\beta$, the sites outside
$B_R(z)$ contribute at most
$C_d\sum_{h>R}h^{d-1}\mathbb P(\mathsf m\geq h/2)=o(1)$. Hence $\mathbb E\mathsf H=o(M)$.

We can now estimate the mass of $\mathcal B$. The set $D_1$ is admissible and independent of $(\omega_e)_e$. For the cycles that visit $D_1$ the
inequality \eqref{eq:flag-cs} with $U=\T$ and $\mathcal A=\mathcal B$ gives
\[
 \mathbb E\sum_{\substack{\mathfrak C\in\mathcal B\\h_{\mathfrak C}(D_1)>0}}s_{\mathfrak C}
 \leq \Bigl(\frac CM\,\mathbb E\mathsf H\Bigr)^{1/2}=o(1).
\]
For the other cycles we condition on $z$ and $\mathsf y$, which determine $D_1$. Since $|\mathfrak C|>K_L$ for all $\mathfrak C\in\mathcal B$, it follows from
\eqref{eq:pd-mismatch} that
\[
 \mathbb E\sum_{\substack{\mathfrak C\in\mathcal B\\h_{\mathfrak C}(D_1)=0}}s_{\mathfrak C}
 \leq\sup_{D\text{ admissible}}\Ee\sum_{\substack{\mathfrak C:|\mathfrak C|>K_L\\h_{\mathfrak C}(D)=0}}s_{\mathfrak C}\longrightarrow0 ,
\]
and \eqref{eq:pd-sample} follows. Finally
$Z_L(K_L)=\sum_{\mathfrak C:|\mathfrak C|>K_L}s_{\mathfrak C}\leq\mathsf W+\sum_{\mathfrak C\in\mathcal B}s_{\mathfrak C}$, and \eqref{eq:full} gives
$\Ee Z_L(K_L)\to\rho$. Hence
\[
 \liminf_{L\to\infty}\mathbb E\mathsf W\geq\lim_{L\to\infty}\Ee Z_L(K_L)-\lim_{L\to\infty}\mathbb E\sum_{\mathfrak C\in\mathcal B}s_{\mathfrak C}=\rho .
 \qedhere
\]
\end{proof}

\begin{lemma}\label{lem:pd-square}
$\limsup_L\Ee\|\mathbf s_L\|_2^2\leq\rho^2/2$.
\end{lemma}

\begin{proof}
Let $v_z$, $t_z$ and $\bar t_z$ be defined with $D=D_0$, and put $\mu_L=\mathbb E_z\bar t_z$. For the cycles that visit $D_0$ we have seen in the proof of
Proposition~\ref{prop:counted-small} that $s_{\mathfrak C}=\mathbb E_zv_z(\mathfrak C)$. Since $\sum_{\mathfrak C}v_z(\mathfrak C)=t_z$, the expected mass of these cycles is $\mu_L$, and
$\mu_L\to\rho$ by \eqref{eq:gridlimit}. The Cauchy-Schwarz inequality for the average over $z$ gives
\[
 s_{\mathfrak C}^2=\Bigl(\mathbb E_z\sqrt{\bar t_z}\,\frac{v_z(\mathfrak C)}{\sqrt{\bar t_z}}\Bigr)^2
 \leq\mathbb E_z\bar t_z\cdot\mathbb E_z\frac{v_z(\mathfrak C)^2}{\bar t_z}
 =\mu_L\,\mathbb E_z\frac{v_z(\mathfrak C)^2}{\bar t_z}\qquad(h_{\mathfrak C}(D_0)>0).
\]
Summation over these cycles leads to $\|v_z\|_2^2$, whose expectation is estimated in \eqref{eq:chain-single}. With $\mu_L\leq1$ we obtain
\[
 \Ee\sum_{\mathfrak C:h_{\mathfrak C}(D_0)>0}s_{\mathfrak C}^2
 \leq\mu_L\,\mathbb E_z\Ee\frac{\|v_z\|_2^2}{\bar t_z}
 \leq\frac{\mu_L^2}2+C\epsilon_L .
\]
For the cycles with $h_{\mathfrak C}(D_0)=0$ we use $s_{\mathfrak C}^2\leq s_{\mathfrak C}K_L/N$ if $|\mathfrak C|\leq K_L$, and $s_{\mathfrak C}^2\leq s_{\mathfrak C}$ otherwise. This gives
\[
 \Ee\|\mathbf s_L\|_2^2
 \leq\frac{\mu_L^2}2+C\epsilon_L
 +\Ee\sum_{\substack{\mathfrak C:|\mathfrak C|>K_L\\h_{\mathfrak C}(D_0)=0}}s_{\mathfrak C}+\frac{K_L}N .
\]
The third term tends to zero by \eqref{eq:pd-mismatch}, and the lemma follows.
\end{proof}

Let $\mathcal S$ be the
set of decreasing nonnegative sequences with sum one, with the Borel
$\sigma$-algebra of $\ell^1$. For a permutation $\sigma$ of $\T$ let $\mathbf c(\sigma)\in\mathcal S$ be the
sequence $x^\downarrow$ for the cycle lengths of $\sigma$ divided by $N$, so that
$\mathbf s_L=\mathbf c(\pi_L)$. In the following lemma $F$ runs over the measurable
functions from $\mathcal S$ to $[-1,1]$, and $\mathbf p_{j_L}$ is the sequence defined at the beginning of this subsection.

\begin{lemma}\label{lem:pd-couple}
There are random sequences $\mathbf s'_L\in\mathcal S$ and $\mathbf p_{j_L}$ on one probability
space such that for large $L$
\begin{align}
 \sup_{F}\bigl|\mathbb E F(\mathbf s'_L)-\Ee F(\mathbf s_L)\bigr|
 &\leq Cl^{-2},\label{eq:pd-comparison}\\
 \mathbb E\|\mathbf s'_L-\rho\mathbf p_{j_L}\|_2^2
 &\longrightarrow0 .\label{eq:pd-coupled}
\end{align}
Moreover $\Ee\|\mathbf s_L\|_2^2\to\rho^2/2$.
\end{lemma}

\begin{proof}
Let $\tau$ be a uniform permutation of $\{1,\ldots,j\}$ which is independent of $(\omega_e)_e$, $z$ and
$(\mathsf o_i)_i$. We define a permutation $\tau'$ of $\T$ by $\tau'(\mathsf o_i)=\mathsf o_{\tau(i)}$,
$1\leq i\leq j$, and $\tau'(x)=x$ for all other sites $x$. With its translate $\tau_z(x)=z+\tau'(x-z)$ we set
$\mathbf s'_L=\mathbf c(\tau_z\pi_L)$. Since $\tau'$ moves at most $j$ sites, all of them in $B_r(0)$, we can apply
\eqref{eq:chain-bounded} with $u_z=1$ to the function $F\circ\mathbf c$, for fixed $(\mathsf o_i)_i$ and
$\tau$, and get
\[
 \bigl|\mathbb E_z\Ee F(\mathbf c(\tau_z\pi_L))-\Ee F(\mathbf c(\pi_L))\bigr|\leq Cl^{-2}.
\]
The constant $C$ does not depend on $(\mathsf o_i)_i$ and $\tau$. We take the expectation over these variables and obtain \eqref{eq:pd-comparison}.

For \eqref{eq:pd-coupled} we condition on the $\sigma$-algebra $\mathcal F$ generated by $(\omega_e)_e$, $z$ and
$(\mathsf o_i)_i$, so that only $\tau$ is random. For $U=\mathsf O$ let $Nb_i$ be the number of sites of the arc of $z+\mathsf o_i$, $1\leq i\leq j$, and
let $\sigma$ be the permutation of $\{1,\ldots,j\}$ with
\[
 \sigma_{\mathsf O}(z+\mathsf o_i)=z+\mathsf o_{\sigma(i)}\qquad(1\leq i\leq j).
\] Since the arcs partition the cycles that meet $\mathsf O$, we
have $\sum_ib_i=\mathsf W$. By \eqref{eq:arc-rule}, in
$\tau_z\pi_L$ the arc of $z+\mathsf o_i$ is followed by the arc of
$\tau_z\sigma_{\mathsf O}(z+\mathsf o_i)=z+\mathsf o_{\tau\sigma(i)}$. Hence a cycle $\mathfrak c=(i_1,\ldots,i_m)$ of $\tau\sigma$
corresponds to the cycle of $\tau_z\pi_L$ that consists of the arcs of
$z+\mathsf o_{i_1},\ldots,z+\mathsf o_{i_m}$, and the mass of this cycle is $\sum_{i\in\mathfrak c}b_i$. The
cycles that do not meet $\mathsf O$ are the same for $\pi_L$ and $\tau_z\pi_L$. With
$\Sigma_0=\sum_{\mathfrak C:\mathfrak C\cap\mathsf O=\varnothing}s_{\mathfrak C}^2$ we get
\begin{equation}\label{eq:pd-norm-new}
 \|\mathbf s'_L\|_2^2=\Sigma_0+\sum_{\mathfrak c}\Bigl(\sum_{i\in\mathfrak c}b_i\Bigr)^2 ,
\end{equation}
where $\mathfrak c$ runs over the cycles of $\tau\sigma$. Given $\mathcal F$ the permutation $\tau\sigma$ is
uniform. We let $\mathbf p_j$ be the sequence $x^\downarrow$ for the numbers $|\mathfrak c|/j$.
Given $\mathcal F$ this sequence has the law of $\mathbf p_j$ defined at the beginning of this subsection.

By \eqref{eq:induced-uniform}, two distinct elements $i,i'$ lie in one cycle of
$\tau\sigma$ with conditional probability $1/2$, the probability that a uniform
permutation of $\{i,i'\}$ is the transposition. For $\mathcal F$-measurable real numbers
$\xi_1,\ldots,\xi_j$,
\[
 \sum_{\mathfrak c}\Bigl(\sum_{i\in\mathfrak c}\xi_i\Bigr)^2
 =\sum_{i,i'=1}^j\xi_i\xi_{i'}\ind_{\{i,i'\text{ lie in one cycle of }\tau\sigma\}},
\]
and hence
\begin{equation}\label{eq:pd-identity}
 \mathbb E\Bigl[\sum_{\mathfrak c}\Bigl(\sum_{i\in\mathfrak c}\xi_i\Bigr)^2
                  \Bigm|\mathcal F\Bigr]
 =\sum_{i=1}^j\xi_i^2+\frac12\sum_{i\neq i'}\xi_i\xi_{i'}
 =\frac12\sum_{i=1}^j \xi_i^2+\frac12\Bigl(\sum_{i=1}^j \xi_i\Bigr)^2 .
\end{equation}
With \eqref{eq:pd-norm-new} and $\xi_i=b_i$ we get
\begin{equation}\label{eq:pd-squared-new}
 \mathbb E[\|\mathbf s'_L\|_2^2\mid\mathcal F]
 =\Sigma_0+\tfrac12\sum_i b_i^2+\tfrac12\mathsf W^2 .
\end{equation}

We turn to the distance of $\mathbf s'_L$ and $\rho\mathbf p_j$. For a cycle $\mathfrak C$ of $\tau_z\pi_L$ let
\[
 x_{\mathfrak C}=\frac{|\mathfrak C|}N,\qquad
 y_{\mathfrak C}=\begin{cases}
  \rho|\mathfrak c|/j & \text{if }\mathfrak C\text{ corresponds to the cycle }\mathfrak c\text{ of }\tau\sigma,\\
  0 & \text{if }\mathfrak C\cap\mathsf O=\varnothing,
 \end{cases}
\]
so that $x^\downarrow=\mathbf s'_L$ and $y^\downarrow=\rho\mathbf p_j$. We have $\|x^\downarrow\|_2=\|x\|_2$ and
$\|y^\downarrow\|_2=\|y\|_2$, while $\sum_ix^\downarrow_iy^\downarrow_i\geq\sum_{\mathfrak C}x_{\mathfrak C}y_{\mathfrak C}$ by the rearrangement inequality. Writing
$\mathcal C'$ for the set of cycles of $\tau_z\pi_L$ we get
\[
 \|\mathbf s'_L-\rho\mathbf p_j\|_2^2\leq\sum_{\mathfrak C\in\mathcal C'}(x_{\mathfrak C}-y_{\mathfrak C})^2
 =\Sigma_0+\sum_{\mathfrak c}\Bigl(\sum_{i\in\mathfrak c}\Bigl(b_i-\frac\rho j\Bigr)\Bigr)^2 .
\]
We use \eqref{eq:pd-identity} with $\xi_i=b_i-\rho/j$, expand the squares, and use
\eqref{eq:pd-squared-new},
\begin{align}
 \mathbb E[\|\mathbf s'_L-\rho\mathbf p_j\|_2^2\mid\mathcal F]
 &\leq \Sigma_0+\frac12\sum_{i=1}^j\Bigl(b_i-\frac\rho j\Bigr)^2+\frac12(\mathsf W-\rho)^2
 \notag\\
 &=\mathbb E[\|\mathbf s'_L\|_2^2\mid\mathcal F]
      -\Bigl(1+\frac1j\Bigr)\rho\mathsf W+\Bigl(1+\frac1j\Bigr)\frac{\rho^2}2 .
 \label{eq:pd-key}
\end{align}
For $x\in\mathcal S$ we have $\|x\|_2^2\leq\|x\|_1\max_ix_i\leq1$. Hence \eqref{eq:pd-comparison}
for $F(x)=\|x\|_2^2$ gives $\mathbb E\|\mathbf s'_L\|_2^2=\Ee\|\mathbf s_L\|_2^2+O(l^{-2})$. With
Lemmas~\ref{lem:pd-visible} and~\ref{lem:pd-square},
\[
 \limsup_{L\to\infty}\mathbb E\|\mathbf s'_L-\rho\mathbf p_j\|_2^2
 \leq\limsup_{L\to\infty}\Ee\|\mathbf s_L\|_2^2-\rho\liminf_{L\to\infty}\mathbb E\mathsf W+\frac{\rho^2}2
 \leq\frac{\rho^2}2-\rho^2+\frac{\rho^2}2=0 .
\]
This proves \eqref{eq:pd-coupled}. The same bound holds for the expectation of
the middle line of \eqref{eq:pd-key}, whose three terms are nonnegative. Hence
\[
 \mathbb E\Sigma_0\to0,\qquad \mathbb E(\mathsf W-\rho)^2\to0,\qquad
 \mathbb E\sum_ib_i^2\leq2\,\mathbb E\sum_i\Bigl(b_i-\frac\rho j\Bigr)^2+\frac{2\rho^2}j\to0 .
\]
With \eqref{eq:pd-squared-new} and \eqref{eq:pd-comparison},
$\Ee\|\mathbf s_L\|_2^2=\mathbb E[\Sigma_0+\frac12\sum_ib_i^2+\frac12\mathsf W^2]+O(l^{-2})\to\rho^2/2$.
\end{proof}

\begin{proof}[Proof of Theorem~\ref{th:pd}]
We first show that $\mathbf p_j\Longrightarrow\mathbf P$ in $\ell^1$ and that $\mathbb E\sum_{i>m}p_{j,i}\leq2^{-m}$ for all $j,m\geq1$, see
\eqref{eq:pd-uniform}. Let $1\leq k\leq n$. To choose a permutation of $\{1,\ldots,n\}$ in which the cycle of $1$ has $k$ elements, we
choose the other $k-1$ elements of this cycle, their order, and a permutation of the remaining $n-k$ elements. There are
\[
 \binom{n-1}{k-1}(k-1)!\,(n-k)!=(n-1)!
\]
possibilities, a number that does not depend on $k$. In a uniform permutation the length of the cycle of $1$ is
therefore uniform on $\{1,\ldots,n\}$, and given this cycle the permutation of the other elements is uniform. For a
uniform permutation of $\{1,\ldots,j\}$ let $\mathfrak c_1$ be the cycle of $1$ and, for $i\geq2$, let $\mathfrak c_i$ be the cycle of
the smallest element of $\{1,\ldots,j\}\setminus(\mathfrak c_1\cup\cdots\cup\mathfrak c_{i-1})$, with $\mathfrak c_i=\varnothing$ if this
set is empty. Put $\mathsf k_i=|\mathfrak c_i|$, $\mathsf n_0=j$ and $\mathsf n_i=j-\mathsf k_1-\cdots-\mathsf k_i$ for $i\geq1$. We have shown that
\[
 \mathbb P(\mathsf k_i=k\mid\mathsf k_1,\ldots,\mathsf k_{i-1})=\frac1{\mathsf n_{i-1}}\qquad(1\leq k\leq\mathsf n_{i-1}).
\]
Such lengths can be constructed from the variables $U_i$ of Section~\ref{sec:results}. Put $V_i=1-U_i$. If $n\geq1$ is an integer,
$\lfloor nV_i\rfloor$ is uniform on $\{0,\ldots,n-1\}$ and hence $n-\lfloor nV_i\rfloor$ is uniform on $\{1,\ldots,n\}$. The numbers
\[
 \mathsf n_0=j,\qquad \mathsf n_i=\lfloor\mathsf n_{i-1}V_i\rfloor,\qquad\mathsf k_i=\mathsf n_{i-1}-\mathsf n_i\qquad(i\geq1)
\]
therefore have the same joint law as above. From now on we use these numbers and put $\mathbf p_j=((\mathsf k_i/j)_i)^\downarrow$, so that all sequences
$\mathbf p_j$, $j\geq1$, are defined on one probability space.

Let $\mathsf q_i=V_1\cdots V_i$ and $\mathsf q_0=1$. We have $P_i^*=U_i\mathsf q_{i-1}=\mathsf q_{i-1}-\mathsf q_i$, and we compare $\mathsf n_i$ with $j\mathsf q_i$. From
\[
 j\mathsf q_i-\mathsf n_i=(j\mathsf q_{i-1}-\mathsf n_{i-1})V_i+\bigl(\mathsf n_{i-1}V_i-\lfloor\mathsf n_{i-1}V_i\rfloor\bigr)\qquad(i\geq1)
\]
we see by induction that $0\leq j\mathsf q_i-\mathsf n_i\leq i$. Since $\mathsf k_i-jP_i^*=(j\mathsf q_i-\mathsf n_i)-(j\mathsf q_{i-1}-\mathsf n_{i-1})$, it follows that
\[
 \Bigl|\frac{\mathsf k_i}j-P_i^*\Bigr|\leq\frac ij\qquad(i,j\geq1).
\]
The sequence $(\mathsf q_m)_m$ is decreasing and $\mathbb E\mathsf q_m=2^{-m}$. Almost surely we therefore have $\mathsf q_m\to0$ and
$\sum_{i>m}P_i^*=\mathsf q_m$. Moreover $\sum_{i>m}\mathsf k_i=\mathsf n_m$, since $\mathsf k_i\geq1$ as long as $\mathsf n_{i-1}\geq1$. For every $m$ it
follows that
\[
 \sum_{i\geq1}\Bigl|\frac{\mathsf k_i}j-P_i^*\Bigr|
 \leq\sum_{i=1}^m\frac ij+\frac{\mathsf n_m}j+\mathsf q_m\leq\frac{m^2}j+2\mathsf q_m .
\]
We let $j\to\infty$ and then $m\to\infty$ and see that $(\mathsf k_i/j)_i\to(P_i^*)_i$ in $\ell^1$ almost
surely.

The same convergence holds for the sequences in decreasing order, because
\[
 \|x^\downarrow-y^\downarrow\|_1\leq\|x-y\|_1
\]
for all nonnegative summable sequences $x,y$. To prove this let first $x$ and $y$ be finite sequences of
the same length. Applying the same permutation to the entries of $x$ and of $y$ we may assume that $x$ is
decreasing. If $y_i<y_{i'}$ for some $i<i'$, we exchange $y_i$ and $y_{i'}$. By the inequality
$|a-c|+|b-d|\leq|a-d|+|b-c|$ for $a\geq b$ and $c\geq d$ this does not increase $\|x-y\|_1$, and
after finitely many such exchanges $y$ is decreasing. For summable $x$ let
$x^{(n)}=(x_1,\ldots,x_n,0,0,\ldots)$. We have
$(x^{(n)})^\downarrow\leq x^\downarrow$ entrywise, so
$\|x^\downarrow-(x^{(n)})^\downarrow\|_1=\|x\|_1-\|x^{(n)}\|_1\to0$, and the claim follows from the
finite case. With $\mathbf P=(P^*)^\downarrow$ we get $\mathbf p_j\to\mathbf P$ in $\ell^1$ almost surely.

The $m$ largest entries of $\mathbf p_j$ have at least the sum $\sum_{i\leq m}\mathsf k_i/j=1-\mathsf n_m/j$. The sum of
the other entries is therefore at most $\mathsf n_m/j\leq\mathsf q_m$, and we have shown that
\begin{equation}\label{eq:pd-uniform}
 \mathbf p_j\Longrightarrow\mathbf P\quad\text{in }\ell^1,
 \qquad \mathbb E\sum_{i>m}p_{j,i}\leq 2^{-m}\quad(j,m\geq1).
\end{equation}

We apply this to the sequences $\mathbf s'_L$ and $\mathbf p_j$ of Lemma~\ref{lem:pd-couple}. For $x\in\mathcal S$
put
\[
 \kappa_L(x)=\bigl(x_i\ind_{\{Nx_i>K_L\}}\bigr)_{i\geq1},\qquad
 \mathbf X'_L=\kappa_L(\mathbf s'_L),\qquad Z'_L=\|\mathbf X'_L\|_1 .
\]
In this notation $\mathbf X_L=\kappa_L(\mathbf s_L)$ and $Z_L(K_L)=\|\kappa_L(\mathbf s_L)\|_1$. By
\eqref{eq:pd-comparison} for $F(x)=|\,\|\kappa_L(x)\|_1-\rho|$ and by \eqref{eq:full},
\[
 \mathbb E|Z'_L-\rho|\leq\Ee|Z_L(K_L)-\rho|+Cl^{-2}
 \leq\bigl(\Ee(Z_L(K_L)-\rho)^2\bigr)^{1/2}+Cl^{-2}\longrightarrow0 .
\]
The sequences $\mathbf X'_L$ and $\mathbf s'_L$ differ only in entries that are at most $K_L/N$, hence
\[
 \|\mathbf X'_L-\mathbf s'_L\|_2^2=\sum_{i:Ns'_{L,i}\leq K_L}(s'_{L,i})^2
 \leq\frac{K_L}N\sum_i s'_{L,i}=\frac{K_L}N ,
\]
and $\mathbb E\|\mathbf X'_L-\rho\mathbf p_j\|_2^2\to0$ by \eqref{eq:pd-coupled}. We have to replace the
$\ell^2$ norm by the $\ell^1$ norm. Let $m\geq1$. The two sequences are nonnegative and have the sums
$Z'_L$ and $\rho$, so that
\[
 \sum_{i>m}|X'_{L,i}-\rho p_{j,i}|\leq\sum_{i>m}X'_{L,i}+\rho\sum_{i>m}p_{j,i}
 =Z'_L-\rho+\sum_{i\leq m}(\rho p_{j,i}-X'_{L,i})+2\rho\sum_{i>m}p_{j,i} .
\]
We add the first $m$ entries and use the Cauchy-Schwarz inequality,
\[
\begin{aligned}
 \|\mathbf X'_L-\rho\mathbf p_j\|_1
 &\leq2\sum_{i\leq m}|X'_{L,i}-\rho p_{j,i}|+|Z'_L-\rho|+2\rho\sum_{i>m}p_{j,i}\\
 &\leq 2\sqrt m\,\|\mathbf X'_L-\rho\mathbf p_j\|_2+|Z'_L-\rho|+2\rho\sum_{i>m}p_{j,i}.
\end{aligned}
\]
As $L\to\infty$, the expectations of the first two terms tend to zero, and by \eqref{eq:pd-uniform} the
third term has expectation at most $2\rho2^{-m}$. Since $m$ is arbitrary, it follows that
$\mathbb E\|\mathbf X'_L-\rho\mathbf p_j\|_1\to0$. By \eqref{eq:pd-uniform} we also have
$\rho\mathbf p_{j_L}\Longrightarrow\rho\mathbf P$ in $\ell^1$, because $j_L\to\infty$, and we conclude that
$\mathbf X'_L\Longrightarrow\rho\mathbf P$ in $\ell^1$.

The same limit holds for $\mathbf X_L=\kappa_L(\mathbf s_L)$. For a bounded continuous function
$\Phi\neq0$ on $\ell^1$ we apply \eqref{eq:pd-comparison} to the measurable function
$F=\Phi\circ\kappa_L/\sup|\Phi|$ from $\mathcal S$ to $[-1,1]$, which may depend on $L$, and get
\[
 \bigl|\mathbb E\Phi(\mathbf X'_L)-\Ee\Phi(\mathbf X_L)\bigr|\leq C\sup|\Phi|\,l^{-2}.
\]
This shows $\mathbf X_L\Longrightarrow\rho\mathbf P$ in $\ell^1$. The map $x\mapsto(x,x/\|x\|_1)$ is
continuous at every $x\neq0$, and $\|\rho\mathbf P\|_1=\rho>0$. With $\widehat{\mathbf X}_L=\mathbf X_L/\|\mathbf X_L\|_1$ for
$\mathbf X_L\neq0$ this proves \eqref{eq:pd-normalised}. Finally, for $1<q<\infty$,
\[
 \|\mathbf s_L-\mathbf X_L\|_q^q=\sum_{i:Ns_{L,i}\leq K_L}s_{L,i}^q
 \leq \Bigl(\frac{K_L}N\Bigr)^{q-1}\sum_i s_{L,i}=\Bigl(\frac{K_L}N\Bigr)^{q-1},
\]
and $\|x\|_q\leq\|x\|_1$ proves \eqref{eq:pd-limit}.
\end{proof}
\section*{Acknowledgements}
\addcontentsline{toc}{section}{Acknowledgements}
I thank Volker Betz for several useful discussions and for comments on the
manuscript. I also thank Dor Elboim for several useful discussions, some
time ago, about his paper with Allan Sly on infinite cycles in dimension
$d\geq5$~\cite{ES}. I thank my postdoctoral supervisor Lisa Hartung for
always having an open ear for me. My thanks also go to my research group for
the good working atmosphere.

\clearpage
\pdfbookmark[1]{References}{biblio}

\end{document}